\RequirePackage{silence}
\documentclass[a4paper,11pt]{amsart}
\usepackage[utf8]{inputenc}
\usepackage{csquotes}
\usepackage{amsmath, amssymb, amsthm, xcolor, enumerate, enumitem}
\usepackage[english]{babel}
\usepackage{tikz-cd}
\usepackage[all]{xy}
\usepackage{microtype}
\usepackage[colorlinks=true, citecolor=blue, linkcolor=blue, bookmarks=true]{hyperref}
\usepackage{bbm,stmaryrd}
\usepackage{mathrsfs}
\usepackage{graphicx}
\usepackage{adjustbox}
\usepackage{mathtools}
\usepackage{comment}

\usepackage{verbatim}
\DeclareFontFamily{U}{mathx}{\hyphenchar\font45}
\DeclareFontShape{U}{mathx}{m}{n}{
      <5> <6> <7> <8> <9> <10>
      <10.95> <12> <14.4> <17.28> <20.74> <24.88>
      mathx10
      }{}
\DeclareSymbolFont{mathx}{U}{mathx}{m}{n}
\DeclareFontSubstitution{U}{mathx}{m}{n}
\DeclareMathAccent{\widecheck}{0}{mathx}{"71}
\DeclareMathAccent{\wideparen}{0}{mathx}{"75}

\theoremstyle{plain}
\newtheorem{theorem}{Theorem}[section]
\newtheorem{lemma}[theorem]{Lemma}
\newtheorem{prop}[theorem]{Proposition}
\newtheorem{cor}[theorem]{Corollary}
\theoremstyle{definition}
\newtheorem{defn}[theorem]{Definition}
\newtheorem{notation}[theorem]{Notation}
\theoremstyle{remark}
\newtheorem*{remark*}{Remark}
\newtheorem{rmk}[theorem]{Remark}
\newtheorem{example}[theorem]{Example}
\numberwithin{equation}{section}

\allowdisplaybreaks
\newcommand{\KK}{\mathrm{KK}}
\newcommand{\Aut}{\operatorname{Aut}}
\newcommand{\triv}{\mathrm{triv}}
\newcommand{\End}{\operatorname{End}}
\newcommand{\Ad}{\operatorname{Ad}}
\newcommand{\Hilb}{\operatorname{Hilb}}
\newcommand{\Irr}{\operatorname{Irr}}
\newcommand{\ONB}{\operatorname{ONB}}
\newcommand{\Hom}{\operatorname{Hom}}

\newcommand{\cspan}{\overline{\mathrm{span}}}
\newcommand{\id}{\mathrm{id}}
\newcommand{\slim}{\mathrm{sot}\text{-}\mathrm{lim}}
\newcommand{\op}{\mathrm{op}}
\newcommand{\rev}{\mathrm{rev}}
\newcommand{\pr}{\mathrm{pr}}

\newcommand{\rotimes}{\mathbin{\overset{\mathrm{rev}}{\otimes}}}
\newcommand{\motimes}{\mathbin{\overset{\mathrm{max}}{\otimes}}}
\newcommand{\mboxtimes}{\mathbin{\overset{\mathrm{max}}{\boxtimes}}}

\newcommand{\bC}{\mathbb{C}}

\newcommand{\bG}{\mathbb{G}}
\newcommand{\bK}{\mathbb{K}}
\newcommand{\bN}{\mathbb{N}}
\newcommand{\bR}{\mathbb{R}}
\newcommand{\bT}{\mathbb{T}}
\newcommand{\bU}{\mathbb{U}}
\newcommand{\bM}{\mathbb{M}}
\newcommand{\bV}{\mathbb{V}}

\newcommand{\bZ}{\mathbb{Z}}

\newcommand{\bu}{\mathbbm{u}}
\newcommand{\bv}{\mathbbm{v}}

\newcommand{\cB}{\mathcal{B}}
\newcommand{\cC}{\mathcal{C}}
\newcommand{\cD}{\mathcal{D}}
\newcommand{\cH}{\mathcal{H}}

\newcommand{\cK}{\mathcal{K}}

\newcommand{\cL}{\mathcal{L}}
\newcommand{\cF}{\mathcal{F}}
\newcommand{\cG}{\mathcal{G}}
\newcommand{\cM}{\mathcal{M}}
\newcommand{\cU}{\mathcal{U}}
\newcommand{\cO}{\mathcal{O}}

\newcommand{\cT}{\mathcal{T}}

\newcommand{\cZ}{\mathcal{Z}}

\newcommand{\fl}{\mathfrak{l}}
\newcommand{\fr}{\mathfrak{r}}
\newcommand{\fs}{\mathfrak{s}}
\newcommand{\fu}{\mathfrak{u}}
\newcommand{\fv}{\mathfrak{v}}
\newcommand{\rs}{\mathrm{s}}
\newcommand{\fw}{\mathfrak{w}}

\newcommand{\fT}{\mathfrak{T}}
\newcommand{\ltau}{{\overline{\tau}}}
\newcommand{\lpi}{{\overline{\pi}}}
\newcommand{\lupsilon}{\overline{\upsilon}}
\newcommand{\lnu}{{\overline{\nu}}}

\newcommand{\im}{\mathrm{Im}}

\newcommand{\alg}{\mathrm{alg}}

\providecommand{\xto}{\xrightarrow}

\newcommand{\wh}{\widehat}

\DeclareMathOperator{\Ker}{Ker}
\DeclareMathOperator{\Rep}{Rep}
\DeclareMathOperator{\Dom}{Dom}

\DeclareMathOperator{\Cor}{Corr}

\newcommand{\bra}{\langle}
\newcommand{\ket}{\rangle}

\title[Quasicentral approximation properties for $\cC$-actions]{Quasicentral approximation properties for actions of unitary tensor categories}

\author{Sergio Girón Pacheco}
\address{\hskip-\parindent Sergio Girón Pacheco, Department of mathematics, KU Leuven, Celestijnenlaan 200B, 3001, Leuven, Belgium.}
\email{sergio.gironpacheco@kuleuven.be}

\author{Kan Kitamura}
\address{\hskip-\parindent Kan Kitamura, Department of Mathematics, College of Science, Rikkyo University, 3-34-1, Nishi-Ikebukuro, Toshima-ku, Tokyo, 171-8501, Japan; Center for Interdisciplinary Theoretical and Mathematical Sciences, RIKEN, 2-1 Hirosawa, Wako Saitama, 351-0198, Japan.}
\email{kan.kitamura@rikkyo.ac.jp}

\author{Robert Neagu}
\address{\hskip-\parindent Robert Neagu, Department of mathematics, KU Leuven, Celestijnenlaan 200B, 3001, Leuven, Belgium.}
\email{robert.neagu@kuleuven.be}

\thanks{RN funded by the European Union. Views and opinions expressed are however those of the authors only and do not necessarily reflect those of the European Union or the European Research Council. Neither the EU nor the ERC can be held responsible for them.}

\begin{document}

\begin{abstract}
In this article, we introduce and study amenability type conditions for actions of unitary tensor categories on C$^*$-algebras.
We call one of these properties the amplified QAP.
In particular, we show it coincides with known characterisations of amenability in various contexts such as group actions, Fell bundles, or actions of discrete quantum groups.
Among many desirable properties which are reminiscent of the classical notion of amenability in C$^*$-dynamics, we show that the amplified QAP yields that certain reduced and universal C$^*$-completions coincide.
Moreover, we prove that any action on a nuclear C$^*$-algebra which has the amplified QAP is $\KK^\cC$-equivalent to an outer, $\cO_\infty$-absorbing action on a Kirchberg algebra which has the amplified QAP.
As a consequence, we obtain large classes of actions with the amplified QAP on Kirchberg algebras.
\end{abstract}

\maketitle

\setcounter{tocdepth}{1}
\tableofcontents

\numberwithin{theorem}{section}	
\section*{Introduction}
\renewcommand*{\thetheorem}{\Alph{theorem}}

Motivated by the famous Banach--Tarski paradox, von Neumann introduced amenability as a lack of paradoxicality condition for groups. Later on, amenability was extended to a property of both C$^*$-algebras and von Neumann algebras in work of Lance \cite{Lance73}, Connes \cite{ConnesInj}, and Effros--Lance \cite{EffrosLance}.
Indeed, the von Neumann algebra of a discrete group $G$ is amenable if and only if the C$^*$-algebra of $G$ is amenable if and only if $G$ is amenable itself.
Since then, amenability (or lack thereof) has been at the core of the interplay between group theory, ergodic theory, and operator algebras.
Whether one wants to mention the Connes--Haagerup seminal classification of amenable factors \cite{ConnesInj, Haagerup}, the classification of actions of amenable groups on amenable factors \cite{connes1,connes2,jonesactions,ocneanu,SuthTake89,KawaSuthTake92,KataSuthTake98,Masuda13}, Popa's classification of amenable subfactors \cite{PO94, PO95}, Popa's deformation rigidity theory \cite{Popa}, or Elliott's classification programme for C$^*$-algebras and their group actions (see e.g.\ \cite{ElliottICM,IzumiICM,WilhelmICM,IzumiMatui21,StuartICM, DynamicalKP}), it is evident that the notion of amenability is a quintessential ingredient in the structure and classification of operator algebras and their dynamics.
This is further supported by \emph{no-go theorems} in the setting of actions of nonamenable groups, such as \cite{JonesNoGo,Popa06,BroVaes15}.

A significant conceptual leap was achieved in \cite{Zimmer78}, where Zimmer offered a paradigm shift and defined a measure-theoretic notion of amenability for actions of locally compact groups on probability spaces. This perspective demonstrated that amenability is not solely an intrinsic property of a group, but may instead manifest itself at the level of its actions. Through the lens of the Gelfand--Naimark duality, Zimmer's work naturally led to the question of whether one can extend amenability to group actions on operator algebras.
Indeed, shortly thereafter, Anantharaman--Delaroche initiated a systematic study of amenability in the context of actions on operator algebras.
She extended Zimmer’s notion to actions on von Neumann algebras \cite{AnantDelar79,AnantDelar82} and later developed a notion of amenability for C$^*$-dynamical systems \cite{AnantDelar87, AnantDelar02}.

One of the key features of amenability is that it comes in many different guises, each suited for different purposes. A particularly prevalent formulation is through approximation properties, such as the Følner condition for groups or the completely positive approximation property in the context of operator algebras.
These formulations are crucial for establishing the main aspects of the theory, such as that the reduced and full group C$^*$-algebras of an amenable group $G$ are canonically isomorphic. In fact, the latter characterises amenability of $G$. 

Mirroring the rich theory of amenable groups, amenability of a C$^*$-dynamical system can be characterised in several equivalent ways.
In \cite{AnantDelar87}, Anantharaman--Delaroche introduced an approximation type condition, called the quasicentral approximation property (or simply the QAP) for actions of discrete groups on commutative C$^*$-algebras.
Akin to the case of amenable groups, Anantharaman--Delaroche showed that the QAP is equivalent to the coincidence of the reduced and full crossed product C$^*$-algebras.
The QAP was further extended to the noncommutative setting by Buss--Echterhoff--Willett in \cite{BuEchtWil20,BuEchtWil24} and, as a result of a series of papers \cite{BeardenCrann22,Suzuki21,BuEchtWil20,Suzuki26,BuEchtWil24,OZSU21}, it was shown to be equivalent to the coincidence of the reduced and full crossed products.
Notably, the QAP has proven to be a powerful reformulation of amenability in the context of C$^*$-dynamical systems,
as is showcased in Suzuki's equivariant $\cO_2$-absorption theorem \cite{Suzuki21} and, more recently, in Gabe and Szabó's breakthrough classification of certain group actions on Kirchberg algebras \cite{GASZ25,DynamicalKP}.

 The Følner condition for groups can be easily seen to coincide with the existence of a net of finitely supported positive definite functions on the group converging pointwise to the unit function. Keeping this characterisation in mind, and the fact that amenability of a group ought to be equivalent to the amenability of its trivial action on the complex numbers, the QAP requires a net with suitable analogous conditions. 
Indeed, to account for the lack of commutativity and triviality of the action, one further requires the net to be approximately central and to exhibit some sort of approximate invariance under the action.
In the case of actions of discrete groups, we thus arrive at the following definition from \cite{BuEchtWil20}.

\begin{defn}\label{defn: QAPIntro}
    Let $(A,\alpha)$ be an action of a discrete group $\Gamma$ on a C$^*$-algebra $A$.
    Then $(A,\alpha)$ is said to have the \emph{quasicentral approximation property (QAP)} if there is a net $(\xi_i)_{i\in I}\in \ell^2(\Gamma,A)$ satisfying 
    \begin{enumerate}[leftmargin=*,label=(\roman*)]
        \item $\lVert \xi_i\rVert\leq 1$,
        \item $\lim_{i\in I} \lVert a\xi_i-\xi_ia\rVert=0$,
        \item $\lim_{i\in I}\langle \xi_i,\widetilde{\alpha}_g(\xi_i)\rangle a=a$,
    \end{enumerate}
    for all $g\in \Gamma$, $a\in A$, where $\widetilde{\alpha}_g(\xi_i)(h)=\alpha_g(\xi_i(g^{-1}h))$.
\end{defn}

In the present article, we develop and study a notion of amenability for actions of unitary tensor categories (or simply UTCs) on C$^*$-algebras. The theory of UTCs provides a unifying framework encompassing groups, their representation categories, and more general non-invertible symmetries arising in quantum field theory. In particular, actions of UTCs on operator algebras form an umbrella theory covering many familiar notions of symmetry, including group actions, anomalous actions, Fell bundles and actions of discrete quantum groups to name a few. The study of UTCs and their actions rose to prominence in operator algebras as a consequence of Jones' groundbreaking work on the index for subfactors \cite{jonessubfactors} and Popa's classification results for amenable subfactors \cite{PO94,PO95}.
Indeed, Popa's classifying invariant, the so-called standard invariant for a finite index, amenable, $\mathrm{II}_1$ subfactor $N\subset M$, canonically determines a UTC acting essentially uniquely on $N$. This observation brought to the forefront a rich dictionary connecting subfactors and actions of tensor categories on von Neumann algebras (see e.g.\ \cite{POVA15,JOPE19,TO21,HAYA00}). Within this framework, the notion of amenability for UTCs (or more precisely for their fusion rings), introduced by Hiai and Izumi in \cite{HIIZ98}, can be viewed as the categorical reformulation of Popa's amenability for subfactors.

Following the introduction of a notion of finite index for inclusions of C$^*$-algebras in \cite{Watatani90}, there has been growing interest in the structure and classification of actions of UTCs on C$^*$-algebras (see e.g.\ \cite{Izumi02,HAHP20,AFclass,intertwining,ARKIKU23,StableUniqUTC,KI26,HEPAMU26,EVJO25, KitZActions26}). An action of a unitary tensor category $\cC$ on a C$^*$-algebra $A$ is a representation of $\cC$ as $(A,A)$-correspondences.
More precisely, it is a unitary tensor functor $(\alpha,\fu)\colon \cC\rightarrow \Cor(A)$, where $\Cor(A)$ is the C$^*$-tensor category of nondegenerate $(A,A)$-correspondences.
Inspired by the quasicentral approximation property for group actions on C$^*$-algebras (see Definition~\ref{defn: QAPIntro}), we turn to defining an analogous notion for actions of UTCs.
An important ingredient to our definition is the $\cC$-equivariant structure on the $(A,A)$-correspondence arising from the $\ell^2$-direct sum of $\alpha(\pi)\otimes\alpha(\overline{\pi})$ over the representatives $\pi$ for irreducibles in $\cC$ (we denote this set by $\Irr(\cC)$).
This $\cC$-equivariant structure is induced from the canonical unitary half braiding on the ind-object $\bigoplus_{\pi\in \Irr(\cC)}\pi\otimes \lpi$ of $\cC$ (see e.g.\ \cite{NEYA16,KI26}).
We denote the resulting $\cC$-equivariant correspondence by $(\ell_\alpha^2(\Irr(\cC)),\bU)$, which is the natural replacement of the $G$-equivariant correpondence $(L^2(G,A),\widetilde{\alpha})$ appearing in Definition~\ref{defn: QAPIntro}.
To account for the fact that a tensor of irreducible objects is not necessarily irreducible, but rather decomposes as a direct sum of irreducible objects, we consider the $\cC$-equivariant structure on the amplified $(A,A)$-correspondence obtained by taking a countably infinite repeat of $\ell_\alpha^2(\Irr(\cC))$.
Denoting this amplified $\cC$-correspondence by $(\ell_\alpha^2(\cC), \bU^\infty)$, we arrive at the following definition.

\begin{defn}[Definition~\ref{defn: AmplifiedQAP}]\label{defnA}
Let $\cC$ be a unitary tensor category and $(A,\alpha,\fu)$ be a $\cC$-C$^*$-algebra.
We say that the action $(\alpha,\fu)$ has the \emph{amplified quasicentral approximation property} (amplified QAP) if there is a net \[(\xi_i)_{i\in I}\in \bigoplus_{\pi\in\Irr(\cC),n\in\mathbb{N}}^{\mathrm{alg}}\alpha(\pi)\otimes_A\alpha(\overline{\pi}) \subset \ell^2_\alpha(\cC)\] such that for any $\pi\in\Irr(\cC)$ and $\eta\in \alpha(\pi)$, we have 
		\begin{itemize}[leftmargin=*]
			\item
			$\sup_{i\in I}\|\xi_i\|\leq 1$, 
			\item
			$\lim_{i\in I} \| T_{\xi_i}^* \bU_\pi^{\infty} (\eta\otimes\xi_i) - \eta \| =0$, 
			\item
			$\lim_{i\in I} \| \bU_\pi^{\infty} (\eta\otimes\xi_i) - \xi_i\otimes\eta\| =0$, and
			\item
			$\lim_{i\in I} \| \bra\xi_i,\xi_i\ket \eta- \eta \| =0$.
		\end{itemize}
\end{defn}

By taking the net $(\xi_i)_{i\in I}$ in $\ell_\alpha^2(\Irr(\cC))$ instead, one can define a similar property which we call the quasicentral approximation property (QAP) (see Definition \ref{defn: QAP}).
In particular, note that the QAP always implies the amplified QAP. Although the converse holds for actions of groups (see Lemma \ref{lem:QAPampQAPgroups}), we do not know whether this is true in general. In upcoming work \cite{ISA}, we obtain the equivalence between the QAP and the amplified QAP for outer actions on Kirchberg algebras. Although the amplified QAP is more suitable for our purposes, we believe that it is an interesting problem whether or not the two notions coincide in general.

To establish the amplified QAP as an appropriate notion of amenability, we start by showing some essential prerequisites. Notably, we show that every action of an amenable UTC satisfies the (amplified) QAP and similarly that the regular actions of $\cC$ on itself, and of certain tensor subcategories $\cD$ on $\cC$, always satisfy the QAP. Moreover, as a consequence of Tomatsu's work \cite{TO06}, we show that given a compact quantum group $\bG$, the trivial action of $\Rep(\bG)$ has the (amplified) QAP if and only if the Pontryagin dual of $\bG$ is amenable as a discrete quantum group.
We continue by comparing our amplified QAP with notions of amenability that have appeared in the literature for specific classes of tensor categories.
Firstly, in the case of group actions, our (amplified) QAP coincides with the quasicentral approximation property in Definition~\ref{defn: QAPIntro}.
Secondly, in the setting of Fell bundles, the (amplified) QAP is equivalent to the so-called Exel--Ng approximation property \cite{Exel,ExelNg}.
Furthermore, when the acting category is the representation category of a compact quantum group, the amplified QAP provides a weakening of a similar approximation property introduced in \cite[Definition~4.1]{VV07}.
More recently, the notion of amenability for actions of discrete quantum groups on von Neumann algebras has attracted considerable attention \cite{Moakhar25, DeCommerDeRo24, DeCommerDeRo25, DeRo26}.
In Proposition~\ref{prop: DeSqComparison}, we show that under the Kac type assumption, the amplified QAP of a $\Rep(\bG)$-action yields that the induced discrete quantum group action on the double dual is amenable.

We also show various desirable permanence properties which play a crucial role in obtaining further examples of actions which have the (amplified) QAP.
Let us cherry-pick a few such properties; we refer the reader to Section \ref{sect: Amenable} for the precise statements of the mentioned permanence properties below.

\begin{theorem}\label{thm:permanenceintro}
The amplified QAP is preserved under countable inductive limits, Morita equivalence, ideals, quotients, and split extensions.
\end{theorem}

On a more conceptual level, we show an analogue of the well-known characterisation of amenability for group actions given by the isomorphism of the reduced and full crossed products. To an action of a unitary tensor category, we associate a symmetric enveloping algebra together with natural reduced and full C$^*$-completions (see Appendix~\ref{sect: Completions}).
Note that this construction has already appeared in the case of actions on unital C$^*$-algebras \cite{BIKALORE15,JOPE19}, but we provide a construction which works in full generality. In this setting, we prove that the amplified QAP forces the reduced and full completions to coincide. Furthermore, under the amplified QAP, if the initial C$^*$-algebra is nuclear, then the resulting crossed product completion is nuclear as well. 

\begin{theorem}[Theorem~\ref{thm_balanced_rep}]\label{thm: CrossedProdGen}
	Let $(A,\alpha,\fu)$ be a $\cC$-C$^*$-algebra and $(B,\beta,\fv)$ be a $\cC^{\rev}$-C$^*$-algebra. If $(\alpha,\fu)$ has the amplified QAP, then the canonical surjection $\cC\ltimes_{f}(A\otimes B) \to \cC\ltimes_{r} (A\otimes B)$ is a $*$-isomorphism. 
	If moreover $A$ and $B$ are both nuclear and $\alpha(\pi)$ and $\beta(\pi)$ are countably generated as Hilbert modules for all $\pi\in\Irr(\cC)$, then $\cC\ltimes_{r} (A\otimes B)$ is also nuclear.
\end{theorem}

In \cite[Proposition~4.4]{VV07}, Vaes and Vergnioux show that their notion of amenability for actions of discrete quantum groups yields the coincidence of the reduced and full crossed products in this setting.
As a consequence of Theorem~\ref{thm: CrossedProdGen}, we show that although the amplified QAP is formally weaker than the notion of amenability from \cite[Definition~4.1]{VV07}, it still yields that the reduced and full crossed products are isomorphic.
Moreover, as in Theorem~\ref{thm: CrossedProdGen}, nuclearity is preserved under the crossed product construction.

\begin{cor}[Theorem~\ref{thm_aQAP_crossprod_nuclear}]\label{thm: QuantGrpsIntro}
	Let $\bG$ be a compact quantum group, $A$ be a C$^*$-algebra, and $\gamma\colon A\to \prod_{\pi\in\Irr(\bG)}\cB(\cG_\pi)\otimes A$ be a left $\widecheck{\bG}$-action on $A$ such that the induced $\Rep(\bG)$-action on $A$ has the amplified QAP. 
	Then, the canonical quotient map $\widecheck{\bG}\ltimes_f A \to \widecheck{\bG}\ltimes_r A$ is a $*$-isomorphism. 
	If moreover $A$ is nuclear, then so is $\widecheck{\bG}\ltimes_r A$. 
\end{cor}
Following the advances in the Elliott classification programme, there has been growing interest in understanding when classifiability is preserved under dynamical constructions, such as crossed products (see e.g.\ \cite{MatuiSato1,MatuiSato2,Sato,GaGeKrNa,GaGeNaVa,AIJiangSu26} and \cite[Sections 11 and 12]{99problems}). We note that both Theorem~\ref{thm: CrossedProdGen} and Corollary~\ref{thm: QuantGrpsIntro} fall into the scope of this study, showing the preservance of nuclearity under crossed product constructions of actions of unitary tensor categories.

In general, it is a difficult task to construct outer actions of UTCs on simple, amenable C$^*$-algebras. Although there has been substantial progress through inductive limit constructions \cite{AFclass,EVJO25}, the first systematic constructions of actions of UTCs on simple, amenable C$^*$-algebras have recently appeared in work of the second-named author \cite{KI26, KitZActions26}.
In particular, the actions in \cite{KI26} are obtained via the Toeplitz--Pimsner construction.
The rest of the article is devoted to adapting the construction in \cite{KI26} to obtain a large class of actions of nonamenable UTCs satisfying the (amplified) QAP.
Inspired by a result of Ozawa--Suzuki \cite[Theorem~6.1]{OZSU21} (see also \cite{Meyer21}), we will show that, tensoring a suitable copy of $\cO_\infty$, the UTC equivariant Toeplitz--Pimsner construction preserves the amplified QAP under some mild assumptions on the C$^*$-correspondence.
As a consequence, we get the following result.

\begin{theorem}[Theorem~\ref{thm:mainv2}]\label{thmB}
	Let $\cC$ be a unitary tensor category with $\Irr(\cC)$ countable, $A$ be a nonzero separable nuclear C$^*$-algebra, and $(\alpha, \fu)$ be a $\cC$-action on $A$ that has the amplified QAP. 
	Then, there is a unital Kirchberg algebra $B$ with a $\cC$-action $(\beta,\fv)$ which is outer, $\cO_\infty$-absorbing, and has the (amplified) QAP such that $(A,\alpha,\fu)$ and $(B,\beta,\fv)$ are $\KK^\cC$-equivalent. 
\end{theorem}

The key ingredient for obtaining Theorem~\ref{thmB} is the preservance of the amplified QAP under a suitable variation of the UTC equivariant Toeplitz--Pimsner construction.
We briefly describe the strategy underlying how we obtain this ingredient. Fix a separable $\cC$-C$^*$-algebra $(A,\alpha,\fu)$ such that $(\alpha,\fu)$ has the amplified QAP, and a nondegenerate, faithful $\cC$-$(A,A)$-correspondence $(E,\varphi,\bv)$.
Unraveling the structure of the canonical gauge action on the Toeplitz--Pimsner algebra $\cT_E$ (see Lemma~\ref{lemma: CircleCrossedProd}), we first show that the induced $\cC$-action on the crossed product $\cT_E\rtimes\bT$ has the amplified QAP. We would want to deduce that the induced action on $\cT_E$ has the amplified QAP as in \cite{OZSU21}. However, we can not show this, and do not have access to a strategy as in \cite{OZSU21}
as we lack a characterisation of the amplified QAP in terms of a suitable equivariant conditional expectation on the centre of the double dual. One of the main technical issue to obtain such a characterisation is that unlike in the case of a group action, a UTC action on a C$^*$-algebra does not restrict to an action on its centre. To overcome this issue, we show that assuming a property which is reminiscent of Gabe and Szabó's isometric shift-absorption \cite{DynamicalKP}, the amplified QAP is preserved under integer crossed products (Lemma~\ref{lem_aQAP_permanence_cross_ISA}).
To use this lemma, we consider $\cO_\infty$ together with an outer $\bZ$-action $\delta$ and perform the Toeplitz construction with the correspondence $E\boxtimes \delta$ instead.
Using Takai's duality and that the amplified QAP is preserved under equivariant Morita equivalence, we can show that the canonical $\cC$-action on $\cT_{E\boxtimes\delta}$ has the amplified QAP (Lemma~\ref{lemma: CircleCrossedProdQAP}).
Essentially since $\cO_\infty$ is $\KK$-equivalent to $\bC$, the argument in Theorem~\ref{thm:mainv2} finishes the proof of Theorem~\ref{thmB}.

Finally, applying Theorem~\ref{thmB} to the right-regular action of a unitary tensor category $\cC$ and to the trivial action of the representation category of a compact quantum group, we obtain the following examples of actions with the (amplified) QAP.

\begin{cor}[Corollary~\ref{cor_O2Actions}]\label{cor: Intro} The following statements hold.
\begin{enumerate}[leftmargin=*,label=(\roman*)]
\item Any countable unitary tensor category $\cC$ admits an outer, $\cO_2$-stable action on $\cO_2$ which has the (amplified) QAP.
\item Let $\bG$ be a coamenable compact quantum group with $\Irr(\bG)$ countable.
For any unital Kirchberg algebra $A$, there is an outer, $\cO_\infty$-stable $\Rep(\bG)$-action on $A$ satisfying the (amplified) QAP.
\end{enumerate}
\end{cor}

The structure of this article is as follows.
In Section~\ref{sect: notation} we set up some notation which we will use throughout, while Section~\ref{subsect: UTCs} offers a brief introduction into unitary tensor categories and their actions.
In particular, after discussing $\cC$-equivariant structures on C$^*$-correspondences as well as $\cC$-equivariant morphisms (called $\cC$-cocycle morphisms), we collect a few preliminaries regarding $\cC$-equivariant extension theory.
In Section~\ref{sect: Amenable} we introduce and study both the QAP and the amplified QAP.
In addition to providing examples and numerous permanence properties, we prove Theorem~\ref{thm: CrossedProdGen}.
Then, in Section~\ref{sect: vNa} we show how to extend actions on C$^*$-algebras to von Neumann completions under suitable Hilbert space representations and formulate an equivalent approximation property for the induced action on the double dual.
In Sections~\ref{sect: Groups} and \ref{sect: QuantumGroups} we recast these approximation properties of Section \ref{sect: Amenable} in various particular situations, such as group actions, Fell bundles, anomalous actions, and actions of discrete quantum groups.
Furthemore, in Section~\ref{sect: QuantumGroups} we prove Corollary~\ref{thm: QuantGrpsIntro}.
The last two sections are devoted to proving Theorem~\ref{thmB}.
Indeed, in Section~\ref{subsect: ToeplitzPimsner} we obtain important structural results regarding the Toeplitz--Pimsner construction together with its canonical gauge action, while in Section~\ref{sect: outerQAP} we use these results to obtain Theorem~\ref{thmB} and Corollary~\ref{cor: Intro}.
Finally, Appendix~\ref{sect: Completions} deals with constructing various C$^*$-completions of the symmetric enveloping algebra of a $\cC\boxtimes \cC^\rev$-C$^*$-algebra, generalising the more familiar notions of the reduced and full crossed product C$^*$-algebras of actions of (discrete quantum) groups.

\subsection*{Acknowledgements}
 KK thanks Yuki Arano, Yosuke Kubota, and Yuhei Suzuki for stimulating discussions.
 SGP was supported by the postdoctoral fellowship 1249225N of the Research Foundation Flanders (FWO).
 KK was supported by JSPS KAKENHI Grant Number 25K17272.
 RN was supported by the European Research Council under the European Union's Horizon Europe research and innovation programme (ERC grant AMEN-101124789) and by the postdoctoral fellowship 1204626N of the Research Foundation Flanders (FWO).

 For the purpose of open access, the authors have applied a CC BY public copyright license to any author accepted manuscript version arising from this submission.

 \subsection*{AI Statement}
 All original mathematical ideas in this work come from the authors and the existing literature. 
 However, we have guided GPT 5.6 to produce an initial draft of the estimations in the first part of the proof of Lemma~\ref{lem_weakExelNg_aQAP} and to check the calculation showing that $\iota_1$ is injective in the proof of Lemma~\ref{lem:outernesstoeplitz}.
 Moreover, AI has been occasionally used for literature search of known results and language editing.

\allowdisplaybreaks

\section{Notation}\label{sect: notation}
\numberwithin{theorem}{section}
Throughout this article, we will denote by $\cC$ a unitary tensor category, by $\otimes$ its monoidal product and by $1_{\cC}$ the tensor unit.
However, we will often simply denote $1_{\cC}$ by $1$ when it is clear from the context.
We will call $\cC$ countable if the set of isomorphism classes of irreducible objects is countable and we denote by $\Irr(\cC)$ a choice of representatives for these isomorphism classes such that $1_\cC\in \Irr(\cC)$. Greek letters $\alpha,\beta,\gamma$ will stand for unitary tensor functors, while objects in $\cC$ will be denoted by Greek letters $\pi,\tau,\upsilon,\sigma,\varsigma,\omega$. We denote by $\cC^{\rev}$ the unitary tensor category $\cC$ equipped with the reversed monoidal structure where we write $\pi\rotimes \tau\coloneqq \tau\otimes\pi$.

All Hilbert modules will have module structures and inner products on the right (in particular inner products will be right linear).
If $E$ and $E'$ are Hilbert $B$-modules, we denote by $\cL(E,E')$ the Banach space of adjointable $B$-linear maps between $E$ and $E'$ and by $\cK(E,E')$ the compact operators from $E$ to $E'$, i.e.\ the norm closure of the finite rank operators in $\cL(E,E')$. 
We simply denote $\cL(E,E)$ and $\cK(E,E)$ by $\cL(E)$ and $\cK(E)$ respectively. 
Recall that $\cL(E)$ is a C$^*$-algebra and that $\cK(E)\subset\cL(E)$ is a closed ideal such that the induced $*$-homomorphism $\cL(E)\to\cM(\cK(E))$ is an isomorphism. 
A Hilbert $B$-module $E$ is called an $(A,B)$-correspondence if it is equipped with a left $A$-action, i.e.\ a $*$-homomorphism $\varphi\colon A\rightarrow\cL(E)$.
In this case, we denote the correspondence by $(E,\varphi)$ or simply by $E$ when $\varphi$ is understood from the context. If $E$ and $E'$ are $(A,B)$-correspondences, then we denote by $\Hom(E,E')$ those operators in $\cL(E,E')$ that also commute with the left $A$-action and denote $\Hom(E,E)$ by $\End(E)$. 
If $T,S\in \cL(A,E)$ we sometimes denote by $\langle T,S\rangle=T^*S\in \cM(A)$.
Furthermore, if $E$ is an $(A,A)$-correspondence, we often identify $\cK(A,E)$ with $E$ as $(A,A)$-correspondences.

For an $(A,B)$-correspondence $E_1$ and a $(B,C)$-correspondence $E_2$, we denote their internal tensor product by $E_1\otimes_{B} E_2$ (sometimes omitting the subscript).
If $e_1\in E_1$ and $e_2\in E_2$, we simply write $e_1\otimes e_2$ for an elementary tensor in the internal tensor product. Moreover, if $E$ is an $(A,A)$-correspondence we denote by $E^{\otimes_A n}$, or simply $E^{\otimes n}$, its $n$-fold internal tensor product. Likewise, when we consider tensor products of operators $T_1, T_2$ between C$^*$-correspondences, we denote their tensor product by $T_1\otimes T_2$, where we assume that $T_2$ is linear with respect to the left module structure. 
We denote by $A$ the $(A,A)$-correspondence that is $A$ as a vector space with left and right actions given by the multiplication in $A$ and the inner product $\langle a,b\rangle=a^*b$. To emphasise the left and right actions on an $(A,B)$-correspondence $E$, we sometimes denote these by $a\rhd \xi$ and $\xi\lhd b$ for $a\in A$, $b\in B$ and $\xi\in E$.
However, we will always suppress the notation when the actions are clear from the context. We denote the algebraic direct sum of $(A,B)$-correspondences $E_i$ for $i$ in some indexing set $I$ by $\bigoplus_i^{\alg} E_i$ and by $\bigoplus_i E_i$ its $\ell^2$-completion. For an $(A,B)$-correspondence $E$ we let $E^{\oplus n}\coloneqq\bigoplus_{i=1}^n E$ and $E^{\oplus\infty}\coloneqq \bigoplus_{n\in \bN} E$.

We say that an $(A,B)$-correspondence $E$ is \emph{nondegenerate} if $E=\overline{AE}=AE$ where the last equality is by Cohen factorisation.
Moreover, we say $E$ is \emph{proper} if the left action consists of compact operators and that $E$ is \emph{full} if the closed ideal generated by the right inner product coincides with $B$. Finally, we will say that $E$ is \emph{faithful} if the left action is injective.

Whenever $E$ is a nondegenerate $(A,A)$-correspondence, and $e_\lambda$ is an approximate unit for $A$, then $e_\lambda\otimes \xi$ and $\xi\otimes e_\lambda$ converges in $A\otimes_A E$ and $E\otimes_A A$ respectively. We denote the resulting limits, which are independent of the choice of approximate unit, by $1_{\cM(A)}\otimes \xi$ and $\xi\otimes 1_{\cM(A)}$ respectively. If $\phi\colon A\rightarrow B$ is a $*$-homomorphism, then we also denote by $\xi\otimes 1_{\cM(B)}$ the limit of $\xi\otimes f_\lambda\in E\otimes_A B$ for an approximate unit $f_\lambda$ of $B$. Note the following well-known fact that we will use often.
\begin{rmk}\label{rmk:adjointabletocompacts}
For Hilbert $B$-modules $E$ and $E'$ we have a mapping
\[
\cL(E,E')\rightarrow \cL(\cK(E),\cK(E,E'))
\]
given by postcomposition. This mapping is easily seen to be a $*$-isomorphism when $E=E'$. Thus we may identify these C$^*$-algebras where convenient. 
\end{rmk}

\par For an $(A,B)$-correspondence $E$ and a Hilbert $A$-module $E'$ with $\xi\in E'$ we write
\begin{align*}
T_{\xi}\colon E&\rightarrow E'\otimes_A E\\
\eta&\mapsto \xi\otimes \eta.
\end{align*}
Note that $T_{\xi}\in\cL(E,E'\otimes E)$ with adjoint given by $T_{\xi}^*(\zeta\otimes \eta)=\langle\xi,\zeta\rangle\eta$.

\begin{lemma}\label{lem:creationcompact}
    Suppose $E$ is a nondegenerate, proper $(A,B)$-correspondence and $E'$ is a proper $(B,C)$-correspondence. Then for $\xi\in E$ the operator $T_{\xi}\in \cL(E',E\otimes_B E')$ is compact.
\end{lemma}
\begin{proof}
    Denote by $\varphi\colon A\rightarrow \cK(E)$ the left action. As $E$ is nondegenerate there exists $a\in A$ and $\eta\in E$ such that $\xi=a\eta$. Then one has that
    \[
    T_{\xi}=(\varphi(a)\otimes \id_{E'})T_\eta.
    \]
    It follows from \cite[Proposition 4.7]{Lance95} that $\varphi(a)\otimes \id_{E'}\in\cK(E\otimes_B E')$ and hence $T_{\xi}\in \cK(E',E\otimes_B E')$.
\end{proof}

Given a C$^*$-algebra $B$ and Hilbert $B$-modules $E$ and $E'$, we shall adopt the following convention: for $a\in\cL(E)$, $b\in \cL(E',E)$, $c\in\cL(E,E')$, and $d\in \cL(E')$, we let \[
\left(\begin{array}{cc} a& b \\ c& d \end{array}\right) \in \cL(E\oplus E')
\]
denote the element $x\in \cL(E\oplus E')$ such that $p_E x p_E=a$, $p_E x p_{E'} =b$, $p_{E'} x p_E =c$, and $p_{E'} xp_{E'}=d$, where $p_E, p_{E'}\in\cL(E\oplus E')$ are the projections onto $E$ and $E'$ respectively.

Given C$^*$-algebras $A$ and $B$, we denote their minimal (or spatial) tensor product by $A\otimes B$ and their maximal tensor product by $A\motimes B$.
Finally, we write $\bK$ for the C$^*$-algebra of compact operators on a separable infinite dimensional Hilbert space.

\section{Unitary tensor categories and their actions}\label{subsect: UTCs}
In this section, we offer a brief introduction to unitary tensor categories and their actions on C$^*$-algebras.
We note that the term \emph{unitary tensor category} follows the conventions of \cite{AFclass} for example.
We refer the reader to \cite[Sections~2.1 and 2.2]{NETU13} and \cite{intertwining} for a more detailed introduction to unitary tensor categories.
All categories in this section will be \emph{$\mathbb{C}$-linear}, that is an additive category such that its space of morphisms $\Hom(\pi,\tau)$ between any two objects $\pi,\tau$ is a $\mathbb{C}$-vector space and the composition of morphisms yields a bilinear map $\Hom(\pi,\tau)\times \Hom(\tau,\upsilon)\rightarrow \Hom(\pi,\upsilon)$ for any $\pi,\tau,\upsilon\in \cC$. Let us recall the definition of a C$^*$-category with direct sums.
\begin{defn}
A $\mathbb{C}$-linear additive category $\cC$ is called a C$^*$-category if the following conditions hold.
\begin{enumerate}[leftmargin=*,label=(\roman*)]
   \item There is an involutive antilinear contravariant endofunctor $*$ of $\cC$ which is the identity on objects.
   The image of a morphism $f$ in the category under $*$ will be denoted by $f^*$.
    \item For each $\pi,\tau\in\cC$, $\Hom(\pi,\tau)$ is equipped with a complete norm.
    Moreover, for any $f\in \Hom(\pi,\tau)$ and $g\in\Hom(\tau,\upsilon)$, $\|gf\|\leq\|g\|\|f\|$.
    \item For each $\pi,\tau\in\cC$ and $f\in\Hom(\pi,\tau)$, $\|f\|^2=\|f^*f\|$. 
    \item $\cC$ is unitarily Cauchy complete (see \cite[Assumption 2.7]{CHHPJOPE22}). Firstly, this means that every projection splits, i.e.\ for any object $\pi\in\cC$ and for any projection $p\in\Hom(\pi,\pi)$ (i.e., $p=p^*=p^2$), there is an object $\pi_p\in\cC$ with an isometry $v\in\Hom(\pi_p,\pi)$ (i.e., $v^*v=\id_{\pi_p}$) such that $vv^*=p$. Moreover, unitary direct sums exist, i.e.\ for $\pi,\tau\in \cC$ there is an object $\pi\oplus\tau$ equipped with $j_\pi\in\Hom(\pi,\pi\oplus\tau)$ and $j_\tau\in\Hom(\tau,\pi\oplus\tau)$ such that $j_\pi$ and $j_\tau$ are isometries satisfying $j_\pi j_\pi^* + j_\tau j_\tau^* =\id_{\pi\oplus\tau}$. 
\end{enumerate}
\end{defn}
\begin{example}
    For C$^*$-algebras $A$ and $B$, the category $\Cor(A,B)$ of nondegenerate $(A,B)$-correspondences with the set of morphisms from $E\in\Cor(A,B)$ to $E'\in\Cor(A,B)$ equal to $\Hom(E,E')$ is a C$^*$-category.
\end{example}

Let $\cC$ and $\mathcal{D}$ be C$^*$-categories.
A functor $\alpha\colon\cC\rightarrow \mathcal{D}$ is called a \emph{C$^*$-functor} if the induced mappings  $\Hom(\pi,\tau)\to\Hom(\alpha(\pi),\alpha(\tau))$ are $\mathbb{C}$-linear and $*$-preserving.
Then, a natural transformation $\nu\colon\alpha\rightarrow \beta$ between C$^*$-functors is called an \emph{isometry} if $\nu_\pi^*\nu_\pi=\id_{\alpha(\pi)}$ for all $\pi\in \cC$. Moreover, $\nu$ is called a \emph{unitary} if it is a surjective isometry in which case $\nu_\pi\nu_\pi^*=\id_{\beta(\pi)}$ for all $\pi\in\cC$.
We will now define C$^*$-tensor categories.

\begin{defn}{(see e.g.\ \cite{JP16})}\label{defn:C*tensor}
    A \emph{$\rm{C}^*$-tensor category} is a $\rm{C}^*$-category $\mathcal{C}$ together with a $\mathbb{C}$-linear bifunctor $\cdot\otimes\cdot\colon\mathcal{C}\times\mathcal{C} \rightarrow \mathcal{C}$, a distinguished object $1_\mathcal{C} \in \cC$ and unitary natural isomorphisms 
        \begin{align}
            \omega_{\pi,\tau,\upsilon}\colon (\pi \otimes \tau) \otimes \upsilon \rightarrow \pi \otimes (\tau \otimes \upsilon),\\
            \lambda_\pi\colon (1_\mathcal{C} \otimes \pi) \rightarrow \pi,\nonumber\\
            \rho_\pi\colon ( \pi \otimes 1_\mathcal{C}) \rightarrow \pi,\nonumber
        \end{align} 
such that $(f \otimes g)^* = (f^* \otimes g^*)$ for $f\in \Hom(\pi,\tau)$ and $g\in \Hom(\upsilon,\sigma)$, the diagrams
\begin{equation}
\begin{tikzcd}[column sep=0.3em]
 {}
&((\sigma\otimes \pi)\otimes \tau)\otimes \upsilon \arrow{dl}{\omega_{\sigma,\pi,\tau}\otimes \operatorname{id_\upsilon}} \arrow{drr}{\omega_{\sigma\otimes \pi,\tau,\upsilon}}
& {}  \\
(\sigma\otimes(\pi\otimes \tau))\otimes \upsilon \arrow{d}{\omega_{\sigma,\pi\otimes \tau,\upsilon}}
& & & (\sigma\otimes \pi)\otimes (\tau\otimes \upsilon) \arrow{d}{\omega_{\sigma,\pi,\tau\otimes \upsilon}} \\
\sigma\otimes ((\pi\otimes \tau)\otimes \upsilon) \arrow{rrr}{\operatorname{id_\sigma}\otimes \omega_{\pi,\tau,\upsilon}}
& & & \sigma\otimes (\pi\otimes(\tau\otimes \upsilon))
\end{tikzcd}
\end{equation}
\vspace{-1em}
and 
\begin{equation}
\begin{tikzcd}
(\pi\otimes 1_{\mathcal{C}})\otimes\arrow{rr}{\omega_{\pi,1,\tau}}\arrow{dr}[swap]{\rho_\pi\otimes \id_\tau} \tau& {} & \pi\otimes (1_{\mathcal{C}}\otimes \tau)\arrow{dl}{\id_\pi\otimes\lambda_\tau}\\
{}&\pi\otimes \tau&{}
\end{tikzcd}
\end{equation} commute for any $\pi,\tau,\upsilon,\sigma\in \cC$.\footnote{Note that in \cite{NETU13} it is assumed that $\rho_{1_\cC}=\lambda_{1_{\cC}}$, but this is immediate by \cite[Corollary 2.2.5]{EGNO}.} 
Moreover, $\cC$ is said to be \emph{strict} if the morphisms $\omega,\lambda,\rho$ are the identity morphisms.
\end{defn}

We call the structure morphisms $\omega$ as in Definition \ref{defn:C*tensor} associated to a C$^*$-tensor category its \emph{associators} and the maps $\lambda$ and $\rho$ the \emph{unitors}. We call an object $\pi\in \cC$ such that $\Hom(\pi,\pi)\cong \mathbb{C}$ \emph{irreducible} or \emph{simple}.

\begin{defn}
Given C$^*$-tensor categories $\cC$ and $\cD$ with associators $\omega$ and $\chi$ respectively, $(\alpha,\fu)\colon\mathcal{C}\to \cD$ is a unitary tensor functor if \[\fu\coloneqq\{\fu_{\pi,\tau}\colon \alpha(\pi)\otimes \alpha(\tau)\rightarrow \alpha(\pi\otimes \tau)\}_{\pi,\tau\in\cC}\] is a family of unitary natural isomorphisms such that
\begin{equation*} 
\begin{tikzcd}[column sep=5em]
(\alpha(\pi)\otimes \alpha(\tau))\otimes \alpha(\upsilon)\arrow[r,"\chi_{\alpha(\pi),\alpha(\tau),\alpha(\upsilon)}"]\arrow[d,"\fu_{\pi,\tau}\otimes\id_{\alpha(\upsilon)}"]  & \alpha(\pi)\otimes (\alpha(\tau) \otimes \alpha(\upsilon)) \arrow[d,"\id_{\alpha(\pi)}\otimes \fu_{\tau,\upsilon}"] \\
\alpha(\pi \otimes \tau)\otimes \alpha(\upsilon) \arrow[d,"\fu_{\pi \otimes \tau,\upsilon}"] & \alpha(\pi)\otimes \alpha(\tau \otimes \upsilon) \arrow[d,"\fu_{\pi, \tau\otimes \upsilon}"]\\
\alpha((\pi \otimes \tau)\otimes \upsilon )\arrow[r,"\alpha(\omega_{\pi,\tau,\upsilon})"] & \alpha(\pi\otimes (\tau \otimes \upsilon))
\end{tikzcd}
\end{equation*}
commutes for all $\pi,\tau,\upsilon\in \cC$, there is a unitary isomorphism $\alpha(1_\cC)\cong 1_\cD$, and $\alpha(f)^*=\alpha(f^*)$ on morphisms $f$ in the category $\cC$.
If the family of unitary isomorphisms $\fu$ makes the diagram above commute, we will often say that the family is \emph{coherent}.
\end{defn}
\begin{defn}
Two unitary tensor functors $(\alpha,\fu),(\beta,\fv)\colon \cC\rightarrow \cD$ are said to be \emph{unitarily monoidally isomorphic} if for any $\pi\in\cC$ there exists a unitary natural isomorphism $\bv_{\pi}\colon \alpha(\pi)\rightarrow \beta(\pi)$ such that 
\[
\fv_{\pi,\tau}(\bv_\pi\otimes \bv_\tau)=\bv_{\pi\otimes \tau}\fu_{\pi,\tau}
\]
for all $\pi,\tau\in \cC$. 
\end{defn}
Following the definition above, two C$^*$-tensor categories $\cC$ and $\cD$ are said to be \emph{unitarily monoidally equivalent} (or simply equivalent) if there exist tensor functors $\alpha\colon \cC \to \cD$ and $\beta\colon \cD\to\cC$ such that $\alpha\beta$ and $\beta\alpha$ are unitarily monoidally isomorphic to the identity functors. In this case we call $\alpha$ a unitary monoidal equivalence and $\beta$ a \emph{quasi-inverse} for $\alpha$.
\begin{defn}\label{defn: UTC}
Let $\cC$ be a C$^*$-tensor category.
Then $\cC$ is called a unitary (or rigid) C$^*$-tensor category if $\Hom(1_{\cC},1_{\cC})\cong \mathbb{C}$ and for any $\pi\in\cC$, there exist $\overline{\pi}\in\cC$ together with morphisms $\overline{R}_\pi\colon 1_{\cC}\rightarrow \pi\otimes \overline{\pi}$, $R_\pi\colon 1_{\cC}\rightarrow \overline{\pi}\otimes \pi$ such that suppressing the associators and unitors for brevity
\begin{equation*}
    (\overline{R}_\pi^*\otimes \id_\pi)(\id_\pi\otimes R_\pi)=\id_\pi
\end{equation*}
and 
\begin{equation*}
    (R_\pi^*\otimes \id_{\overline{\pi}})(\id_{\overline{\pi}}\otimes \overline{R}_\pi)=\id_{\overline{\pi}}.
\end{equation*}
These two equalities above are called the \emph{conjugate equations}, while the morphisms $(R,\overline{R})$ are said to be solutions of the conjugate equations and $\overline{\pi}$ the \emph{dual} of $\pi$.
\end{defn}
Note that conjugate equations make sense in a general C$^*$-tensor category. 
The conjugate equations ensure that the Hom spaces of unitary tensor categories are always finite dimensional which moreover implies that every object can be written as a finite direct sum of irreducible objects. 

By Maclane's strictness theorem, every C$^*$-tensor category is unitarily monoidally equivalent to a strict C$^*$-tensor category.
Thus, often we may assume that $\cC$ is strict without loss of generality. For the remainder of the paper, all unitary tensor categories will be assumed to have trivial unitors. However, we will not generally assume that the associator is trivial due to the following running example.

\begin{example}\label{exm:HilbG}
    Let $\Gamma$ be a countable discrete group. We denote by $\Hilb_\Gamma$ the unitary tensor category whose objects are finite-dimensional $\Gamma$-graded Hilbert spaces, i.e.\ finite-dimensional Hilbert spaces $\mathcal{H}$ endowed with a decomposition $\mathcal{H}=\bigoplus_{g\in \Gamma} \mathcal{H}_g$. The morphisms are linear maps that preserve the $\Gamma$-grading. The tensor product is the usual Hilbert space tensor product with the grading defined by \[(\mathcal{H}\boxtimes\mathcal{K})_g=\bigoplus_{hk=g}\mathcal{H}_h\boxtimes \mathcal{K}_{k}.\]The isomorphism classes of irreducible objects in this category are indexed by group elements in $\Gamma$. We denote these graded Hilbert spaces by $\mathbb{C}_g$ where
    \[(\mathbb{C}_g)_h=\begin{cases}\mathbb{C}\ \text{if}\ g=h,\\
    0\ \text{otherwise}.
    \end{cases}\]Moreover, the duals of $\Hilb_\Gamma$ are determined by sending the Hilbert space on the $g$-th grading to its dual Hilbert space on the grading $g^{-1}$ (see \cite[Example 2.2.2]{NETU13} for more details on the conjugate equations in this case).
    Let $\omega\in Z^3(\Gamma,\mathbb{T})$ be a normalised $3$-cocycle, i.e.\ $\omega\colon \Gamma\times \Gamma\times\Gamma\rightarrow \bT$ is such that
    \begin{equation}\label{eqn:cocycleid}
    \omega(h,k,l)\overline{\omega(gh,k,l)}\omega(g,hk,l)\overline{\omega(g,h,kl)}\omega(g,h,k)=1
    \end{equation}
    and
    \begin{equation}
      \omega(g,h,k)=1\ \text{whenever any of $g,h,k$ is $1$.}  
    \end{equation}
    Note that any element in $H^3(\Gamma,\bT)$ can be represented by some normalised $3$-cocycle $\omega\in Z^3(\Gamma,\bT)$ (see \cite[Section 6.5]{Weibel94} for example). 
    Then the category $\Hilb_{\Gamma,\omega}$ is defined exactly as is $\Hilb_\Gamma$ but with associators now given by
    \[\omega_{\mathcal{H},\mathcal{K},\mathcal{L}}\colon(\xi\otimes\eta)\otimes\zeta \mapsto \omega(g,h,k) \xi\otimes(\eta\otimes\zeta)\]
    for $\xi\in \mathcal{H}_g,\eta\in \mathcal{K}_h$ and $\zeta\in \mathcal{H}_k$ and trivial unitors.
    In particular, $\Hilb_{\Gamma,\omega}$ is not strict unless $\omega(g,h,k)=1$ for all $g,h,k\in\Gamma$.
\end{example}

\begin{example}\label{exmp: Corr}
 Let $A$ be a C$^*$-algebra.
 Then $\Cor(A)=\Cor(A,A)$ is a C$^*$-tensor category under the internal tensor product. The tensor identity of $\Cor(A)$ is given by $A$ with the left and right $A$-actions given by the multiplication in $A$, the associator is given by the rebracketing morphism of the triple tensor product.
\end{example}

\begin{example}\label{exmp: Rep}
Another important example is given by the representation category of a compact group. If $G$ is a compact group $\Rep(G)$ is the unitary tensor category whose objects are finite-dimensional, unitary representations of $G$.
Moreover, given two unitary representations $\pi=(\cH_\pi,u^\pi)$ and $\tau=(\cH_\tau,u^\tau)$, we let \[\Hom(\pi,\tau)=\{T\in\cB(\cH_\pi, \cH_\tau)\mid Tu^\pi(g)=u^\tau(g)T, \ \forall \ g\in G\}.\]The tensor product is given by the tensor product of unitary representations, with the identity element being the trivial representation and the associator is simply given by rebracketing.
Finally, the dual objects are given by the associated dual representations.
More generally, as we will recall in Section~\ref{sect: QuantumGroups}, one has a unitary tensor category $\Rep(\bG)$ whenever $\bG$ is a compact quantum group.
\end{example}

Let us now fix a unitary tensor category $\cC$. We say solutions to the conjugate equations $(R,\overline{R})$ are \emph{standard} if the left and right traces coincide, i.e.\ that for any $T\in \End(\pi)$ for $\pi\in \cC$
\begin{equation*}
    R_\pi^*(\id_{\overline{\pi}}\otimes T)R_\pi=\overline{R}_\pi^*(T\otimes\id_{\overline{\pi}})\overline{R}_\pi.\footnote{This is often called \emph{sphericity}.}
\end{equation*}
In particular, standard solutions satisfy $\|R_\pi\|=\|\overline{R}_\pi\|=d_\pi^{1/2}$ where $d_\pi$ is called the \emph{intrinsic dimension} of $\pi$. Note that standard solutions exist and are unique up to unitary equivalence by \cite[Proposition 2.2.15]{NETU13}. Note that, $d_\pi$ only depends on the isomorphism class of $\pi\in\cC$ and the map $\cC/{\cong}\ni[\pi]\to d_\pi\in[0,\infty)$ is additive and multiplicative such that $d_\pi=0$ if and only if $\pi=0$. Hereinafter, we fix standard solutions of the conjugate equations.
We denote by $\mu_\pi\colon\pi\to\overline{\overline{\pi}}$ the canonical pivotal structure defined by
\begin{equation}\label{eqn:muX}
\mu_\pi=(\overline{R}_\pi^*\otimes\id_{\overline{\lpi}})(\id_\pi\otimes \overline{R}_{\lpi})=(\id_{\overline{\lpi}}\otimes R_{\pi}^*)(R_{\lpi}\otimes \id_{\pi}).\footnote{See \cite[Lemma~7.6]{SEL11} for this equality.}
\end{equation}
Here, we have omitted the associators for simplicity. 
Note that each $\mu_\pi$ is a unitary isomorphism. For a morphism $f\colon\pi\rightarrow \tau$ in $\cC$ we let
\begin{align*}
\widehat{f}\coloneqq{}&(\id_{\overline{\pi}}\otimes \overline{R}_{\tau}^*)(\id_{\overline{\pi}}\otimes f\otimes \id_{\overline{\tau}})(R_\pi\otimes \id_{\overline{\tau}})\\
={}&(R_\tau^*\otimes \id_\lpi)(\id_\ltau \otimes f\otimes \id_\lpi)(\id_\ltau\otimes \overline{R}_\pi)\in \Hom(\ltau,\lpi),
\end{align*}
where the latter equality is by sphericity (see e.g.\ \cite[Section 7.3]{SEL11}). Recall that the assignment
\begin{align*}
\widehat{\cdot}\colon \cC&\rightarrow \cC\\
\pi&\mapsto\overline{\pi}\\
f&\mapsto\widehat{f}
\end{align*}
defines a contravariant C$^*$-functor. We also denote by $\nu_{\tau,\pi}\colon\overline{\pi}\otimes \overline{\tau}\rightarrow \overline{\tau\otimes\pi}$ the isomorphism given by
\[
\nu_{\tau,\pi}=(R_\pi^*\otimes \id_{\overline{\tau\otimes\pi}})(\id_\lpi\otimes R_\tau^*\otimes \id_{\pi\otimes\overline{\tau\otimes\pi}})(\id_{\lpi\otimes \ltau}\otimes \overline{R}_{\tau\otimes\pi}).
\]

When $\pi\in \Irr(\cC)$ and $\tau\in \cC$ the space $\Hom(\pi,\tau)$ is a finite dimensional Hilbert space with inner product
\[
\langle T,S\rangle=T^*S
\]
for $S,T\in \Hom(\pi,\tau)$. We denote by $\ONB(\pi,\tau)$ a choice of orthonormal basis of $\Hom(\pi,\tau)$ and write $N_{\pi,\tau}^{\upsilon}=\dim_\bC(\Hom(\upsilon,\pi\otimes\tau))$ where $\upsilon\in\Irr(\cC)$. For a finite set $F\subset \Irr(\cC)$ we let $D_{F}\coloneqq\sum_{\pi\in F} d_{\pi}^2$. We recommend that the reader follows the proof below using the graphical calculus of unitary tensor categories (see e.g.\ \cite[Section XIV]{KASSELQG}). Throughout this paper, we will present proofs in the form of equations, although we will indicate whenever the graphical calculus provides useful intuition or clarification.
\begin{lemma}\label{lem:dimensions}
    Let $f\in \Hom(\upsilon,\pi\otimes\tau)$ be an isometry for $\upsilon,\pi\in \Irr(\cC)$ and $\tau\in \cC$.
    Then 
    \[
    (\id_\pi \otimes \overline{R}_\tau^*)(ff^*\otimes \id_\ltau)(\id_\pi \otimes \overline{R}_\tau)=\frac{d_\upsilon}{d_\pi}. 
    \]
\end{lemma}
\begin{proof}
As $\pi\in \Irr(\cC)$ we have that $ (\id_\pi \otimes \overline{R}_\tau^*)(ff^*\otimes \id_{\ltau})(\id_\pi \otimes \overline{R}_\tau)=\lambda\id_\pi$ for some constant $\lambda\in \bC$. Conjugating by $\overline{R}_\pi$ we have that
\[
\overline{R}_\pi^*((\id_\pi \otimes \overline{R}_\tau^*)ff^*(\id_\pi \otimes \overline{R}_\tau)\otimes \id_{\lpi})\overline{R}_{\pi}=\lambda d_\pi
\]
We note that as a consequence of naturality and the conjugate equations, the left hand side coincides with
\[
\overline{R}_{\upsilon}^*(\id_{\upsilon}\otimes \widehat{f}\nu_{\pi,\tau})(\id_{\upsilon}\otimes \widehat{f}\nu_{\pi,\tau})^*\overline{R}_\upsilon=\overline{R}_\upsilon^*(\id_{\upsilon}\otimes \widehat{f}\widehat{f^*})\overline{R}_\upsilon=d_\upsilon.
\]
In particular, it follows that $\lambda=d_\upsilon/d_\pi$ as required.
\end{proof}
We finish this section by recalling amenability for unitary tensor category, more precisely for its fusion ring, as introduced in \cite{HIIZ98} and motivated by Popa's amenability for subfactors \cite{PO94}. We will use one of its equivalent formulations shown in \cite{HIIZ98}.
\begin{defn}[cf.\ {\cite[Definition 4.5]{HIIZ98}}]\label{defn:amenablecat}
    Let $\cC$ be a unitary tensor category. Then it is called \emph{amenable} if for all $\varepsilon>0$ and any finite set $K\subset \Irr(\cC)$ there is a nonempty finite set $F\subset \Irr(\cC)$ such that
    \[
    \left(1-\sum_{\pi,\tau\in F}\frac{d_\tau d_\pi}{d_\sigma D_F}N_{\sigma,\pi}^{\tau}\right)+\sum_{\pi\notin F,\tau\in F}\frac{d_\tau d_\pi}{d_\sigma D_F}N_{\sigma,\pi}^{\tau}<\varepsilon
    \]
    for all $\sigma\in K$.
\end{defn}
\begin{rmk}
    One can apply Definition~\ref{defn:amenablecat} iteratively to obtain a net of finite sets $(F_i)_{i\in I}\subset\Irr(\cC)$ such that 
     \[
    \left(1-\sum_{\pi,\tau\in F_i}\frac{d_\tau d_\pi}{d_\sigma D_{F_i}}N_{\sigma,\pi}^{\tau}\right)+\sum_{\pi\notin F_i,\tau\in F_i}\frac{d_\tau d_\pi}{d_\sigma D_{F_i}}N_{\sigma,\pi}^{\tau}\xrightarrow{i\in I} 0
    \]
    for all $\sigma\in\Irr(\cC)$. 
    Moreover, as the the first part of the sum above is always positive, this also implies that
    \[
     \left(1-\sum_{\pi,\tau\in F_i}\frac{d_\tau d_\pi}{d_\sigma D_{F_i}}N_{\sigma,\pi}^{\tau}\right)\xrightarrow{i\in I} 0.
    \]
    We call such $(F_i)_{i\in I}$ a F{\o}lner net. This can be chosen to be a sequence when $\Irr(\cC)$ is countable.
\end{rmk}

\subsection{Actions of unitary tensor categories}
\par We now recall some important notions and notation about actions of unitary tensor categories on C$^*$-algebras. We refer the reader to \cite{intertwining, ARKIKU23, StableUniqUTC} for more details.
\begin{defn}\label{defn: categaction}
An \emph{action} of a unitary tensor category $\cC$ on a C$^*$-algebra $A$ is a unitary tensor functor $(\alpha,\fu)\colon\mathcal{C}\to \Cor(A)$, where \[\fu\coloneqq\{\fu_{\pi,\tau}\colon \alpha(\pi)\otimes_A \alpha(\tau)\rightarrow \alpha(\pi\otimes \tau)\}_{\pi,\tau\in\cC}\] is the coherent family of unitary natural isomorphisms associated to the functor $\alpha$.
We will often denote such an action by $(\alpha,\fu)\colon\mathcal{C}\curvearrowright A$ and by $\alpha_\pi\colon A\rightarrow \cK(\alpha(\pi))$ the left action for each $\pi\in \cC$. In this case, we say that $(\alpha,\fu)$ is a $\cC$-action on $A$ and that $(A,\alpha,\fu)$ is a \emph{$\cC$-C$^*$-algebra}. We call $(\alpha,\fu)$ \emph{outer} whenever $\alpha$ is fully faithful as a functor. Note that, when $A\neq 0$, every $(\alpha,\fu)$ is faithful (see e.g., \cite[Remark 4.2]{KI26}). 
\end{defn}

For a $\cC$-action $(\alpha,\fu)$ on $A$ one can always take $\alpha(1_{\cC})$ to be $A$ and \[\fu_{1_{\cC},\pi}\colon A\otimes_A \alpha(\pi)\rightarrow \alpha(\pi) \ \text{and} \ \fu_{\pi,1_{\cC}}\colon \alpha(\pi)\otimes_A A\rightarrow \alpha(\pi)\] to be given by the left and right actions respectively (\cite[Section 2.5]{EGNO}). 
Throughout the article, we shall assume that every action of a unitary tensor category satisfies them. 

\begin{rmk}
In this paper, $\cC$ will always be a unitary tensor category. In this case, each $\alpha(\pi)$ is proper (this follows from \cite{KWP04}, see also \cite[(2)~Lemma~2.26]{ARKIKU23}). Moreover, whenever $A$ is separable, $\alpha(\pi)$ has a countable dense subset (see \cite[Corollary~2.24]{KWP04} and also \cite[(3)~Lemma~2.26]{ARKIKU23}).
\end{rmk}

\begin{rmk}\label{rmk_falpha_conj}
For a $\cC$-C$^*$-algebra $(A,\alpha,\fu)$ and $f\in\Hom(\pi,\tau\otimes\upsilon)$ with $\pi,\tau,\upsilon\in\cC$, we shall write
\begin{align*}
    &
    f^\alpha \coloneqq \fu_{\tau,\upsilon}^*\alpha(f) \in \Hom(\alpha(\pi), \alpha(\tau)\otimes_A\alpha(\upsilon)). 
\end{align*}
In particular, $R_\pi^{\alpha}=\fu_{\overline{\pi},\pi}^*\alpha(R_\pi)$ and $\overline{R}_\pi^{\alpha}=\fu_{\pi,\overline{\pi}}^*\alpha(\overline{R}_\pi)$. 
Then, $\alpha(\overline{\pi})$ is a dual of $\alpha(\pi)$ and $R_\pi^{\alpha}$, $\overline{R}_\pi^{\alpha}$ are also solutions to the conjugate equations which are standard whenever $(\alpha,\fu)$ is outer.
In particular, if $\pi=\tau$ and $\upsilon=1_\cC$, we will write $\id_\pi^\alpha$ for the identity map on $\alpha(\pi)$.
\end{rmk}
\par We say that a right Hilbert module $E$ over a C$^*$-algebra $A$ is of \emph{finite rank} if there exist $n\in \bN$ and an isometry in $\cL(E,A^{\oplus n})$.
Equivalently, $E$ is of finite rank if and only if there exists a collection of elements $\xi_i\in \cL(A,E)$ for $1\leq i\leq n$ such that
\[
\sum_{i=1}^n\xi_i\xi_i^*=\id_{E}.
\]
\begin{defn}
    We say that a $\cC$-C$^*$-algebra $(A,\alpha,\fu)$ is of \emph{finite rank} if each $\alpha(\pi)$ for $\pi\in \Irr(\cC)$ is of finite rank.
    In this case, we often say that the action $(\alpha,\fu)$ is of finite rank.
\end{defn}

\begin{rmk}\label{rmk: FiniteRank}
By \cite{KWP04} any action on a unital C$^*$-algebra is of finite rank.
Similarly, any action by endomorphisms is of finite rank, e.g.\ if the C$^*$-algebra $A$ is stable any $\cC$-action on $A$ is of finite rank.
\end{rmk}

Let us now recall the notion of morphism between actions of unitary tensor categories.
We invite the reader to consult \cite{StableUniqUTC} for more details.
Throughout, we let $(A,\alpha,\fu)$ and $(B,\beta,\fv)$ be $\cC$-C$^*$-algebras for a unitary tensor category $\cC$. We start by recalling the definition of a $\cC$-equivariant structure on a correspondence (see e.g.\ \cite[Definition~3.2]{AFclass} or \cite[Definition~2.12]{ARKIKU23} and \cite[Definition~3.1]{intertwining} where the same notion appears under different names).

\begin{defn}\label{defn: cocyclerep} 
  Let $\cC$ be a unitary tensor category and $(A, \alpha,\fu)$, $(B, \beta,\fv)$ be $\cC$-C$^*$-algebras. Let $(E,\phi)$ be an $(A,B)$-correspondence. A \emph{$\cC$-equivariant structure} on $E$ consists of a natural family of (not necessarily adjointable) $(A,B)$-bilinear isometries $\bu=\{\bu_\pi\colon \alpha(\pi)\otimes_A E\to E\otimes_B\beta(\pi)\}_{\pi\in\cC}$ which satisfy the pentagon diagram (see e.g.\ \cite[Definition~1.9]{StableUniqUTC}).
  In this case, we call $(E,\phi,\bu)$ a \emph{$\cC$-$(A,B)$-correspondence}. We sometimes drop $\phi$ and $\bu$ when they are clear from the context. 
When $E=B$ with the left action given by a $*$-homomorphism $\phi\colon A\rightarrow \cM(B)$, a pair $\phi$ along with a $\cC$-equivariant structure $\bv=\{\bv_\pi\}_{\pi\in\cC}$ on ${}_\phi B$, denoted simply by $(\phi,\bv)$, is called a \emph{$\cC$-cocycle representation}.
If $\phi$ is in fact valued in $B$, then we call $(\phi,\bv)$ a \emph{$\cC$-cocycle morphism}.
If $(\phi,\bv)$ is a $\cC$-cocycle morphism such that $\phi$ is injective, we often call $(\phi,\bv)$ a \emph{$\cC$-cocycle embedding}. 
\end{defn}
Note that one can compose nondegenerate $\cC$-correspondences under the internal tensor product (see \cite[Definition 2.17]{ARKIKU23}), which brings us to the following definition.
\begin{defn}
    Let $(A,\alpha,\fu)$ and $(B,\beta,\fv)$ be $\cC$-C$^*$-algebras.\ We say that they are \emph{$\cC$-equivariantly Morita equivalent} if there exists a $\cC$-$(A,B)$-correspondence $E$ such that $E$ is a Morita equivalence.\footnote{The correspondence $E$ is a Morita equivalence precisely when it is invertible under the internal tensor product i.e.\ there exists a $(B,A)$-correspondence $E'$ such that $E\otimes_B E'\cong A$ and $E'\otimes_A E\cong B$ (see e.g.\ \cite[Lemma 2.4]{ECHKAQURA06}).}
\end{defn}

By \cite[Proposition~1.11]{StableUniqUTC} $\cC$-cocycle representations and $\cC$-cocycle morphisms are equivalently defined as follows.
\begin{defn}[cf.\ {\cite[Proposition~1.11]{StableUniqUTC}}]\label{def:phiXmaps}
    Let $(A,\alpha,\fu)$ and $(B,\beta,\fv)$ be $\cC$-C$^*$-algebras for a unitary tensor category $\cC$. Then a \emph{$\cC$-cocycle representation} $\phi=(\phi_\pi)_{\pi\in \cC}\colon(A,\alpha,\fu)\rightarrow (B,\beta,\fv)$ consists of a family of linear maps $\phi_\pi\colon \alpha(\pi)\rightarrow \cL(B,\beta(\pi))$ such that for any $\pi,\tau\in \cC$, $a\in A$, $\xi,\eta\in\alpha(\pi)$, and $\zeta\in\alpha(\tau)$ we have that
    \begin{enumerate}[leftmargin=*,label=(\roman*)]
    \item $\phi_1(\langle \eta,\xi\rangle)=\langle \phi_\pi(\eta),\phi_\pi(\xi)\rangle$,\label{item:isometric}
    \item $\phi_{\pi\otimes \tau}(\fu_{\pi,\tau} (\xi\otimes \zeta))=\fv_{\pi,\tau}\circ(\phi_\pi(\xi)\otimes \id_{\tau}^\beta)\circ \phi_\tau(\zeta)$,\label{item:coherence}
     \item $\phi_\tau\circ \alpha(f)=\beta(f)\circ \phi_\pi$ for any $f\in \Hom(\pi,\tau)$.\label{item:naturality}
\end{enumerate}
If $\phi_\pi(\alpha(\pi))\subset \cK(B,\beta(\pi))$ for all $\pi\in\cC$ then we say $\phi$ is a \emph{$\cC$-cocycle morphism} and we identify $\cK(B,\beta(\pi))$ with $\beta(\pi)$ in the range.
\end{defn}
\begin{rmk}\label{rmk: ExtraConditions}
    Note that by condition \ref{item:coherence} for $\pi,\tau=1_{\cC}$ the linear map $\phi_1$ is multiplicative. Also, by condition \ref{item:isometric} for $\pi=1_{\cC}$ one has that $\phi_1$ is positive and hence $*$-preserving. Finally, applying condition \ref{item:coherence} with either $\pi$ or $\tau$ being $1_{\cC}$ one can recover \cite[Proposition 1.11 (ii)]{StableUniqUTC}. In this way it is clear that Definition~\ref{def:phiXmaps} coincides with the notion of a $\cC$-equivariant structure on $\phi_1$ as a consequence of \cite[Proposition 1.11]{StableUniqUTC}.
\end{rmk}
\begin{rmk}\label{rmk: LinearMapsNotation}
For ease of notation, we will often denote a $\cC$-cocycle representation by $\phi\colon (A,\alpha,\fu)\to (B,\beta,\fv)$, where $\phi$ stands for the collection of linear maps $(\phi_\pi)_{\pi\in\cC}$ satisfying the conditions of Definition~\ref{def:phiXmaps} with respect to the $*$-homomorphism $\phi_1$.
\end{rmk}
One can compose $\cC$-cocycle morphisms by composing the underlying linear maps pointwise. The category of $\cC$-C$^*$-algebras with $\cC$-cocycle morphisms between them was introduced in \cite{intertwining} as the \emph{$\cC$-cocycle category}. Note that a cocycle morphism $\phi$ is invertible in the $\cC$-cocycle category precisely when $\phi_\pi$ is bijective for all $\pi\in \cC$, the inverse is then given by $\phi^{-1}=(\phi_\pi^{-1})_{\pi\in \cC}$. An invertible $\cC$-cocycle morphism is called a \emph{$\cC$-cocycle conjugacy}.

\begin{rmk}\label{rmk: CocycleConj}
Let $(A,\alpha,\fu)$ and $(B,\beta,\fv)$ be $\cC$-C$^*$-algebras and $\phi\colon (A,\alpha,\fu)\to (B,\beta,\fv)$ be a $\cC$-cocycle representation. 
\begin{enumerate}[leftmargin=*,label=(\roman*)]
    \item 
    If $\phi_1\colon A\to \cM(B)$ is injective, then $\phi_\pi\colon \alpha(\pi) \to \cL(B,\beta(\pi))$ is isometric for all $\pi\in\cC$. Indeed, for any $\xi\in\alpha(\pi)$, it follows from Definition~\ref{def:phiXmaps} \ref{item:isometric} that 
    \[ 
    \|\phi_\pi(\xi)\|^2 = \| \phi_\pi(\xi)^* \phi_\pi(\xi) \| = \| \phi_1( \bra \xi,\xi\ket ) \| = \| \bra\xi,\xi\ket \| =\|\xi\|^2. 
    \]
    \item 
    If $\phi\colon (A,\alpha,\fu)\to (B,\beta,\fv)$ is a $\cC$-cocycle morphism such that $\phi_1$ is an isomorphism, then $\phi$ is a cocycle conjugacy. 
    Indeed, since $\phi_1$ is nondegenerate, \cite[Lemma~2.31(i)]{ARKIKU23} yields that the $(A,B)$-bilinear isometries $\mathbbm{u}_\pi\colon \alpha(\pi)\otimes {}_{\phi_1} B\to {}_{\phi_1} B\otimes\beta(\pi)$ are in fact unitaries for each $\pi\in\cC$. 
    This combined with the bijectivity of $\phi_1$ implies that the linear maps $\phi_\pi\colon\alpha(\pi)\to\beta(\pi)$ are surjective for each $\pi\in\cC$.
    Since \ref{item:isometric} above implies that $\phi_\pi$ is isometric if $\phi_1$ is, we thus get that $\phi_\pi$ is bijective for each $\pi\in\cC$.
    Hence, $\phi$ is a cocycle conjugacy.
\end{enumerate}
\end{rmk}

\begin{rmk}\label{rmk: ActionImageCocMor}
If $\phi\colon (A,\alpha,\fu)\to (B,\beta,\fv)$ is a $\cC$-cocycle embedding, then there is an induced $\cC$-action on the image C$^*$-algebra $C\coloneqq\phi_1(A)$.
Indeed, for each $\pi\in\cC$, let $\gamma(\pi)= \phi_\pi(\alpha(\pi))$.
Then, each $\gamma(\pi)$ has a well-defined $C$-valued inner product since $\phi$ satisfies the first condition in Definition~\ref{def:phiXmaps} and is complete as $\phi_\pi$ is isometric by Remark \ref{rmk: CocycleConj} (i). 
Moreover, we have left and right $C$-actions by \cite[Proposition 1.11 (ii)]{StableUniqUTC} (see Remark~\ref{rmk: ExtraConditions} above).
For each $\pi,\tau\in\cC$, we simply let $\fw_{\pi,\tau}\colon \gamma(\pi)\otimes_C\gamma(\tau)\to \gamma(\pi\otimes\tau)$ be the restriction of $\fv_{\pi,\tau}$ to $\gamma(\pi)\otimes_C\gamma(\tau)$.
Indeed, note that there is an inclusion $\gamma(\pi)\otimes_C\gamma(\tau)\subset \beta(\pi)\otimes_B\beta(\tau)$ and $\fw_{\pi,\tau}$ maps onto $\gamma(\pi\otimes\tau)$ because $\phi$ satisfies the second condition in Definition~\ref{def:phiXmaps}.
Thus, $(\gamma,\fw)$ yields a $\cC$-action on $\phi_1(A)$.
\end{rmk}

We recall a notation from \cite{StableUniqUTC} which will be useful to us at various points.

\begin{lemma}[cf.\ {\cite[Lemma 1.7]{StableUniqUTC}}]\label{lem:barnotation} Let $(A,\alpha,\fu)$ be a $\cC$-C$^*$-algebra and $\pi\in \cC$.
Then there is an anti-linear bijection 
\begin{align*}
\cL(A,\alpha(\pi))&\rightarrow \cL(A,\alpha(\overline{\pi}))\\
\xi&\mapsto\overline{\xi}= (\xi^*\otimes \id_{\lpi}^\alpha)\overline{R}_{\pi}^\alpha.
\end{align*}
This bijection satisfies $\overline{a\xi b}=b^*\overline{\xi}a^*$, $\overline{\overline{\xi}}=\alpha(\mu_\pi)\xi$, and $\overline{\fu_{\pi,\tau}(\xi\otimes \id_{\tau}^\alpha) \eta}=\alpha(\nu_{\pi,\tau})\fu_{\ltau,\lpi}(\overline{\eta}\otimes \id_{\lpi}^\alpha) \overline{\xi}$ for any $a,b\in A$, $\xi\in \cL(A,\alpha(\pi))$ and $\eta\in \cL(A,\alpha(\tau))$ for $\pi,\tau\in \cC$.
\end{lemma}
\begin{proof}
 The proof is contained in \cite[Lemma 1.7]{StableUniqUTC}. Although the last identity is not checked in the aforementioned lemma, it follows immediately from the conjugate equations and coherence.
\end{proof}
\begin{rmk}
    The bijection $\overline\cdot$ restricts to a bijection \[\alpha(\pi)\cong \cK(A,\alpha(\pi))\mapsto \cK(A,\alpha(\lpi)\cong \alpha(\lpi).\] This bijection satisfies analogous compatibility conditions as in Lemma \ref{lem:barnotation}.
\end{rmk}
\begin{rmk}\label{rmk:cocyclemorphismcompacts}
    Whenever $(A,\alpha,\fu)$ is a $\cC$-C$^*$-algebra for a unitary tensor category $\cC$, then for any $\pi,\tau\in \cC$ we equip $\cK(\alpha(\pi),\alpha(\tau))$ with the structure of an $A$-bimodule under the actions
    \[
    a\rhd T=\alpha_\tau(a)T, \quad T\lhd a=T\alpha_\pi(a)
    \]
    for $T\in \cK(\alpha(\pi),\alpha(\tau))$ and $a\in A$. Note that we have a canonical isomorphism of $A$-bimodules
    \begin{align}
    \cK(\alpha(\pi),\alpha(\tau))&\cong \alpha(\tau)\otimes_A\alpha(\lpi)\label{eqn:mapfrobenious}\\
    T_\xi T_\eta^*&\mapsto \xi\otimes \overline{\eta}\notag
    \end{align}
    In particular, if $\phi:(A,\alpha,\fu)\rightarrow (B,\beta,\fv)$ is a $\cC$-cocycle morphism, then we also have an induced map
    \[    \phi_{\pi,\tau}:\cK(\alpha(\pi),\alpha(\tau))\cong \alpha(\tau)\otimes_A \alpha(\lpi)\xrightarrow{\phi_\tau\otimes \phi_\lpi}\beta(\tau)\otimes_B\beta(\lpi)\cong \cK(\beta(\pi),\beta(\tau)).
    \]
    By \cite[Proposition 1.16]{StableUniqUTC}, we have that $\phi_\lpi(\overline{\eta})=\overline{\phi_\pi(\eta)}$ and hence, the map above can be alternatively written as $\phi_{\pi,\tau}(T_\xi T_\eta^*)=T_{\phi_\tau(\xi)}T_{\phi_\pi(\eta)}^*$ and we have the relations
    \[
    \phi_{\pi,\tau}(T)\lhd\phi_1(a)=\phi_{\pi,\tau}(T\lhd a),\quad \phi_1(a)\rhd\phi_{\pi,\tau}(T)=\phi_{\pi,\tau}(a\rhd T)\]
    for all $a\in A$ and $T\in \cK(\alpha(\pi),\alpha(\tau))$. It also follows that $\phi_{\pi,\tau}$ is isometric if $\phi_1$ is injective. Indeed, for rank one operators
    \begin{align*}
    \lVert T_{\phi_\tau(\xi)}T_{\phi_\pi(\eta)}^*\rVert&=\lVert \phi_\pi(\xi)\langle \phi_\tau(\eta),\phi_\tau(\eta)\rangle^{1/2}\rVert=\lVert \phi_\pi(\xi)\phi_1(\langle \eta,\eta\rangle^{1/2})\rVert\\
    &=\lVert \phi_\pi(\xi\langle \eta,\eta\rangle^{1/2})\rVert=\lVert \xi\langle \eta,\eta\rangle^{1/2}\rVert=\lVert T_\xi T_\eta^*\rVert
    \end{align*}
    for $\xi\in \alpha(\pi)$, $\eta\in \alpha(\tau)$ as $\phi_\pi$ is isometric. That $\phi_{\pi,\tau}$ is isometric for arbitrary compact operators follows from a matrix trick.
\end{rmk}

\subsection{Tensor product actions}\label{subsect: tensorprod}

In this subsection, we will discuss how to induce $\cC$-actions on minimal and maximal tensor products of C$^*$-algebras.
We first set up some notation.
For an $(A_1,B_1)$-correspondence $E_1$ and an $(A_2,B_2)$-correspondence $E_2$, we denote their external tensor product by $E_1\boxtimes E_2$.
As in the case of internal tensor products, if $e_1\in E_1$ and $e_2\in E_2$, we simply write $e_1\otimes e_2$ for an elementary tensor in the external tensor product.
Given Hilbert spaces $\cH$ and $\cK$, we write $\cH\boxtimes\cK$ for the tensor product of the two Hilbert spaces.
Moreover, if $S\in\cB(\cH)$ and $T\in\cB(\cK)$, we denote the tensor operator on $\cH\boxtimes\cK$ by $S\otimes T$.

Following \cite{Lance95}, the case of the minimal tensor product is well-known.
When $(\alpha,\fu)$ is an action of $\cC$ on a C$^*$-algebra $A$, and $B$ is another C$^*$-algebra, we can induce an action $(\alpha\boxtimes B,\fu\boxtimes 1)$ on the minimal tensor product $A\otimes B$ by 
\[(\alpha\boxtimes B)(\pi)=\alpha(\pi)\boxtimes B\] 
\[(\fu_{\pi,\tau}\boxtimes 1)((\xi\otimes b)\otimes(\eta\otimes b'))=\fu_{\pi,\tau}(\xi\otimes \eta)\otimes bb'\] 
with $\pi,\tau\in \cC$, $\xi\in \alpha(\pi)$, $\eta\in \alpha(\tau)$ and $b,b'\in B$. If $B=\bK$, we simply denote $(\alpha\boxtimes \bK,\fu\boxtimes 1)$ by $(\alpha^\rs,\fu^\rs)$ and $A\otimes\bK$ by $A^\rs$. In the same way, one can also make sense of $(B\boxtimes \alpha,1\boxtimes\fu)$ which is an action of $\cC$ on $B\otimes A$.

\par More generally, if $\cC$ and $\cD$ are unitary tensor categories and $(\alpha,\fu)\colon\cC\curvearrowright A$ and $(\beta,\fv)\colon\cD\curvearrowright B$ are actions, one can induce an action $(\alpha\boxtimes\beta,\fu\boxtimes \fv)$ of the Deligne tensor product $\cC\boxtimes \cD$ on $A\otimes B$ by 
\[
(\alpha\boxtimes \beta) (\pi\boxtimes \upsilon)=\alpha(\pi)\boxtimes \beta(\upsilon),
\]
\[
(\fu\boxtimes\fv)_{\pi\boxtimes\upsilon,\tau\boxtimes\sigma}((\xi_1\otimes \eta_1)\otimes (\xi_2\otimes \eta_2))=\fu_{\pi,\tau}(\xi_1\otimes\xi_2)\otimes \fv_{\upsilon,\sigma}(\eta_1\otimes \eta_2)
\]
for $\pi,\tau\in \cC$, $\upsilon,\sigma\in\cD$, $\xi_1\in\alpha(\pi)$, $\xi_2\in \alpha(\tau)$, $\eta_1\in\beta(\upsilon)$, and $\eta_2\in \beta(\sigma)$.
Taking $(\beta,\fv)$ to be the trivial action of the trivial unitary tensor category on $B$, we recover $(\alpha\boxtimes B,\fu\boxtimes 1)$.

Similarly, if $\cC$ and $\cD$ are unitary tensor categories and $(\alpha,\fu)\colon\cC\curvearrowright A$ and $(\beta,\fv)\colon\cD\curvearrowright B$ are actions, \cite[Proposition~3.7]{MarSalv25} shows that one can induce an action $(\alpha\mboxtimes\beta,\fu\mboxtimes \fv)$ of the Deligne tensor product $\cC\boxtimes \cD$ on $A\motimes B$.
In particular, taking $(\beta,\fv)$ to be the trivial action of the trivial tensor category on $B$, we get a $\cC$-action $(\alpha\mboxtimes B,\fu\mboxtimes 1)$ on $A\motimes B$.

\begin{rmk}\label{rmk:stabilisationmoreq}
    The stabilised $\cC$-action $(\alpha^\rs,\fu^\rs)$ is equivariantly Morita equivalent to $(\alpha,\fu)$. Indeed, it is straightforward to identify the conjugate of $(\alpha,\fu)$ by the $(A^\rs,A)$-Morita equivalence $A\boxtimes l^2(\bN)$ with the action $(\alpha^\rs,\fu^\rs)$.
\end{rmk}

We note that outerness is preserved under the minimal tensor product construction (see for example \cite[Lemma~4.11]{KI26}).
Before proving this result, we start with a preparatory lemma.

\begin{lemma}\label{lem_sliceargument}
    Let $A,B$ be nonzero C$^*$-algebras, $D$ be a finite dimensional C$^*$-subalgebra of $\cM(B)$ containing $1_{\cM(B)}$, and $x\in\cM(A\otimes B)$.
    If $(f\otimes \id_B)(x) \in D$ for any $f\in A^*$, then $x\in \cM(A)\otimes D$. 
\end{lemma}

\begin{proof}
Let us first consider the case when $D=\bC1_{\cM(B)}$.
Fix a state $h$ on $B$ and set $y\coloneqq x - (\id_A\otimes h)(x) \otimes1_{\cM(B)}$.
Then, we claim that $(f\otimes g) (y) = 0$ for any $f\in A^*$ and $g\in B^*$.
Indeed, for $f\in A^*$, by assumption there exists $\lambda\in\bC$ such that $(f\otimes \id_B)(x)=\lambda 1_{\cM(B)}$.
Then \[(f\otimes g)(x)=g(f\otimes \id_B)(x)=\lambda g(1_{\cM(B)}).\]On the other hand, \[(f\otimes g)((\id_A\otimes h)(x)\otimes 1_{\cM(B)})=h(f\otimes\id_B)(x) g(1_{\cM(B)}) =\lambda g(1_{\cM(B)}),\]so the claim follows. 
We now suppose for a contradiction that $y\neq 0$.
Consider nondegenerate faithful $*$-representations $A\subset\cB(\cH)$, $B\subset\cB(\cG)$, and identify $y\in \cM(A\otimes B)\subset \cB(\cH\otimes\cG)$.
Since $y\neq 0$, there exist $v,v'\in\cH$ and $w,w'\in\cG$ such that $\bra v'\otimes w', y(v\otimes w)\ket\neq 0$.
Considering the states $f\in A^*$ and $g\in B^*$ given by $f(a)=\bra v',av\ket$ and $g(b)=\bra w',bw\ket$, we then get that $(f\otimes g)(y)\neq 0$, which is a contradiction.
Hence $y=0$, which yields that $x\in\cM(A)\otimes D$.

    We now consider the general case.
    Let $p,q$ be minimal projections in $D$.
    We then have \[(f\otimes \id_B)((1_{\cM(A)}\otimes p)x(1_{\cM(A)}\otimes q)) \in pDq\] for any $f\in A^*$.
    If $pDq=0$, then by the first part of the proof, we get that \[(1_{\cM(A)}\otimes p)x(1_{\cM(A)}\otimes q)\in \cM(A)\otimes \mathbb{C} 1_{\cM(B)}\subset \cM(A)\otimes D.\]If $pDq$ is one-dimensional, then let $v$ be the partial isometry such that $qDp=\bC v$. 
    Then, we have \[(1_{\cM(A)}\otimes p)x(1_{\cM(A)}\otimes v)\in \cM(A\otimes pBp)\] and 
    \[(f\otimes \id_B)((1_{\cM(A)}\otimes p)x(1_{\cM(A)}\otimes v)) \in pDp = \bC p \] for any $f\in A^*$.
    
    Thus, by the first part of the proof, \[(1_{\cM(A)}\otimes p)x(1_{\cM(A)}\otimes v)\in \cM(A)\otimes p.\]
    Therefore, we get  \[(1_{\cM(A)}\otimes p)x(1_{\cM(A)}\otimes q)\in \cM(A)\otimes pv^*\subset \cM(A)\otimes D.\]
    Writing $1_D=1_{\cM(B)}$ as a finite sum of mutually orthogonal minimal projections in $D$, we see that $x\in \cM(A)\otimes D$ as desired. 
\end{proof}

\begin{prop}\label{prop_outerness_external}
    Let $(A,\alpha,\fu)$ be a $\cC$-C$^*$-algebra and $(B,\beta,\fv)$ be a $\cD$-C$^*$-algebra. If $(\alpha,\fu)$ and $(\beta,\fv)$ are both outer, then the induced $\cC\boxtimes\cD$-action $(\alpha\boxtimes\beta,\fu\boxtimes\fv)$ on $A\otimes B$ is outer. 
    In particular, if $(\alpha,\fu)$ is outer and $B$ has trivial center, the $\cC$-action $(\alpha\boxtimes B, \fu\boxtimes 1)$ on $A\otimes B$ is outer.
\end{prop}

\begin{proof}
    Let $0\neq \pi\in\cC$ and $0\neq \tau\in\cD$. Then $\alpha\boxtimes \beta$ induces a map
    \[
    \End(\pi\boxtimes \tau)\rightarrow \End(\alpha(\pi))\otimes \End(\beta(\tau))\subset \End(\alpha(\pi)\boxtimes \beta(\tau))
    \]
    where the first arrow is a bijection by fullness of $\alpha$ and $\beta$. Notice also that the inclusion 
    \[
    \End(\alpha(\pi))\otimes \End(\beta(\tau))\subset \End(\alpha(\pi)\boxtimes \beta(\tau))
    \]
    is also a surjection. Indeed, as $\beta_\tau(B)'\cap \cL(\beta(\tau))=\End(\beta(\tau)) \cong \End(\tau)$ is finite dimensional, it follows from Lemma~\ref{lem_sliceargument} that 
    \begin{align*}
        &
        \big( 1_{\cL(\alpha(\pi))}\otimes \beta_\tau(B) \big)' \cap \cL(\alpha(\pi)\boxtimes\beta(\tau)) = \cL(\alpha(\pi)) \otimes \big( \beta_\tau(B)'\cap \cL(\beta(\tau)) \big) 
        \\ &\ = \cM\big( \cK(\alpha(\pi)) \otimes \big( \beta_\tau(B)'\cap \cL(\beta(\tau)) \big) \big) . 
    \end{align*}
   Also, as $\alpha_\pi(A)'\cap \cL(\alpha(\pi)) \cong \Hom(\pi,\pi)$ is finite dimensional, 
    it follows from Lemma~\ref{lem_sliceargument} applied to \[(A,B,D) \coloneqq ( \beta_\tau(B)'\cap \cL(\beta(\tau)) , \cK(\alpha(\pi)) , \alpha_\pi(A)'\cap \cL(\alpha(\pi)) )\] that 
    \begin{align*}
        &
        (\alpha_\pi(A)\otimes1_{\cL(\beta(\tau))})' \cap \cM\big( \cK(\alpha(\pi)) \otimes \big( \beta_\tau(B)'\cap \cL(\beta(\tau)) \big) \big) 
        \\ & \ = \big( \alpha_\pi(A)'\cap \cL(\alpha(\pi)) \big) \otimes \big( \beta_\tau(B)'\cap \cL(\beta(\tau)) \big) . 
    \end{align*}
    Consequently, we have 
    \begin{align*}
        &
        \End(\alpha(\pi)\boxtimes\beta(\tau)) 
        = 
        (\alpha_\pi(A)\otimes \beta_\tau(B))' \cap \cL(\alpha(\pi)\boxtimes\beta(\tau)) 
        \\&\ = (\alpha_\pi(A)'\cap \cL(\alpha(\pi))) \otimes (\beta_\tau(B)'\cap \cL(\beta(\tau)))=\End(\alpha(\pi))\otimes \End(\beta(\tau)) , 
    \end{align*}
    Thus $\alpha\boxtimes \beta$ induces an isomorphism $\End(\pi\boxtimes\tau)\rightarrow \End(\alpha(\pi)\boxtimes \beta(\tau))$. Thus, for all $\pi_1,\pi_2\in\cC$ and $\tau_1,\tau_2\in\cD$, the map from $\Hom(\pi_1\boxtimes\tau_1, \pi_2\boxtimes\tau_2)$ to $\Hom(\alpha(\pi_1)\boxtimes\beta(\tau_1), \alpha(\pi_2)\boxtimes\beta(\tau_2))$ given by $\alpha\boxtimes\beta$ is also bijective by letting $\pi=\pi_1\oplus\pi_2$ and $\tau=\tau_1\oplus\tau_2$ and by passing to the corners. The latter statement is a special case of the former statement when $\cD=\Hilb$. 
\end{proof}

We finish this subsection by briefly recalling the notion of $\cC$-equivariant stability.

\begin{defn}[{\cite[Definition~4.3]{EVGIPAJO26}}]\label{defn: EquivDStab}
Let $(A,\alpha,\fu)$ be a $\cC$-C$^*$-algebra and $D$ be a strongly self-absorbing C$^*$-algebra. We say that the action $(\alpha,\fu)$ is \emph{$D$-stable} if there exists a $\cC$-cocycle conjugacy from $(A,\alpha,\fu)$ to $(A\otimes D,\alpha\boxtimes D,\fu\boxtimes 1)$. 
\end{defn}

Later, we will use an equivalent characterisation of $D$-stability proved in \cite{EVGIPAJO26} (see Remark~\ref{rmk_QAP_vs_aQAP}). 
Indeed, \cite[Theorem~4.4]{EVGIPAJO26} shows that an action $(\alpha,\fu)$ on $A$ is $D$-stable if and only if there exists a unital embedding of $D$ into a certain C$^*$-subalgebra of the central sequence algebra of $A$.

\subsection{Regular \texorpdfstring{$\cC$}{C}-equivariant correspondences}\label{subsect: EquivCorr}

In this subsection, we discuss two particular relevant $\cC$-equivariant correspondences.
Let $(A,\alpha,\fu)$ be a $\cC$-C$^*$-algebra and let $\ell^2_\alpha(\Irr(\cC))\coloneqq\bigoplus_{\pi\in\Irr(\cC)}\alpha(\pi)\otimes_A\alpha(\overline{\pi})$.
One can equip $\ell^2_\alpha(\Irr(\cC))$ with a $\cC$-equivariant structure (see \cite[Section 3.2]{NEYA16}). Indeed, we now describe the family of unitaries $(\bU_{\pi})_{\pi\in\cC}$ witnessing this $\cC$-equivariant structure.
For $\upsilon\in\cC$, $\pi,\tau\in\Irr(\cC)$, and $f\in\ONB(\tau,\upsilon\otimes\pi)$, we set
	\begin{equation}\label{eqn:basisdual}
		\overline{f}\coloneqq\frac{d_\pi^{1/2}}{d_\tau^{1/2}}(\id_{\overline{\tau}\otimes \upsilon}\otimes \overline{R}_\pi^*) (\id_{\overline{\tau}}\otimes f\otimes \id_{\overline{\pi}}) (R_\tau\otimes\id_{\overline{\pi}}) 
	\end{equation}
    where we've supressed associators for convenience. Observe that $\{ \overline{s} \mid s\in\ONB(\tau,\upsilon\otimes\pi) \}$ is an orthonormal basis of $\Hom(\overline{\pi},\overline{\tau}\otimes\upsilon)$. 
	Using the convention from Remark~\ref{rmk_falpha_conj}, we let 
	\begin{align*}
		\bU^\alpha_{\upsilon,\pi,\tau} = \bU_{\upsilon,\pi,\tau} 
		\coloneqq{}&
		\sum_{s\in\ONB(\tau,\upsilon\otimes\pi)} s^{\alpha *} \otimes_A \overline{s}^{\alpha}
		\\={}&
        \sum_{s\in\ONB(\tau,\upsilon\otimes\pi)} (\alpha(s^*)\fu_{\upsilon,\pi}) \otimes_A (\fu_{\overline{\tau},\upsilon}^*\alpha( \overline{s} ))
		\\
		\colon {}& \alpha(\upsilon) \otimes_A \alpha(\pi) \otimes_A \alpha(\overline{\pi}) \to \alpha(\tau) \otimes_A \alpha(\overline{\tau}) \otimes_A \alpha(\upsilon).
	\end{align*}
	Note that this does not depend on the choice of $\ONB(\tau,\upsilon\otimes\pi)$ or on the choice of solutions for the conjugate equations by \cite[Lemma~3.2]{NEYA16} and 
	\begin{align*}
		&
		\bU^\alpha_\upsilon 
		\coloneqq 
		\bigoplus_{\pi,\tau\in\Irr(\cC)} \bU_{\upsilon,\pi,\tau} \colon \alpha(\upsilon)\otimes_A \ell^2_\alpha(\Irr(\cC)) \to \ell^2_\alpha(\Irr(\cC)) \otimes_A \alpha(\upsilon)
	\end{align*}
    equips $\ell^2_\alpha(\Irr(\cC))$ with the structure of a $\cC$-equivariant correspondence by \cite[Theorem 3.4]{NEYA16}.
    We call $\ell^2_\alpha(\Irr(\cC))$ the \emph{regular $\cC$-$(A,A)$-correspondence}.
    Note that $\ell^2_\alpha(\Irr(\cC))$ with $\bU^\alpha$ was denoted by $\ell^2(\cC; A)$ with $\bU$ in \cite{KI26} (see also the discussion before Theorem \ref{thm:mainv2}). 
    
    We shall simply write $\bU_\upsilon$ for $\bU^\alpha_\upsilon$ if the action $\alpha$ is clear from the context. We often view vectors $\xi\in \ell^2_\alpha(\Irr(\cC))$ as bimodule valued functions on $\Irr(\cC)$, we denote by $\xi(\pi)$ the projection of $\xi$ onto $\alpha(\pi)\otimes \alpha(\overline{\pi})$ for $\pi\in \Irr(\cC)$.
    \begin{rmk}\label{rmk:strictnessCeqstructure}
        In \cite{NEYA16} the authors assume that $\cC$ is strict, which we have also implicitly done in \eqref{eqn:basisdual} to simplify the exposition. However, it is clear that the arguments follow from unwinding graphical calculus. Thus they also hold in the nonstrict case by Maclane's coherence theorem.
    \end{rmk}
    \begin{rmk}\label{rmk:terminologyregular}
        The terminology for the regular $\cC$-equivariant correspondence comes from the fact than when $\alpha$ comes from an action of a discrete group $\Gamma$ then $\ell^2_\alpha(\Irr(\cC))$ can be canonically identified with $L^2(\Gamma,A)$, the $\Gamma$-equivariant correspondence arising from tensoring the left regular representation on $L^2(\Gamma)$ with $\alpha$ (see Section \ref{sect: Groups}).
    \end{rmk}

Let $\ell^2_\alpha(\cC)\coloneqq\ell^2_\alpha(\Irr(\cC))^{\oplus\infty}$ and equip it with the canonical $\cC$-equivariant structure induced from $\ell_\alpha^2(\Irr(\cC))$, making it a $\cC$-$(A,A)$-correspondence.
We denote the family of unitaries inducing the $\cC$-equivariant structure on $\ell_\alpha^2(\cC)$ by $(\bU_\pi^{\alpha,\infty})_{\pi\in\cC}$.
We call $\ell_\alpha^2(\cC)$ the \emph{amplified regular $\cC$-$(A,A)$-correspondence}.
 We shall simply write $(\bU_\pi^\infty)_{\pi\in\cC}$ if the action $\alpha$ is clear from the context. For a vector $\xi\in \ell^2_\alpha(\cC)$ we often denote by $\xi(\pi,n)$ its projection into the $n$-th $\alpha(\pi)\otimes \alpha(\overline{\pi})$ component for $n\in \bN$ and $\pi\in \Irr(\cC)$.

 We now set up some notation that will be useful for later sections.

\begin{rmk}\label{rmk_Cmor_ell2U}
	Let $(A,\alpha,\fu)$ and $(B,\beta,\fv)$ be $\cC$-C$^*$-algebras and $\phi\colon (A,\alpha,\fu)\to (B,\beta,\fv)$ be a $\cC$-cocycle representation. 
	For $\pi_1,\ldots,\pi_n\in\cC$ with $n\in\mathbb{N}$ and $n\geq 2$, we set \[\phi_{\pi_1}\otimes\ldots\otimes\phi_{\pi_n}\colon \alpha(\pi_1)\otimes_A\ldots\otimes_A\alpha(\pi_n) 
		\to 
		\cL(B, \beta(\pi_1)\otimes_B\ldots\otimes_B\beta(\pi_n)) \] to be the map given by
        \begin{align*}
        &(\id_{A_n}\otimes\fv_{\pi_{n-1},\pi_n}^*) \ldots (\id_{\alpha(\pi_1)}\otimes\fv_{\pi_2,\pi_3\otimes\ldots\otimes\pi_n}^*) \fv_{\pi_1,\pi_2\otimes\ldots\otimes\pi_n}^* \\
		&\phi_{\pi_1\otimes\ldots\otimes\pi_n}\big( \fu_{\pi_1,\pi_2\otimes\ldots\otimes\pi_n} (\id_{\alpha(\pi_1)}\otimes\fu_{\pi_2,\pi_3\otimes\ldots\otimes\pi_n}) \ldots (\id_{A_n}\otimes\fu_{\pi_{n-1},\pi_n}) (\cdot) \big),
        \end{align*}where $A_n=A$ if $n=2$ and $A_n={\alpha(\pi_1)\otimes_A\ldots\otimes_A\alpha(\pi_{n-2})}$ if $n>2$.
        This is a contractive map such that for any $\eta_i\in\alpha(\pi_i)$, where $1\leq i\leq n$, 
	\begin{align*}
		&
		(\phi_{\pi_1}\otimes\ldots\otimes\phi_{\pi_n}) (\eta_1\otimes\ldots\otimes\eta_n) = \phi_{\pi_1}(\eta_1)\otimes\ldots\otimes\phi_{\pi_n}(\eta_n) .
	\end{align*}
	By definition, for any $\tau\in\cC$, the maps \[\bigoplus_{\pi\in \Irr(\cC)} \phi_\tau\otimes\phi_\pi\otimes\phi_{\overline{\pi}} \ \text{and} \ \bigoplus_{\pi\in \Irr(\cC)} \phi_\pi\otimes\phi_{\overline{\pi}}\otimes\phi_\tau\] extend to contractive maps \[\alpha(\tau)\otimes_A\ell^2_\alpha(\Irr(\cC)) \to \cL(B,\beta(\tau)\otimes_B\ell^2_\beta(\Irr(\cC)))\] and \[\ell^2_\alpha(\Irr(\cC))\otimes_A\alpha(\tau) \to \cL(B,\ell^2_\beta(\Irr(\cC))\otimes_B\beta(\tau))\] respectively. 
	
	Then, passing to a strict category if necessary (see Remark~\ref{rmk:strictnessCeqstructure}), for $\upsilon\in\cC$, $\eta\in\alpha(\upsilon)$, and $\xi\in\ell^2_\alpha(\Irr(\cC))$, we have 
	\begin{align*}
		&
		\bigoplus_{\tau\in\Irr(\cC)}
		(\phi_\tau\otimes\phi_{\overline{\tau}}\otimes\phi_\upsilon) \bU_\upsilon^{\alpha}(\eta\otimes\xi) 
		\\={}& 
		\bigoplus_{\tau\in\Irr(\cC)}(\phi_\tau\otimes\phi_{\overline{\tau}}\otimes\phi_\upsilon) \Big( 
		\sum_{\substack{ \pi\in\Irr(\cC) \\ s\in\ONB(\tau,\upsilon\otimes\pi) }} ( \alpha(s^*)\fu_{\upsilon,\pi} \otimes \fu_{\overline{\tau},\upsilon}^*\alpha( \overline{s} ) ) ( \eta\otimes\xi(\pi) ) 
		\Big) 
		\\={}& 
		\bigoplus_{\tau\in\Irr(\cC)} \sum_{\substack{ \pi\in\Irr(\cC) \\ s\in\ONB(\tau,\upsilon\otimes\pi) }} 
		( \beta(s^*)\fv_{\upsilon,\pi} \otimes \fv_{\overline{\tau},\upsilon}^*\beta( \overline{s} ) )
		(\phi_\upsilon\otimes\phi_\pi\otimes\phi_{\overline{\pi}}) ( \eta\otimes\xi(\pi) ) 
		\\={}& 
		\bU_\upsilon^{\beta}\Big( \bigoplus_{\pi\in\Irr(\cC)}
		(\phi_\upsilon\otimes\phi_\pi\otimes\phi_{\overline{\pi}})(\eta\otimes\xi) \Big). 
	\end{align*}
	Similarly, we have for $\eta\in\alpha(\upsilon)$ and $\xi\in\ell^2_\alpha(\cC)$ that 
	\begin{align*}
		& \bigoplus_{\tau\in\Irr(\cC),n\in\bN}
		(\phi_\tau\otimes\phi_{\overline{\tau}}\otimes\phi_\upsilon) \bU_\upsilon^{\alpha,\infty}(\eta\otimes\xi)\\ 
		&=
		\bU_\upsilon^{\beta,\infty}\Big( \bigoplus_{\pi\in\Irr(\cC),n\in\bN}
		(\phi_\upsilon\otimes\phi_\pi\otimes\phi_{\overline{\pi}})(\eta\otimes\xi) \Big). 
	\end{align*}
\end{rmk}

\subsection{Extension theory}

In this subsection, we record some structure theory for extensions in the $\cC$-cocycle category.
\begin{defn}[cf.\ {\cite[Definition A.3]{ARKIKU23}}]
    Let $(A,\alpha,\fu)$ be a $\cC$-C$^*$-algebra. An ideal $J\subset A$ is called \emph{$\cC$-invariant} if $\langle \xi, a\eta\rangle\subset J$ for all $a\in J$ and $\xi,\eta\in \alpha(\pi)$ for $\pi\in \cC$.
\end{defn}
The following two lemmas contain a detailed proof of the discussion following Definition A.3 in \cite{ARKIKU23}.
\begin{lemma}\label{lem_CC*alg_ideal_quot}
	Let $(A,\alpha,\fu)$ be a $\cC$-C$^*$-algebra and let $J\subset A$ be a $\cC$-invariant ideal. Then the following statements hold.
	\begin{enumerate}[leftmargin=*,label=(\roman*)]
		\item\label{item: Ideal}
		$\{\overline{J\alpha(\pi)}\}_{\pi\in\cC}$ is a family of nondegenerate $(J,J)$-correspondences which induce a $\cC$-action on $J$.
		Moreover, if we write $j_\pi\colon \overline{J\alpha(\pi)} \subset \alpha(\pi)$ for the inclusion, then $j\coloneqq (j_\pi)_\pi\colon J\to A$ is a $\cC$-cocycle morphism. 
		\item\label{item: Quotient}
		$\{\alpha(\pi)\otimes_A A/J\}_{\pi\in\cC}$ is a family of nondegenerate $(A/J,A/J)$-correspon-~dences which induce a $\cC$-action on $A/J$.
        Moreover, if we write $q_\pi$ for the map $\alpha(\pi)\to \alpha(\pi)\otimes_A (A/J)$ sending $\xi\mapsto \xi\otimes1_{\cM(A/J)}$, 
		then $q\coloneqq (q_\pi)_\pi\colon A\to A/J$ is a $\cC$-cocycle morphism.\footnote{Recall from Section~\ref{sect: notation} that $\xi\otimes 1_{\cM(A/J)}\coloneqq \lim_{\lambda}\xi\otimes e_{\lambda}$ for $\xi\in \alpha(\pi)$  and an approximate unit $e_{\lambda}\in A/J$.} 
		\item\label{item: Exactness}
		We have $J\alpha(\pi) = \overline{J\alpha(\pi)} = \alpha(\pi)J = \Ker q_\pi$ for all $\pi\in\cC$. 
	\end{enumerate}
\end{lemma}

\begin{proof}
	We first show \ref{item: Ideal}.
    Fix $\pi\in\cC$ and note that by assumption, $\gamma(\pi)\coloneqq \overline{J\alpha(\pi)}$ has a canonical structure of a nondegenerate $(J,J)$-correspondence induced by $\alpha(\pi)$. 
	Furthermore, for all $\pi,\tau\in\cC$ and $f\in\Hom(\pi,\tau)$, it is easy to see that $\alpha(f)(\gamma(\pi))\subset \gamma(\tau)$ and \[\fu_{\pi,\tau}(\gamma(\pi)\otimes_J \gamma(\tau)) \subset \overline{ J\alpha(\pi\otimes\tau)} = \gamma(\pi\otimes\tau).\] 
	Moreover, we have 
	\begin{align*}
		&
		\fu_{\pi,\tau}^*(\gamma(\pi\otimes\tau)) 
		\subset 
        \overline{
		\fu_{\pi,\tau}^*(J\alpha(\pi\otimes\tau)) 
		}\subset 
		\overline{J\alpha(\pi)} \otimes_A \alpha(\tau)
		\\&
		\subset 
		\overline{ \gamma(\pi) J} \otimes_A \alpha(\tau) 
		\subset 
		\gamma(\pi) \otimes_A \gamma(\tau) 
		=
		\gamma(\pi) \otimes_J \gamma(\tau) , 
	\end{align*}
	and thus $\fu_{\pi,\tau}$ restricts to a $(J,J)$-bilinear unitary in $\cL( \gamma(\pi) \otimes_{J} \gamma(\tau), \gamma(\pi\otimes\tau) )$. 
	Thus, $(J,\gamma,\fu)$ is a $\cC$-C$^*$-algebra.
    Moreover, by construction we get that \[j\colon (J,\gamma,\fu)\to (A,\alpha,\fu)\] is a $\cC$-cocycle morphism. 
	
	We now show \ref{item: Quotient}.
    Fix $\pi\in\cC$ and note that for all $a\in J$, $b\in A/J$, and $\xi\in\alpha(\pi)$, we have $a\xi\otimes_A b = 0$ because $\bra a\xi, a\xi\ket\in J$.
    Denoting the canonical quotient map by $q_1\colon A\to A/J$, it follows that the left $A$-module structure $A\to\cL( \alpha(\pi)\otimes_{A} A/J )$ of $ \alpha(\pi)\otimes_{A} A/J $ factors through $q_1$, and thus that $\beta(\pi)\coloneqq \alpha(\pi)\otimes_{A} A/J$ has a canonical structure of a nondegenerate $(A/J,A/J)$-correspondence. 
	Furthermore, for any $\pi,\tau\in\cC$ and $f\in\Hom(\pi,\tau)$, we let $\beta(f)=\alpha(f)\otimes \id_{A/J}\in \Hom(\beta(\pi),\beta(\tau))$.
    For any $\pi,\tau\in\cC$, $a,b\in A/J$, $\xi\in\alpha(\pi)$, $\eta\in\alpha(\tau)$, the assignment \[( \xi \otimes a ) \otimes (\eta \otimes b) 
		\mapsto 
		\xi \otimes a( \eta \otimes b )
		= \xi \otimes (\tilde{a}\eta) \otimes b,\]where $\tilde{a}\in q_1^{-1}(a)$\footnote{Note that the formula is independent of the choice of $\tilde{a}$.} yields an $(A/J,A/J)$-bilinear surjection
	\begin{align*}
		( \alpha(\pi)\otimes_{A} A/J ) \otimes_{A/J} ( \alpha(\tau)\otimes_{A} A/J ) 
		&\to 
		\alpha(\pi) \otimes_A \alpha(\tau) \otimes_{A} A/J,
	\end{align*}which also preserves the inner products.
    Via this identification, we see that $\fu_{\pi,\tau}\otimes \id_{A/J}$ induces a well-defined $(A/J,A/J)$-bilinear unitary in $\cL( \beta(\pi) \otimes_{A} \beta(\tau), \beta(\pi\otimes\tau) )$.
    Finally, a routine check shows that $(A/J,\beta,\fu\otimes1_{\cM(A/J)})$ is a $\cC$-C$^*$-algebra and that $q\colon A\to A/J$ is a $\cC$-cocycle morphism. 
	
	Let us now show \ref{item: Exactness}.
    Since each $\gamma(\pi)$ is a nondegenerate $(J,J)$-correspon-~dence, using Cohen's factorisation, we have that \[J\alpha(\pi) \supset J\gamma(\pi) =\gamma(\pi) = \gamma(\pi)J \subset \alpha(\pi)J.\]
    Moreover, by definition we have $J\alpha(\pi)\subset \gamma(\pi)$, so $J\alpha(\pi) = \gamma(\pi)$.
    To see that $\alpha(\pi)J= \gamma(\pi)$, let us fix $\xi\in \alpha(\pi)$ and $c\in J$.
    Since $\overline{\xi} \in \alpha(\overline{\pi})$ using the bar-notation from Lemma~\ref{lem:barnotation}, we have $c^*\overline{\xi} \in J\alpha(\overline{\pi}) \subset \gamma(\overline{\pi})$ and thus $\overline{c^*\overline{\xi}}=\overline{\overline{\xi c}}=\gamma(\mu_\pi)(\xi c)\in \gamma(\overline{\overline{\pi}})$ or equivalently
    $\xi c \in \gamma(\pi)$ as $\mu_\pi$ is an isomorphism.
    Thus, $\alpha(\pi)J = \gamma(\pi) = J\alpha(\pi)$.
    By construction, we also have that 
    \begin{equation}\label{eq: Exact}
    \alpha(\pi) (\Ker q_1) = \alpha(\pi)J \subset \Ker q_{\pi}.
    \end{equation}Moreover, \[\bra\Ker q_{\pi}, \Ker q_{\pi}\ket \subset \Ker q_1 = J\] by Definition~\ref{def:phiXmaps} \ref{item:isometric}. Thus, $\Ker q_{\pi}\subset \alpha(\pi)$ is a Hilbert $J$-module, and we have $\Ker q_{\pi} = (\Ker q_{\pi}) J \subset \alpha(\pi) J$.
    Combining this with \eqref{eq: Exact}, we get that $\Ker q_{\pi} = \alpha(\pi) J$, which finishes the proof of \ref{item: Exactness}.
\end{proof}

\begin{rmk}
Using Lemma~\ref{lem_CC*alg_ideal_quot}, we can extend the discussion in Remark~\ref{rmk: ActionImageCocMor}.
Indeed, if $\phi\colon (A,\alpha,\fu)\to (B,\beta,\fv)$ is a $\cC$-cocycle morphism, then there is an induced $\cC$-action on the image C$^*$-algebra $C\coloneqq\phi_1(A)$.
For each $\pi\in\cC$, let $\gamma(\pi)= \phi_\pi(\alpha(\pi))$.
Then, each $\gamma(\pi)$ has a well-defined $C$-valued inner product since $\phi$ satisfies the first condition in Definition~\ref{def:phiXmaps}.
To see that $\gamma(\pi)$ is complete with respect to this inner product let $J=\ker(\phi_1)$, note by Lemma~\ref{lem_CC*alg_ideal_quot} that each $\phi_\pi\colon \alpha(\pi)\to \beta(\pi)$ factors through $\alpha(\pi)\otimes_A A/J\to \beta(\pi)$, and we have a cocycle morphism $A/J\to B$ that is injective at $1_\cC$ and so isometric for all $\pi\in\cC$.
The rest of the discussion in Remark~\ref{rmk: ActionImageCocMor} follows verbatim.
\end{rmk}

We can now deduce that short exactness in the category of $\cC$-cocycle morphisms coincides with short exactness at the level of the underlying $*$-homomorphisms.

\begin{lemma}\label{rmk_CC*alg_exact}
	Consider a sequence of $\cC$-cocycle morphisms \[(J,\gamma,\fw)\xto{\psi}(A,\alpha,\fu)\xto{\phi}(B,\beta,\fv)\] between $\cC$-C$^*$-algebras such that \[0\to J\xto{\psi_1}A\xto{\phi_1}B\to 0\] is exact.
    Then the following statements hold.
	\begin{enumerate}[leftmargin=*,label=(\roman*)]
		\item\label{item: ExactExt}
		For any $\pi\in\cC$, we have that $\psi_\pi$ is injective and that \[\Ker\phi_{\pi}=\psi_{\pi}(\gamma(\pi)) \ \text{and}\ \phi_\pi(\alpha(\pi))=\beta(\pi).\]
		\item\label{item: Representation}
        There exists a $\cC$-cocycle representation $\vartheta\colon (A,\alpha,\fu)\to (J,\gamma,\fw)$ such that $\vartheta_\pi\circ\psi_\pi=\id^\gamma_\pi$ for any $\pi\in\cC$.
	\end{enumerate}
    \end{lemma}
    
    \begin{proof}
    We shall first prove \ref{item: ExactExt}. Firstly the injectivity of $\psi_\pi$ follows from Remark~\ref{rmk: CocycleConj}. Also, by Definition~\ref{def:phiXmaps} \ref{item:isometric}, for any $\xi\in \gamma(\pi)$ we have 
		\[\bra \phi_{\pi}\psi_{\pi}(\xi),\phi_{\pi}\psi_{\pi}(\xi)\ket = \phi_1\psi_1(\bra\xi,\xi\ket) = 0,\] which shows that $\psi_\pi(\gamma(\pi)) \subset \Ker\phi_\pi$. 
		For the converse inclusion, note that $\Ker\phi_\pi$ is a Hilbert $\psi_1(J)$-module since $\bra \eta,\eta\ket \in\Ker\phi_1 = \psi_1(J)$ for any $\eta\in\Ker\phi_{\pi}$. 
		Thus, we see that 
		\begin{align*}
			&
			\Ker\phi_\pi 
			\subset 
			\alpha(\pi) \psi_1(J) 
			\subset 
			(\overline{R}^{\alpha*}_{\pi} \otimes \id_\pi^\alpha) (\id_\pi^\alpha \otimes R^{\alpha}_{\pi}) ( \alpha(\pi) \otimes_A \psi_1(J) ) 
			\\&
			\ =
			(\overline{R}^{\alpha*}_{\pi} \otimes \id_\pi^\alpha) \big( \alpha(\pi) \otimes_A \fu_{\overline{\pi},\pi}^* \psi_{\overline{\pi}\otimes\pi}( \gamma(R_{\pi}) J ) \big) 
			\\&
			\ \subset 
			(\overline{R}^{\alpha*}_{\pi} \otimes \id_\pi^{\alpha
            }) \big( \alpha(\pi) \otimes_A \psi_{\overline{\pi}}(\gamma(\overline{\pi})) \otimes_A \psi_\pi(\gamma(\pi)) \big) 
			\\&
			\ \subset 
			\cspan A \psi_\pi(\gamma(\pi)) 
			= 
			\cspan A \psi_1(J) \psi_\pi(\gamma(\pi)) 
			\subset 
			\psi_\pi(\gamma(\pi)) . 
		\end{align*}
		Here, note that the ideal $\psi_1(J)\subset A$ is $\cC$-invariant since \[\phi_1( \bra \alpha(\pi), \psi_1(J)\alpha(\pi) \ket ) = \bra \phi_{\pi}( \alpha(\pi) ), \phi_1(\psi_1(J)) \phi_\pi( \alpha(\pi) ) \ket =0.\] 
		Moreover, $(\psi_{\pi})_\pi\colon J\to \psi_1(J)$ and $(\phi_\pi)_\pi \colon A/\psi_1(J)\to B$ are $\cC$-cocycle morphisms, where $\psi_1(J)$ and $A/\psi_1(J)$ are equipped with the $\cC$-actions from Remark~\ref{rmk: ActionImageCocMor} and Lemma~\ref{lem_CC*alg_ideal_quot}. 
		Since $\psi_1\colon J\to \psi_1(J)$ and $\phi_1\colon A/\psi_1(J)\to B$ are $*$-isomorphisms, these $\cC$-cocycle morphisms are $\cC$-cocycle conjugacies by Remark~\ref{rmk: CocycleConj}. 
		Thus it follows from Lemma~\ref{lem_CC*alg_ideal_quot} that \[\Ker\phi_\pi=\psi_\pi(\gamma(\pi)) \ \text{and} \ \phi_\pi(\alpha(\pi))=\beta(\pi).\] 
        
    Finally, let us prove \ref{item: Representation}.
    Since $J$ is an ideal of $A$, we have a nondegenerate $*$-homomorphism $\vartheta_1\colon A\to \cM(J)$ defined by $\vartheta_1(a)(c)=\psi_1^{-1}(a\psi_1(c))$ for $a\in A$ and $c\in J$, which does indeed satisfy that $\vartheta_1\circ\psi_1=\id_J$. 
		Similarly, for any $\pi\in\cC$, $\eta\in\alpha(\pi)$, and $c\in J$ note that 
        \[\eta \psi_1(c)\in \alpha(\pi)\psi_1(J) \subset \Ker\phi_\pi= \psi_{\pi}(\gamma(\pi)).\]
        Therefore, we have a well-defined map $\vartheta_\pi\colon \alpha(\pi) \to \cL(J, \gamma(\pi))$ given by the assignment
        \[\vartheta_\pi(\eta)\colon J\ni c\mapsto \psi_{\pi}^{-1}(\eta \psi_1(c))\in \gamma(\pi),\]
        whose adjoint is given by 
        \[\vartheta_\pi(\eta)^*\colon \gamma(\pi)\ni \xi\mapsto \psi_{1}^{-1}(\bra\eta, \psi_\pi(\xi)\ket)\in J.\]
		Then $\vartheta\coloneqq(\vartheta_{\pi})_{\pi\in\cC}$ is a $\cC$-cocycle representation $(A,\alpha,\fu)\to(J,\gamma,\fw)$.
        Indeed, note first that for any $\pi\in\cC$, $\eta,\zeta\in\alpha(\pi)$, and $c,d\in J$
        \begin{align*}
        &d\vartheta_1(\bra\eta,\zeta\ket)c=\psi_1^{-1}(\psi_1(d)\bra\eta,\zeta\ket\psi_1(c))= \psi_1^{-1}(\bra\eta \psi_1(d),\zeta \psi_1(c)\ket)\\
        &= d\bra \vartheta_\pi(\eta),\vartheta_\pi(\zeta)\ket c,
        \end{align*}where the last equality uses the definition of $\vartheta_\pi$ and the fact that $\psi$ is a $\cC$-cocycle conjugacy on its image, i.e.\ $\psi^{-1}$ satisfies the conditions in Definition~\ref{def:phiXmaps}.
        Similarly, for any $\pi,\tau\in\cC$, $\eta\in\alpha(\pi)$, $\zeta\in\alpha(\tau)$, and $c\in J$, we have
        \begin{align*}
        & \vartheta_{\pi\otimes\tau}(\fu_{\pi,\tau}(\eta\otimes\zeta))(c)=\psi_{\pi\otimes\tau}^{-1}(\fu_{\pi,\tau}(\eta\otimes\zeta)\psi_1(c))\\
        & = \left(\fw_{\pi,\tau}\circ (\vartheta_\pi(\eta)\otimes\id_{\gamma(\tau)})\circ\vartheta_\tau(\zeta)\right)(c).
        \end{align*}
        Finally, naturality follows immediately from the naturality of the $\psi_\pi$ maps and hence $\vartheta$ is a $\cC$-cocycle representation.
        By construction, we also have that $\vartheta_\pi\circ\psi_\pi=\id_{\pi}^\gamma$ for any $\pi\in\cC$.
    \end{proof}

    \begin{cor}\label{cor_CC*alg_exact}
	Let $(A,\alpha,\fu)$ and $(B,\beta,\fv)$ be $\cC$-C$^*$-algebras and \[\phi\colon (A,\alpha,\fu)\to (B,\beta,\fv)\] be a $\cC$-cocycle morphism such that $\phi_1$ is surjective.
    Then, $\phi_\pi$ is surjective for all $\pi\in\cC$.
\end{cor}

\begin{proof}
	The ideal $\Ker\phi_1\subset A$ is $\cC$-invariant since
    \begin{align*}
		&
		\phi_1(\bra \alpha(\pi), (\Ker\phi_1)\alpha(\pi)\ket) \subset \langle \phi_{\pi}(\alpha(\pi)), \phi_1(\Ker\phi_1) \phi_\pi(\alpha(\pi))\rangle =0
	\end{align*}
    for all $\pi\in\cC$.
    Therefore, by Lemma~\ref{lem_CC*alg_ideal_quot}, we can equip $\Ker \phi_1$ with a canonical $\cC$-action and there exists a $\cC$-cocycle embedding from $\Ker\phi_1$ to $A$.
    Since the sequence $0\to \Ker\phi_1 \to A\xto{\phi_1} B\to 0$ is exact, it follows from Lemma~\ref{rmk_CC*alg_exact} \ref{item: ExactExt} that $\phi_\pi(\alpha(\pi))= \beta(\pi)$ for all $\pi\in\cC$. 
\end{proof}

\begin{example}\label{eg_mapping_cone}
    Let $\phi\colon (A,\alpha,\fu) \to (B,\beta,\fv)$ be a $\cC$-cocycle morphism between $\cC$-C$^*$-algebras. 
    For each $\pi\in\cC$, we define 
    \begin{align*}
        \mathrm{Cone}(\phi)_\pi 
        \coloneqq{}& 
        \{ (a,b) \in \alpha(\pi)\oplus (C[0,1]\boxtimes \beta(\pi)) \mid b(0)=\phi_\pi(a), b(1)=0 \} , 
        \\
        \mathrm{Cyl}(\phi)_\pi 
        \coloneqq{}& 
        \{ (a,b) \in \alpha(\pi)\oplus (C[0,1]\boxtimes \beta(\pi)) \mid b(0)=\phi_\pi(a) \} . 
    \end{align*}
    Then, the C$^*$-algebras $\mathrm{Cone}(\phi)\coloneqq \mathrm{Cone}(\phi)_{1}$ and $\mathrm{Cyl}(\phi)\coloneqq \mathrm{Cyl}(\phi)_{1}$ are nothing but the mapping cone and the mapping cylinder of $\phi_{1}\colon A\to B$ respectively. 
    It is routine to check that $(\mathrm{Cone}(\phi),(\fu,1\boxtimes\fv))$ and $(\mathrm{Cyl}(\phi),(\fu,1\boxtimes\fv))$ are well-defined $\cC$-actions on $\mathrm{Cone}(\phi_1)$ and $\mathrm{Cyl}(\phi_1)$ respectively; see \cite[Lemma A.5, Example A.6]{ARKIKU23}. 
    It is easy to see that $\mathrm{Cone}(\phi)_1$ is a $\cC$-invariant ideal of $\mathrm{Cyl}(\phi)_1$. 
    When we write $\pr^\alpha_\pi\colon \mathrm{Cone}(\phi)_\pi\subset\mathrm{Cyl}(\phi)_\pi\to \alpha(\pi)$ for the projection to $\alpha(\pi)$, we have the following short exact sequences of $\cC$-cocycle morphisms, 
    \begin{align*}
        &
        0\to C_0(0,1)\otimes B \to \mathrm{Cone}(\phi) \xto{\pr^\alpha} A \to 0, 
    \end{align*}
    \begin{align*}
        &
        0\to C_0(0,1]\otimes B \to \mathrm{Cyl}(\phi) \xto{\pr^\alpha} A \to 0, 
    \end{align*}
    where the latter splits with the $\cC$-cocycle morphism given by \[(\id_\pi^\alpha,1_{C[0,1]}\otimes\phi_\pi)\colon \alpha(\pi)\to \mathrm{Cyl}(\phi)_\pi \ \text{with} \ \pi\in\cC.\] 
\end{example}

\section{Quasicentral approximation properties}\label{sect: Amenable}

In this section we introduce several approximation properties for actions of unitary tensor categories on C$^*$-algebras.
We start with what we call the quasicentral approximation property.

\begin{defn}\label{defn: QAP}
Let $\cC$ be a unitary tensor category and $(A,\alpha,\fu)$ be a $\cC$-C$^*$-algebra.
We say that the action $(\alpha,\fu)$ has the \emph{quasicentral approximation property} (QAP) if there is a net $(\xi_i)_{i\in I}$ in $\bigoplus_{\pi\in\Irr(\cC)}^{\mathrm{alg}}\alpha(\pi)\otimes_A\alpha(\overline{\pi}) \subset \ell^2_\alpha(\Irr(\cC))$ such that for any $\pi\in\Irr(\cC)$ and $\eta\in \alpha(\pi)$, we have 
		\begin{itemize}[leftmargin=*]
			\item
			$\sup_{i\in I}\|\xi_i\|\leq 1$, 
			\item
			$\lim_{i\in I} \| T_{\xi_i}^* \bU_\pi (\eta\otimes\xi_i) - \eta \| =0$, 
			\item
			$\lim_{i\in I} \| \bU_\pi (\eta\otimes\xi_i) - \xi_i\otimes\eta\| =0$, 
			\item
			$\lim_{i\in I} \| \bra\xi_i,\xi_i\ket \eta- \eta \| =0$.
		\end{itemize}
In this case, we shall often say that $(\alpha,\fu)$ has the QAP.
\end{defn}

The following lemma collects a series of equivalent characterisations for the quasicentral approximation property.

\begin{lemma}\label{def_ExelNg_QAP}
	Let $\cC$ be a unitary tensor category and $(A,\alpha,\fu)$ be a $\cC$-C$^*$-algebra. Then the following are equivalent. 
	\begin{enumerate}[leftmargin=*,label=(\roman*)]
		\item\label{def_ExelNg_QAP_1}
		There is a bounded net $(\xi_i)_{i\in I}$ in $\ell^2_\alpha(\Irr(\cC))$ such that \[\lim_{i\in I} \| T_{\xi_i}^* \bU_\pi (\eta\otimes\xi_i) - \eta\| =0\] 
		for any $\pi\in\Irr(\cC)$ and $\eta\in \alpha(\pi)$. 
        \item\label{def_ExelNg_QAP_2}
		There is a bounded net $(\xi_i)_{i\in I}$ in $\ell^2_\alpha(\Irr(\cC))$ such that \[\lim_{i\in I} \| \bU_\pi (\eta\otimes\xi_i) - \xi_i\otimes \eta \| =0 = \lim_{i\in I} \| \bra\xi_i,\xi_i\ket \eta- \eta \|\] 
		for any $\pi\in\Irr(\cC)$ and $\eta\in \alpha(\pi)$. 
		\item\label{def_ExelNg_QAP_3}
		The action $(\alpha,\fu)$ has the QAP.
	\end{enumerate}
\end{lemma}

\begin{proof}
	By definition, \ref{def_ExelNg_QAP_3}$\Rightarrow$\ref{def_ExelNg_QAP_2}.
    Let us assume that \ref{def_ExelNg_QAP_2} holds.
    Then,
    \begin{equation}\label{eq: QAP1}
    \lim_{i\in I}\|T_{\xi_i}^*\left(\bU_\pi(\eta\otimes\xi_i)-\xi_i\otimes\eta\right)\|=0.
    \end{equation}
    Since \[T_{\xi_i}^*(\xi_i\otimes\eta)=\langle \xi_i,\xi_i\rangle\eta\] and $\lim_{i\in I} \| \bra\xi_i,\xi_i\ket \eta- \eta \|=0$, \eqref{eq: QAP1} implies \ref{def_ExelNg_QAP_1}.

	We now show that \ref{def_ExelNg_QAP_1}$\Rightarrow$\ref{def_ExelNg_QAP_3}.
    Fix a bounded net $(\xi_i)_{i\in I}$ as in \ref{def_ExelNg_QAP_1}.
    Choosing an appropriate approximation of the net if necessary, we may assume $\xi_i\in\bigoplus_{\pi\in\Irr(\cC)}^{\mathrm{alg}}\alpha(\pi)\otimes_A\alpha(\overline{\pi})$ for each $i\in I$.
   Let $(e_j)_{j\in J}$ be an approximate unit for $A$. Then, let $\zeta_{i,j}\coloneqq\sqrt{e_j}\xi_i$ for each $i\in I, j\in J$.
    Note that applying \ref{def_ExelNg_QAP_1} for $\pi=1_{\cC}$ and $\eta=e_j$, we get that
    \begin{equation}\label{eq: QAP2}
    \lim_{i\in I}\|\langle\xi_i,e_j\xi_i\rangle -e_j\|=0,\ \forall j\in J.
    \end{equation}
    Therefore, \eqref{eq: QAP2} lets us obtain that
    \begin{equation}\label{eq: QAP3}
    \lim_{i\in I}\bra \zeta_{i,j},\zeta_{i,j}\ket =\lim_{i\in I}\langle \xi_i,e_j\xi_i\rangle=e_j,
    \end{equation}
    in norm. 
	In particular, $\limsup_{i}\|\zeta_{i,j}\|\leq 1$ for each $j\in J$. 

Combining \eqref{eq: QAP3} with the inequality 
\begin{align*}
\| T_{\zeta_{i,j}}^* \bU_\pi (\eta\otimes\zeta_{i,j}) - \eta \| 
		\leq 
		\| \sqrt{e_j}\eta\sqrt{e_j} -\eta \| (\sup_i\| \xi_i \|)^2 
		+ \| T_{\xi_i}^* \bU_\pi (\eta\otimes\xi_{i}) - \eta \|, 
\end{align*}we get that for any $\varepsilon>0$ and any finite $F\subset \coprod_{\tau\in\Irr(\cC)}\alpha(\tau)$, we can take $j\in J$ and then $i\in I$ such that $\|\zeta_{i,j}\|<1+\varepsilon$,
\begin{equation}\label{eq: QAP4}
\| \bra \zeta_{i,j},  \zeta_{i,j}\ket \eta -\eta \| 
		\leq \varepsilon, \ \forall \ \eta\in F,
\end{equation}
and
\begin{equation}\label{eq: QAP5}
\| T_{\zeta_{i,j}}^* \bU_\pi (\eta\otimes\zeta_{i,j}) - \eta \|\leq \varepsilon,\ \forall \ \pi\in\Irr(\cC), \ \eta\in F\cap\alpha(\pi).
\end{equation}
	
	We let $\zeta_{F,\varepsilon}\coloneqq (1+\varepsilon)^{-1} \zeta_{i,j}$ and claim that $(\zeta_{F,\varepsilon})_{F,\varepsilon}$ is a net satisfying \ref{def_ExelNg_QAP_3}.
    Indeed, by \eqref{eq: QAP4} and \eqref{eq: QAP5}, it remains to show that for any $\pi\in\Irr(\cC)$ and $\eta\in\alpha(\pi)$, we have that \[\lim_{(F,\varepsilon)}\|\bU_\pi(\eta\otimes\zeta_{F,\varepsilon})-\zeta_{F,\varepsilon}\otimes\eta\|=0.\]
First note that
	\begin{align*}
		&
		\| \bU_\pi(\eta\otimes \zeta_{F,\varepsilon}) - \zeta_{F,\varepsilon}\otimes \eta \|^2
		\leq 
		\| \bra \zeta_{F,\varepsilon}\otimes \eta, \bU_\pi(\eta\otimes \zeta_{F,\varepsilon}) - \zeta_{F,\varepsilon}\otimes \eta\ket \| \\
		&+ 
		\| \bra \bU_\pi(\eta\otimes \zeta_{F,\varepsilon}) , \bU_\pi(\eta\otimes \zeta_{F,\varepsilon}) - \zeta_{F,\varepsilon}\otimes \eta\ket \|.
	\end{align*}
    Then, assuming $\|\eta\|\leq 1$, choosing $F$ containing $\eta$, and applying \eqref{eq: QAP4} and \eqref{eq: QAP5}, we have 
    \begin{align*}
     &\| \bra \zeta_{F,\varepsilon}\otimes \eta, \bU_\pi(\eta\otimes \zeta_{F,\varepsilon}) - \zeta_{F,\varepsilon}\otimes \eta\ket \|\\
     &= \|\langle \eta, T_{\zeta_{F,\varepsilon}}^*\bU_\pi(\eta\otimes\zeta_{F,\varepsilon})-\langle \zeta_{F,\varepsilon},\zeta_{F,\varepsilon}\rangle\eta\rangle\|\\
     &\leq \|T_{\zeta_{F,\varepsilon}}^*\bU_\pi(\eta\otimes\zeta_{F,\varepsilon})-\langle \zeta_{F,\varepsilon},\zeta_{F,\varepsilon}\rangle\eta\|\\
     &\leq \|T_{\zeta_{F,\varepsilon}}^*\bU_\pi(\eta\otimes\zeta_{F,\varepsilon})-\eta\|+\|\langle \zeta_{F,\varepsilon},\zeta_{F,\varepsilon}\rangle\eta-\eta\|\\
     &\leq 2\varepsilon/(1+\varepsilon)^2.
    \end{align*}
Similarly, assuming $\|\eta\|\leq 1$, and choosing $F$ containing $\{ \eta, \bra \eta, \eta\ket \}$, we estimate
\begin{align*}
&\| \bra \bU_\pi(\eta\otimes \zeta_{F,\varepsilon}) , \bU_\pi(\eta\otimes \zeta_{F,\varepsilon}) - \zeta_{F,\varepsilon}\otimes \eta\ket \|\\
&= \|\bra \bU_\pi(\eta\otimes \zeta_{F,\varepsilon}) , \bU_\pi(\eta\otimes \zeta_{F,\varepsilon})\ket- \bra \bU_\pi(\eta\otimes \zeta_{F,\varepsilon}) ,\zeta_{F,\varepsilon}\otimes\eta\ket \|\\
&= \|\bra \eta\otimes \zeta_{F,\varepsilon} , \eta\otimes \zeta_{F,\varepsilon}\ket- \bra T_{\zeta_{F,\varepsilon}}^*\bU_\pi(\eta\otimes\zeta_{F,\varepsilon}),\eta\ket\|\\
&\leq \|\bra\zeta_{F,\varepsilon}, \bra\eta,\eta\ket\zeta_{F,\varepsilon}\ket-\bra\eta,\eta\ket\|+\|\bra T_{\zeta_{F,\varepsilon}}^*\bU_\pi(\eta\otimes\zeta_{F,\varepsilon})-\eta,\eta\ket\|\\
     &\leq 2\varepsilon/(1+\varepsilon)^2.
\end{align*}
where we have applied \eqref{eq: QAP5} for $\pi=1_{\cC}$ and $\bra\eta,\eta\ket\in \alpha(1_{\cC})$ and \eqref{eq: QAP5} for $\eta\in\alpha(\pi)$. We obtain that the net $\zeta_{F,\varepsilon}$ witnesses the QAP for $(\alpha,\fu)$.
\end{proof}
We will say $(\alpha,\fu)$ has the \emph{$\cC$-Exel--Ng property} if \ref{def_ExelNg_QAP_1} above holds.
\begin{defn}\label{defn: AmplifiedQAP}
Let $\cC$ be a unitary tensor category and $(A,\alpha,\fu)$ be a $\cC$-C$^*$-algebra.
Recalling that $\ell^2_\alpha(\cC)=\ell^2_\alpha(\Irr(\cC))^{\oplus\infty}$, we say that the action $(\alpha,\fu)$ has the \emph{amplified QAP} if there is a net \[(\xi_i)_{i\in I} \quad\text{in}\quad \bigoplus_{\pi\in\Irr(\cC), n\in\bN}^{\mathrm{alg}}\alpha(\pi)\otimes_A\alpha(\overline{\pi}) \subset \ell^2_\alpha(\cC)\] such that for any $\pi\in\Irr(\cC)$ and $\eta\in \alpha(\pi)$, 
		\begin{itemize}[leftmargin=*]
			\item
			$\sup_{i\in I}\|\xi_i\|\leq 1$, 
			\item
			$\lim_{i\in I} \| T_{\xi_i}^* \bU_\pi^{\infty} (\eta\otimes\xi_i) - \eta \| =0$, 
			\item
			$\lim_{i\in I} \| \bU_\pi^{\infty} (\eta\otimes\xi_i) - \xi_i \otimes\eta \| =0$, 
			\item
			$\lim_{i\in I} \| \bra\xi_i,\xi_i\ket \eta- \eta \| =0$.
		\end{itemize}
\end{defn}

Exactly the same argument as in Lemma~\ref{def_ExelNg_QAP} gives the following equivalent characterisations of the amplified QAP.
We say that $(\alpha,\fu)$ has the \emph{amplified $\cC$-Exel--Ng property} if \ref{def_ExelNg_AmplQAP_1} below holds. 

\begin{lemma}\label{def_ExelNg_AmplQAP}
	Let $\cC$ be a unitary tensor category and $(A,\alpha,\fu)$ be a $\cC$-C$^*$-algebra. Then the following are equivalent. 
	\begin{enumerate}[leftmargin=*,label=(\roman*)]
		\item\label{def_ExelNg_AmplQAP_1}
		There is a bounded net $(\xi_i)_{i\in I}$ in $\ell^2_\alpha(\cC)$ such that \[\lim_{i\in I} \| T_{\xi_i}^* \bU_\pi^\infty (\eta\otimes\xi_i) - \eta\| =0\] 
		for any $\pi\in\Irr(\cC)$ and $\eta\in \alpha(\pi)$. 
		\item\label{def_ExelNg_AmplQAP_2}
		There is a bounded net $(\xi_i)_{i\in I}$ in $\ell^2_\alpha(\cC)$ such that \[\lim_{i\in I} \| \bU_\pi^\infty (\eta\otimes\xi_i) - \xi_i\otimes \eta \| =0 = \lim_{i\in I} \| \bra\xi_i,\xi_i\ket \eta- \eta \|\] 
		for any $\pi\in\Irr(\cC)$ and $\eta\in \alpha(\pi)$. 
		\item\label{def_ExelNg_AmplQAP_3}
		The action $(\alpha,\fu)$ has the amplified QAP.
	\end{enumerate}
\end{lemma}
The following result shows that the (amplified) QAP of a $\cC$-C$^*$-algebra $(A,\alpha,\fu)$ is equivalent to the (amplified) QAP after passing to a strictification of $\cC$. In particular, we may often assume that $\cC$ is strict without loss of generality.

\begin{prop}\label{prop: StrictCategEquiv}
    The (amplified) QAP of a $\cC$-C$^*$-algebra $(A,\alpha,\fu)$ is independent of the choice of $\Irr(\cC)$. In particular, if $(A,\alpha,\fu)$ is a $\cC$-C$^*$-algebra and $(\beta,\fv)\colon \cD\rightarrow \cC$ is a unitary monoidal equivalence, then $(\alpha,\fu)$ has the (amplified) QAP if and only if $(\alpha,\fu)\circ (\beta,\fv)$ has the (amplified) QAP.
\end{prop}

\begin{proof}
    We show this for the QAP as the case of the amplified QAP is entirely analogous. Let $\Irr(\cC)$ and $\Irr(\cC)'$ be two choices of isomorphism classes for irreducible objects of $\cC$.
    Then there exists a bijection $S\colon\Irr(\cC)\rightarrow \Irr(\cC)'$ and unitary isomorphisms $f_\pi\colon\pi\rightarrow S\pi$ in $\cC$ for every $\pi \in \Irr(\cC)$.
    Let us denote by $\bU$ the $\cC$-equivariant structure on $\ell^2_\alpha(\Irr(\cC))$ and by $\widetilde{\bU}$ the $\cC$-equivariant structure on $\ell^2_\alpha(\Irr(\cC)')$.
    Then it is straightforward to see that for any $\xi\in \ell^2_\alpha(\Irr(\cC)),\upsilon\in \cC$ and $\eta\in \alpha(\upsilon)$
    \begin{equation}\label{eqn:independencebasis1}
    T_{\xi}^*\bU_{\upsilon}(\eta\otimes \xi)=T_{f^\alpha(\xi)}^*(f^{\alpha}\otimes \id^\alpha_\upsilon)\bU_{\upsilon}(\id^\alpha_\upsilon\otimes {(f^{\alpha})}^{-1})(\eta\otimes f^\alpha(\xi))
    \end{equation}
    where $f^{\alpha}=\bigoplus_{\pi\in \Irr(\cC)} \alpha(f_\pi)\otimes \alpha(\widehat{f}_{\pi}^*)\colon \ell^2_\alpha(\Irr(\cC))\rightarrow \ell^2_\alpha(\Irr(\cC)')$. It follows from naturality and the conjugate equations that 
    \[
    (f^{\alpha}\otimes \id^{\alpha}_\upsilon)\bU_{\upsilon}(\id^{\alpha}_\upsilon\otimes {(f^{\alpha})}^{-1})=\widetilde{\bU}_\upsilon
    \]
    where $\widetilde{\bU}_\upsilon$ is built with the orthonormal basis of $\Hom(S\pi,\upsilon\otimes S\tau)$ given by $\{(\id^\alpha_{\upsilon}\otimes f_\tau)sf_\pi^*\mid s\in \ONB(\pi,\upsilon\otimes \tau)\}$. As $\widetilde{\bU}_\upsilon$ is independent of the choice of basis, it follows from \eqref{eqn:independencebasis1} that
    \[
     T_{\xi}^*\bU_{\upsilon}(\eta\otimes \xi)=T_{f^\alpha(\xi)}^*\widetilde{\bU}_{\upsilon}(\eta\otimes f^\alpha(\xi)).
    \]
    As $f^\alpha$ is an isomorphism, the Exel--Ng, and thus the QAP, is independent of the choice of isomorphism classes of irreducible objects of $\cC$.

    Now let $\beta\colon\cD\rightarrow \cC$ be a unitary monoidal equivalence with quasi-inverse $\overline{\beta}\colon\cC\rightarrow \cD$. Then the set $\Irr(\cD)=\{\overline{\beta}(\pi)\mid\pi\in \Irr(\cC)\}$ is a valid choice of isomorphism classes of simple objects for $\cD$.
    As $\beta$ is essentially surjective, it is immediate that $\alpha\circ \beta$ has the QAP if and only if there is a net in $\ell^2_\alpha(\Irr(\cC)')$ satisfying the Exel--Ng condition for $\Irr(\cC)'=\{\beta\overline{\beta}(\pi)\mid\pi\in \Irr(\cC)\}$.
    By the first part of the proof, this holds precisely when $\alpha$ has the QAP.
\end{proof}
\begin{rmk}\label{rmk:Exel--Ngmultiplier}
    To check the $\cC$-Exel--Ng approximation property it suffices to find a bounded net $(\xi_i)\in \Hom(A,\ell^2_\alpha(\Irr(\cC)))$ such that 
    \[
    \lim_{i\in I}(\xi_i^*\otimes \id^\alpha_\tau)\bU_\tau(\id^\alpha_\tau\otimes \xi_i)= \id^\alpha_\tau 
    \]
    in the pointwise topology of $\End(\alpha(\tau))$. Indeed, one can deduce the $\cC$-Exel--Ng approximation property by suitably reindexing the net $(\xi_i(e_j))$ for an approximate unit $e_j$ of $A$. The same holds for the amplified version of the $\cC$-Exel--Ng approximation property by replacing $\ell^2_\alpha(\Irr(\cC))$ with $\ell^2_\alpha(\cC)$.
\end{rmk}

\begin{rmk}\label{rmk_QAP_vs_aQAP}
	Let $(A,\alpha,\fu)$ be a $\cC$-C$^*$-algebra. 
	While if $(\alpha,\fu)$ has the QAP, then it has the amplified QAP, we do not know if the converse holds in general. However, we will show that in some cases the converse does hold (see Lemma \ref{lem:QAPampQAPgroups} and Corollary \ref{cor_aQAP_crossprod_nuclear}). An instance where the converse holds is when $\Irr(\cC)$ is countable, $(A,\alpha,\fu)$ is a separable $\cC$-C$^*$-algebra, and the action $(\alpha,\fu)$ is $\cO_\infty$-stable. Indeed, suppose $(A,\alpha,\fu)$ has the amplified QAP. Using the notation in \cite[Proposition~3.2]{EVGIPAJO26}, we get a unital embedding of $\varphi\colon\cO_\infty\to\frac{\bigcap_{\pi\in\cC}A_\infty\cap \alpha(\pi)'}{A_\infty\cap A^\perp}$ by \cite[Theorem~4.4]{EVGIPAJO26}. 
        Letting $(t_j)_{j\in\mathbb{N}}$ be the generating isometries for $\cO_\infty$, we denote a representative sequence of contractions for $\varphi(t_j)$ by $(t_j^{(n)})_{n\in\mathbb{N}}$ for each $j\in\mathbb{N}$.
        Then, we have a sequence of linear maps \[\psi_n\colon \bigoplus_{\pi\in\Irr(\cC), j\in\bN}^{\mathrm{alg}}\alpha(\pi)\otimes_A\alpha(\overline{\pi})\to \bigoplus_{\pi\in\Irr(\cC)}^{\mathrm{alg}}\alpha(\pi)\otimes_A\alpha(\overline{\pi})\] given by \[\psi_n((\zeta_j)_{j\in\mathbb{N}})=\sum_{j=1}^\infty t_j^{(n)}\zeta_j.\]
        Let $(\xi_i)_{i\in I}$ be a bounded net in $\bigoplus_{\pi\in\Irr(\cC), n\in\bN}^{\mathrm{alg}}\alpha(\pi)\otimes_A\alpha(\overline{\pi})$ which witnesses that $(\alpha,\fu)$ has the amplified QAP.
        Then let $\xi_{i,n}=\psi_n(\xi_i)$, and by Lemma~\ref{def_ExelNg_QAP}, it suffices to show that a reindexation of $(\xi_{i,n})_{i\in I,n\in\mathbb{N}}$ has the $\cC$-Exel--Ng approximation property.
        Using that $t_j^{(n)}$ act like mutually orthogonal isometries and commute with elements of $\alpha(\pi)$ as $n$ tends to infinity, we have 
        \begin{align*}
            &
            \sup_{i\in I}\limsup_{n\to\infty}\|\xi_{i,n}\|\leq \sup_{i\in I}\|\xi_i\|<\infty
        \end{align*}
        and 
        \begin{align*}
\lim_{n\to\infty}T_{\xi_{i,n}}^*\bU_\pi(\eta\otimes \xi_{i,n})&=\lim_{n\to\infty}T_{\xi_{i,n}}^*\circ (\psi_n\otimes\id_{\pi}^\alpha)\circ \bU_\pi^{\infty}(\eta\otimes\xi_i)\\
        &=T_{\xi_i}^*\bU_\pi^{\infty}(\eta\otimes\xi_i) . 
        \end{align*}Note that the net $\xi_i$ has the amplified $\cC$-Exel--Ng approximation property.
        Therefore, $(\alpha,\fu)$ has the QAP.
\end{rmk}

\begin{example}\label{eg_QAP_fusion}
Let $\cC$ be an amenable unitary tensor category. Then any action $(A,\alpha,\fu)$ of $\cC$ has the QAP.
Indeed, by Remark~\ref{rmk:Exel--Ngmultiplier}, it suffices to show the existence of a bounded net $\xi_i\in \Hom(A,\bigoplus_{\pi\in \Irr(\cC)}\alpha(\pi)\otimes_A\alpha(\overline{\pi}))$ such that 
\[
\lim_{i\in I}(\xi_i^*\otimes \id_\upsilon^\alpha)\bU_\upsilon( \id_{\upsilon}^\alpha\otimes \xi_i)(\eta)=\eta
\]
for all $\eta\in \alpha(\upsilon)$ and $\upsilon\in \Irr(\cC)$.
By Proposition~\ref{prop: StrictCategEquiv}, we can assume that $\cC$ is strict.
Let $(F_i)_{i\in I}$ be a F{\o}lner net witnessing the amenability of $\cC$ and consider the net
\[
\xi_i\coloneqq \sum_{\pi\in F_i} \frac{d_{\pi}^{1/2}}{\sqrt{D_{F_i}}} \overline{R}_\pi^{\alpha} 
		\in
		\Hom\left(A, \bigoplus_{\pi\in \Irr(\cC)} \alpha(\pi)\otimes_{A}\alpha(\overline{\pi}) \right).
\]
Then, for $\eta\in\alpha(\upsilon)$ with $\upsilon\in\Irr(\cC)$, we have 
	\begin{align*}
		&
		\eta - (\xi_i^*\otimes \id^\alpha_\upsilon) \bU_{\upsilon} (\id^\alpha_\upsilon\otimes \xi_i)(\eta) 
		\\&
		= \eta-
		\sum_{\tau,\pi\in F_i, s\in\mathrm{ONB}(\tau,\upsilon\otimes\pi)}  \frac{d_{\pi}}{D_{F_i}} (\id^\alpha_{\upsilon}\otimes {\overline{R}_\pi^\alpha}^*) (s^\alpha s^{\alpha *}\otimes\id^\alpha_{\overline{\pi}}) (\id^\alpha_\upsilon\otimes \overline{R}_\pi^\alpha)(\eta) 
        \\&
        = \eta-
		\sum_{\tau,\pi\in F_i}  \frac{d_{\pi}d_\tau N_{\upsilon,\pi}^{\tau}}{D_{F_i}d_{\upsilon}} \eta\\
        &\xrightarrow{i\in I}  0,
	\end{align*}
    where we have used the conjugate equations in the first equality and Lemma~\ref{lem:dimensions} in the second equality.
    \end{example}

\subsection{Permanence properties}

We now study several permanence properties for the (amplified) QAP.

\begin{lemma}\label{lem_QAP_permanence}
	Let $\cC$ be a unitary tensor category and $(A,\alpha,\fu)$ be a $\cC$-C$^*$-algebra. 
    \begin{enumerate}[leftmargin=*,label=(\roman*)]
    \item\label{item: DirectSum}
    Let $(B,\beta,\fv)$ be a $\cC$-C$^*$-algebra.
    Then the action $(\alpha\oplus\beta,\fu\oplus\fv)$ on $A\oplus B$ has the (amplified) QAP if and only if both $(\alpha,\fu)$ and $(\beta,\fv)$ have the (amplified) QAP.
        \item\label{item_lem_QAP_permanence_Deligne} 
        Let $\cD$ be a unitary tensor category and $(B,\beta,\fv)$ be a $\cD$-C$^*$-algebra. 
	    If $(\alpha,\fu)$ and $(\beta,\fv)$ have the (amplified) QAP, then the $\cC\boxtimes\cD$-action $(\alpha\boxtimes\beta,\fu\boxtimes\fv)$ has the (amplified) QAP.
        \item\label{item_lem_QAP_permanence_tensor}
		Let $D$ be a nonzero C$^*$-algebra. 
		Then, $(\alpha,\fu)$ has the amplified QAP if and only if $(\alpha\boxtimes D, \fu\boxtimes 1)$ has the amplified QAP. 
        \item\label{item_lem_QAP_permanence_ind} 
        Suppose that $(A,\alpha,\fu)$ is the inductive limit of a sequence of $\cC$-C$^*$-algebras $\phi_n\colon (A_n,\alpha_n,\fu_n)\to (A_{n+1},\alpha_{n+1},\fu_{n+1})$ with $\phi_{n,1}\colon A_1\rightarrow A_n$ injective. 
        If $(\alpha_n,\fu_n)$ has the (amplified) QAP for all $n\in\bN$, then $(\alpha,\fu)$ has the (amplified) QAP. 
    \end{enumerate}
\end{lemma}

\begin{proof}
We will first prove \ref{item: DirectSum}.
If both $(\alpha,\fu)$ and $(\beta,\fv)$ have the (amplified) QAP via contractive nets $(\xi_i)_{i\in I}$ and $(\zeta_j)_{j\in J}$, then the net $(\xi_i\oplus\zeta_j)_{(i,j)\in I\times J}$ witnesses the (amplified) QAP for $(\alpha\oplus\beta,\fu\oplus\fv)$.
Conversely, if $(\xi_i)_{i\in I}$ witnesses the (amplified) QAP for $(\alpha\oplus\beta,\fu\oplus\fv)$, then both $(\alpha,\fu)$ and $(\beta,\fv)$ have the (amplified) QAP via the nets induced from $(\xi_i)_{i\in I}$ by restriction.

    To see \ref{item_lem_QAP_permanence_Deligne}, 
    take nets $(\xi_i)_{i\in I}$ in $\ell^2_\alpha(\Irr(\cC))$ and $(\zeta_j)_{j\in J}$ in $\ell^2_\beta(\Irr(\cD))$ that witness the QAP of $\alpha$ and $\beta$. 
	Then consider the net $(\xi_i\otimes\zeta_j)_{(i,j)\in I\times J}$ in $\bigoplus_{\pi,\in\Irr(\cC),\tau\in\Irr\cD} \big( \alpha(\pi)\otimes_A\alpha(\overline{\pi}) \big) \boxtimes \big( \beta(\tau)\otimes_B\beta(\overline{\tau}) \big) = \ell^2_{\alpha\boxtimes\beta}(\Irr(\cC\boxtimes\cD))$ which satisfies the required conditions for the QAP of $\alpha\boxtimes\beta$.
    The proof for the amplified QAP follows in exactly the same fashion.

    The only if part of \ref{item_lem_QAP_permanence_tensor} follows by combining Example~\ref{eg_QAP_fusion} and \ref{item_lem_QAP_permanence_Deligne} with $\cD=\Hilb$. 
	We show the converse. Throughout its proof, we will denote $\boxtimes$ for the external tensor product of vectors and morphisms to avoid confusion. Let $(\xi_i)_{i\in I}$ be a contractive net in $\left(\bigoplus_{\pi\in\Irr(\cC),n\in\bN}\alpha(\pi)\otimes_A\alpha(\overline{\pi})\right)\boxtimes D$ witnessing the amplified QAP of $(\alpha\boxtimes D,\fu\boxtimes 1)$.
	We fix a state $\omega$ on $D$ and write $(\cH,\Phi,\Omega)$ for its GNS construction and take an approximate unit $(e_\lambda)_{\lambda\in\Lambda}$ of $D$. 
	For all $\varepsilon>0$, $n\in\mathbb{N}$, $\pi_k\in\Irr(\cC)$, $\eta_k\in\alpha(\pi_k)$ with $\|\eta_k\|\leq 1$ for $1\leq k\leq n$, 
	there are $\lambda\in\Lambda$ and $i\in I$ such that
    \begin{equation}\label{eq: Tensor}
    \omega(e_\lambda^2)\geq 1-\varepsilon
    \end{equation} and 
    \begin{equation}\label{eq: Tensor1}
    \| T_{\xi_i}^* \bU^{\alpha\boxtimes D,\infty}_{\pi_k}( (\eta_k\boxtimes e_\lambda^2)\otimes \xi_i ) - \eta_k\boxtimes e_\lambda^2 \| <\varepsilon
    \end{equation}for all $1\leq k\leq n$.
    Note also that there is a unitary isomorphism of $(A\otimes D,A)$-correspondences
    \begin{align*}
    \Psi\colon (\ell_\alpha^2(\cC)\boxtimes D)\otimes_{A\otimes D}(A\boxtimes\cH)&\to \ell_\alpha^2(\cC)\boxtimes\cH\\
    (\xi\boxtimes d)\otimes_{A\otimes D}(a\boxtimes v)&\mapsto \xi a\boxtimes \Phi(d)v
    \end{align*}
    for $\xi\in \ell^2_\alpha(\cC)$, $d\in D$, $a\in A$ and $v\in \cH$. Moreover, there exist $m\in\mathbb{N}$ and an isometry $s\colon \bC^{\oplus m}\to \cH$ such that
    \begin{equation}\label{eq: Tensor2}
    \Big\| \big(\id_{\ell_\alpha^2(\cC)}\boxtimes (\id_\cH-ss^*)\big)\Psi \Big((\id_{\ell_\alpha^2(\cC)}\boxtimes e_\lambda)\xi_i\otimes(1_{\cM(A)}\boxtimes\Omega) \Big)\Big\|<\varepsilon.\footnote{Note that for any $\xi\in \ell^2_\alpha(\cC)\boxtimes D$, $v\in \cH$ and approximate unit $(f_\mu)$ for $A$, a straightforward computation shows that the limit $\lim_{\mu}\xi\otimes (f_\mu\boxtimes v)$ exists and is independent of $f_\mu$. We denote this limit by $\xi\otimes (1_{\cM(A)}\boxtimes v)$.}
    \end{equation}
    Let
    \begin{align*}
\zeta_{\lambda,i}\coloneqq(\id_{\ell_\alpha^2(\cC)}\boxtimes e_\lambda)\xi_i \otimes (1_{\cM(A)} \boxtimes \Omega),
\end{align*}which is an element in $(\ell_\alpha^2(\cC)\boxtimes D)\otimes_{A\otimes D}(A\boxtimes\cH)$ and \[\zeta_{\lambda,i,m}\coloneqq (\id_{\ell_\alpha^2(\cC)}\otimes s^*)\Psi(\zeta_{\lambda,i})\]
which we view as an element in $\ell^2_\alpha(\cC)^{\oplus m}$. Now note that the contractive element $\zeta_{\lambda,i,m}$ satisfies that, for all $1\leq k\leq n$,
	\begin{align*}
		&
		T_{\zeta_{\lambda,i,m}}^* (\bU^{\alpha,\infty}_{\pi_k})^{\oplus m}( \eta_k\otimes \zeta_{\lambda,i,m}) 
		\\ & \ = 
		T_{(\id_{\ell_\alpha^2(\cC)}\boxtimes ss^*)\left(\Psi(\zeta_{\lambda,i})\right)}^* (\bU^{\alpha,\infty}_{\pi_k} \boxtimes \id_\cH) \Big( \eta_k\otimes \Psi(\zeta_{\lambda,i}) \Big) 
		\\ & \stackrel{\eqref{eq: Tensor2}}{=}_{\!\!\varepsilon}
		T_{\Psi(\zeta_{\lambda,i})}^* (\bU^{\alpha,\infty}_{\pi_k}\boxtimes \id_\cH) \Big( \eta_k\otimes \Psi(\zeta_{\lambda,i}) \Big) 
		\\ & \ = 
		(\id_{\alpha(\pi_k)}\otimes\omega) \Big(
		T_{ \xi_i }^* \bU^{\alpha\boxtimes D,\infty}_{\pi_k} \big( (\eta_k\otimes e_\lambda^2)\otimes \xi_i \big) \Big) 
		\\ & \stackrel{\eqref{eq: Tensor1}}{=}_{\!\!\varepsilon}
		(\id_{\alpha(\pi_k)}\otimes\omega) (\eta_k\otimes e_\lambda^2) 
		\stackrel{\eqref{eq: Tensor}}{=}_{\!\!\varepsilon}
		\eta_k . 
	\end{align*}
    Where in the third equality we have used the general equality
    \begin{align*}
    &T^*_{\Psi(\xi\otimes(1_{\cM(A)}\boxtimes \Omega))}(\bU_\pi^{\alpha,\infty}\boxtimes \id_{\cH})(\eta\otimes \Psi(\xi\otimes(1_{\cM(A)}\boxtimes \Omega)))\\
    &=(\id_{\alpha(\pi)} \otimes \omega) \big( T_{\xi}^*(\bU^{\alpha,\infty}_\pi\boxtimes \id_{D})((\eta\boxtimes 1_{\cM(D)})\otimes \xi) \big)
    \end{align*}
    for all $\pi\in \cC$, $\eta\in \alpha(\pi)$ and $\xi\in \ell^2_\alpha(\cC)\boxtimes D$, which follows by approximating $\xi$ by sums of elementary tensors. Via the identification $\ell^2_\alpha(\cC)^{\oplus m}\cong \ell^2_\alpha(\Irr(\cC))^{\oplus\infty}\cong \ell^2_\alpha(\cC)$ coming from some bijection $\bN^{\sqcup m}\to \bN$, we see that $(\alpha,\fu)$ has the amplified Exel--Ng property, so the amplified QAP by Lemma~\ref{def_ExelNg_AmplQAP}.
    
    We will now prove \ref{item_lem_QAP_permanence_ind}.
    For each $n\in\mathbb{N}$, let $(\xi_i^{(n)})_{i\in I}$ be a contractive net in $\ell_{\alpha_n}^2(\Irr(\cC))$ witnessing the QAP for $(\alpha_n,\fu_n)$.
    Since $(A,\alpha,\fu)$ is an inductive limit with injective connecting maps, for each $n\in\bN$, we have a $\cC$-cocycle embedding $\phi_{n,\infty}\colon (A_n,\alpha_n,\fu_n)\to (A,\alpha,\fu)$ (see \cite[Section~4]{intertwining}).
    Then, applying the construction in Remark~\ref{rmk_Cmor_ell2U} to the $\cC$-cocycle morphism $\phi_{n,\infty}\colon (A_n,\alpha_n,\fu_n)\to (A,\alpha,\fu)$, we define a map $\tilde{\phi}_{n,\infty}\colon \ell_{\alpha_n}^2(\Irr(\cC))\to \ell_\alpha^2(\Irr(\cC))$ which for each $\pi\in\Irr(\cC)$ simply applies the map $\phi_{n,\infty,\pi}\otimes\phi_{n,\infty,\overline{\pi}}$ to the $\alpha_n(\pi)\otimes\alpha_n(\overline{\pi})$ summand.
    Then, for each $n\in\bN$ we consider the net $\zeta_{i,n}\coloneqq\tilde{\phi}_{n,\infty}(\xi_i^{(n)})\in \ell_\alpha^2(\Irr(\cC))$.
    Note that the injectivity of $\phi_{n,\infty,1}$ implies that the map $\phi_{n,\infty,\pi}$ is isometric for each $\pi\in\cC$ (see Remark~\ref{rmk: CocycleConj}), so $\zeta_{i,n}$ is a contractive net.
    Also recall from \cite[Section~4]{intertwining} that $\alpha(\pi)$ is the norm closure of the increasing union of the images of $\alpha_n(\pi)$ over all $n\in\bN$.
    Then, for any $\varepsilon>0$, $n\in\bN$, $\pi_1,\ldots,\pi_n\in\Irr(\cC)$, and contractions $\eta_i\in\alpha(\pi_i)$ for $i=1,\ldots,n$, there exist $m\in\bN$, contractions $b_i\in\alpha_m(\pi_i)$ for $i=1,\ldots,n$, and $\xi_j^{(m)}\in \ell^2_{\alpha_m}(\Irr(\cC))$ such that $\| \eta_i - \phi_{m,\infty,\pi_i}(b_i) \|<\frac{\varepsilon}{3}$ and $ \| T_{\xi_j^{(m)}}^*\bU_{\pi_i}^{\alpha_m}(b_i\otimes\xi_j^{(m)})-b_i \| <\frac{\varepsilon}{3}$ for all $i=1,\ldots,n$. It is easy to see from Definition \ref{def:phiXmaps} and Remark \ref{rmk_Cmor_ell2U} that for each $\pi\in\cC$ and $1\leq i \leq n$
    \begin{align*}
        \|  T_{\zeta_{j,m}}^*\bU_{\pi_i}^\alpha(\eta_i\otimes\zeta_{j,m})-\eta_i \|&\leq \lVert \eta_i-\phi_{m,\infty,\pi_i}(b_i)\rVert\\
        &\quad +\lVert \phi_{m,\infty,\pi_i}(b_i-T^*_{\xi_{j}^{(m)}}\bU_{\pi_i}^{\alpha_m}(b_i\otimes \xi_{j}^{(m)}))\rVert\\
        &\quad+\lVert T_{\zeta_{j,m}}^*\bU_{\pi_i}^\alpha((\eta_i-\phi_{m,\infty,\pi_i}(b_i))\otimes\zeta_{j,m})\rVert\\
        &\leq \varepsilon
    \end{align*}
    where in the last inequality we have used that $\lVert T_{\xi}\rVert\leq \lVert \xi\rVert$.
    Thus, $(\alpha,\fu)$ has the $\cC$-Exel--Ng approximation property and hence the QAP by Lemma~\ref{def_ExelNg_QAP}.
    The proof for the amplified QAP follows in exactly the same fashion.
    \end{proof}

\begin{cor}\label{cor_QAP_permanence_sum}
    Let $\Lambda$ be a set, and for each $\lambda\in\Lambda$, let $(A_\lambda,\alpha_\lambda,\fu_\lambda)$ be a $\cC$-C$^*$-algebra. 
    Then, $(\alpha_\lambda,\fu_\lambda)$ has the (amplified) QAP for all $\lambda\in\Lambda$ if and only if the $\cC$-action $( \bigoplus_{\lambda\in\Lambda}\alpha_\lambda, \bigoplus_{\lambda\in\Lambda}\fu_\lambda )$ on $\bigoplus_{\lambda\in\Lambda}A_\lambda$ has the (amplified) QAP. 
\end{cor}

\begin{proof}
    The if part is a consequence of Lemma~\ref{lem_QAP_permanence} \ref{item: DirectSum}. If $\Lambda$ is finite, then the converse follows also from Lemma~\ref{lem_QAP_permanence} \ref{item: DirectSum}. 
    If $\Lambda$ is infinite and if $(\xi_{\lambda,i})_{i\in I_\lambda}$ witnesses the QAP of $(\alpha_\lambda, \fu_\lambda )$ for all $\lambda\in\Lambda$, then, by using the case when $\Lambda$ is finite, it is routine check that the elements of the form $(\xi_{\lambda,i_\lambda})_{\lambda\in F} \in \ell^2_{\bigoplus_{\lambda\in F}\alpha_\lambda}(\Irr(\cC)) \subset \ell^2_{\bigoplus_{\lambda\in \Lambda}\alpha_\lambda}(\Irr(\cC))$ for some finite subset $F\subset\Lambda$ and $i_\lambda\in I_\lambda$ for each $\lambda\in F$ form a net witnessing the QAP of $( \bigoplus_{\lambda\in\Lambda}\alpha_\lambda, \bigoplus_{\lambda\in\Lambda}\fu_\lambda )$. 
    The proof for the amplified QAP is similar. 
\end{proof}

\begin{lemma}\label{lem_QAP_permanence_surj}
	Let $\cC$ be a unitary tensor category, $(A,\alpha,\fu)$, $(B,\beta,\fv)$ be $\cC$-C$^*$-algebras, and $\phi\colon (A,\alpha,\fu)\to (B,\beta,\fv)$ be a $\cC$-cocycle morphism such that $\phi_1$ is surjective. 
	If $(\alpha,\fu)$ has the (amplified) QAP, then $(\beta,\fv)$ has the (amplified) QAP.
    In particular, the (amplified) QAP is preserved under cocycle conjugacy.
\end{lemma}

\begin{proof}
By Proposition~\ref{prop: StrictCategEquiv}, we can assume that $\cC$ is strict.
Note that $\phi_\pi$ is surjective for all $\pi\in\cC$ by Corollary~\ref{cor_CC*alg_exact}. 
	For a net $(\xi_i)_{i\in I}$ in $\bigoplus_{\pi\in\Irr(\cC)}^{\alg} \alpha(\pi) \otimes_A \alpha(\overline{\pi})$ witnessing the QAP, using the convention of Remark~\ref{rmk_Cmor_ell2U}, we let 
	$\zeta_i\coloneqq\bigoplus_{\pi\in \Irr(\cC)}(\phi_\pi\otimes \phi_{\overline{\pi}})(\xi_i(\pi))$, 
	which forms a bounded net in $\bigoplus_{\pi\in\Irr(\cC)}^{\alg} \beta(\pi) \otimes_B \beta(\overline{\pi})$. Note that $(\zeta_i)_{i\in I}$ satisfies
	\[
	\lim_{i\in I}\langle \zeta_i,\zeta_i\rangle b=\lim_{i\in I}\phi_1(\langle \xi_i,\xi_i\rangle a)=b
	\]
	for all $b\in B$ and $a\in \phi_1^{-1}(b)$. Moreover, for all $\eta \in \alpha(\upsilon)$ and $\upsilon\in \cC$, using Remark~\ref{rmk_Cmor_ell2U} one has that
	\begin{align*}
		\bU_\upsilon^{\beta}(\phi_\upsilon(\eta)\otimes \zeta_i)&=\bigoplus_{\tau\in \Irr(\cC)} (\phi_\tau\otimes\phi_{\overline{\tau}} \otimes \phi_{\upsilon}) ( \bU^{\alpha}_{\upsilon}(\eta\otimes\xi_i) )  
	\end{align*}
    for all $i\in I$. As $\phi$ is a family of contractive maps we have that 
	\begin{align*}
		&\lim_{i\in I}\bU_\pi^{\beta}(\phi_\upsilon(\eta)\otimes \zeta_i)-\zeta_i\otimes \phi_\upsilon(\eta)\\
        &=
		\lim_{i\in I}\bigoplus_{\tau\in \Irr(\cC)} (\phi_\tau\otimes\phi_{\overline{\tau}}\otimes\phi_\upsilon)(\bU_{\upsilon}^\alpha(\eta\otimes\xi_i)-\xi_i\otimes\eta)= 0. 
	\end{align*}
	
	The statement for the amplified QAP follows in exactly the same fashion. 
\end{proof}

\begin{prop}\label{prop_QAP_Morita}
	Let $\cC$ be a unitary tensor category, $(A,\alpha,\fu)$, $(B,\beta,\fv)$ be $\sigma$-unital $\cC$-C$^*$-algebras and $(X,\psi,\bv)$ be a $\cC$-$(A,B)$-Morita equivalence. 
	If $(\alpha,\fu)$ has the (amplified) QAP, then $(\beta,\fv)$ has the (amplified) QAP. 
\end{prop}

\begin{proof}
	Assume first that $(\alpha,\fu)$ has the QAP.
    Then, Lemma~\ref{lem_QAP_permanence} \ref{item_lem_QAP_permanence_tensor} shows that $(A^\rs,\alpha^\rs,\fu^\rs)$ has the QAP. 
	Note that $(X\boxtimes \bK,\bv\boxtimes 1)$ is a $\cC$-$(A^\rs,B^\rs)$-Morita equivalence, but since $A$ and $B$ are $\sigma$-unital, by \cite[Theorem 3.4]{Moritaeq}, this must be $\cC$-equivariantly unitarily isomorphic to some cocycle conjugacy $\phi=(\phi_\pi)_{\pi}\colon (A^\rs,\alpha^\rs,\fu^\rs)\to (B^\rs,\beta^\rs,\fv^\rs)$. 
	It follows from Lemma~\ref{lem_QAP_permanence_surj} that $(\beta^\rs,\fv^\rs)$ has the QAP. 

	Let $(\xi_i)_{i\in I}$ be a contractive net in $\left(\bigoplus_{\pi\in\Irr(\cC)}\beta(\pi)\otimes_B\beta(\overline{\pi})\right)\boxtimes\bK$ which satisfies \ref{def_ExelNg_QAP_2} of Lemma~\ref{def_ExelNg_QAP} and hence witnesses the QAP of the action $(\beta^\rs,\fv^\rs)$. 
	We fix a minimal projection $e\in\bK$ and an approximate unit $(e_n)_{n=1}^{\infty}$ of $B\otimes e\subset B^\rs$.
    Let $\varepsilon>0$ and any finite subset consisting of contractive elements $F \subset \coprod_{\tau\in\Irr(\cC)}\beta(\tau)\boxtimes e$.
    We then choose $n\in\mathbb N$ such that 
\begin{equation}\label{eq: Morita5}
        \| \eta e_n -\eta \|+\| e_n\eta - \eta \|+\|e_n^2\eta-\eta\|<\varepsilon
     \end{equation} for all $\eta\in F$.
     Then, by the definition of the QAP, there exists 
	$i\in I$ such that
    \begin{equation}\label{eq: Morita2}
     \| \bU_{\tau}^{\beta^\rs}(\eta \otimes \xi_i ) - \xi_i \otimes \eta \| <\varepsilon, \ \eta\in F\cup\{e_n^2\},   
    \end{equation}and 
    \begin{equation}\label{eq: Morita3}
    \| \bra \xi_i,\xi_i\ket \eta - \eta \|<\varepsilon, \ \eta\in F.
    \end{equation}
    Moreover, we get that 
     \begin{align}
      &\| e_n\bra\xi_i,e_n^2\xi_i\ket\eta - e_n\bra\xi_i,\xi_i\ket\eta \| \notag\\
      & \ \ \leq \|e_n\bra\xi_i,e_n^2\xi_i\ket\eta-e_n^3\eta\|+\|e_n^3\eta-e_n\bra\xi_i,\xi_i\ket\eta\| \notag \\
      & \ \ \leq \|\bra\xi_i,e_n^2\xi_i\ket-e_n^2\|+\|e_n^2\eta-\bra\xi_i,\xi_i\ket\eta\| \notag \\
      &\stackrel{\eqref{eq: Morita2}}{<}\varepsilon +\|e_n^2\eta-\eta\|+\|\eta-\bra\xi_i,\xi_i\ket\eta\| < 3\varepsilon \label{eq: Morita4},
    \end{align}where the last inequality follows by \eqref{eq: Morita5} and \eqref{eq: Morita3}.

     Let $\zeta_{F,\varepsilon}=e_n\xi_ie_n$ be a contractive net in $\bigoplus_{\pi\in\Irr(\cC)}\beta(\pi)\otimes_B\beta(\overline{\pi})$, we claim that it satisfies the conditions in \ref{def_ExelNg_QAP_2} of Lemma~\ref{def_ExelNg_QAP}.
     First we have that
	\begin{align*}
		&
		\| \bU_{\tau}^{\beta\boxtimes\bC e}(\eta\otimes e_n \xi_i e_n) - e_n \xi_i e_n \otimes \eta \| 
		\\&
		\leq 
		\|\bU_\tau^{\beta\boxtimes\bC e}(\eta\otimes e_n \xi_i e_n-e_n(\eta\otimes\xi_i)e_n)\| \\
        &\quad +\|\bU_\tau^{\beta\boxtimes\bC e}(e_n(\eta\otimes\xi_i)e_n)-e_n(\xi_i\otimes\eta)e_n\|
        +\|e_n(\xi_i\otimes\eta)e_n-e_n\xi_ie_n\otimes\eta\|\\
        &=\|\eta e_n\otimes\xi_i e_n-e_n\eta\otimes\xi_i e_n\|+\|e_n\bU_\tau^{\beta^\rs}(\eta\otimes\xi_i)e_n-e_n(\xi_i\otimes\eta)e_n\|\\
        &\quad + \|e_n\xi_i\otimes\eta e_n-e_n\xi_i\otimes e_n\eta\|,
	\end{align*}where the equality uses that $\bU_\tau^{\beta\boxtimes\bC e}$ is a $B\boxtimes e$-bilinear isometry.
    Since $e_n$ and $\xi_i$ are contractions, combining \eqref{eq: Morita5} and \eqref{eq: Morita2}, we obtain that \[\| \bU_{\tau}^{\beta\boxtimes\bC e}(\eta\otimes e_n \xi_i e_n) - e_n \xi_i e_n \otimes \eta \|\leq 5\varepsilon.\]

	Moreover, whenever $\eta\in A\cap F$ is a contraction, we have that
	\begin{align*}
		&
		\| \bra e_n\xi_ie_n, e_n\xi_i e_n \ket \eta -\eta \|\\
        &= \|e_n\bra \xi_i,e_n^2\xi_i\ket e_n\eta-\eta\|\\
        &\leq \|e_n\bra \xi_i,e_n^2\xi_i\ket (e_n\eta-\eta)\|+\|e_n\bra\xi_i,e_n^2\xi_i\ket \eta-e_n\bra\xi_i,\xi_i\ket\eta\|\\&\quad +\|e_n(\bra\xi_i,\xi_i\ket\eta-\eta)\|+\|e_n\eta-\eta\|.
	\end{align*}Since $e_n$ and $\xi_i$ are contractions, combining \eqref{eq: Morita5}, \eqref{eq: Morita4}, and \eqref{eq: Morita3}, we get that \[\| \bra e_n\xi_ie_n, e_n\xi_i e_n \ket \eta -\eta \|\leq 6\varepsilon.\]
    Thus, the actions $(\beta\boxtimes\bC e,\fv\boxtimes 1)$ on $B\otimes e$ and thus $(\beta,\fv)$ on $B$ have the QAP by Lemma~\ref{def_ExelNg_QAP}.
    If $(\alpha,\fu)$ has the amplified QAP instead, then the argument in the first paragraph of the proof implies that $(\beta,\fv)$ has the amplified QAP as a consequence of Lemma~\ref{lem_QAP_permanence}.
\end{proof}
We now study permanence of (amplified) QAP under extensions. 
\begin{prop}\label{prop_QAP_permanence_exact}
	Let $\psi\colon (J,\gamma,\fw)\to (A,\alpha,\fu)$ and $\phi\colon (A,\alpha,\fu)\to (B,\beta,\fv)$ be $\cC$-cocycle morphisms between $\cC$-C$^*$-algebras such that the sequence 
	\begin{align*}
		&
		0\to J\xrightarrow{\psi_1}A\xrightarrow{\phi_1}B\to 0
	\end{align*}
	is short exact. 
    \begin{enumerate}[leftmargin=*,label=(\roman*)]
        \item\label{item_prop_QAP_permanence_exact_ideal} 
        Then, $(\gamma,\fw)$ and $(\beta,\fv)$ both have the (amplified) QAP if $(\alpha,\fu)$ has the (amplified) QAP. 
        \item\label{item_prop_QAP_permanence_exact_split} 
        If there exists a $\cC$-equivariant split $\theta\colon (B,\beta,\fv)\to (A,\alpha,\fu)$ (i.e.\ a $\cC$-cocycle morphism with $\phi_\pi \theta_\pi=\id_\pi^\beta$ for all $\pi\in\cC$), then $(\alpha,\fu)$ has the amplified QAP if both $(\gamma,\fw)$ and $(\beta,\fv)$ have the amplified QAP. 
    \end{enumerate}
\end{prop}

\begin{proof}
    Consider the $\cC$-cocycle representation $\vartheta\colon (A,\alpha,\fu)\to (J,\gamma,\fw)$ as in Lemma~\ref{rmk_CC*alg_exact}. 
	Then, by applying \cite[Lemma B.2]{ARKIKU23} (see also \cite[Lemma 1.22]{StableUniqUTC})
	to the subspaces $\vartheta_\pi(\alpha(\pi)) \subset \cL(J,\gamma(\pi))$, there is an approximate unit $(e'_\lambda)_{\lambda\in \Lambda}$ of $J$ such that $\lim_\lambda\| e'_\lambda \vartheta_\pi(\eta) - \vartheta_\pi(\eta) e'_\lambda \|=0$ for all $\pi\in\Irr(\cC)$ and $\eta\in\alpha(\pi)$.\footnote{
		We do not need $e'_\mu\leq e'_\lambda$ for $\mu\leq \lambda$, but by letting $\Lambda\coloneqq\{ (F,G) \mid F\subset J, G\subset \coprod_{\pi\in\Irr(\cC)} \vartheta_\pi(\alpha(\pi)), \text{$F, G$ finite} \}$ with the partial order induced by inclusions, we can ensure that $e'_\mu\leq e'_\lambda$ for $\mu\leq \lambda$ inductively by applying \cite[Lemma~B.2]{ARKIKU23} to $0\leq e'<1$ with $e'\geq e_\mu$ for all $\mu\lneqq \lambda$ (the number of such $\mu$ is at most finite).
        When $J,A,B$ are all separable and $\Irr(\cC)$ is countable, \cite[Lemma~1.22]{StableUniqUTC} suffices. 
	}
    By Lemma~\ref{rmk_CC*alg_exact}, $\vartheta_\pi$ is injective and thus isometric on $\psi_\pi(\gamma(\pi)) = \alpha(\pi)\psi_1(J) = \psi_1(J)\alpha(\pi)$ for all $\pi\in\Irr(\cC)$, so if we let $e_\lambda\coloneqq \psi_1(e'_\lambda)$ and use Definition~\ref{def:phiXmaps}, then $(e_\lambda)_{\lambda\in\Lambda}$ is an approximate unit of $\psi_1(J)$ such that 
	\begin{align*}
		&
		\| e_\lambda \eta - \eta e_\lambda \| 
		= 
		\| \vartheta_\pi (e_\lambda \eta) - \vartheta_\pi (\eta e_\lambda) \| 
		\\={}& 
		\| \vartheta_1\psi_1(e'_\lambda) \vartheta_\pi (\eta) - \vartheta_\pi (\eta) \vartheta_1\psi_1(e'_\lambda) \| 
		\\={}& 
		\| e'_\lambda \vartheta_\pi (\eta) - \vartheta_\pi (\eta) e'_\lambda \| 
		\xto{\lambda\in\Lambda}
		0 
	\end{align*}
	for any $\eta\in \alpha(\pi)$ with any $\pi\in\Irr(\cC)$ and thus any $\pi\in\cC$. 
    
    We will now show \ref{item_prop_QAP_permanence_exact_ideal}.
    Let $(\xi_i)_{i\in I}$ be a contractive net in $\bigoplus_{\pi\in\Irr(\cC)}^{\alg}\alpha(\pi)\otimes_A\alpha(\overline{\pi})$ witnessing the QAP of $(\alpha,\fu)$. The QAP of $(\beta,\fv)$ follows from Lemma~\ref{lem_QAP_permanence_surj}. 
    We fix $\varepsilon>0$, $n\in\mathbb{N}$, $\pi_k\in\Irr(\cC)$, and $\eta_k\in\gamma(\pi_k)$ with $\|\eta_k\|\leq 1$ for each $1\leq k\leq n$. 
    Then, using the QAP of $(\alpha,\fu)$ and the approximate unit $e_\lambda$, there exist $i\in I$ and $\lambda\in\Lambda$ such that
	\[\| T_{ \xi_i }^* 
		\bU^{\alpha}_{\pi_k} ( \psi_{\pi_k}(\eta_k) \otimes \xi_i ) - \psi_{\pi_k}(\eta_k) \| <\varepsilon\] and 
		\[\| \psi_{\pi_k}(\eta_k) (1-e_\lambda) \|+\| (1-e_\lambda) \psi_{\pi_k}(\eta_k) \| <\varepsilon\]
    for all $1\leq k \leq n$. We then have 
	\begin{align*}
		& 
		T_{ e_\lambda \xi_i }^* 
		\bU^{\alpha}_{\pi_k} \big( \psi_{\pi_k}(\eta_k) \otimes e_\lambda \xi_i \big) 
		=
        T_{ \xi_i }^* 
		\bU^{\alpha}_{\pi_k} \big( e_\lambda \psi_{\pi_k}(\eta_k) e_\lambda \otimes \xi_i \big)\\&
		=_{2\varepsilon} 
		T_{ \xi_i }^* 
		\bU^{\alpha}_{\pi_k} ( \psi_{\pi_k}(\eta_k) \otimes \xi_i ) =_{\varepsilon}
		\psi_{\pi_k}(\eta_k) 
	\end{align*}
    for all $1\leq k \leq n$. Since \[e_\lambda\xi_i \in \bigoplus_{\pi\in\Irr(\cC)}^{\alg} \psi_1(J)\alpha(\pi)\otimes_A\alpha(\overline{\pi}) \subset \bigoplus_{\pi\in\Irr(\cC)}^{\alg} (\psi_{\pi}\otimes\psi_{\overline{\pi}}) ( \gamma(\pi) \otimes_J \gamma(\overline{\pi}) ),\] we see that $\zeta_{i,\lambda}\coloneqq \bigoplus_{\pi\in\Irr(\cC)}(\vartheta_\pi\otimes\vartheta_{\overline{\pi}})(e_\lambda \xi_i)$ is a contractive element in $\bigoplus_{\pi\in\Irr(\cC)}^{\alg} \gamma(\pi) \otimes_J \gamma(\overline{\pi})$ such that \[T_{\zeta_{i,\lambda}}^* \bU^{\gamma}_{\pi_k} (\eta_k\otimes\zeta_{i,\lambda}) = \vartheta_{\pi_k}\big( T_{e_\lambda \xi_{i}}^* \bU^{\alpha}_{\pi_k} (\psi_{\pi_k}(\eta_k)\otimes e_\lambda\xi_{i}) \big) =_{3\varepsilon} \vartheta_{\pi_k}\psi_{\pi_k}(\eta_k)=\eta_k.\] 
    Thus, $(\gamma,\fw)$ has the QAP by Lemma~\ref{def_ExelNg_QAP}.
    The statement for the amplified QAP follows in exactly the same fashion. 
    
    Next, we show \ref{item_prop_QAP_permanence_exact_split}. 
	Let $(\xi_i)_{i\in I_1}$ and $(\zeta_j)_{j\in I_2}$ be contractive nets witnessing the amplified QAP of $(\beta,\fv)$ and $(\gamma,\fw)$, respectively. For simplicity of exposition we denote by $1$ the unit in the multiplier algebra of $A$, $\theta(\xi_i)\coloneqq\bigoplus_{\pi\in \Irr(\cC)}\theta_\pi\otimes \theta_\lpi(\xi_i)$ and $\psi(\zeta_j)\coloneqq\bigoplus_{\pi\in \Irr(\cC)}\psi_\pi\otimes \psi_{\lpi}(\zeta_j)$.
    Then for each $(i,j,\lambda)\in I_1\times I_2\times \Lambda$, we set $f_\lambda\coloneqq \sqrt{2e_\lambda -e_\lambda^2}$, for $(e_\lambda)_{\lambda\in \Lambda}$ as in the proof of \ref{item_prop_QAP_permanence_exact_ideal}, and consider the element 
	$((1- e_\lambda)\theta(\xi_i) , f_\lambda\psi(\zeta_j)) \in \ell^2_\alpha(\cC)^{\oplus 2}$, whose norm is no greater than $3$. We fix $\varepsilon>0$, $n\in\mathbb{N}$, $\pi_k\in\Irr(\cC)$, and $\eta_k\in\alpha(\pi_k)$ with $\|\eta_k\|\leq 1$ for $1\leq k\leq n$.
    Since $f_\lambda \eta_k f_\lambda \in \psi_1(J)\alpha(\pi_k) = \psi_{\pi_k}(\gamma(\pi_k))$, there is $\eta'_{k,\lambda}\coloneqq \vartheta_{\pi_k}(f_\lambda \eta_k f_\lambda) \in \gamma(\pi_k)$ such that $\psi_{\pi_k}(\eta'_{k,\lambda})=f_\lambda \eta_k f_\lambda$. 
	Then, using the amplified QAP and by uniformly approximating $\sqrt{2t-t^2}$ for $t\in[0,1]$ with polynomials of $t$, there exist $i\in I_1$, $\lambda\in \Lambda$, and $j\in I_2$ such that 
\begin{equation}\label{eq: ExtQAP1}
\| T_{ \xi_i }^* 
		\bU^{\beta,\infty}_{\pi_k} ( \phi_{\pi_k}(\eta_k) \otimes \xi_i ) - \phi_{\pi_k}(\eta_k) \| <\varepsilon,
\end{equation}
\begin{equation}\label{eq: ExtQAP2}
\| (\eta_k-\theta_{\pi_k}\phi_{\pi_k}(\eta_k))(1-e_\lambda) \|+\| (1-e_\lambda) \theta(\xi_i) - \theta(\xi_i) (1-e_\lambda) \|<\varepsilon,
\end{equation}
\begin{equation}\label{eq: ExtQAP3}
\| e_\lambda\eta_k - \eta_ke_\lambda \|+\| f_\lambda\eta_k - \eta_kf_\lambda \|<\varepsilon,
\end{equation}and
\begin{equation}\label{eq: ExtQAP4}
\| T_{\zeta_j}^* \bU^{\gamma,\infty}_{\pi_k} (\eta'_{k,\lambda}\otimes \zeta_j) - \eta'_{k,\lambda} \|<\varepsilon
\end{equation}
for all $1\leq k \leq n$. We now compute that 
	\begin{align*}
		& 
		T_{ ( (1 - e_\lambda)\theta(\xi_i), f_\lambda \psi(\zeta_j)) }^* 
		(\bU^{\alpha,\infty}_{\pi_k})^{\oplus2} \big( \eta_k \otimes ( (1 - e_\lambda)\theta(\xi_i), f_\lambda \psi(\zeta_j) ) \big) 
		\\& \quad \ = \ \
		T_{ (1 - e_\lambda)\theta(\xi_i) }^* 
		\bU^{\alpha,\infty}_{\pi_k} \big( \eta_k(1 - e_\lambda) \otimes \theta(\xi_i) \big) 
		+ 
		T_{ \psi(\zeta_j) }^* 
		\bU^{\alpha,\infty}_{\pi_k} \big( f_\lambda \eta_k f_\lambda \otimes \psi(\zeta_j) \big) 
		\\& \quad \stackrel{\eqref{eq: ExtQAP2}}{=_{\varepsilon}} 
		T_{ (1 - e_\lambda)\theta(\xi_i) }^* 
		\bU^{\alpha,\infty}_{\pi_k} \big( \theta_{\pi_k}\phi_{\pi_k}(\eta_k)(1 - e_\lambda) \otimes \theta(\xi_i) \big) \\
		& \quad \quad \quad + 
		T_{ \psi(\zeta_j) }^* 
		\bU^{\alpha,\infty}_{\pi_k} \big( \psi_{\pi_k}(\eta'_{k,\lambda}) \otimes \psi(\zeta_j) \big) 
		\\& \quad \stackrel{\eqref{eq: ExtQAP2}}{=_{2\varepsilon}}
		(1 - e_\lambda) T_{ \theta(\xi_i) }^* 
		\bU^{\alpha,\infty}_{\pi_k} \big( \theta_{\pi_k}\phi_{\pi_k}(\eta_k) \otimes \theta(\xi_i) \big) (1 - e_\lambda) \\
		&\quad \quad \quad + 
		T_{ \psi(\zeta_j) }^* 
		\bU^{\alpha,\infty}_{\pi_k} \big( \psi_{\pi_k}(\eta'_{k,\lambda}) \otimes \psi(\zeta_j) \big) 
		\\& \quad \  = \ \
		(1 - e_\lambda) \theta_{\pi_k}\big( T_{ \xi_i }^* 
		\bU^{\beta,\infty}_{\pi_k} ( \phi_{\pi_k}(\eta_k) \otimes \xi_i ) \big) (1 - e_\lambda) \\
		&\quad \quad\quad + 
		\psi_{\pi_k}\big( T_{ \zeta_j }^* 
		\bU^{\gamma,\infty}_{\pi_k} ( \eta'_{k,\lambda} \otimes \zeta_j ) \big) 
		\\& \stackrel{\eqref{eq: ExtQAP1},\eqref{eq: ExtQAP4}}{=_{2\varepsilon}}
		(1 - e_\lambda) \theta_{\pi_k}\phi_{\pi_k}(\eta_k) (1 - e_\lambda) 
		+ 
		\psi_{\pi_k}( \eta'_{k,\lambda} ) 
		\\& \quad \stackrel{\eqref{eq: ExtQAP2}}{=_\varepsilon}
		(1 - e_\lambda) \eta_k (1 - e_\lambda) 
		+ 
		f_\lambda \eta_{k} f_\lambda 
		\\& \quad \stackrel{\eqref{eq: ExtQAP3}}{=_{3\varepsilon}}
		\eta_k (1 - e_\lambda)^2 
		+ 
		\eta_{k} f_\lambda^2 
		=
		\eta_k . 
	\end{align*}
	Via the identification $\ell^2_\alpha(\cC)^{\oplus 2}\cong \ell^2_\alpha(\Irr(\cC))^{\oplus\infty}\cong \ell^2_\alpha(\cC)$ coming from some bijection $\bN\sqcup\bN\to \bN$, we see that $(\alpha,\fu)$ has the amplified QAP as a consequence of Lemma~\ref{def_ExelNg_AmplQAP}.
\end{proof}

As an application of this proposition, we note that the mapping cone construction preserves the amplified QAP. In the next corollary, we use the notation from Example~\ref{eg_mapping_cone}. 

\begin{cor}\label{cor_QAP_permanence_mc}
    Let $\phi\colon (A,\alpha,\fu) \to (B,\beta,\fv)$ be a $\cC$-cocycle morphism between $\cC$-C$^*$-algebras. 
    If $(\alpha,\fu)$ and $(\beta,\fv)$ both have the amplified QAP, then the canonical $\cC$-actions on $\mathrm{Cone}(\phi_1)$ and $\mathrm{Cyl}(\phi_1)$ have the amplified QAP. 
\end{cor}

\begin{proof}
    Note that the $\cC$-action $(C_0(0,1]\boxtimes\beta,1\boxtimes\fv)$ on $C_0(0,1]\otimes B$ has the amplified QAP by Lemma~\ref{lem_QAP_permanence}~\ref{item_lem_QAP_permanence_tensor}. 
    By the split exact sequence of $\cC$-cocycle morphisms in Example~\ref{eg_mapping_cone}, it follows from Proposition~\ref{prop_QAP_permanence_exact}~\ref{item_prop_QAP_permanence_exact_split} that $(\mathrm{Cyl}(\phi),(\fu,1\boxtimes\fv))$ has the amplified QAP. 
    Since the mapping cone of $\phi$ is a $\cC$-invariant ideal of the mapping cylinder of $\phi$, it follows from Proposition~\ref{prop_QAP_permanence_exact}~\ref{item_prop_QAP_permanence_exact_ideal} that $(\mathrm{Cone}(\phi),(\fu,1\boxtimes\fv))$ has the amplified QAP. 
\end{proof}

With these permanence properties at hand, we can obtain examples of actions which satisfy the amplified QAP. A source of such actions can be provided by the next proposition. 
Let us first set up some notation.
Let $\cC$ be a unitary tensor category.
We consider the Hilbert space $\ell^2(\Irr(\cC))$ with the orthonormal basis $(\delta_\pi)_{\pi\in\Irr(\cC)}$ indexed by the set $\Irr(\cC)$ and for each $\pi,\tau\in\Irr(\cC)$ write $e_{\pi,\tau}$ for the rank one partial isometry in $\cK(\ell^2(\Irr(\cC)))$ which sends $\delta_\tau$ to $\delta_\pi$.
For each $\pi\in\Irr(\cC)$, we simply denote $e_{\pi,\pi}$ by $e_\pi$.
Since $c_0(\Irr(\cC))=\bigoplus_{\pi\in\Irr(\cC)}\bC e_\pi$, note that $\bC e_{\pi,\tau}$ is a nondegenerate $(c_0(\Irr(\cC)),c_0(\Irr(\cC)))$-correspondence such that \[\bra e_{\pi,\tau}, e_{\pi,\tau}\ket = e_{\tau}, \ e_{\pi,\tau} \lhd e_\upsilon = \delta_{\tau,\upsilon} e_{\pi,\tau} \ \text{and} \ e_\upsilon \rhd e_{\pi,\tau} = \delta_{\upsilon,\pi}e_{\pi,\tau}\]for any $\pi,\tau,\upsilon\in\Irr(\cC)$. 

Then, there is a canonical $\cC\boxtimes\cC^{\rev}$-action $(\gamma,\fw)$ on $c_0(\Irr(\cC))$.
Indeed, for each $\sigma,\varsigma\in\cC$, we let \[\gamma(\sigma\boxtimes\varsigma) = \bigoplus_{\pi,\tau\in\Irr(\cC)} \Hom(\tau,\varsigma\otimes\pi\otimes\sigma) \boxtimes e_{\pi,\tau}.\footnote{See also \cite[Remark~4.15~(3)]{KI26}.}\]
Then, for any $\upsilon,\omega,\sigma,\varsigma\in\cC$, using the identifications 
\begin{align*}
    &
    \gamma(\upsilon\boxtimes\omega) \otimes_{c_0(\Irr(\cC))} \gamma(\sigma\boxtimes\varsigma) 
    \\={}& 
    \bigoplus_{\pi, \tau, \varrho \in\Irr(\cC)} \big( \Hom(\varrho, \omega\otimes\pi\otimes\upsilon) \otimes_\bC \Hom(\tau, \varsigma\otimes\varrho\otimes\sigma) \big) \boxtimes e_{\pi,\varrho}e_{\varrho,\tau}
\end{align*}
and 
\begin{align*}
    & \gamma\big( (\upsilon\otimes\sigma) \boxtimes (\omega\rotimes\varsigma) \big) 
    = 
    \bigoplus_{\pi,\tau\in\Irr(\cC)} \Hom(\tau, \varsigma \otimes \omega \otimes \pi \otimes \upsilon \otimes \sigma) \boxtimes e_{\pi,\tau},
\end{align*}
$\fw_{\upsilon\boxtimes\omega,\sigma\boxtimes\varsigma}$ is given by 
\[\fw_{\upsilon\boxtimes\omega,\sigma\boxtimes\varsigma} \big( (f\otimes g) \otimes e_{\pi,\tau} \big) = \big( (\id_{\varsigma}\otimes f\otimes\id_{\sigma})g \big) \otimes e_{\pi,\tau}.\]
Then, the restrictions of $(\gamma,\fw)$ to $\cC\boxtimes1_{\cC^{\rev}}\simeq\cC$ and $1_{\cC}\boxtimes\cC^{\rev}\simeq\cC^{\rev}$ are denoted by $(\rho,\fr)=(\rho^\cC,\fr^\cC)$ and $(\lambda,\fl)=(\lambda^\cC,\fl^\cC)$ respectively. By definition, $(c_0(\Irr(\cC)),\lambda^\cC,\fl^\cC)$ is $\cC^{\rev}$-cocycle conjugate to $(c_0(\Irr(\cC^{\rev})),\rho^{\cC^{\rev}},\fr^{\cC^{\rev}})$ via the identity maps. 

Note that given a countable discrete group $\Gamma$, the $\Hilb_\Gamma$-action $(\rho,\fr)$ coincides with the right translation  $\Gamma$-action on $c_0(\Gamma)$, i.e.\ $\rho\colon \Gamma^{\op}\to \Aut(c_0(\Gamma))$ such that $\rho_g(e_h)=e_{hg}$ for $g,h\in\Gamma$.
Assuming the notation above, we prove that the restriction of the $\cC$-action $(\rho,\fr)$ on $c_0(\Irr(\cC))$ to certain strictly full subcategories has the QAP.

For the rest of this section, we say that  $\cD$ is a \emph{unitary tensor full subcategory} of a unitary tensor category $\cC$ if $\cD\subset\cC$ is an idempotent-complete, additive, rigid, monoidal, strictly full subcategory.\footnote{A subcategory $\cD\subset\cC$ is strictly full if it is full and $y\in\cD$ whenever $x\in\cD$, $y\in\cC$, and $x\cong y$ in $\cC$.}  We recommend that the reader follows the proof below using the graphical calculus of unitary tensor categories.

\begin{prop}\label{prop: RegularActionSubCateg}
Let $\cC$ be a unitary tensor category and $\cD\subset\cC$ be a unitary tensor full subcategory such that $\overline{\pi}\otimes\pi\in\cD$ for all $\pi\in\Irr(\cC)$.
Then, the restriction of the $\cC$-action $(\rho,\fr)$ to $\cD$ is a $\cD$-action on $c_0(\Irr(\cC))$ with the QAP. 
Also, the restriction of the $\cC^{\rev}$-action $(\lambda,\fl)$ to $\cD^{\rev}$ is a $\cD^{\rev}$-action on $c_0(\Irr(\cC))$ with the QAP. 
\end{prop}

\begin{proof}
Note first that by Proposition~\ref{prop: StrictCategEquiv}, we can assume that $\cC$ is strict.
Indeed, let $\cC^\mathrm{st}$ be the strictification of $\cC$, $F\colon \cC\to \cC^\mathrm{st}$ be an equivalence of unitary tensor categories, and $\cD^\mathrm{st}\coloneqq F(\cD)$.
Assume that the induced $\cD^\mathrm{st}$-action $(\rho^\mathrm{st},\fr^\mathrm{st})$ of $\cD^\mathrm{st}$ on $c_0(\Irr(\cC^\mathrm{st}))$ has the QAP.
Precomposing with $F$ and using Proposition~\ref{prop: StrictCategEquiv}, we get that the $\cD$-action $\rho^\mathrm{st}\circ F|_\cD$ on $c_0(\Irr(\cC^\mathrm{st}))$ has the QAP.
Letting $c_0(F)\colon c_0(\Irr(\cC))\to c_0(\Irr(\cC^\mathrm{st}))$ denote the isomorphism induced by $F$, we immediately get that $c_0(F)$ is a cocycle conjugacy and hence the restriction of the $\cC$-action $(\rho,\fr)$ to $\cD$ is a $\cD$-action on $c_0(\Irr(\cC))$ which has the QAP by Lemma~\ref{lem_QAP_permanence_surj}.

Let us now assume that $\cC$ is strict and consider the equivalence relation $\sim_\cD$ on $\Irr(\cC)$ such that $\pi\sim_\cD\tau$ for $\pi,\tau\in\Irr(\cC)$ if and only if there is $\sigma\in\Irr(\cD)$ such that $N^\tau_{\pi,\sigma}\geq 1$. It is clear that this relation is reflexive, whereas transitivity and symmetry follow by Frobenius reciprocity. Then, for each equivalence class $\tilde{J}\in\Irr(\cC)/{\sim_\cD}$, with preimage $J$ in $\Irr(\cC)$, we see that $c_0(J)$ has the well-defined $\cD$-action such that $\cD \ni \sigma \mapsto \rho_J(\sigma) \coloneqq \bigoplus_{\pi,\tau\in J} \Hom(\tau,\pi\otimes\sigma) \boxtimes e_{\pi,\tau} \subset \rho(\sigma)$ with the restriction of $\fr$. 
	By construction, the canonical quotient map yields a $\cD$-cocycle conjugacy from $c_0(\Irr(\cC))$ to $\bigoplus_{\tilde{J}\in\Irr(\cC)/{\sim_\cD}} c_0(J)$.
    Therefore, by Lemma~\ref{lem_QAP_permanence_surj} it suffices to show that the $\cD$-action on $\bigoplus_{\tilde{J}\in\Irr(\cC)/{\sim_\cD}} c_0(J)$ has the QAP.
    We first check that $c_0(J)$ with this action has the QAP for all $\tilde{J}\in \Irr(\cC)/{\sim_\cD}$. 
	We fix $\tilde{J}\in \Irr(\cC)/{\sim_\cD}$ with its preimage $J\in\Irr(\cC)$ and $\epsilon\in J$. First we note that for any $\pi\in J$, we have $\overline{\epsilon}\otimes\pi\in\cD$.
    Indeed, since $\pi,\epsilon\in J$, there is $\sigma\in\cD$ with $N^{\pi}_{\epsilon,\sigma}\geq 1$ and hence there is an isometry from $\overline{\epsilon}\otimes\pi$ to $\overline{\epsilon}\otimes\epsilon\otimes\sigma$.
    Since the latter is in $\cD$ by hypotheses, we get that $\overline{\epsilon}\otimes\pi\in\cD$ by the idempotent-completeness and the strict fullness of $\cD$.
	
	We let 
	\begin{align*}
		S_\epsilon\coloneqq{}& 
		\sum_{\substack{ \sigma\in \Irr(\cD), \pi \in J \\ r\in\ONB(\pi,\epsilon\otimes\overline{\sigma}) }} 
		\left( \frac{\sqrt{d_\sigma}}{d_\pi} \big( ( r^* \otimes \id_{\sigma} ) ( \id_{\epsilon} \otimes R_{\sigma} ) \otimes \id_{\overline{\sigma}} \big) r 
		\right) \otimes e_{\pi,\pi} 
		\\\in{}& 
		\cL\Big(c_0(J), \bigoplus_{\sigma\in\Irr(\cD)} \bigoplus_{\pi\in J} \Hom(\pi,\pi\otimes\sigma\otimes\overline{\sigma}) \boxtimes e_{\pi,\pi} \Big) 
		\\\subset{}& \cL\Big(c_0(J), \bigoplus_{\sigma\in\Irr(\cD)} \rho_J(\sigma)\otimes_{c_0(J)}\rho_J(\overline{\sigma}) \Big) , 
	\end{align*}
    where note that $\bigoplus_{\pi\in J}$ indicates the $c_0$-direct sum and $\bigoplus_{\sigma\in\Irr(\cD)}$ indicate the $\ell^2$-direct sums. 
    Here, $S_\epsilon$ is indeed a bounded operator because \[\|S_\epsilon e_\pi\| \leq \sum_{\sigma\in\Irr(\cD),r\in\ONB(\pi,\epsilon\otimes\overline{\sigma})} \frac{\sqrt{d_\sigma}}{d_\pi}\sqrt{d_\sigma}\leq d_\epsilon\] for any $\pi\in J$ and thus $\|S_\epsilon\|=\sup_{\pi\in J}\|S_\epsilon e_\pi\| \leq d_\epsilon$. From this, it is easy to see $S_\epsilon$ is a well-defined $(c_0(J),c_0(J))$-bilinear map from $c_0(J)$ to $\ell^2_{\rho_J}(\Irr(\cD))$. It is easy to see that $S_\epsilon$ is adjointable. 
    
	For any $\tau,\upsilon,\sigma,\varsigma\in\Irr(\cC)$, using Lemma~\ref{lem:dimensions} and Frobenius reciprocity, we see that \[\left\{\left. \sqrt{\frac{d_\epsilon}{d_{\tau}}} (t^*\otimes\id_{\varsigma}) (\id_{\epsilon}\otimes R_\varsigma) \ \right|\ t\in\ONB(\tau,\epsilon\otimes\overline{\varsigma}) \right\}\] is an orthonormal basis of $\Hom(\epsilon,\tau\otimes\varsigma)$.
    Therefore,
    \begin{equation}\label{eq: basis}
    \left\{ \sqrt{\frac{d_\epsilon}{d_{\tau}}} (t^*\otimes s) (\id_{\epsilon}\otimes R_\varsigma) \ \left|\ 
    \begin{aligned}
        &\varsigma\in \Irr(\cC), t\in\ONB(\tau,\epsilon\otimes\overline{\varsigma}), 
        \\
        &s\in\ONB(\varsigma,\upsilon\otimes\sigma)
    \end{aligned}
    \right.\right\}
    \end{equation} is an orthonormal basis of $\Hom(\epsilon,\tau\otimes\upsilon\otimes\sigma)$.
    Moreover, note that
\begin{equation}\label{eq: UnitProj}
\sum_{v\in\ONB(\epsilon,\tau\otimes\upsilon\otimes\sigma)} vv^*g =g
\end{equation}for any $g\in\Hom(\epsilon,\tau\otimes\upsilon\otimes\sigma)$, as $\sum vv^*$ is the projection onto the $\epsilon$ component in $\tau\otimes \upsilon\otimes \sigma$.

Let us fix $\pi,\tau\in J$, $\upsilon\in \Irr(\cD)$, and $f\in\Hom(\pi,\tau\otimes\upsilon)$. We then have
	\begin{align*}
		&
		(S_\epsilon^*\otimes\id_{\rho_J(\upsilon)}) \bU_\upsilon T_{f\otimes e_{\tau,\pi}} S_\epsilon 
		\\={}& 
		\sum_{\substack{ \sigma,\varsigma\in\Irr(\cD) \\ r\in\ONB(\pi,\epsilon\otimes\overline{\sigma}) \\ s\in\ONB(\varsigma,\upsilon\otimes\sigma) \\ t\in\ONB(\tau,\epsilon\otimes\overline{\varsigma}) }} 
		\begin{aligned}[t]
			\frac{\sqrt{d_\varsigma}}{d_\tau} \frac{\sqrt{d_\sigma}}{d_\pi} \sqrt{\frac{d_\sigma}{d_\varsigma}} 
			\Big(& 
			( t^* \otimes \id_{\upsilon} ) ( \id_{\epsilon} \otimes R_{\varsigma}^* \otimes \id_{\overline{\varsigma}\otimes\upsilon} \otimes \overline{R}_\sigma^* ) 
			\\&
			\big( ( t \otimes s^* \otimes \id_{\overline{\varsigma}} \otimes s ) ( f \otimes \id_\sigma \otimes R_{\varsigma} ) \otimes \id_{\overline{\sigma}} \big) 
			\\& 
			\big( 
			( r^* \otimes \id_{\sigma} ) ( \id_{\epsilon} \otimes R_{\sigma} ) \otimes \id_{\overline{\sigma}} \big) r 
			\Big) \otimes e_{\tau,\pi} 
		\end{aligned}
		\\={}& 
		\sum_{\substack{ \sigma,\varsigma\in\Irr(\cD) \\ r\in\ONB(\pi,\epsilon\otimes\overline{\sigma}) \\ s\in\ONB(\varsigma,\upsilon\otimes\sigma) \\ t\in\ONB(\tau,\epsilon\otimes\overline{\varsigma}) }} 
		\begin{aligned}[t]
			\frac{d_\sigma}{d_\epsilon d_\pi} \frac{d_\epsilon}{d_\tau}
			\Big(& 
			( \id_{\tau\otimes\upsilon} \otimes \overline{R}_{\sigma}^* ) 
			\big( ( t^* \otimes s ) ( \id_{\epsilon} \otimes R_{\varsigma}R_{\varsigma}^* ) ( t \otimes s^* ) \otimes\id_{\overline{\sigma}} \big) 
			\\&
			\big( 
			( fr^* \otimes \id_{\sigma} ) ( \id_{\epsilon} \otimes R_{\sigma} ) \otimes \id_{\overline{\sigma}} \big) r 
			\Big) \otimes e_{\tau,\pi} 
		\end{aligned}
		\\={}& 
		\sum_{\substack{ \sigma\in\Irr(\cD) \\ r\in\ONB(\pi,\epsilon\otimes\overline{\sigma}) \\ v\in\ONB(\epsilon,\tau\otimes\upsilon\otimes\sigma) }} 
		\begin{aligned}[t]
			\frac{d_\sigma}{d_\epsilon d_\pi} 
			\Big( &
			( \id_{\tau\otimes\upsilon} \otimes \overline{R}_{\sigma}^* ) 
			\\&\big( \big( 
			vv^* ( fr^* \otimes \id_{\sigma} ) ( \id_{\epsilon} \otimes R_{\sigma} ) \big) \otimes \id_{\overline{\sigma}} \big) r 
			\Big) \otimes e_{\tau,\pi} 
		\end{aligned}
		\\={}& 
		\sum_{\substack{ \sigma\in\Irr(\cD) \\ r\in\ONB(\pi,\epsilon\otimes\overline{\sigma}) }} 
		\frac{d_\sigma}{d_\epsilon d_\pi} 
		\Big( 
		( \id_{\tau\otimes\upsilon} \otimes \overline{R}_{\sigma}^* ) 
		\big( 
		( fr^* \otimes \id_{\sigma} ) ( \id_{\epsilon} \otimes R_{\sigma} ) \otimes \id_{\overline{\sigma}} \big) r 
		\Big) \otimes e_{\tau,\pi} 
		\\={}& 
		\sum_{\substack{ \sigma\in\Irr(\cD) \\ r\in\ONB(\pi,\epsilon\otimes\overline{\sigma}) }} 
		\frac{d_\sigma}{d_\epsilon d_\pi} 
		fr^*r \otimes e_{\tau,\pi} 
		= 
		\sum_{\substack{ \sigma\in\Irr(\cD) }} 
		\frac{d_\sigma N^{\overline{\sigma}}_{\overline{\epsilon},\pi}}{d_\epsilon d_\pi} 
		f \otimes e_{\tau,\pi} 
		= 
		f \otimes e_{\tau,\pi}. 
	\end{align*}Indeed, the first and second equalities follow by using naturality and coherence of graphical calculus, the third equality uses \eqref{eq: basis}, the fourth follows by \eqref{eq: UnitProj}, the fifth uses the conjugate equations, and the last uses that $\overline{\epsilon}\otimes\pi\in\cD$.
    This implies that \[(S_\epsilon^*\otimes\id_{\rho_J(\upsilon)})\bU_\upsilon T_\eta S_\epsilon = \eta\] for any $\eta\in\rho_J(\upsilon)$. 
	Thus, it follows from Remark~\ref{rmk:Exel--Ngmultiplier} that the $\cD$-action on $c_0(J)$ has the QAP.
    Hence, the former statement follows by combining Corollary~\ref{cor_QAP_permanence_sum} and Lemma~\ref{lem_QAP_permanence_surj}. 

    Now, applying the former statement to the restriction of the $\cC^{\rev}$-action $(\rho^{\cC^{\rev}},\fr^{\cC^{\rev}})$ on $c_0(\Irr(\cC^{\rev}))$ to $\cD^{\rev}$, we obtain the latter statement. 
\end{proof}

\begin{rmk}\label{rmk: RegularActionSubCateg}
In particular, we note that Proposition~\ref{prop: RegularActionSubCateg} above can be applied in the following cases.
	\begin{enumerate}[leftmargin=*, label=(\roman*)]
		\item\label{rmk: RegularActionSubCateg_1}
		When $\cC=\cD$ is any unitary tensor category. 
		\item\label{rmk: RegularActionSubCateg_2}
		When $\cC=\Hilb_{\Gamma,\omega}$ and $\cD=\Hilb_{\Lambda,\omega}$ for a discrete group $\Gamma$, a subgroup $\Lambda$, and $\omega\in\mathop{\mathrm{H}}^3(\Gamma;\bT)$. 
		\item\label{rmk: RegularActionSubCateg_3}
		When $\cC=\Rep(G)$ for $G$ being a compact group then the admissible $\cD$ are $\cD=\Rep(Q)$ for $Q$ being a quotient of $G$ by a closed subgroup of the centre $\cZ(G)$. Indeed, that $\Rep(Q)$ is a unitary tensor full subcategory of $\Rep(G)$ is clear and if $\pi\in\Irr(\Rep(G))$, then $\overline{\pi}\otimes\pi\in\Rep(Q)$ as an immediate consequence of Schur's lemma. That $\cD$ has to be of this form is well-known (see e.g.\ \cite[Exercise 4.11.2 (ii)]{EGNO} and \cite[Proposition 2.8]{MU04}).
        Moreover, note that if $G$ is a connected, simply connected, compact Lie group whose associated Lie algebra is simple, then the condition \[\pi\in\Irr(\Rep(G))\implies \overline{\pi}\otimes\pi\in\Rep(Q)\] holds if and only if the unitary tensor full subcategory $\cD\subset\cC$ is nontrivial.
        Indeed, this is a consequence of the fact that $\cZ(G)$ is the largest nontrivial normal subgroup of $G$.
        \item\label{rmk: RegularActionSubCateg_4} 
		When $\cC=\Rep(G_q)$ and $\cD\neq\Hilb$ for a connected, simply connected, compact Lie group $G$ whose associated Lie algebra is simple and $0<q\leq 1$. 
		Also, when $\cC=\Rep(SU_q(2))$ and $\cD=\Rep(SO_{|q|}(3))$ for $0\neq q\in[-1,1]$ (see \cite[Section 3]{Podles95} for the definition and some of properties of $SO_q(3)$). 
        When $q=1$, these are particular cases of \ref{rmk: RegularActionSubCateg_3} as $G_1\coloneqq G$. 
        The general case follows from the case $q=1$. This follows because the fusion rules of $\Rep(G_q)$ do not depend on $q$. More precisely, there is a canonical bijection $\Irr(\Rep(G_q))\to \Irr(\Rep(G_1))=\Irr(\Rep(G))$ that induces a unital isomorphism of the associated fusion rings $\bZ[\Rep(G_q)]\to \bZ[\Rep(G_1)]$ which is compatible with taking conjugate objects (see e.g.\ \cite[Section 2.4]{NETU13} and references therein). 
        This isomorphism restricts to a unital isomorphism of the fusion rings $ \bZ[\cD]\to \bZ[\cD_1]$ which is again compatible with taking conjugate objects, for some nontrivial unitary tensor full subcategory $\cD_1\subset\Rep (G)$ such that if $\pi\in \Rep (G)$ then $\pi\otimes \lpi\in \cD_1$. 
	\end{enumerate}
\end{rmk}

\subsection{Equivalence of crossed products}
We will now show that the amplified QAP implies the isomorphism between the reduced and full crossed product constructions discussed in the appendix. This is the tensor categorical analogue of \cite[Proposition 4.8]{AnantDelar87} (see Example \ref{example:crossedgroupact}).
We will assume the notational conventions in Appendix~\ref{sect: Completions}.
\begin{theorem}\label{thm_balanced_rep}
	Let $(A,\alpha,\fu)$ be a $\cC$-C$^*$-algebra and $(B,\beta,\fv)$ be a $\cC^{\rev}$-C$^*$-algebra. If $(\alpha,\fu)$ has the amplified QAP, then $\id_{\cC\ltimes_{\alg}(A\otimes B)}$ induces a $*$-isomorphism $\cC\ltimes_{f}(A\otimes B) \to \cC\ltimes_{r} (A\otimes B)$. 
	If moreover $A$ and $B$ are both nuclear and $\alpha(\pi)$ and $\beta(\pi)$ are countably generated as Hilbert modules for all $\pi\in\Irr(\cC)$, then $\cC\ltimes_{r} (A\otimes B)$ is also nuclear.
\end{theorem}

\begin{proof}
    Firstly we may assume that $\cC$ is a strict unitary tensor category by Remark \ref{rmk:functoriality}. Let $(\widehat{\cH},\widehat{\Phi},\widehat{U})$ be the $(\gamma,\fw)\coloneqq (\alpha\boxtimes\beta,\fu\boxtimes\fv)$-balanced $*$-representation of $A\otimes B$ as in Example~\ref{eg_balanced_rep_full}.
    Then let $V$ be the unitary defined in Example~\ref{eg_balanced_rep_red}. 
    As in Example~\ref{eg_balanced_rep_red} we denote by $\widetilde{\cH}=\bigoplus_{\pi\in \Irr(\cC)}\gamma(\pi\boxtimes\lpi)\otimes_{A\otimes B}\widehat{\cH}$ and $\widetilde{\Phi}$ the $*$-representation induced on $\widetilde{\cH}$ by $\Phi$.
    Let $(\xi_i)_{i\in I}$ be a contractive net in $\ell^2_\alpha(\cC)$ witnessing the amplified QAP of $(\alpha,\fu)$. Let $n\in\bN$, $\upsilon_k\in\Irr(\cC)$ and $ x_k \in \gamma(\upsilon_k\boxtimes \overline{\upsilon_k})$ for $k=1,\ldots,n$.
    Then there is $i_0\in I$ such that for any $i_0\leq i\in I$ we have\footnote{Here we will locally denote by $\boxtimes$ the external tensor products of vectors and morphisms too. The purpose is to avoid potential confusion with the internal tensor product of vectors and morphisms.}
	\begin{equation}\label{eq: RedFull1}
		\big\| (\bU^{\alpha,\infty}_{\upsilon_k}\boxtimes\id_{\beta(\overline{\upsilon_k})}) \big( x_k\otimes(\xi_i\boxtimes 1_{\cM(B)}) \big) - (\xi_i\boxtimes 1_{\cM(B)}) \otimes x_k \big\| 
		< 
		(d_{\upsilon_k}n)^{-1}\varepsilon
	\end{equation}and 
    \begin{equation}\label{eq: RedFull2}
      \| x_k - (\bra \xi_i,\xi_i\ket \boxtimes 1_{\cM(B)})\rhd x_k \| <   (d_{\upsilon_k}n)^{-1}\varepsilon. 
    \end{equation}

For ease of notation, let us denote by $\widehat{\mathbf{U}}$ the balanced unitary induced by $\widehat{U}$ on the infinite repeat $(\widehat{\cH}^{\oplus\infty},\widehat{\Phi}^{\oplus\infty})$.  Consider the contraction
    \begin{align*}
    S_i&=\bigoplus_{\pi\in \Irr(\cC)}\widehat{\mathbf{U}}_{\pi\boxtimes 1}^{\lpi}\circ((\bigoplus_{\pi\in \Irr(\cC)} \fu_{\pi,\lpi}\boxtimes \id_B)\otimes \id_{\widehat{\cH}}^{\oplus\infty})\circ \ T_{\xi_i\boxtimes 1_{\cM(B)}}\\
    &\in \cB\Bigl(\widehat{\cH},\bigoplus_{\pi\in\Irr(\cC)}\gamma(\pi\boxtimes\lpi)\otimes _{A\otimes B}\widehat{\cH}^{\oplus\infty}\Bigr)
    \end{align*}
    Let $\sum_{k=1}^nx_k\in \cC\ltimes_{\alg}(A\otimes B)$.
    Using Lemma~\ref{lem_balanced_rep} and Example~\ref{eg_balanced_rep_red}, we get that for all $i\geq i_0$
    \begin{align*}
    &S_i^* (\cC\ltimes_{V\otimes{\id_{\widehat{\cH}^{\oplus\infty}}}}
    \widetilde{\Phi}^{\oplus\infty}) 
    \Big(\sum_{k=1}^n x_k\Big) S_i
    \\
    &=\sum_{k=1}^n S_i^*
    (\cC\ltimes_{V\otimes{\id_{\widehat{\cH}^{\oplus\infty}}}}
    \widetilde{\Phi}^{\oplus\infty})(x_k) S_i\\
    &=\sum_{1\leq k\leq n} \sqrt{d_{\upsilon_k}}
    T_{\xi_i\boxtimes 1_{\cM(B)}}^*\circ(\id_{\ell^2_\alpha(\cC)\boxtimes B}
    \otimes\gamma(\id_{1_{\cC}}\boxtimes \overline{R}_{\upsilon_k}^*)
    \mathbf{\widehat{U}}_{1\boxtimes\lupsilon_k}^{\upsilon_k})\\
    &\qquad\qquad\circ T_{(\bU_{\upsilon_k}^{\alpha,\infty}
    \boxtimes\id_{\lupsilon_k}^\beta)
    (x_k\otimes (\xi_i\boxtimes 1_{\cM(B)}))}\\
    &\overset{\mathclap{\eqref{eq: RedFull1}}}{=}_\varepsilon
    \sum_{1\leq k\leq n} \sqrt{d_{\upsilon_k}}
    T_{\xi_i\boxtimes 1_{\cM(B)}}^*
    \circ(\id_{\ell^2_\alpha(\cC)\boxtimes B}
    \otimes\gamma(\id_{1_{\cC}}\boxtimes \overline{R}_{\upsilon_k}^*)
    \mathbf{\widehat{U}}_{1\boxtimes\lupsilon_k}^{\upsilon_k}) \\
    &\qquad\qquad\circ T_{(\xi_i\boxtimes 1_{\cM(B)})\otimes x_k}\\
    &=\sum_{1\leq k\leq n} \sqrt{d_{\upsilon_k}}
    \gamma(\id_{1_{\cC}}\boxtimes \overline{R}_{\upsilon_k}^*)
    \mathbf{\widehat{U}}_{1\boxtimes\lupsilon_k}^{\upsilon_k}
    T_{(\langle\xi_i\boxtimes 1_{\cM(B)},
    \xi_i\boxtimes 1_{\cM(B)}\rangle\rhd x_k)}\\
    &\overset{\mathclap{\eqref{eq: RedFull2}}}{=}_\varepsilon
    \sum_{1\leq k\leq n} \sqrt{d_{\upsilon_k}}
    \gamma(\id_{1_{\cC}}\boxtimes \overline{R}_{\upsilon_k}^*)
    \mathbf{\widehat{U}}_{1\boxtimes\lupsilon_k}^{\upsilon_k}
    T_{x_k}\\
    &=(\cC\ltimes_{\widehat{\mathbf{U}}}\Phi)
    \Big(\sum_{k=1}^{n} x_k\Big),
\end{align*}
    where in the second equality we have expanded the definition of $\cC\ltimes_{V\otimes{\id_{\widehat{\cH}^{\oplus\infty}}}}\widetilde{\Phi}^{\oplus\infty}$ and used naturality of $\mathbf{\widehat{U}}$ to move it from the right hand side to the left hand side (see Notation \ref{notation:balanced}).
    Since $\varepsilon>0$ is arbitrary and the map $S_i$ is contractive, it follows that 
	$\|\sum_{k=1}^{n} x_k\|_{\cC\ltimes_{V\otimes\id_{\widehat{\cH}}}(A\otimes B)} \geq 
	\|\sum_{k=1}^{n} x_k\|_{\cC\ltimes_{\widehat{U}}(A\otimes B)}$. 
	Since the converse inequality holds by Example~\ref{eg_balanced_rep_full}, we conclude that \[\cC\ltimes_r(A\otimes B) = \cC\ltimes_f(A\otimes B)\] as C$^*$-completions of $\cC\ltimes_{\alg}(A\otimes B)$. 

	We now show the latter statement. 
	Since \[\cC\ltimes_r(A\otimes\bK \otimes B\otimes\bK)\cong (\cC\ltimes_r(A\otimes B))\otimes\bK\] and $(\alpha\boxtimes\bK) \boxtimes (\beta\boxtimes\bK)$ is of finite rank by Kasparov's stabilisation, we may assume that $\alpha$ and $\beta$ are both of finite rank.
    Let $D$ be any C$^*$-algebra. Combining the first part of the proof and Lemma \ref{lem_QAP_permanence}\ref{item_lem_QAP_permanence_tensor}, we have that the canonical map induces an isomorphism
    \[
    \cC\ltimes_r(D\otimes A\otimes B)\cong \cC\ltimes_f(D\otimes A\otimes B).
    \]
    Moreover, since $A\otimes B$ is nuclear, we have $D\motimes A\otimes B=D\otimes A\otimes B$.
    Then, using Lemma~\ref{lemma: FullTensor}, Lemma~\ref{lemma: ReducedTensor}, and the first part of the proof, we have that
    \begin{align*}
    D\motimes (\cC\ltimes_r(A\otimes B))&\cong D\motimes (\cC\ltimes_f(A\otimes B)) 
    \cong\cC\ltimes_f(D\otimes A\otimes B)\\
    &\cong \cC\ltimes_r(D\otimes A\otimes B)\cong D\otimes (\cC\ltimes_r(A\otimes B)),
    \end{align*}
    with the composition of the chain of isomorphisms being the identity on $D\odot (\cC\ltimes_{\alg}(A\otimes B))$. Thus $\cC\ltimes_{r}(A\otimes B)$ is nuclear.
\end{proof}

\section{Actions on von Neumann algebras}\label{sect: vNa}
For our purposes, an action of a unitary tensor category $\cC$ on a von Neumann algebra will simply be a $\cC$-C$^*$-algebra whose underlying C$^*$-algebra is a von Neumann algebra. Note that this is different to most instances where actions of tensor categories on von Neumann algebras have been considered, where often one acts by W$^*$-correspondences (see e.g.\ \cite{HEPE23}). We start by showing that this notion is well-behaved with respect to the canonical topologies of a von Neumann algebra. 

\begin{lemma}\label{lem_automatic_normal_lem}
	Let $M,N$ be von Neumann algebras, $\phi\colon N\to M$ be a unital $*$-homomorphism, and $E\colon M\to N$ be a unital faithful positive map with $E\phi=\id_N$. Then, $\phi$ is normal.\footnote{Note that by Tomiyama's theorem $\phi E$ is a conditional expectation, in particular $E$ is automatically completely positive.}
\end{lemma}

\begin{proof}
	It suffices to show that $\phi(\sup_i x_i)-\sup_i \phi(x_i)=0$ for any increasing net $(x_i)_i$ of positive contractive elements in $N$. 
	Since $\phi(\sup_i x_i)\geq \phi(x_i)$ for all $i$, we have that $\phi(\sup_i x_i)-\sup_i \phi(x_i)\geq 0$. 
	But also 
	\begin{align*}
		&
		\sup_i x_i = E \phi(\sup_i x_i) \geq E(\sup_i \phi(x_i)) \geq E(\phi(x_i))=x_i 
	\end{align*}
	for all $i$ and thus $E \phi(\sup_i x_i) = E(\sup_i \phi(x_i)) = \sup_i x_i$. Hence, as $E$ is faithful, $\phi(\sup_i x_i)-\sup_i \phi(x_i)=0$ as desired. 
\end{proof}

\begin{lemma}\label{lem_automatic_normal}
	Let $M$ and $N$ be von Neumann algebras, $(\alpha,\fu)$ and $(\beta,\fv)$ be $\cC$-actions on $M$ and $N$ respectively, and $(\cH,\Phi)$ be a unital faithful normal $*$-representation of $M$. 
	Then, we have the following for any $\pi\in\cC$. 
	\begin{enumerate}[leftmargin=*,label=(\roman*)]
		\item\label{item_lem_automatic_normal_1}
		$\cK(\alpha(\pi))$ is a von Neumann algebra.
        \item\label{item_lem_automatic_normal_1.1} The unital faithful $*$-representation \[(\cdot)\otimes \id_\cH\colon\cK(\alpha(\pi)) \to \cB(\alpha(\pi)\otimes_M \cH)\] is normal. 
		\item\label{item_lem_automatic_normal_2}
		There is a unique norm-closed subspace $\alpha(\pi)_*\subset\alpha(\pi)^*$ such that the canonical linear map $\alpha(\pi)\to (\alpha(\pi)_*)^*$ induced by the pairing is an isometric bijection.
        Moreover,
		\[
        \quad\quad \alpha(\pi)_*=\cspan\{ \bra w, (\cdot)\otimes_M v\ket \mid v\in\cH, w\in\alpha(\pi)\otimes_M \cH \} \subset \alpha(\pi)^*.
        \]
		\item\label{item_lem_automatic_normal_3}
		Let $\phi\colon M\to N$ be a $\cC$-cocycle morphism such that $\phi_1$ is unital and normal. Then, $\phi_\pi\colon \alpha(\pi) \to \beta(\pi)$ is continuous on the unit ball in the weak topologies for $\alpha(\pi)_*$ and $\beta(\pi)_*$. 
		\item\label{item_lem_automatic_normal_4}
		The unital $*$-homomorphism $\alpha_\pi\colon M\to\cK(\alpha(\pi))$ is normal. 
	\end{enumerate}
\end{lemma}

Note that \ref{item_lem_automatic_normal_4} can be regarded as a generalisation of the fact that a $*$-automorphism of a von Neumann algebra is automatically normal. 

\begin{proof}
	The assertions are trivial when $\pi=0$. Let us assume $0\neq\pi\in\cC$. 
	
	Since $M$ is unital and $\alpha(\pi)$ has a dual object $\alpha(\overline{\pi})$ for any $\pi \in \cC$, then by \cite[Theorem 4.13]{KWP04} (see also \cite{KW00}) there is an isometry $s\in\cL(\alpha(\pi), M^{\oplus n})$ for some $n\in\bN$. Then we have that $\cL(\alpha(\pi))=\cK(\alpha(\pi))=s^*(\bM_n\otimes M)s$. Now $\Ad(s)\colon\cK(\alpha(\pi))\rightarrow ss^*(\bM_n\otimes M)ss^*$ is a $*$-isomorphism and since $ss^*(\bM_n\otimes M)ss^*$ is a von Neumann algebra, so is $\cK(\alpha(\pi))$.
    Hence \ref{item_lem_automatic_normal_1} follows.
    \par The $*$-homomorphism $(\cdot)\otimes \id_\cH\colon \cK(\alpha(\pi))\to \cB(\alpha(\pi)\otimes_M\cH)$ is normal since it coincides with the canonical embedding \[ss^*(\bM_n\otimes M)ss^*\to  \cB((ss^*\otimes \id_{\cH})\cH^{\oplus n})\] after precomposing with $\Ad(s)$ and identifying $M^{\oplus n}\otimes_M\cH$ with $\cH^{\oplus n}$. This shows \ref{item_lem_automatic_normal_1.1}. 
    \par We turn to \ref{item_lem_automatic_normal_2}.
    By \ref{item_lem_automatic_normal_1} and \ref{item_lem_automatic_normal_1.1} for $\pi\oplus 1_{\cC}$, we know that $\cK(\alpha(\pi)\oplus M)$ is a von Neumann algebra and that \[(\cdot)\otimes_M\id_\cH \colon \cK(\alpha(\pi)\oplus M) \to \cB\big( (\alpha(\pi)\oplus M) \otimes_M \cH \big)\] is a unital, faithful, normal $*$-representation. Thus, we may view $\cK(\alpha(\pi)\oplus M)$ as a von Neumann algebra on the Hilbert space $(\alpha(\pi)\oplus M)\otimes_M \cH$.

    \par By Sakai's characterisation, there is a unique norm-closed subspace \[\cK(\alpha(\pi)\oplus M)_* \subset \cK(\alpha(\pi)\oplus M)^*\] such that the pairing induces $\cK(\alpha(\pi)\oplus M) \cong (\cK(\alpha(\pi)\oplus M)_*)^*$ isometrically.
    In fact, this is given by the space of normal linear functionals on $\cK(\alpha(\pi)\oplus M)$, i.e.
	\begin{align}
		\cK(\alpha(\pi)\oplus M)_* 
		&= 
		\cspan \{ \bra w, ((\cdot)\otimes \id_{\cH})v\ket \mid v,w\in (\alpha(\pi)\oplus M)\otimes_M \cH \} \label{eq: Sakai}
        \\ \notag
		&\subset 
		\cK(\alpha(\pi)\oplus M)^* . 
	\end{align}
	
    Let $p_{\alpha(\pi)}=\id_{\cK(\alpha(\pi))}$ and $p_M=\id_M$ which we view as elements of $\cK(\alpha(\pi)\oplus M)$. 
    We then identify $\cK(X,Y)$ with the corner $p_{Y}\cK(\alpha(\pi)\oplus M)p_{X}$ for each $X,Y\in\{ M, \alpha(\pi) \}$ to get the direct sum decomposition of $\cK(\alpha(\pi)\oplus M)$ into the corners 
    \begin{align*}
        &
        \cK(\alpha(\pi)\oplus M) = \cK(\alpha(\pi))\oplus \cK(\alpha(\pi),M)\oplus \alpha(\pi)\oplus M .
    \end{align*}
    Likewise, by identifying $\cK(X,Y)^*$ with \[\{ \omega(p_Y(\cdot)p_X) \mid \omega\in\cK(\alpha(\pi)\oplus M)^* \}\subset\cK(\alpha(\pi)\oplus M)^*\] for each $X,Y\in\{ M, \alpha(\pi) \}$, 
    we have the direct sum decomposition of $\cK(\alpha(\pi)\oplus M)^*$ into the closed subspaces 
    \begin{align*}
        &
        \cK(\alpha(\pi)\oplus M)^* = \cK(\alpha(\pi))^*\oplus \cK(\alpha(\pi),M)^*\oplus \alpha(\pi)^*\oplus M^* . 
    \end{align*}
    Here, note that under these identifications, for $X$,$Y$,$Z$,$W\in \{ M,\alpha(\pi) \}$, $\omega\in\cK(X,Y)^*$, and $x\in\cK(Z,W)$ we have that $\omega(x)=0$ if $(X,Y)\neq(Z,W)$ and otherwise $\omega(x)$ coincides with the pairing of $\cK(X,Y)^*$ and $\cK(X,Y)$. 
    Therefore, 
    \begin{align*}
        \alpha(\pi)_* \coloneqq{}& \cK(\alpha(\pi)\oplus M)_*\cap\alpha(\pi)^*
        \\={}&\cspan \{ \bra w, (\cdot)\otimes_M v\ket \mid v\in\cH, w\in\alpha(\pi)\otimes_M \cH \} \subset \alpha(\pi)^*
    \end{align*}
    satisfies the desired properties. Moreover, the uniqueness of such $\alpha(\pi)_*$ follows from the uniqueness of $\cK(\alpha(\pi)\oplus M)_*$ via the direct sum decomposition 
    \[
    \cK(\alpha(\pi)\oplus M)_* = \bigoplus_{X,Y\in\{\alpha(\pi),M\}} \cK(\alpha(\pi)\oplus M)_*\cap \cK(X,Y)^* . 
    \]
    Hence \ref{item_lem_automatic_normal_2} follows. 
	
	To see \ref{item_lem_automatic_normal_3}, take a unital, normal, faithful $*$-representation $(\cH_1,\Phi_1)$ of $N$ and apply \ref{item_lem_automatic_normal_2} to the unital, faithful, normal $*$-representation $(\cH_1,\Phi_1\circ \phi_1) \oplus (\cH,\Phi)$ of $M$ 
	to see that
	\begin{align}
		&
		\cspan\{ \bra w, (\cdot)\otimes v\ket \in\alpha(\pi)^* \mid v\in\cH_1, w\in\alpha(\pi)\otimes_{\Phi_1\circ \phi_1} \cH_1 \} \label{eqn:predual}
		\\\subset{}& 
		\cspan\biggl\{ \bra w, (\cdot)\otimes v\ket \in\alpha(\pi)^* \ \bigg|\ 
        \begin{aligned}
        & v\in\cH_1\oplus\cH, 
        \\& w\in\alpha(\pi)\otimes_{\Phi_1\circ \phi_1\oplus\Phi} (\cH_1\oplus\cH)
        \end{aligned} 
        \biggr\} \notag
		\\={}&
		\alpha(\pi)_* . \notag
	\end{align}
	As $\phi$ is a $\cC$-cocycle morphism, then 
	\begin{align*}
		\alpha(\pi) \otimes_{\Phi_1\circ \phi_1} \cH_1 \ni 
		\xi\otimes v &\mapsto \phi_\pi(\xi)\otimes v 
		\in \beta(\pi) \otimes_{\Phi_1} \cH_1
	\end{align*}
    defines an isometry which we denote by $S$. It follows that
	\begin{align*}
		&
		\beta(\pi)_*\circ\phi_\pi 
		\subset 
		\cspan \{ \bra w, \phi_\pi(\cdot)\otimes_{\Phi_1} v \ket \in\alpha(\pi)^* \mid v\in\cH_1, w\in\beta(\pi)\otimes_{\Phi_1} \cH_1 \} 
		\\&
		\subset 
		\cspan \{ \bra S^*w, (\cdot)\otimes_{\Phi_1\circ \phi_1} v\ket \in\alpha(\pi)^* \mid v\in\cH_1, w\in\beta(\pi)\otimes_{\Phi_1} \cH_1 \} 
		\subset
		\alpha(\pi)_*,
	\end{align*}
	where we have used \eqref{eqn:predual} in the last inclusion. 
    
    Finally, we show \ref{item_lem_automatic_normal_4}.
    Note that $\cK(\alpha(\pi))$ is a von Neumann algebra by \ref{item_lem_automatic_normal_1}.
	We set \[E_\pi \coloneqq d_\pi^{-1} {\overline{R}^{\alpha}_\pi}^* ((\cdot)\otimes1) \overline{R}_\pi^{\alpha} \colon \cK(\alpha(\pi)) \to M.\] 
	Then $E_\pi$ is a unital and positive map with $E_\pi\alpha_\pi=\id_{M}$.
    In particular, $\alpha_\pi E_\pi\colon \cK(\alpha(\pi))\to \alpha_\pi(M)$ is a conditional expectation. 
	For any $0\leq x\in \cK(\alpha(\pi))$, it follows from the conjugate equations that
	\begin{align*}
    &\begin{aligned}
        x={}&
		({\overline{R}^\alpha_\pi}^*\otimes \id_\pi^\alpha) (x\otimes R_\pi^\alpha {R_\pi^\alpha}^*) (\overline{R}_\pi^\alpha\otimes \id_\pi^\alpha) 
		\\
        \leq{}&
		d_\pi ({\overline{R}_\pi^\alpha}^*\otimes \id_\pi^\alpha) (x\otimes \id_{\alpha(\overline{\pi})\otimes \alpha(\pi)}) (\overline{R}_\pi^\alpha\otimes \id_\pi^\alpha) 
		=
		d_\pi^2 \alpha_\pi E_\pi(x). 
    \end{aligned}
	\end{align*}
	This implies that $\alpha_\pi E_\pi$ is faithful and thus so is $E_\pi$.
    Now, $\alpha_\pi$ is normal as a consequence of Lemma~\ref{lem_automatic_normal_lem}. 
\end{proof}
We will now discuss when one can extend an action of a unitary tensor category on a C$^*$-algebra $A$ to an action on the von Neumann algebra generated by $A$ under a given representation. To our knowledge, such a construction is only available for C$^*$-algebras with a trace that satisfies a particularly strong compatibility condition with the action (see \cite[Section 5]{HAHP20}).
Before starting with the extension process, we recall the following consequence of the proof of \cite[Theorem 2.4.26]{BRRO87}.

\begin{lemma}[cf.\ {\cite[Theorem 2.4.26]{BRRO87}}]\label{lem:quasiequivalent}
    Let $(\cH,\Phi)$ and $(\cK,\Psi)$ be nondegenerate $*$-representations of a C$^*$-algebra $A$. 
    \begin{enumerate}[leftmargin=*,label=(\roman*)]
    \item There exists a normal, surjective $*$-homomorphism $\rho\colon\Phi(A)''\rightarrow \Psi(A)''$ such that $\rho\circ\Phi(a)=\Psi(a)$ for all $a\in A$ if and only if there exist nonzero Hilbert spaces $\cG$ and $\cF$ and an isometry $S\colon\cK\boxtimes \cF \rightarrow \cH\boxtimes \cG$ such that, for all $a\in A$, \[S(\Psi(a)\otimes \id_{\cF})=(\Phi(a)\otimes \id_{\cG})S.\footnote{Note that one could simply take $\cF=\bC$.}\]\label{item: BratRob1}
    \item There exists a normal $*$-isomorphism $\rho\colon\Phi(A)''\rightarrow \Psi(A)''$ such that $\rho\circ\Phi(a)=\Psi(a)$ for all $a\in A$ if and only if there exist nonzero Hilbert spaces $\cG,\cF$ and a unitary $S\colon\cK\boxtimes \cF\rightarrow \cH\boxtimes \cG$ such that, for all $a\in A$, \[S(\Psi(a)\otimes \id_{\cF})=(\Phi(a)\otimes \id_{\cG})S.\]\label{item: BratRob2}
    \end{enumerate}
\end{lemma}

If $(\cH,\Phi)$ and $(\cK,\Psi)$ satisfy the hypothesis of Lemma~\ref{lem:quasiequivalent}~\ref{item: BratRob1}, we say that \emph{$(\cK,\Psi)$ is quasicontained in $(\cH,\Phi)$}, denoted by $(\cK,\Psi)\prec (\cH,\Phi)$. If $(\cK,\Psi)\prec(\cH,\Phi)\prec (\cK,\Psi)$, then we say that $(\cH,\Phi)$ is \emph{quasiequivalent} to $(\cK,\Psi)$, denoted by $(\cH,\Phi)\sim (\cK,\Psi)$.
The latter is precisely that the representations satisfy the hypothesis of Lemma~\ref{lem:quasiequivalent}~\ref{item: BratRob2}. For an $(A,B)$-correspondence $E$ and a $*$-representation $(\cH,\Phi)$ of $B$, we denote by $E\otimes_B(\cH,\Phi)$ the $*$-representation of $A$ on $E\otimes_B\cH$ given by the left action $A\ni a \mapsto a\otimes \id_{\cH}\in \cB(E\otimes_B\cH)$.

\begin{rmk}\label{rmk:quasiequivalentdef}
Let $(\cH,\Phi)$ be a nondegenerate $*$-representation and $(E,\varphi)\in \Cor(A)$. Observe that $E\otimes_A (\cH,\Phi)\prec (\cH,\Phi)$ if and only if the $*$-representation $A\rightarrow \cB(E\otimes_A\cH)$ given by the left action factors through a normal $*$-homomorphism $\Phi(A)''\rightarrow \cB(E\otimes_A\cH)$. The only if direction is clear, whereas the if direction follows from Kaplansky's density theorem. Indeed, if $\rho\colon \Phi(A)''\rightarrow \cB(E\otimes_A\cH)$ is such that $\rho(\Phi(a))=\varphi(a)\otimes \id_{\cH}$, then by normality of $\rho$, any bounded net $(a_i)_i$ in $A$ such that $\Phi(a_i)$ converges in strong operator topology satisfies \[\rho(\slim_{i}\Phi(a_i))=\slim_i\rho(\Phi(a_i))=\slim_i (\varphi(a_i)\otimes\id_{\cH}) \in (\varphi(A)\otimes \id_\cH)''.\] Thus $\rho\colon\Phi(A)''\rightarrow (\varphi(A)\otimes \id_\cH)''$ is a surjection. 
\end{rmk}

\begin{lemma}\label{lem:tensoriallyclosedquasi}
    Let $(\cH,\Phi)$ be a nondegenerate $*$-representation of $A$ and $E,X\in \Cor(A)$ such that $E\otimes_A (\cH,\Phi)\prec (\cH,\Phi)$ and $X\otimes_A(\cH,\Phi)\prec (\cH,\Phi)$. Then $E\otimes_A X\otimes_A (\cH,\Phi)\prec(\cH,\Phi)$.
\end{lemma}

\begin{proof}
    As a consequence of Lemma \ref{lem:quasiequivalent}, there are nonzero Hilbert spaces $\cF$ and $\cG$ and left $A$-linear isometries 
    \[
    V_E\colon E\otimes_{A} \cH\rightarrow \cH\boxtimes \cG,\quad V_X\colon X\otimes_{A}\cH\rightarrow \cH\boxtimes \cF.
    \]
    In particular, we also have a left $A$-linear isometry
    \[
    E\otimes_A X\otimes_{A} \cH\xrightarrow{\id_E\otimes V_X} (E\otimes_A\cH)\boxtimes \cF\xrightarrow{V_E\otimes \id_\cF}\cH\boxtimes \cG\boxtimes\cF. 
    \]
    Thus it follows from the converse direction in Lemma \ref{lem:quasiequivalent} \ref{item: BratRob1} that \[E\otimes_A X\otimes_A(\cH,\Phi)\prec (\cH,\Phi). \qedhere\]
\end{proof}

For a nondegenerate $*$-representation $(\cH,\Phi)$ of $A$, we denote by $\Cor^{(\cH,\Phi)}(A)$ the full subcategory $\Cor(A)$ consisting of finite rank, nondegenerate correspondences $E$ over $A$ such that $E\otimes_A (\cH,\Phi)\prec (\cH,\Phi)$. Note that $\Cor^{(\cH,\Phi)}(A)$ is tensorially closed, and thus a C$^*$-tensor subcategory of $\Cor(A)$, as a consequence of Lemma \ref{lem:tensoriallyclosedquasi}. 
\par We now build a unitary tensor functor from $\Cor^{(\cH,\Phi)}(A)$ to $\Cor(\Phi(A)'')$. Let $E\in \Cor^{(\cH,\Phi)}(A)$. For $\xi\in E$, we recall that $T_{\xi}\in \cB(\cH,E\otimes_{A} \cH)$ denotes the operator defined by $T_\xi(v)=\xi\otimes v$. We set $M\coloneqq \Phi(A)''\subset\cB(\cH)$ and denote by $L_E$ the von Neumann algebra generated by the image of the map $(\cdot)\otimes \id_{\cH}\colon \cK(E)\rightarrow \cB(E\otimes_A \cH)$. Observe that $L_E$ also contains the image of $\cL(E)$, and thus of $A$, in $\cB(E\otimes_A \cH)$. Then, $L_{E\oplus A}\subset \cB((E\otimes_A \cH) \oplus\cH)$ is a von Neumann subalgebra, and its corner given by $\id_{E\otimes\cH}L_{E\oplus A} \id_\cH$ coincides with the strong closure of $\{T_{\xi}\colon \xi\in E\}\in \cB(\cH,E\otimes_A\cH)$ which we denote by $\overline{E}$. We equip $\overline{E}$ with the inner product $\langle x,y\rangle=x^*y$ for $x,y\in \overline{E}$. Note that by construction, this inner product is valued in $L_A=M$.
\par We have a well-defined unital $*$-homomorphism $q_E\colon L_E\to\cL(\overline{E})$ given by postcomposition. Then, $(\overline{E},q_E)$ is a well-defined $(L_E,M)$-correspondence. Moreover, by Remark \ref{rmk:quasiequivalentdef} we have the unital normal $*$-homomorphism $h_E\colon M\to \cB(E\otimes_A\cH)$ that extends the left action of $A$ on $E\otimes_A\cH$. In particular, $h_E$ maps into $L_{E}$.\ We thus have that $(\overline{E},q_E h_E)$ is an $(M,M)$-correspondence. Note that by construction, if $a\in A$ and $\xi\in \overline{E}$ we have that $\Phi(a)\rhd \xi=(a\otimes\id_{\cH})\xi$.
\par If $E,X\in \Cor^{(\cH,\Phi)}(A)$ and $V\in \cL(E,X)$, we may define the mapping
\begin{align*}
\overline{V}\colon\cB(\cH,E\otimes_{A}\cH)&\rightarrow \cB(\cH,X\otimes_{A}\cH)\\
S&\mapsto (V\otimes\id_{\cH})S.
\end{align*}
Note that $\overline{V}$ is strong-to-strong continuous and $\overline{V}(T_{\xi})=T_{V(\xi)}$. In particular, $\overline{V}$ restricts to a linear mapping $\overline{E}$ to $\overline{X}$ with adjoint $\overline{V^*}$. Moreover, if $V\in \Hom(E,X)$ then $\overline{V}\in \Hom(\overline{E},\overline{X})$. Indeed, for $a\in A$ and $\xi \in \overline{E}$ we have that $\overline{V}(\Phi(a)\rhd\xi)=(Va\otimes \id_\cH)\xi=(aV\otimes \id_\cH)\xi=\Phi(a)\rhd \overline{V}(\xi)$, and approximating an arbitrary element in $\Phi(A)''$ by a bounded sequence in $\Phi(A)$, and using the fact that $\overline{V}$ is strong-to-strong continuous, we get that $\overline{V}\in \Hom(\overline{E},\overline{X})$.
\begin{lemma}\label{lem_qeq_rep_W*}
Let $(\cH,\Phi)$ be a nondegenerate $*$-representation of $A$. Then the assignment
\begin{align*}
    \Cor^{(\cH,\Phi)}(A)&\rightarrow \Cor(\Phi(A)'')\\
    E&\mapsto \overline{E}\\
    \Hom(E,X)\ni V&\mapsto \overline{V}\in \Hom(\overline{E},\overline{X})
\end{align*}
gives rise to a unitary tensor functor such that $E\otimes_A\cH = \overline{E}\otimes_{\Phi(A)''}\cH$.
\end{lemma}

\begin{proof}
Let $E,X\in \Cor^{(\cH,\Phi)}(A)$ and set $M\coloneqq\Phi(A)''$. It suffices to show that there is a natural coherent unitary isomorphism $\overline{E}\otimes_M\overline{X}\rightarrow \overline{E\otimes_AX}$. Consider the linear mapping defined on elementary tensors by
\begin{align*}
\phi\colon E\otimes_AX&\rightarrow \overline{E}\otimes_M \overline{X}\\
\xi\otimes \eta&\mapsto T_{\xi}\otimes T_\eta
\end{align*}
for $\xi\in E$, $\eta\in X$. Note that this is everywhere defined as $E$ and $X$ are finite rank and so every element of $E\otimes_A X$ is a finite sum of elementary tensors. Denote by $\fT\colon E\otimes_A X\rightarrow \cB(\cH,E\otimes_A X\otimes_A\cH)$ the map $\fT_\zeta(v)=\zeta\otimes v$ for $v\in \cH$ and $\zeta\in E\otimes_A X$. By computing the relevant norms, it is immediate that $\ker(\phi)= \ker(\fT)$. Thus we get an injective linear map $\psi\colon\im(\fT)\rightarrow \overline{E}\otimes_M\overline{X}$ defined by $\psi(\fT_{\xi\otimes \eta})=T_{\xi}\otimes T_\eta$ for $\xi\in E$ and $\eta\in X$. Denote by $s_E\in \cL(E,A^{\oplus n})$ for some $n\in\mathbb{N}$ an isometry which induces an element $\overline{s_E}\in \cL(\overline{E},\overline{A^{\oplus n}})=\cL(\overline{E},M^{\oplus n})$. We have the following commuting diagram
\[
\begin{tikzcd}
    \cB(\cH,E\otimes_A X\otimes_A\cH)\arrow[r,"\overline{s_E\otimes\id_X}"]& \cB(\cH,X^{\oplus n}\otimes_A \cH)\\
    &\overline{X}^{\oplus n}\ar[u]\\
    \im(\fT)\ar[uu]\ar[r,"\psi"]&\overline{E}\otimes_M\overline{X}\ar[u,"\overline{s_E}\otimes \id_{\overline{X}}",swap].
\end{tikzcd}
\]
As the image of $\overline{E}\otimes_M\overline{X}$ in $\cB(\cH,X^{\oplus n}\otimes_A \cH)$ under $\overline{s_E}\otimes \id_{\overline{X}}$ is already closed in the strong operator topology, and $\overline{s_E\otimes \id_X}$ is strong-to-strong continuous, we have that the image of the strong closure of $\im(\fT)$ under $\overline{s_E\otimes\id_X}$ is contained in the image of $\overline{E}\otimes_M\overline{X}$ under $\overline{s_E}\otimes \id_{\overline{X}}$. As both of these maps are unitary isomorphisms onto their image, this implies that \[(\overline{s_E}\otimes \id_{\overline{X}})^{-1}(\overline{s_E\otimes \id_X}|_{\overline{\im(\fT)}})\] is a unitary $M$-bilinear extension of $\psi$. Thus $\psi$ passes to a unitary isomorphism $\psi\colon \overline{E\otimes_A X}\rightarrow \overline{E}\otimes_M\overline{X}$.
It is straightforward from the construction that $\psi$ is coherent. 

For the final claim, as $E$ is of finite rank let $\xi_i\in \cL(A,E)$ for $1\leq i \leq n$ such that $\sum_{i}\xi_i\xi_i^*=\id_E$. Then $\overline{\xi}_i\in \cL(M,\overline{E})$ also satisfies $\sum_i\overline{\xi}_i\overline{\xi}_i^*=\id_{\overline{E}}$. Consider the isometric linear map
\begin{align*}
\rho\colon E\otimes_A\cH&\rightarrow \overline{E}\otimes_M \cH\\
\xi\otimes v&\mapsto T_\xi \otimes v.
\end{align*}
Note that for any approximate unit $e_\lambda\in A$, $\xi\in \cL(A,E)$ and $v\in \cH$ we have that $\lim_\lambda \xi(e_\lambda)\otimes v$ exists. We simply call this limit $\xi\otimes v$. Also note that by definition $\lim_\lambda T_{\xi(e_{\lambda})}(v)=(\slim_\lambda\overline{\xi}(e_{\lambda}))(v)=\overline{\xi}(1)(v)$. Thus $\rho(\xi_i\otimes v)=\overline{\xi_i}(1)\otimes v$ for all $1\leq i \leq n$. As the later elements span $\overline{E}\otimes_M \cH$, it follows that $\rho$ is surjective.
\end{proof}

Let $(A,\alpha,\fu)$ be a $\cC$-C$^*$-algebra such that $\alpha(\pi)$ is of finite rank and $\alpha(\pi)\otimes_A(\cH,\Phi)\prec (\cH,\Phi)$ for all $\pi \in \cC$. Then $\alpha$ falls into $\Cor^{(\cH,\Phi)}(A)$. Thus, by postcomposing with the functor of Lemma \ref{lem_qeq_rep_W*} we get an action $(\overline{\alpha},\overline{\fu})$ on $\Phi(A)''$ with 
\[
\overline{\alpha}(\pi)\coloneqq \overline{\alpha(\pi)}.
\]
Observe that the map $\xi\in \alpha(\pi)\mapsto T_\xi\in \overline{\alpha}(\pi)$ gives a $\cC$-cocycle morphism from $(A,\alpha,\fu)$ to $(\Phi(A)'',\overline{\alpha},\overline{\fu})$ which is a $\cC$-cocycle embedding whenever $\Phi$ is faithful.
\begin{cor}\label{cor_qeq_rep}
	Let $(A,\alpha,\fu)$ be a $\cC$-C$^*$-algebra. 
	A nondegenerate $*$-represen-~tation $(\cH,\Phi)$ of $A$ satisfies $\alpha(\pi)\otimes_A(\cH,\Phi)\prec (\cH,\Phi)$ for all $0\neq \pi\in \cC$ if and only $\alpha(\pi)\otimes_A(\cH,\Phi)$ is quasiequivalent to $(\cH,\Phi)$  for all $0\neq\pi\in\cC$. 
\end{cor}
\begin{proof}
	The if part is clear. The only if part follows as $\overline{\alpha}(\pi)$ is dualisable and thus, as a consequence of \cite[Corollary 2.28]{KWP04}, the left action of $\Phi(A)''$ on $\overline{\alpha}(\pi)$ is injective. Note that by construction, the left action of $\Phi(A)''$ on $\overline{\alpha}(\pi)$ factors through the normal $*$-homomorphism $h_{\alpha(\pi)}\colon \Phi(A)''\to \cB(\alpha(\pi)\otimes_A\cH)$ with image $(\alpha_\pi(A)\otimes \id_\cH)''\subset \cB(\alpha(\pi)\otimes_A \cH)$. Thus $h_{\alpha(\pi)}\colon \Phi(A)''\rightarrow (\alpha_\pi(A)\otimes \id_\cH)''$ is injective and hence a normal $*$-isomorphism such that $h_{\alpha(\pi)}\Phi(a)=\alpha_\pi(a)\otimes \id_{\cH}$ for all $a\in A$.
\end{proof}
Let $(A,\alpha,\fu)$ be a $\cC$-C$^*$-algebra. We say that a nondegenerate $*$-representation $(\cH,\Phi)$ of $A$ is \emph{$\alpha$-quasiequivalent} if $\alpha(\pi)\otimes_A(\cH,\Phi)\prec (\cH,\Phi)$ for all $\pi \in \cC$. This terminology is justified by the preceeding corollary. We have the following standard examples of $\alpha$-quasiequivalent $*$-representations.
\begin{example}\label{eg_qeq_normal}
Any faithful, unital, normal $*$-representation of $A^{**}$ restricts to a faithful $\alpha$-quasiequivalent $*$-representation of $A$ by the universality of $A^{**}$ (see \cite[Section 4]{BROZ}). Thus the universal $*$-representation of $A$ is always $\alpha$-quasiequivalent. In particular, if $\alpha(\pi)$ is of finite rank for every $\pi\in\cC$, then the $\cC$-action $(\alpha,\fu)$ extends to a $\cC$-action on $A^{**}$ by Lemma~\ref{lem_qeq_rep_W*}.
Moreover, if the $\cC$-action $(\alpha,\fu)$ is by endomorphisms, then each $\overline{\alpha}_\pi$ is an endomorphism and it coincides with the canonical extension of the endomorphism $\alpha_\pi$ to $A^{**}$, denoted by $\alpha^{**}_\pi$.
\end{example}

\begin{example}
For any faithful $*$-representation $(\cH_0,\Phi_0)$ of $A$, the induced nondegenerate $*$-representation on $\cH\coloneqq \bigoplus_{\pi\in\Irr(\cC),n\in\bN}\alpha(\pi)\otimes_A\cH_0$ is faithful and $\alpha$-quasiequivalent as a consequence of Corollary \ref{cor_qeq_rep}. Indeed, the $(A,A)$-correspondences $\alpha(\tau)\otimes \bigoplus_{\pi\in \Irr(\cC),n\in \bN}\alpha(\pi)$ for $0\neq \tau\in \cC$ and $\bigoplus_{\pi\in \Irr(\cC),n\in \bN}\alpha(\pi)$ are unitarily equivalent by using the fusion rules in $\cC$. In particular, whenever $A$ is separable and $\Irr(\cC)$ is countable, there is a faithful $\alpha$-quasiequivalent $*$-representation of $A$ on some separable Hilbert space. 
\end{example}

\begin{example}
Suppose $A=M$ is an infinite dimensional von Neumann algebra. 
Then, it follows that a unital, faithful, normal $*$-representation $(\cH,\Phi)$ of $M$ is always $\alpha$-quasiequivalent 
as both $(\cdot)\otimes\id_\cH\colon \cK(\alpha(\pi)) \to \cB(\alpha(\pi)\otimes_\Phi\cH)$ and $\alpha_\pi\colon M\to \cK(\alpha(\pi))$ are normal for any $\pi\in\cC$ by Lemma~\ref{lem_automatic_normal} \ref{item_lem_automatic_normal_2} and \ref{item_lem_automatic_normal_4}. 
However, not all faithful $\alpha$-quasiequivalent $*$-representation of $M$ are normal. For example, consider the restriction of any faithful, unital, normal $*$-representation of $M^{**}$ that is not normal when restricted to $M$. Such a representation exists as the inclusion of $M$ into $M^{**}$ is strict.
\end{example}

We end this section by showing that the amplified QAP for an action on a C$^*$-algebra is equivalent to an Exel--Ng type approximation property in the weak topology.
Recall that combining Lemma~\ref{lem_qeq_rep_W*} and Example~\ref{eg_qeq_normal}, any $\cC$-action of finite rank $(\alpha,\fu)$ on a C$^*$-algebra $A$ extends to a $\cC$-action $(\overline{\alpha},\overline{\fu})$ on $A^{**}$.

\begin{lemma}\label{lem_weakExelNg_aQAP}
	Let $(A,\alpha,\fu)$ be a $\cC$-C$^*$-algebra such that $\alpha(\pi)$ is of finite rank for any $\pi\in\Irr(\cC)$.
    Then, the following are equivalent. 
    \begin{enumerate}[leftmargin=*,label=(\roman*)]
		\item\label{item_lem_weakExelNg_aQAP_1}
		There is a uniformly bounded net $(\widetilde{\xi}_i)_{i\in I}$ in $\ell^2_{\overline{\alpha}}(\cC)$ such that for all $\pi\in\Irr(\cC)$, $\eta\in\alpha(\pi)$, $v\in\cH$, and $w\in\overline{\alpha}(\pi)\otimes_{A^{**}}\cH$, we have $\bra w, T_{\widetilde{\xi}_i}^* \bU^{\overline{\alpha},\infty}_\pi (\eta\otimes \widetilde{\xi}_i) \otimes v \ket \xto{i\in I} \bra w, \eta\otimes v\ket$. 
		\item\label{item_lem_weakExelNg_aQAP_2}
		$(\alpha,\fu)$ has the amplified QAP. 
	\end{enumerate}
\end{lemma}

\begin{proof}
	Clearly, \ref{item_lem_weakExelNg_aQAP_2} implies \ref{item_lem_weakExelNg_aQAP_1} by simply sending a net $(\xi_i)_{i\in I}$ which witnesses the amplified QAP for $(\alpha,\fu)$ through the canonical $\cC$-cocycle embedding $(A,\alpha,\fu)\to (A^{**},\overline{\alpha},\overline{\fu})$.
    We now show the converse. Throughout this proof, we let $Q(\xi)\coloneqq\bra\xi,\xi\ket$ for $\xi$ an element of a Hilbert module. 
	
	Let $(\widetilde{\xi}_i)_i$ be a bounded net as in \ref{item_lem_weakExelNg_aQAP_1} and set $r\coloneqq \sup_{i\in I}\|\widetilde{\xi}_i\| <\infty$. 
	Let $n\in\mathbb{N}$, $\{\pi_1,\ldots,\pi_n\}\subset\Irr(\cC)$, $a_k\in A$ and $\eta_k\in\alpha(\pi_k)$ for $1\leq k\leq n$. 
	Then, we claim that the weak closure of the bounded convex set 
	\begin{align*}
		C\coloneqq{}&
		\mathrm{conv}
		\Big\{ \big( a_k^* a_k - Q(a_k\xi) , Q(\bU_{\pi_k}^{\alpha,\infty} (\eta_k \otimes \xi) - \xi \otimes \eta_k) \big)_k \ \Big|\ \xi \in \ell^2_\alpha(\cC), \|\xi\|\leq r \Big\} \\
		& \subset 
		(A\oplus A)^{\oplus n}, 
	\end{align*}contains $0$.

Let $\pi\in\Irr(\cC)$, $\eta\in\alpha(\pi)$, $v\in\cH$, and $w\in\alpha(\pi)\otimes_A\cH$ be contractions, and $0<\varepsilon<1$.
By assumption, there exists $i\in I$ such that 
\begin{equation}\label{eq: Kapl}
\|\bra w, (T_{\widetilde{\xi}_i}^* \bU^{\overline{\alpha},\infty}_\pi (\eta\otimes \widetilde{\xi}_i)-\eta) \otimes v \ket\|<\varepsilon.
\end{equation}
Following the construction above Lemma~\ref{lem_qeq_rep_W*}, we view $\ell^2_\alpha(\cC)\subset \ell_{\overline\alpha}^2(\cC)$ via the assignment $\xi\mapsto T_\xi$.
Then, by Kaplansky's density theorem, for each $i\in I$, there exists a bounded net $(x_{i,j})_j\subset \ell_\alpha^2(\cC)$ such that $x_{i,j}\xto{j}\tilde{\xi}_i$ in the strong topology.
Therefore, there exists $\xi_i\in \ell_\alpha^2(\cC)$ such that $\|\xi_i\|\leq r$,
\[\|(\xi_i-\widetilde{\xi}_i)\otimes v\|<\varepsilon\]and using Corollary \ref{cor_qeq_rep}
\begin{equation}\label{eq: Kapl1}
\|T_{\xi_i}w-T_{\widetilde\xi_i}w\|<\varepsilon.
\end{equation}
Since $\bU_\pi^{\overline\alpha,\infty}$ is a unitary, we also get that
\begin{equation}\label{eq: Kapl2}
\|\bU_\pi^{\overline\alpha,\infty}(\eta\otimes \xi_i)\otimes v-\bU_\pi^{\overline\alpha,\infty}(\eta\otimes \widetilde\xi_i)\otimes v\|<\varepsilon.
\end{equation}
Therefore, using that $\bU_\pi^{\overline\alpha,\infty}(\eta\otimes \xi_i)=\bU_\pi^{\alpha,\infty}(\eta\otimes \xi_i)$, we get that 
\begin{align*}
&\|\bra w, (T_{\xi_i}^* \bU^{\alpha,\infty}_\pi (\eta\otimes \xi_i)-\eta) \otimes v \ket\|\\
&\quad \  =\|\bra T_{\xi_i}w, \bU^{\alpha,\infty}_\pi (\eta\otimes \xi_i)\otimes v\ket-\bra w, \eta\otimes v\ket\|\\
&\quad \  \leq \|\bra T_{\xi_i}w-T_{\widetilde\xi_i}w, \bU^{\alpha,\infty}_\pi (\eta\otimes \xi_i)\otimes v\ket\|\\
&\quad \quad +\|\bra T_{\widetilde\xi_i}w, \bU^{\alpha,\infty}_\pi (\eta\otimes \xi_i)\otimes v\ket-\bra w, \eta\otimes v\ket\|\\
& \quad \stackrel{\eqref{eq: Kapl1}}{\leq} r\varepsilon +\|\bra T_{\widetilde\xi_i}w, \bU_\pi^{\overline\alpha,\infty}(\eta\otimes \xi_i)\otimes v-\bU_\pi^{\overline\alpha,\infty}(\eta\otimes \widetilde\xi_i)\otimes v\ket\|\\
&\quad \quad +\|\bra w, (T_{\widetilde{\xi}_i}^* \bU^{\overline{\alpha},\infty}_\pi (\eta\otimes \widetilde{\xi}_i)-\eta) \otimes v \ket\|\\
&\stackrel{\eqref{eq: Kapl},\eqref{eq: Kapl2}}{\leq} (2r+1)\varepsilon.
\end{align*}

We thus get that there exists a bounded net $(\xi_j)_{j\in J}\subset \ell_\alpha^2(\cC)$ such that 
\begin{equation}\label{eq: WeakExelNgCStar}
\bra w, T_{\xi_j}^* \bU^{\alpha,\infty}_\pi (\eta\otimes \xi_j) \otimes v \ket \xto{j\in J} \bra w, \eta\otimes v\ket,
\end{equation}for any $\pi\in\Irr(\cC)$, $\eta\in\alpha(\pi)$, $v\in\cH$, and $w\in\alpha(\pi)\otimes_A\cH$.
For $\pi=1_\cC$, $a\in A$, and $v,w\in\cH$, we then get that \[\bra w, \bra\xi_j,a^*a\xi_j\ket v\ket\xto{j} \bra w,a^*a v\ket.\]
Since the linear span of vector functionals is norm-dense in $\cB(\cH)_*$ and the net $\xi_j$ is bounded, we then get that
\begin{equation}\label{eq: YetAnotherOne}
\bra \xi_j, a^*a\xi_j\ket \xto{j} a^*a, \ \text{weakly}.
\end{equation}

Let $(e_l)_l$ be an approximate unit for $A$ and consider the net $\zeta_{j,l}=e_l^{1/2}\xi_j$.
Using \eqref{eq: WeakExelNgCStar}, the same argument as in the proof in Lemma~\ref{def_ExelNg_QAP}~\ref{def_ExelNg_QAP_1}$\implies$\ref{def_ExelNg_QAP_3} then shows that
\begin{equation}\label{eq: WeakExelNgCStar1}
\lim_l\lim_j\bra w, T_{\zeta_{j,l}}^* \bU^{\alpha,\infty}_\pi (\eta\otimes \zeta_{j,l}) \otimes v \ket = \bra w, \eta\otimes v\ket,
\end{equation}for any $\pi\in\Irr(\cC)$, $\eta\in\alpha(\pi)$, $v\in\cH$, and $w\in\alpha(\pi)\otimes_A\cH$.
By \eqref{eq: YetAnotherOne}, we also get that 
\begin{equation}\label{eq: HahnBanach1}
\lim_l\lim_j\bra \zeta_{j,l},a^*a\zeta_{j,l}\ket = a^*a , \ \text{weakly}. 
\end{equation}
In particular, we get the weak convergence 
\begin{equation*}
\lim_{l}\lim_{j} \bra \zeta_{j,l}, a_k^*a_k\zeta_{j,l}\ket - a_k^*a_k =0.
\end{equation*}
This implies that for any $1\leq k\leq n$, \[\lim_l\lim_j a_k^* a_k - Q(a_k\zeta_{j,l}))_{j,l}=0, \ \text{weakly}.\] 

We will show that \[\lim_l\lim_j Q(\bU_{\pi_k}^{\alpha,\infty} (\eta_k \otimes \zeta_{j,l}) - \zeta_{j,l} \otimes \eta_k)=0, \ \text{weakly}.\]
First, by \eqref{eq: HahnBanach1}, we get the weak convergence
\begin{equation}\label{eq: HahnBanach2}
\lim_{l}\lim_jQ(\bU_{\pi_k}^{\alpha,\infty} (\eta_k \otimes \zeta_{j,l})) - Q(\eta_k) =\lim_{l}\lim_j \bra \zeta_{j,l} , Q(\eta_k) \zeta_{j,l}\ket - Q(\eta_k)=0.
\end{equation}
Then, we obtain the weak limit
\begin{align}
&\lim_{l}\lim_j Q( \zeta_{j,l}\otimes\eta_k) - Q(\eta_k) =\lim_{l}\lim_j \bra \eta_k, \bra \zeta_{j,l}, \zeta_{j,l} \ket \eta_k-\eta_k \ket \label{eq: HahnBanach3}\\
&= \lim_{l}\lim_j\bra \eta_k, \bra \xi_j,e_l\xi_j\ket \eta_k-\eta_k\ket \stackrel{\eqref{eq: YetAnotherOne}}{=} \lim_l \bra \eta_k, e_l\eta_k-\eta_k\ket = 0.\notag
\end{align}
Using again that it is enough to check weak convergence on vector functionals, applying \eqref{eq: WeakExelNgCStar1}, we also get the weak limit
\begin{align}\label{eq: HahnBanach4}
&\lim_{l}\lim_j Q(\eta_k) - \bra \zeta_{j,l} \otimes \eta_k, \bU_{\pi_k}^{\alpha,\infty} (\eta_k\otimes \zeta_{j,l}) \ket \\\notag
&\ = \lim_{l}\lim_j
\bra \eta_k, \eta_k - T_{\zeta_{j,l}}^* \bU_{\pi_k}^{\alpha,\infty} (\eta_k\otimes \zeta_{j,l}) \ket = 0.
\end{align}
Taking the adjoint of \eqref{eq: HahnBanach4}, we also have that
\begin{equation}\label{eq: HahnBanach5}
\lim_{l}\lim_j Q(\eta_k) - \bra \bU_{\pi_k}^{\alpha,\infty} (\eta_k\otimes \zeta_{j,l}), \zeta_{j,l} \otimes \eta_k \ket = 0 \ \text{weakly}.   
\end{equation}
Hence, expanding $Q(\bU_{\pi_k}^{\alpha,\infty} (\eta_k \otimes \zeta_{j,l}) - \zeta_{j,l} \otimes \eta_k)$, we can use \eqref{eq: HahnBanach2}, \eqref{eq: HahnBanach3}, \eqref{eq: HahnBanach4}, and \eqref{eq: HahnBanach5} to conclude that
\begin{equation}\label{eq: HahnBanach6}
\lim_{l}\lim_j Q(\bU_{\pi_k}^{\alpha,\infty} (\eta_k \otimes \zeta_{j,l}) - \zeta_{j,l}\otimes \eta_k) = 0 \ \text{weakly}.
\end{equation}
Thus, the weak closure of $C$ contains $0$. 
	
	Since $C$ is convex, an application of the Hahn--Banach separation theorem shows that the norm closure of $C$ coincides with its weak closure.
	Thus, the norm closure of $C$ contains $0$, which implies that for any $\varepsilon>0$, there exist $\lambda_1,\ldots,\lambda_m\in[0,1]$ with $\sum_i\lambda_i=1$ and $\zeta_1,\ldots,\zeta_m\in \ell^2_\alpha(\cC)$ such that 
	\begin{equation}\label{eq: WQAP1}
		\| a_k^*a_k - \sum_{i=1}^{m} \lambda_i Q(a_k\zeta_i) \|<\varepsilon
	\end{equation}and 
	\begin{equation}\label{eq: WQAP2}
		\| \sum_{i=1}^{m} \lambda_i Q(\bU_{\pi_k}^{\alpha,\infty} (\eta_k \otimes \zeta_i) - \zeta_i \otimes \eta_k) \| <\varepsilon
	\end{equation}for all $k=1,\ldots,n$.
	
	Consider \[\xi \coloneqq (\lambda_i^{1/2}\zeta_i)_{1\leq i\leq m} \in (\ell^2_\alpha(\Irr(\cC))^{\oplus\infty})^{\oplus m}\cong \ell^2_\alpha(\Irr(\cC))^{\oplus\infty} =\ell^2_\alpha(\cC),\]where we identify $(\ell^2_\alpha(\Irr(\cC))^{\oplus\infty})^{\oplus m}$ and $\ell^2_\alpha(\Irr(\cC))^{\oplus\infty}$ via an arbitrary bijection $\coprod_{i=1}^m\bN\cong \bN$. 
	First note that $\|\xi\|\leq r$ and since $\sum_{i=1}^m\lambda_i=1$, we have that
	\begin{align*}
		&
		\| a_k^* a_k - \bra\xi, a_k^*a_k \xi\ket \|
		= 
		\| \sum_{i=1}^{m} \lambda_i (a_k^*a_k -\bra\zeta_i,a_k^*a_k\zeta_i\ket ) \| \\ &= \| a_k^*a_k-\sum_{i=1}^m\lambda_i\bra\zeta_i,a_k^*a_k\zeta_i\ket \|\stackrel{\eqref{eq: WQAP1}}{<} \varepsilon. 
	\end{align*}Moreover, we also get that
	\begin{align*}
		&\|\bU_{\pi_k}^{\alpha,\infty} (\eta_k \otimes \xi) - \xi \otimes \eta_k\| = \| Q(\bU_{\pi_k}^{\alpha,\infty} (\eta_k \otimes \xi) - \xi \otimes \eta_k) \|^{1/2}\\
		&= \| \sum_{i=1}^{m} \lambda_i Q(\bU_{\pi_k}^{\alpha,\infty} (\eta_k \otimes \zeta_i) - \zeta_i \otimes \eta_k) \|^{1/2}\stackrel{\eqref{eq: WQAP2}}{\leq} 
		\varepsilon^{1/2}.
	\end{align*}
	Therefore, we obtain a bounded net $(\xi_i)_{i\in \tilde{I}}$ in $\ell^2_\alpha(\cC)$ such that  
	$\|\bra \xi_i, a^*a\xi_i\ket -a^*a\| \xto{{i\in \tilde{I}}} 0$, and $\| \bU^{\alpha,\infty}_\pi (\eta\otimes \xi_i) - \xi_i \otimes \eta \| \xto{{i\in \tilde{I}}} 0$ for all $a\in A$, $\pi\in\Irr(\cC)$, and $\eta\in\alpha(\pi)$. 
	In particular, an application of Cohen's factorisation yields that the condition appearing in Lemma~\ref{def_ExelNg_AmplQAP}~\ref{def_ExelNg_AmplQAP_2} holds.
    Thus, $(\alpha,\fu)$ has the amplified QAP.
\end{proof}

\section{Group actions, Fell bundles, and anomalous actions}\label{sect: Groups}
In this section, we will recast the (amplified) QAP in the setting of group actions, Fell bundles, and anomalous actions by considering actions of the tensor category $\Hilb_{\Gamma,\omega}$. 
\subsection{QAP for group actions.}
Amenability for actions of discrete groups on C$^*$-algebras was introduced by Anantharaman--Delaroche in \cite{AnantDelar87}. In this section, we recall two characterisations of amenability that motivate our definitions in Section \ref{sect: Amenable}. We direct the reader to \cite{OZSU21} for an overview on amenability of group actions.

Let $(A,\alpha)$ be an action of a discrete group $\Gamma$. Let $C_c(\Gamma,A)$ be the (algebraic) $A$-bimodule of compactly supported $A$-valued $\Gamma$-functions under the $A$-actions
\[
(a\xi)(g)=a\xi(g),\quad (\xi a)(g)=\xi(g)a.
\]
We can define an $A$-valued pre inner product on $C_c(\Gamma,A)$ by
\[
\langle \xi,\eta\rangle=\sum_{g\in \Gamma}\xi(g)^*\eta(g)
\]
for $\xi,\eta\in C_c(\Gamma,A)$. The Hilbert $A$-module resulting from the completion of $C_c(\Gamma,A)$ with respect to the norm $\lVert \xi\rVert=\lVert\langle \xi,\xi\rangle\rVert^{1/2}$ is often denoted by $L^2(\Gamma,A)$. Moreover, letting
\[
\widetilde{\alpha}_g(\xi)(h)=\alpha_g(\xi(g^{-1}h))
\]
equips $L^2(\Gamma,A)$ with the structure of a $\Gamma$-$(\alpha,\alpha)$-correspondence in the sense of Definition \ref{defn: EquivCorr}.
\begin{defn}{(\cite[Definition 4.4]{Exel} see also \cite[Definition 3.27]{BuEchtWil24})}
    Let $(A,\alpha)$ be an action of a discrete group $\Gamma$. Then $(A,\alpha)$ is said to have the \emph{Exel--Ng approximation property} if there exists a bounded net $(\xi_i)_{i\in I}\in L^2(\Gamma,A)$ such that
    \[
    \langle\xi_i,a\widetilde{\alpha}_g(\xi_i)\rangle\xrightarrow{i\in I} a
    \]
    for all $a\in A$ and $g\in \Gamma$.
\end{defn}
\begin{rmk}
    By the density of $C_c(\Gamma,A)$ in $L^2(\Gamma,A)$, the Exel--Ng approximation property for $(\alpha,\fu)$ is equivalent to the existence of a  net $(\xi_i)_{i\in I}\in C_c(\Gamma,A)$ that is bounded in the norm of $L^2(\Gamma,A)$ such that
    \[
    \sum_{h\in \Gamma}\xi_i(h)^*a\alpha_g(\xi_i(g^{-1}h))\xrightarrow{i\in I} a
    \]
    for all $a\in A$ and $g\in \Gamma$.
\end{rmk}
The Exel--Ng approximation property is equivalent to the quasicentral approximation property introduced in \cite{BuEchtWil20}.
\begin{defn}
    Let $(A,\alpha)$ be an action of a discrete group $\Gamma$. Then $(A,\alpha)$ is said to have the \emph{quasicentral approximation property (QAP)} if there exists a net $(\xi_i)_{i\in I}\in L^2(\Gamma,A)$ satisfying 
    \begin{enumerate}[leftmargin=*,label=(\roman*)]
        \item $\lVert \xi_i\rVert\leq 1$,
        \item $\lim_{i\in I} \lVert a\xi_i-\xi_ia\rVert=0$,
        \item $\lim_{i\in I}\langle \xi_i,\widetilde{\alpha}_g(\xi_i)\rangle a=a$,
    \end{enumerate}
    for all $g\in \Gamma$, $a\in A$.
\end{defn}
We will simply say that $(A,\alpha)$ is \emph{amenable} if it has the Exel--Ng approximation property or equivalently if it has the QAP.

\subsection{QAP for $\Hilb_{\Gamma,\omega}$-actions}
Throughout this section, we fix a countable discrete group $\Gamma$ and a normalised $3$-cocycle $\omega\in Z^3(\Gamma,\bT)$. Recall that if $\alpha,\beta$ are automorphisms of a C$^*$-algebra $A$, then we have a canonical isomorphism of $(A,A)$-correspondences
\begin{align*}
   (A,\alpha)\otimes_A(A,\beta)&\cong(A,\beta\alpha)\\
    a\otimes b&\mapsto\beta(a)b.
\end{align*}

Moreover, any unitary element $T\in \Hom((A,\alpha),(A,\beta))$ is given by a unitary $u\in \cU(\cM(A))$ such that $T(a)=ua$ and $\Ad(u)\alpha=\beta$.

Let $(\alpha,\fu)\colon\Hilb_{\Gamma,\omega}\curvearrowright A$ be an action by automorphisms, i.e.\ for each $g\in \Gamma$ there is an automorphism $\alpha_g$ of $A$ such that $\alpha(\bC_g)=(A,\alpha_g)$.
Throughout this section, we will simply denote $\alpha(\bC_g)$ by $\alpha(g)$.
Then it follows from the previous paragraph that there exist unitaries $u_{g,h}\in \cU(\cM(A))$ such that
\begin{align*}
\fu_{g,h}\colon\alpha(g)\otimes_A \alpha(h)&\rightarrow \alpha(gh)\\
a\otimes b&\mapsto u_{g,h}\alpha_h(a)b
\end{align*}
and
\begin{equation}\label{eqn:intertwianom}
\Ad(u_{g,h})\alpha_h\alpha_g=\alpha_{gh}.
\end{equation}
Moreover, the pentagon diagram for $\fu$ coincides with the condition that
\begin{equation}\label{eqn:cocycleanom}
\omega_{g,h,k}u_{gh,k}\alpha_k(u_{g,h})=u_{g,hk}u_{h,k}
\end{equation}
for all $g,h,k\in \Gamma$. Such a pair $(\alpha,u)$ is called an \emph{anomalous (right) action} of $\Gamma$ in $A$ (see e.g.\ \cite{JO21}).
Before we proceed, recall the following well-known argument about existence of approximately invariant approximate units (\cite[Lemma 1.4]{KA88} see also \cite[Lemma 2.12]{OZSU21}).

\begin{lemma}\label{lem:invariantunit}
Let $(\alpha,\fu)\colon\Hilb_{\Gamma,\omega}\curvearrowright A$ be an action by automorphisms with associated anomalous action $(\alpha,u)$.
Then there exists an approximate unit $(e_i)_{i\in I}$ of $A$ such that $\lim_{i\in I}\|\alpha_g(e_i)-e_i\|=0$ for any $g\in \Gamma$.
\end{lemma}

\begin{proof}
Let $(f_j)_{j\in J}$ be an approximate unit for $A$.
Since $\alpha_g$ is an automorphism for each $g\in \Gamma$, we have that $\alpha_g(f_j)-f_j\to 0$ weakly for any $g\in \Gamma$.
Let \[C=\mathrm{conv}\{f_j\mid j\in J\}.\]
Then, $0$ is in weak closure of $(\alpha_g-\id)(C)$ for each $g\in \Gamma$, so by the Hahn--Banach theorem, $0$ is in the norm closure as well, i.e.\ there exists an approximate unit $(e_i)_{i\in I}$ for $A$ such that $\lim_{i\in I}\|\alpha_g(e_i)-e_i\|=0$ for any $g\in \Gamma$.
\end{proof}

In the setting of $\Hilb_{\Gamma,\omega}$-actions, we can show that the QAP and amplified QAP coincide.
 
    \begin{lemma}\label{lem:QAPampQAPgroups}
        Let $\Gamma$ be a discrete group and $\omega\in Z^3(\Gamma,\bT)$. Then an action $(\alpha,\fu)\colon\Hilb_{\Gamma,\omega}\curvearrowright A$ has the amplified QAP if and only if it has the QAP.
    \end{lemma}
    \begin{proof}
        Since the QAP implies the amplified QAP by definition, we only need to show the only if direction.
        The argument is essentially contained in \cite[Claim on ($\bigstar$)\ pg. 92]{OZSU21}).
        We sketch the argument for the convenience of the reader.
        Suppose that $(\xi_i)_{i\in I}$ is a contractive net in $\bigoplus_{g\in\Gamma,n\in\bN}^{\alg}\alpha(g)\otimes_A\alpha(g^{-1})$ which witnesses the amplified QAP of the $\Hilb_{\Gamma,\omega}$-action $(\alpha,\fu)$ on $A$.
        If $\Gamma$ is finite, then $(\alpha,\fu)$ has the QAP by Example~\ref{eg_QAP_fusion}.
        Therefore, we assume that $\Gamma$ is infinite. 
		Then, for all $\varepsilon>0$, $k\in\bN$, $g_j\in\Gamma$ and $\eta_j\in \alpha(g_j)$ for $j=1,\ldots,k$, there is $i\in I$ such that $\| T_{\xi_i}^* \bU_{g_j}^{\infty}(\eta_j \otimes \xi_i)-\eta_j\| < \varepsilon$ for all $j=1,\ldots,k$. We put $g_0\coloneqq 1_\Gamma$. 
		Then, by recalling the convention of $\xi(\pi,n)$ introduced right before Remark~\ref{rmk_Cmor_ell2U}, there is a map \[f\colon \{ n\in\bN \mid \xi_i(h,n)\neq 0, \ \text{for some}\ h\in \Gamma \}\to \Gamma\] such that for all $m,n\in\Dom(f)\subset\bN$ with $m\neq n$, the sets 
		\begin{align*}
			&
			\{ g_j h f(m) \mid \xi_i(h,m)\neq 0, j=0,\ldots,k \}  
		\end{align*} and \[\{ g_j h f(n) \mid \xi_i(h,n)\neq 0, j=0,\ldots,k \} \] have empty intersection.
        
		We let $\xi_i' \in \bigoplus_{g\in\Gamma}^{\mathrm{alg}}\alpha(g)\otimes_A\alpha(g^{-1})$ be the contractive element such that 
        \[
        \xi_i'(g)=
        \begin{cases}
        (\fu_{h,f(n)}\otimes\fu_{f(n)^{-1},h^{-1}})(\id_{h}^\alpha\otimes\overline{R}^\alpha_{f(n)}\otimes\id_{h^{-1}}^\alpha)\xi_i(h,n) &\text{if $g=hf(n)$},\\
            0 & \text{otherwise.}
        \end{cases}
        \]
        Note that for any $g\in\Gamma$, the pair $(h,n)\in \Gamma\times \bN$ with $g=hf(n)$ is at most unique by the choice of $f$. 
        Therefore $\xi_i'$ forms a well-defined net.
		As a consequence of our choice of the function $f$, one can check that 
		\begin{align*}
			&
			\| T_{\xi_i'}^* \bU_{g_j}(\eta_j \otimes \xi_i')-\eta_j\| \leq \| T_{\xi_i}^* \bU_{g_j}^{\infty}(\eta_j \otimes \xi_i)-\eta_j\| < \varepsilon 
		\end{align*}
		for all $j=1,\ldots,k$.
        Hence, the action $(\alpha,\fu)$ has the $\Hilb_{\Gamma,\omega}$-Exel--Ng approximation property and hence the QAP by Lemma~\ref{def_ExelNg_QAP}.
    \end{proof}

\begin{prop}\label{thm:QAPanomalous}
    Let $(\alpha,\fu)\colon\Hilb_{\Gamma,\omega}\curvearrowright A$ be an action by automorphisms with associated anomalous action $(\alpha,u)$.
    Then the following statements are equivalent.
    \begin{enumerate}[leftmargin=*, label=(\roman*)]
    \item The action $(\alpha,\fu)$ has the QAP.\label{item: QAPAnomDef}
    \item There exists a net of functions $(\xi_i)_{i\in I}\subset C_c(\Gamma,A)$ that is bounded in $L^2(\Gamma,A)$ such that
    \[
    \sum_{g\in \Gamma}\alpha_h(\xi_i(hg)^*)a\xi_i(g)\xrightarrow{i\in I} a, \ \forall \ a\in A, \ h\in\Gamma.
    \]\label{item: ExelNgAnom}
    \item There exists a net of functions $(\xi_i)_{i\in I}\subset C_c(\Gamma,A)$ that is contractive in $L^2(\Gamma,A)$ such that
    \begin{itemize}
        \item $\|[\xi_i,a]\|\xrightarrow{i\in I} 0, \ \forall \ a\in A$,
        \item $\sum_{g\in \Gamma}\xi_i(g)^*\xi_i(g)$ converges strictly to $1$, and
        \item $\sum_{g\in\Gamma}\|(\alpha_h(\xi_i(hg))-\xi_i(g))a\|^2\xrightarrow{i\in I} 0, \ \forall \ a\in A, \  h\in\Gamma$.
    \end{itemize}\label{item: QAPAnom}
    \item There exists a $\Gamma^{\op}$-equivariant conditional expectation \[E\colon L^\infty(\Gamma)\bar{\otimes}\mathcal{Z}(A^{**})\to\cZ(A^{**}),\] i.e.\ a conditional expectation such that for any $F\in L^\infty(\Gamma)\bar{\otimes}\mathcal{Z}(A^{**})$ and $g\in\Gamma$, we have \[\alpha_g^{**}(E(F))=E(\widehat{\alpha}_g(F)),\]where $\alpha_g^{**}$ is the extension of $\alpha_g$ to $A^{**}$ and $\widehat{\alpha}_g(F)(h)=\alpha^{**}_g(F(gh))$ for any $h\in\Gamma$.\label{item: CondExp}
    \end{enumerate}
\end{prop}
\begin{proof}
We will first show that conditions \ref{item: QAPAnomDef} and \ref{item: ExelNgAnom} are equivalent.
This follows from describing $\bU^\alpha_{{\bC_h},\bC_g,\bC_k}$ for $h,g,k\in \Gamma$.
First note that the conjugate equations for $\Hilb_{\Gamma,\omega}$ coincide with a choice of scalars $\overline{R}_g, R_g$ in the unit circle for $g\in \Gamma$ such that $R_g=\omega_{g,g^{-1},g}\overline{R}_g$. Without loss of generality, we may assume that $R_g=\omega_{g,g^{-1},g}$ and $\overline{R}_g=1$. We let $s\in \ONB(\bC_{hg},\bC_h\otimes \bC_g)$ be the identity map. Then it follows from the choice of solutions to the conjugate equations that, using the notation of Section \ref{subsect: EquivCorr},
\[
\overline{s}=\omega_{hg,g^{-1}h^{-1},hg}\overline{\omega_{g^{-1}h^{-1},h,g}}\omega_{g^{-1},g,g^{-1}}.
\]
Using this identity, it is a straightforward computation that for any $a,b\in A$
\begin{align*}
\bU^\alpha_{{\bC_h},\bC_g,\bC_k}(a\otimes 1_{\cM(A)}\otimes b)=&\delta_{hg,k}\omega_{hg,g^{-1}h^{-1},hg}\overline{\omega_{g^{-1}h^{-1},h,g}}\omega_{g^{-1},g,g^{-1}}\\
&(1_{\cM(A)} \otimes \alpha_{g^{-1}h^{-1}}(u_{g,h}) \otimes u_{g^{-1}h^{-1},h}^*\alpha_{g^{-1}}\alpha_g(a)b).
\end{align*}
Note also that we have a isometric bijection $\Phi\colon C_c(\Gamma,A)\rightarrow\bigoplus_{g\in \Gamma}^{\alg}\alpha(g)\otimes_A\alpha(g^{-1})$ with $\Phi(\xi)=\bigoplus_{g\in \Gamma} 1_{\cM(A)}\otimes \xi(g)$. So $(\alpha,\fu)$ has the $\Hilb_{\Gamma,\omega}$-QAP if and only if there is a net of functions $(t_i)_{i\in I}\in C_c(\Gamma,A)$ that is bounded in $L^2(\Gamma,A)$ such that
\begin{equation}\label{eq: IdentifQAP}
T^*_{\Phi(t_i)}\bU^\alpha_h(a\otimes \Phi(t_i))\xrightarrow{i\in I} a, \ \forall \ h\in \Gamma, a \in A.
\end{equation}
The left hand side above agrees with
\begin{align*}
    &\sum_{g\in \Gamma}\omega_{hg,g^{-1}h^{-1},hg}\overline{\omega_{g^{-1}h^{-1},h,g}}\omega_{g^{-1},g,g^{-1}}\alpha_h(t_i(hg)^*)\alpha_h\alpha_{g^{-1}h^{-1}}(u_{g,h})\\
    &\quad \quad u_{g^{-1}h^{-1},h}^*\alpha_{g^{-1}}\alpha_g(a)t_i(g)\\
    &= \sum_{g\in \Gamma} \omega_{hg,g^{-1}h^{-1},hg}\overline{\omega_{g^{-1}h^{-1},h,g}}\omega_{g^{-1},g,g^{-1}}\alpha_h(t_i(hg)^*)u_{g^{-1}h^{-1},h}^*\alpha_{g^{-1}}(u_{g,h})\\
    &\quad \quad \alpha_{g^{-1}}\alpha_g(a)t_i(g)\\
    &= \sum_{g\in \Gamma} \omega_{hg,g^{-1}h^{-1},hg}\overline{\omega_{g^{-1}h^{-1},h,g}}\omega_{g^{-1},g,g^{-1}}\overline{\omega_{h,g,g^{-1}}}\alpha_h(t_i(hg)^*)u_{g^{-1}h^{-1},h}^*\\
    &\quad\quad u_{hg,g^{-1}}^*u_{g,g^{-1}}\alpha_{g^{-1}}\alpha_g(a)t_i(g)\\
    &=\sum_{g\in \Gamma}\omega_{hg,g^{-1}h^{-1},hg}\overline{\omega_{g^{-1}h^{-1},h,g}}\omega_{g^{-1},g,g^{-1}}\overline{\omega_{h,g,g^{-1}}\omega_{hg,g^{-1}h^{-1},h}}\alpha_h(t_i(hg)^*)\\
    &\quad\quad \alpha_h(u_{hg,g^{-1}h^{-1}}^*)au_{g,g^{-1}}t_i(g)\\
    &=\sum_{g\in \Gamma}\omega_{hg,g^{-1},g}\omega_{g^{-1},g,g^{-1}}\overline{\omega_{h,g,g^{-1}}}\alpha_h(t_i(hg)^*u_{hg,g^{-1}h^{-1}}^*)au_{g,g^{-1}}t_i(g)\\
    &=\sum_{g\in \Gamma}\alpha_h(t_i(hg)^* u_{hg,g^{-1}h^{-1}}^*)a u_{g,g^{-1}}t_i(g),
\end{align*}
where we have used \eqref{eqn:intertwianom} in the first equality, \eqref{eqn:cocycleanom} in the second and third equalities, and the cocycle identity for $\omega$ (i.e.\ \eqref{eqn:cocycleid}) in the last two equalities. Substituting $\xi_i(g)=u_{g,g^{-1}}t_i(g)$ yields the desired equivalence.

We will now show that \ref{item: ExelNgAnom} and \ref{item: QAPAnom} are equivalent.
Since \ref{item: QAPAnom} clearly implies \ref{item: ExelNgAnom}, we will show the converse.
This follows by the same argument as in \cite[Theorem~2.13]{OZSU21}.
Let $(f_j)_{j\in J}$ be a bounded net as in \ref{item: ExelNgAnom} and $c=\sup_{j\in J}\|f_j\|^2$.
Let $K\subset \Gamma$ and $\cF\subset A$ be finite sets with the elements of $\cF$ being contractions, and $\varepsilon>0$.
By Lemma~\ref{lem:invariantunit}, we can find an approximate unit $(e_i)_{i\in I}$ for $A$ which is approximately invariant under each $\alpha_g$.
Let $i\in I$ such that 
\begin{equation}\label{eq: approxunit1}
\max\{\|e_ia-a\|, \|ae_i-a\|\}\leq\varepsilon,
\end{equation}and 
\begin{equation}\label{eq: approxunit2}
\|\alpha_h(e_i^2)-e_i^2\|+\|\alpha_h(e_i)-e_i\|\leq \min\{\varepsilon,\varepsilon/c\}, 
\end{equation}for all $a\in\cF$ and $h\in K$.
Then we let $j\in J$ such that 
\begin{equation}\label{eq: exelngcond}
\|\sum_{g\in \Gamma}\alpha_h(f_j(hg)^*)xf_j(g)- x\|\leq\varepsilon,
\end{equation}for all $x\in \{e_i^2, e_iae_i,e_ia^*ae_i\mid a\in\cF\}$ and $h\in K\cup\{1_\Gamma\}$.

As in the proof of \cite[Theorem~2.13]{OZSU21}, we let $\xi=e_if_j$.
Note that \eqref{eq: exelngcond} when $h=1_\Gamma$ and $x=e_i^2$ yields that 
\begin{equation}\label{eq: strictlimit}
\|\sum_{g\in\Gamma}\xi(g)^*\xi(g)-e_i^2\|\leq\varepsilon,
\end{equation} which on the one hand gives that $\|\xi\|\leq1+\varepsilon$ and on the other hand, it ensures that 
\[
\lVert\sum_{g\in \Gamma}\xi(g)^*\xi(g)a-a\rVert\leq 3\varepsilon
\]
Using \eqref{eq: approxunit1} and \eqref{eq: exelngcond} applied to $h=1_{\Gamma}$, the fact that $\|\xi a-a\xi\|^2\leq 8\varepsilon$ for any $a\in \cF$ follows exactly as in \cite[Theorem~2.13]{OZSU21}.
For ease of notation, for any $h\in\Gamma$, let us denote by $\widehat{\alpha}_h(\xi)$ the function given by $g\mapsto \alpha_h(\xi(hg))$.
Finally, as in \cite[Theorem~2.13]{OZSU21}, by \eqref{eq: approxunit2} and \eqref{eq: exelngcond} applied to $x=e_i^2$, we get that 
\begin{equation}\label{eq: SomeExelNgTypeThing}
\|\bra \widehat{\alpha}_h(\xi),\xi\ket-e_i^2\|\leq 2\varepsilon, \ h\in K.
\end{equation}
For ease of notation, let us write $a\approx_\varepsilon b$ if $a,b\in A$ and $\|a-b\|\leq \varepsilon$.
We then have that
\begin{align*}
&\sum_{g\in\Gamma}\|(\alpha_h(\xi(hg))-\xi(g))a\|^2\\
&= a^*\left(\sum_{g\in\Gamma}\alpha_h(\xi(hg)^*\xi(hg))+\sum_{g\in\Gamma}\xi(g)^*\xi(g)- \bra \widehat\alpha_h(\xi),\xi\ket - \bra\xi,\widehat\alpha_h(\xi)\ket\right)a\\
&\stackrel{\eqref{eq: SomeExelNgTypeThing}}{\approx_{4\varepsilon}}a^*\left(\alpha_h\left(\sum_{g\in\Gamma}\xi(hg)^*\xi(hg)\right)+\sum_{g\in\Gamma}\xi(g)^*\xi(g)- 2e_i^2\right)a\\
&\stackrel{\eqref{eq: strictlimit}}{\approx_{2\varepsilon}} a^*(\alpha_h(e_i^2)-e_i^2)a \stackrel{\eqref{eq: approxunit2}}{\approx_{\varepsilon}} 0,
\end{align*}
which finishes the proof of \ref{item: ExelNgAnom}$\implies$\ref{item: QAPAnom}.

The fact that \ref{item: QAPAnom}$\implies$\ref{item: CondExp} follows as in \cite[Theorem~3.2]{OZSU21}, so we shall only emphasise the important steps in the argument.
Indeed, for any $\xi,\eta\in C_c(\Gamma, A)$, we let \[\Theta_{\xi,\eta}\colon L^{\infty}(\Gamma)\bar{\otimes}\cZ(A^{**})\to A^{**}\] defined by \[\Theta_{\xi,\eta}(F)=\sum_{g\in\Gamma}\xi(g)^*F(g)\eta(g), \ F\in  L^{\infty}(\Gamma)\bar\otimes\cZ(A^{**}).\]
As in \cite[Theorem~3.2]{OZSU21}, this map is bounded, normal, and if we further have that $\xi=\eta$, then it is also completely positive.
Now let $(\xi_i)_{i\in I}\subset C_c(\Gamma, A)$ be a net satisfying the conditions in \ref{item: QAPAnom}, consider the net $(\Theta_{\xi_i,\xi_i})_{i\in I}$, and let $\Theta$ be a point-ultraweak cluster point of this net.
Using the approximate centrality of the net $(\xi_i)_{i\in I}$, the same argument as in \cite[Theorem~3.2]{OZSU21} yields that $\Theta$ maps into $\cZ(A^{**})$. 
Moreover, using that $\sum_{g\in \Gamma}\xi_i(g)^*\xi_i(g)$ converges strictly to $1$, we get that $\Theta\colon L^\infty(\Gamma)\bar{\otimes}\cZ(A^{**})\to \cZ(A^{**})$ is a conditional expectation.
Finally, since the net $(\xi_i)_{i\in I}$ satisfies the third bullet point in \ref{item: QAPAnom}, the same argument as in \cite[Theorem~3.2]{OZSU21} yields the $\Gamma^{\op}$-equivariance of $\Theta$.
Note indeed that when restricted to $\cZ(A^{**})$, $\alpha$ becomes a genuine action and hence the same calculation as in \cite[Theorem~3.2]{OZSU21} finishes the argument.

We will finally show that \ref{item: CondExp}$\implies$\ref{item: QAPAnomDef}.
This follows by combining \cite[Théorème~3.3]{AnantDelar87} (f)$\implies$(b) and Lemma~\ref{lem_weakExelNg_aQAP}.
Indeed, using the implication (f)$\implies$(b) in \cite[Théorème~3.3]{AnantDelar87} for the $\Gamma^\op$-action on $\cZ(A^{**})$, we get a contractive net $(f_i)_{i\in I}\subset C_c(\Gamma, \cZ(A^{**}))$ such that for any $h\in\Gamma$ we have 
\begin{equation}\label{eq: AnantDelCond}
\sum_{g\in\Gamma}\alpha_h^{**}(f_i(hg)^*)f_i(g)\to 1
\end{equation}in the ultraweak topology. Let $\cH$ be the universal $*$-representation of $A$.
Then by Lemma \ref{lem_weakExelNg_aQAP} (see also Example~\ref{eg_qeq_normal}), and the proof of the equivalence of \ref{item: QAPAnomDef} and \ref{item: ExelNgAnom}, we have that $(\alpha,\fu)$ has the amplified QAP if for all $v,w\in \cH$ and $a\in A$
\begin{equation}\label{eqn:convergenceweak}
\langle w,\sum_{g\in\Gamma}\alpha_h^{**}(f_i(hg)^*)af_i(g)v\rangle\xrightarrow{i\in I} \langle w,av\rangle.
\end{equation}
Denoting by $\theta_{w,av}=\langle w,(\cdot)av\rangle$ the normal linear functional on $A^{**}$, we note that by centrality of $f_i$, \eqref{eqn:convergenceweak} is precisely that 
$\theta_{w,av}(\sum_{g\in\Gamma}\alpha_h^{**}(f_i(hg)^*)f_i(g))\rightarrow \theta_{w,av}(1)$ for all $a\in A$ and $v,w\in \cH$, which holds as a consequence of \eqref{eq: AnantDelCond}. We thus get that $(\alpha,\fu)$ has the amplified QAP.
Hence $(\alpha,\fu)$ has the QAP by Lemma~\ref{lem:QAPampQAPgroups}.
\end{proof}

\begin{rmk}\label{rmk:QAPgroup}
A $\Gamma$-action $(A,\alpha)$ is amenable if and only if the $\Gamma^{\op}$-action $(A,\alpha^{\op})$ with $\alpha^{\op}_g=\alpha_{g^{-1}}$ is amenable. By Proposition~\ref{thm:QAPanomalous}, this holds if and only if the induced $\Hilb_\Gamma$-action on $A$ by $\alpha^{\op}$ has the QAP as a  $\Hilb_\Gamma$-action.
\end{rmk}

\begin{rmk}\label{rmk: QAPfell}
    Let $\Gamma$ be a discrete group. It is well-known that saturated Fell bundles over $\Gamma$ with unit fibre $A$ coincide with actions of $\Hilb_\Gamma$ on $A$. We claim that an action $(\alpha,\fu)\colon\Hilb_\Gamma\curvearrowright A$ has the $\Hilb_\Gamma$-Exel--Ng approximation property if and only if its associated Fell bundle has Exel's approximation property (see \cite[Definition 4.4]{Exel}).
    Whenever $A$ is nuclear, the latter is equivalent to the nuclearity of the reduced crossed product of the Fell bundle \cite{BuEchtWil24}.
    Indeed, $(\alpha,\fu)$ induces the Fell bundle with fibres $A_g=\alpha(g)$ with product and adjoint given by
    \begin{align*}
    A_g\times A_h&\rightarrow A_{gh}\\
    (\xi, \eta) &\mapsto \fu_{\bC_g,\bC_h}(\xi\otimes \eta)\coloneqq\xi\cdot \eta
    \end{align*}
    and 
    \begin{align*}
        A_g&\mapsto A_{g^{-1}}\\
        \xi &\mapsto T_\xi^*\circ \fu_{\bC_g,\bC_{g^{-1}}}^*\coloneqq\xi^*,
    \end{align*}
    where we have identified $\cK(A,A_{g^{-1}})$ with $A_{g^{-1}}$ above. Note that any vector $\xi\in \bigoplus_{g\in \Gamma}A_g\otimes_A A_{g^{-1}}$ can be identified with a function $\tilde{\xi}\colon\Gamma\rightarrow A$ by letting $\tilde{\xi}(g)=\fu_{\bC_g,\bC_{g^{-1}}}(\xi(g))$ for $g\in \Gamma$. Under this isometric identification, elements of the algebraic direct sum coincide with finitely supported functions. Passing through this identification, it follows from unwinding definitions in the same way as in Proposition~\ref{thm:QAPanomalous}, that there exists a bounded net $(\xi_i)_{i\in I}\in \bigoplus_{g\in \Gamma}^{\alg}A_g\otimes_A A_{g^{-1}}$ satisfying
    \[
    T_{\xi_i}^*\bU_{g}(\eta\otimes \xi_i)\xrightarrow{i\in I} \eta
    \]
    for all $\eta\in A_h$ for $h\in \Gamma$, if and only if the $L^2$-bounded net of finitely supported functions $\tilde{\xi}_i\colon\Gamma\rightarrow A$  satisfies
    \[
    \sum_{g\in \Gamma}\tilde{\xi}_i(hg)^*\cdot\eta\cdot\tilde{\xi}_i(g)\xrightarrow{i\in I}\eta.
    \]
    This last condition is precisely Exel's approximation property.
    \end{rmk}

Recall from \cite[Section 2.6]{EGNO} that any unitary tensor functor $\Hilb_{\Gamma,\omega}\rightarrow \Hilb_{Q,\tilde{\omega}}$ is given by a pair of a group homomorphism $\rho\colon\Gamma\rightarrow Q$ and a $2$-cochain $\eta\colon\Gamma\times \Gamma\to\bT$ such that $\omega=\rho^*\tilde{\omega}\cdot d\eta$.
    \begin{prop}\label{prop:quotientsgroup}
      Let $\Gamma,Q$ be countable discrete groups, $\omega\in Z^3(\Gamma,\bT)$, $\tilde{\omega}\in Z^3(Q,\bT)$, and $(\alpha,\fu)\colon\Hilb_{Q,\tilde{\omega}}\curvearrowright A$ be an action by automorphisms.
      Let $(\rho,\eta)\colon \Hilb_{\Gamma,\omega}\rightarrow \Hilb_{Q,\tilde{\omega}}$ be a unitary tensor functor with $\rho$ surjective.
      If $(\alpha,\fu)\circ(\rho,\eta)$ has the QAP, then so does $(\alpha,\fu)$.
    \end{prop}

    \begin{proof}
    The proof is an immediate consequence of Proposition~\ref{thm:QAPanomalous}.
    If $(\alpha,\fu)\circ(\rho,\eta)$ has the QAP, then Proposition~\ref{thm:QAPanomalous} yields the existence of a $\Gamma^{\op}$-conditional expectation $E\colon L^\infty(\Gamma)\bar{\otimes}\cZ(A^{**})\to \cZ(A^{**})$ with respect to the action $(\alpha\circ\rho)^{\op}$.
    Then, the surjection $\rho$ induces an inclusion $\rho^*\colon L^\infty(Q)\hookrightarrow L^\infty(\Gamma)$ such that \[E\circ (\rho^*\otimes \id_{\cZ(A^{**})})\colon L^\infty(Q)\bar{\otimes}\cZ(A^{**})\to \cZ(A^{**})\] is a $Q^{\op}$-conditional expectation with respect to the action $\alpha^{\op}$.
    Applying Proposition~\ref{thm:QAPanomalous} one more time, we get that $(\alpha,\fu)$ has the QAP.
    \end{proof}

    \begin{rmk}
    If the C$^*$-algebra $A$ in the proposition above is further assumed to be $\sigma$-unital, then the same conclusion holds without assuming that the action $(\alpha,\fu)$ is by automorphisms.
    Indeed, stabilising $(\alpha,\fu)$ if necessary, we may assume as a consequence of Proposition \ref{prop_QAP_Morita} that the action $(\alpha,\fu)$ is by automorphisms and hence the conclusion of the proposition still applies.
    \end{rmk}

\section{Actions of discrete quantum groups}\label{sect: QuantumGroups}
In this section, we start by recalling some important facts about compact quantum groups.
We invite the reader to consult \cite{NETU13} for a detailed exposition on the topic. Let $\bG=(C(\bG),\Delta_\bG)$ be a compact quantum group. By passing to the reduced form, we assume that the Haar state $h_\bG$ on $C(\bG)$ is faithful. We write $L^2(\bG)$ for the GNS representation of $C(\bG)$ with $h_\bG$.
Via this $*$-representation, we often implicitly regard the unital C$^*$-algebra $C(\bG)$ as a nondegenerate C$^*$-subalgebra of $\cB(L^2(\bG))$.
Similarly, we often regard $C(\bG)$ as a subspace of $L^2(\bG)$, but we will make it clear when we do so.

Using the leg-numbering notation, we recall that a \emph{unitary $\bG$-representation} is a pair $(\cH,u)$ of a Hilbert space $\cH$ and a unitary $u\in \cU(\cM(\cK(\cH)\otimes C(\bG)))$ such that $(\id_{\cK(\cH)}\otimes\Delta_\bG)(u) = u_{12}u_{13}$.
The tensor product of two unitary $\bG$-representations $(\cH,u)$ and $(\cG,v)$ is defined by \[(\cH,u)\otimes (\cG,v) \coloneqq (\cH\otimes\cG,u_{13}v_{23}).\]
We write $\Rep(\bG)$ for the C$^*$-tensor category of unitary $\bG$-representations on finite dimensional Hilbert spaces, where for $\pi=(\cG_\pi,u^\pi)$ and $\tau=(\cG_\tau,u^\tau)$ in $\Rep(\bG)$, we have
\[\Hom(\pi,\tau)\coloneqq\{T\in\cB(\cG_\pi,\cG_\tau)\mid (T\otimes 1)u^\pi=u^\tau(T\otimes 1)\}.
\]For ease of notation, we will denote the set of isomorphism classes of irreducible objects in $\Rep(\bG)$ by $\Irr(\bG)$. The unit object $1\in\Irr(\bG)$ is given by the trivial unitary $\bG$-representation $(\cG_1,u^1)\coloneqq (\bC,1)$. 

\begin{example}\label{exm:actiontriv}
We always have an action of $\Rep(\bG)$ on $\bC$ via the associated fibre functor $(\cG,\id)\colon \Rep(\bG) \ni \pi \to \cG_\pi\in \Hilb \simeq \Cor(\bC)$ sending each unitary $\bG$-representation to its underlying Hilbert space.
Indeed, $(\cG,\id)$ is canonically a unitary tensor functor, where $\id$ indicates the family of the identity maps $\id_{\pi\otimes\tau}\colon \cG_{\pi}\otimes\cG_{\tau}\to \cG_{\pi}\otimes\cG_{\tau} \eqqcolon \cG_{\pi\otimes\tau}$. We call $(\cG,\id)$ the \emph{trivial action} of $\Rep(\bG)$.
More generally, given a C$^*$-algebra $A$, we will call $(\cG\boxtimes A, \id\boxtimes 1)$ the trivial $\Rep(\bG)$-action on $A$ (see Section~\ref{subsect: tensorprod}).
\end{example}

The C$^*$-tensor category $\Rep(\bG)$ is in fact a unitary tensor category. We proceed to set up the standard solutions to the conjugate equations in this category. For each $\pi\in\Irr(\bG)$, there is a positive invertible matrix $F^{\pi} \in \cB(\cG_\pi)$ with \[\mathrm{Tr}(F^{\pi}) = \mathrm{Tr}((F^{\pi})^{-1}) = d_\pi.\] 
Note that $F^\pi$ is denoted by $\rho_{u^\pi}$ in \cite[Section 1.4]{NETU13}.
    Since any positive matrix is diagonalisable, we can choose an orthonormal basis $(e^\pi_i)_i$ of $\cG_\pi$ such that $F^\pi$ is a diagonal matrix $\mathrm{diag}(F^\pi_i)_i$. We express $u^\pi$ by $(u^{\pi}_{i,j})_{i,j}$ with respect to the basis $(e^\pi_i)_i$.
    We often regard $u^{\pi}_{i,j}$ as an element in $L^2(\bG)$ via the GNS representation by $h_\bG$.
    Note also that the collection of $u_{i,j}^\pi$ for $\pi\in \Irr(\bG)$, $i,j\in\{1,\ldots, \dim_{\bC}\cG_\pi \}$ spans a dense subspace of $L^2(\bG)$ (see e.g.\ \cite[Corollary 1.5.5]{NETU13}). By the definition of a unitary $\bG$-representation, we have that
    \begin{equation}\label{eq: Delta}
    \Delta_\bG(u^{\pi}_{i,j}) = \sum_{k=1}^{\dim_\bC\cG_\pi} u^{\pi}_{i,k}\otimes u^{\pi}_{k,j}
    \end{equation}for all $\pi\in\Irr(\bG)$ and $i,j\in\{1,\ldots, \dim_{\bC}\cG_\pi \}$. Moreover, assuming the notation above, recall that the Schur orthogonality relations (see e.g.\ \cite[Theorem 1.4.3]{NETU13}) are 
    \[h_{\bG}( u^{\pi}_{i,j} u^{\tau*}_{k,l} ) = \delta_{\pi,\tau}\delta_{i,k}\delta_{j,l} d_\pi^{-1} F^\pi_j \quad \text{and} \quad h_\bG( u^{\pi*}_{i,j} u^{\tau}_{k,l} ) = \delta_{\pi,\tau}\delta_{i,k}\delta_{j,l} (d_\pi F^\pi_i)^{-1}\] 
    for all $\pi,\tau\in\Irr(\bG)$, $i,j\in \{ 1 , \ldots , \dim_\bC\cG_\pi \}$, $k,l\in \{ 1 , \ldots , \dim_\bC\cG_\tau \}$. 
    Note that $F^\pi\in\cB(\cG_\pi)$ is determined by these relations. 
    
    Let $\overline{e}^{\pi}_i \in \cG_{\pi}^*$ be the unit vector $\bra e^\pi_i, \cdot\ket$. Then
    $\lpi = (\cG_{\lpi},u^{\lpi}) \coloneqq (\cG_\pi^*,\overline{u}^{\pi})$, where
	\begin{equation}\label{eq: PW1}
    u^{\overline{\pi}}_{i,j} = \overline{u}^{\pi}_{i,j} = \sqrt{\frac{F^{\pi}_i}{F^{\pi}_j}} (u^{\pi}_{i,j})^*
    \end{equation}
    expressed in the basis $(e^{\lpi}_i)_i \coloneqq (\overline{e}_i^{\pi})_i$, together with the maps \[R_\pi=\sum_{i=1}^{\dim_\bC\cG_\pi} \sqrt{F_i^{\pi}}^{-1} \overline{e}^{\pi}_i\otimes e_i^{\pi} \quad\text{and}\quad
    \overline{R}_\pi=\sum_{i=1}^{\dim_\bC\cG_\pi} \sqrt{F_i^{\pi}} e_i^{\pi}\otimes \overline{e}^{\pi}_i\] form a standard solution of the conjugate equation for $\pi\in\Irr(\bG)$ (see e.g.\ \cite[Examples 2.2.3, 2.2.13]{NETU13}). 
    
    Before recording the following well-known lemma (see e.g.\ \cite[Section 2]{TO06}), let us set up the notation for the left and right regular unitary representations.
    There are unitaries \[V^\bG\in \cU(\cM(\cK(L^2(\bG))\otimes C(\bG))) \quad \text{and} \quad W^\bG\in \cU(\cM(C(\bG)\otimes \cK(L^2(\bG)))\] uniquely determined by 
\begin{align*}
	&
	V^\bG(\xi\otimes a)=\Delta_\bG(\xi)(1_{C(\bG)}\otimes a)
	\quad\text{and}\quad
	W^{\bG*}(a\otimes \xi)=\Delta_\bG(\xi)(a\otimes 1_{C(\bG)})
\end{align*}
for $a,\xi\in C(\bG)$ with $\xi$ and $1_{C(\bG)}$ identified as vectors in $L^2(\bG)$. Note that we have identified $\cM(\cK(L^2(\bG))\otimes C(\bG))=\cL(L^2(\bG)\boxtimes C(\bG))$ and $\cM(C(\bG)\otimes \cK(L^2(\bG)))=\cL(C(\bG)\boxtimes L^2(\bG))$ in the definitions above. Then $(L^2(\bG),V^\bG)$ and $(L^2(\bG),W^{\bG}_{21})$ are unitary $\bG$-representations (called the right and left regular unitary representations, respectively).
\begin{rmk}
    Via $C(\bG)\subset\cB(L^2(\bG))$, we often view $V^{\bG}$ and $W^{\bG}$ as unitary operators on the Hilbert space $L^2(\bG)\boxtimes L^2(\bG)$. In the literature, $V^{\bG}$ and $W^{\bG}$ are often defined as operators on $L^2(\bG)\boxtimes L^2(\bG)$ and then shown to define adjointable operators on $L^2(\bG)\boxtimes C(\bG)$ and $C(\bG)\boxtimes L^2(\bG)$ respectively instead (see e.g.\ \cite[Theorem 1.5.2]{NETU13}).
    These two approaches are equivalent.
\end{rmk}

We also record the equality 
\begin{equation}\label{eq: VGeq}
    V^\bG_{23} V^{\bG}_{12} V^{\bG*}_{23} = (\id\otimes\Delta_{\bG})(V^\bG) = V^\bG_{12} V^\bG_{13}
\end{equation}
which follows from the definition of the right regular representation.

\begin{lemma}\label{lemma: JhatJUnitary}
Let $\bG$ be a compact quantum group and $U^\bG$ be the operator on $L^2(\bG)$ defined by \[U^\bG\colon L^2(\bG)\ni u^{\pi}_{i,j} \mapsto (F^{\pi}_{i})^{-1} u^{\pi*}_{j,i} \in L^2(\bG).\]Then $U^\bG$ is a unitary and \[(U^\bG\otimes1)W^\bG_{21}=V^\bG(U^\bG\otimes1).\]  
\end{lemma}

\begin{proof}
Note first that $U^{\bG}$ is a well-defined unitary by the Schur orthogonality relations and the density of the image of $C(\bG)$ in $L^2(\bG)$ via the GNS construction for $h_\bG$.
Furthermore, regarding each $u^{\pi}_{i,j}$ as a vector in $L^2(\bG)$, we have the following equalities in $L^2(\bG)\boxtimes C(\bG)$, 
    \begin{align*}
        &
        W^{\bG *}_{21} (U^{\bG*}\otimes 1) V^{\bG}(U^{\bG}u^{\pi}_{i,j}\otimes 1) 
        = 
        (F^{\pi}_i)^{-1} W^{\bG *}_{21} (U^{\bG*}\otimes 1) V^{\bG}(u^{\pi*}_{j,i}\otimes 1) 
        \\\overset{\eqref{eq: Delta}}{=}& 
        \sum_{k=1}^{\dim_\bC\cG_{\pi}}(F^{\pi}_i)^{-1} W^{\bG *}_{21} (U^{\bG*} u^{\pi*}_{j,k}\otimes u^{\pi*}_{k,i}) 
        = 
        \sum_{k=1}^{\dim_\bC\cG_{\pi}} (F^{\pi}_i)^{-1} F^{\pi}_k W^{\bG *}_{21} (u^{\pi}_{k,j}\otimes u^{\pi*}_{k,i}) 
        \\\overset{\eqref{eq: Delta}}{=}& 
        \sum_{k,l=1}^{\dim_\bC\cG_\pi} (F^{\pi}_i)^{-1} F^{\pi}_k (u^{\pi}_{l,j}\otimes u^{\pi}_{k,l} u^{\pi*}_{k,i}) 
        \overset{\eqref{eq: PW1}}{=} 
        \sum_{k,l=1}^{\dim_\bC\cG_{\pi}} \sqrt{\frac{F^{\pi}_l}{F^{\pi}_i}} (u^{\pi}_{l,j}\otimes u^{\overline{\pi}*}_{k,l} u^{\overline{\pi}}_{k,i}) 
        \\={}& 
        \sum_{l=1}^{\dim_\bC\cG_{\pi}} \sqrt{\frac{F^{\pi}_l}{F^{\pi}_i}} (u^{\pi}_{l,j}\otimes \delta_{l,i}1 ) 
        = u^{\pi}_{i,j}\otimes 1.
    \end{align*} By the density of the span of $u_{i,j}^\pi$ in $L^2(\bG)$, it follows that \[(U^\bG\otimes1)W^\bG_{21}=V^\bG(U^\bG\otimes1). \qedhere\] 
\end{proof}

For later use, we record the following folklore variation of the Peter--Weyl Theorem in the case of compact quantum groups.\footnote{Compare to \cite[Section 1]{VV07}.}
For the convenience of the reader, we provide a computation verifying the statement.

\begin{theorem}\label{thm: PeterWeyl}
	Let $\bG$ be a compact quantum group. 
	Then there is a unitary $X\in \cU( L^2(\bG) , \ell^2_\cG(\Irr(\bG)) )$
	such that 
    \begin{equation}\label{eq: left}
    \Ad (X\otimes \id_{C(\bG)})(V^\bG)= \bigoplus_{\pi\in\Irr(\bG)} u^{\pi}_{13}
    \end{equation}and 
    \begin{equation}\label{eq: right}
    \Ad (X\otimes \id_{C(\bG)})(W^{\bG}_{21})= \bigoplus_{\pi\in\Irr(\bG)} u^{\overline{\pi}}_{23}.
    \end{equation}
	In particular, we have the $\bG$-unitary equivalence 
	\begin{align*}
		&
		\ell^2_{\cG}(\Irr(\bG)) = \bigoplus_{\pi\in\Irr(\bG)} ( \cG_\pi \otimes \cG_{\overline{\pi}} , u^{\pi}_{13}u^{\overline{\pi}}_{23} ) \xto{X^*} (L^2(\bG), V^\bG W^{\bG}_{21}) .
	\end{align*}
\end{theorem}

\begin{proof}
	A computation shows that the unitary $X$ given by
	\begin{align}\label{eq: thm: PeterWeyl}
		&
		X (u^{\pi}_{i,j}) 
		= 
		e_j^{\pi} \otimes (d_\pi F_i^{\pi})^{-1/2} e_i^{\overline{\pi}} 
	\end{align}satisfies the desired conclusion.
    Here $X$ is indeed a unitary because it is a well-defined isometry by the Schur orthogonality relations and its range is norm-dense.

    We will now check that $X$ satisfies \eqref{eq: left} and \eqref{eq: right}.
    Regarding $u^{\pi}_{i,j} \in L^2(\bG)$, we see that for all $a\in C(\bG)$, 
	\begin{align*}
		&(X^*\otimes \id_{C(\bG)}) \bigoplus_{\tau\in\Irr(\bG)} u^{\tau}_{13} (X\otimes \id_{C(\bG)}) (u^{\pi}_{i,j} \otimes a)\\
        &\quad \stackrel{\eqref{eq: thm: PeterWeyl}}{=} 
		(X^*\otimes \id_{C(\bG)}) u^{\pi}_{13} 
		(e_j^{\pi} \otimes (d_\pi F_i^{\pi})^{-1/2} e_i^{\overline{\pi}} \otimes a) 
		\\
        &\quad\ =
		(X^*\otimes \id_{C(\bG)}) \left( \sum_{k=1}^{\dim_\bC\cG_{\pi}} e_k^{\pi} \otimes (d_\pi F_i^{\pi})^{-1/2} e_i^{\overline{\pi}} \otimes u^{\pi}_{k,j} a \right)
        \\ 
        &\quad \stackrel{\eqref{eq: thm: PeterWeyl}}{=} 
		\sum_{k=1}^{\dim_\bC\cG_{\pi}} u^{\pi}_{i,k} \otimes u^{\pi}_{k,j} a
		\stackrel{\eqref{eq: Delta}}{=} 
		V^\bG(u^\pi_{i,j}\otimes a). 
	\end{align*}This shows \eqref{eq: left}.
	Moreover, we have
	\begin{align*}
		&(X^*\otimes \id_{C(\bG)}) \bigoplus_{\tau\in\Irr(\bG)} (u^{\overline{\tau}}_{23})^* (X\otimes \id_{C(\bG)}) (u^{\pi}_{i,j} \otimes a) 
		\\ &\quad\stackrel{\eqref{eq: thm: PeterWeyl}}{=} 
		(X^*\otimes \id_{C(\bG)}) (u^{\overline{\pi}}_{23})^* 
		(e_j^{\pi} \otimes (d_\pi F_i^{\pi})^{-1/2} e_i^{\overline{\pi}} \otimes a) 
		\\
        &\quad \ = 
		(X^*\otimes \id_{C(\bG)}) \left( \sum_{k=1}^{\dim_\bC\cG_{\pi}} 
		e_j^{\pi} \otimes (d_\pi F_i^{\pi})^{-1/2} e_k^{\overline{\pi}} \otimes (u^{\overline{\pi}}_{i,k})^* a \right) 
		\\
        &\quad \stackrel{\eqref{eq: PW1}}{=} 
		(X^*\otimes \id_{C(\bG)}) \left( \sum_{k=1}^{\dim_\bC\cG_{\pi}} 
		e_j^{\pi} \otimes (d_\pi F_k^{\pi})^{-1/2} e_k^{\overline{\pi}} \otimes u^{\pi}_{i,k} a \right) 
		\\
        &\quad \stackrel{\eqref{eq: thm: PeterWeyl}}{=}
		\sum_{k=1}^{\dim_\bC\cG_{\pi}} u^{\pi}_{k,j} \otimes u^{\pi}_{i,k} a
		\stackrel{\eqref{eq: Delta}}{=} 
		{W^\bG_{21}}^* (u^\pi_{i,j}\otimes a). 
	\end{align*}This shows \eqref{eq: right}.
    The last part of the theorem follows immediately from \eqref{eq: left} and \eqref{eq: right}.
\end{proof}

\begin{example}\label{exmp: FibreFunctorQAP}
	For a compact quantum group $\bG$, the trivial $\Rep(\bG)$-action $(\cG,\id)\colon \Rep(\bG)\to \Hilb \simeq \Cor(\bC)$ on $\bC$ has the QAP if and only if $\bG$ is coamenable as a compact quantum group.
    Note that the latter occurs if and only if the Pontryagin dual of $\bG$ is amenable as a discrete quantum group by \cite{TO06}.
	
	To see this, we need to rewrite the QAP in terms of $L^2(\bG)$. 
	Let $X\in \cU\bigl( L^2(\bG),\ell^2_\cG(\Irr(\bG)) \bigr)$ be the unitary defined by \eqref{eq: thm: PeterWeyl} in Theorem~\ref{thm: PeterWeyl}. 
	Via this $X$, for each $\upsilon\in\Irr(\bG)$, we identify \[\bU_\upsilon^{\cG}=\bU_\upsilon\colon \cG_{\upsilon}\otimes \ell^2_\cG(\Irr(\bG)) \to \ell^2_\cG(\Irr(\bG))\otimes \cG_{\upsilon}\] with 
	$\cG_{\upsilon}\otimes L^2(\bG) \ni\xi \mapsto (u^{\upsilon}\xi)_{21} \in L^2(\bG)\otimes \cG_{\upsilon}$. 
	To do this, we explicitly compare $u^{\upsilon}$ and $\bU_\upsilon$.
	
	For $\pi,\upsilon\in\Irr(\bG)$ and indices $1\leq i,j\leq \dim_\bC\cG_{\pi}$, $1\leq k\leq \dim_\bC\cG_{\upsilon}$, viewing $(u^{\pi}_{i,j})_{i,j}, (u^{\tau}_{a,b})_{a,b}$ as elements in $L^2(\bG)$, we have\footnote{For ease of notation, we suppress the notation on some of the sums in the following two displayed computations. As in the proofs of Lemma~\ref{lemma: JhatJUnitary} and Theorem~\ref{thm: PeterWeyl}, the numbers $l,a,b$ below are indexed over appropriate finite sets of natural numbers depending on the dimensions of the corresponding representations.}
	\begin{align*}
		&
		(\id_{\cG_{\upsilon}}\otimes X) u^{\upsilon} (e^{\upsilon}_k \otimes u^{\pi}_{i,j}) 
		\\
        =& 
		(\id_{\cG_{\upsilon}}\otimes X) \left( \sum_{l} e^{\upsilon}_{l} \otimes ( u^{\upsilon}_{l,k}u^{\pi}_{i,j} ) \right) 
		\\={}& 
		\sum_{ \substack{\tau\in\Irr(\bG) \\ s\in\ONB(\tau,\upsilon\otimes\pi)} } \sum_{l,a,b} 
		e^\upsilon_l \otimes X\bigl( \bra e^{\upsilon}_{l} \otimes e^{\pi}_i , s (e^{\tau}_a) \ket \bra e^{\tau}_b , s^* (e^{\upsilon}_{k} \otimes e^{\pi}_j) \ket u^{\tau}_{a,b} \bigr) 
		\\
		\stackrel{\eqref{eq: thm: PeterWeyl}}{=}&
		\sum_{ \substack{\tau\in\Irr(\bG) \\ s\in\ONB(\tau,\upsilon\otimes\pi)} } \sum_{l,a,b} 
		e^\upsilon_l \otimes 
		e^{\tau}_{b} \bra e^{\tau}_b , s^* (e^{\upsilon}_{k} \otimes e^{\pi}_j) \ket \otimes (d_\tau F_a^{\tau})^{-1/2} 
		e^{\overline{\tau}}_{a} \bra e^{\upsilon}_{l} \otimes e^{\pi}_i , s (e^{\tau}_a) \ket 
		\\={}& 
		\sum_{ \substack{\tau\in\Irr(\bG) \\ s\in\ONB(\tau,\upsilon\otimes\pi)} } \sum_{l,a}
		(d_\tau F_a^{\tau})^{-1/2} 
		e^\upsilon_l \otimes 
		s^* (e^{\upsilon}_{k} \otimes e^{\pi}_j) \otimes 
		e^{\overline{\tau}}_{a} \bra e^{\upsilon}_{l} \otimes e^{\pi}_i , s (e^{\tau}_a) \ket. 
	\end{align*}
	Moreover, another computation using the definition of $\bU_\upsilon$ yields that 
	\begin{align*}
		&
		\bU_\upsilon (e^{\upsilon}_k \otimes X(u^{\pi}_{i,j}))\\ 
		\stackrel{\eqref{eq: thm: PeterWeyl}}{=}& 
		(d_\pi F^{\pi}_i)^{-1/2} \bU_\upsilon( e^{\upsilon}_k \otimes e^{\pi}_{j} \otimes e^{\overline{\pi}}_{i} ) 
		\\={}& 
		\sum_{ \substack{\tau\in\Irr(\bG) \\ s\in\ONB(\tau,\upsilon\otimes\pi)} } 
		(d_\pi F^{\pi}_i)^{-1/2} s^*( e^{\upsilon}_k \otimes e^{\pi}_{j} ) \otimes \overline{s}( e^{\overline{\pi}}_{i} ) 
		\\\stackrel{\eqref{eqn:basisdual}}{=}& 
		\sum_{ \substack{\tau\in\Irr(\bG) \\ s\in\ONB(\tau,\upsilon\otimes\pi)} }
        \begin{aligned}[t]
        &
        (d_\pi F^{\pi}_i)^{-1/2} s^*( e^{\upsilon}_k \otimes e^{\pi}_{j} )
        \\&
        \otimes \sum_{a,l} \frac{ e^{\overline{\tau}}_a  \otimes e^{\upsilon}_l }{\sqrt{F^\tau_a}} \bra e^{\upsilon}_l\otimes e^{\pi}_i , s( e^{\tau}_{a} ) \ket \sqrt{F^{\pi}_i} \sqrt{\frac{d_\pi}{d_\tau}}
        \end{aligned}
		\\={}& 
		\sum_{ \substack{\tau\in\Irr(\bG) \\ s\in\ONB(\tau,\upsilon\otimes\pi)} } \sum_{a,l} 
		(d_\tau F^{\tau}_a)^{-1/2} s^*( e^{\upsilon}_k \otimes e^{\pi}_{j} ) \otimes e^{\overline{\tau}}_a \otimes e^{\upsilon}_l \bra e^{\upsilon}_l\otimes e^{\pi}_i , s( e^{\tau}_{a} ) \ket .
	\end{align*}
    Thus, $u^{\upsilon}_{21}(u^{\pi}_{i,j}\otimes e^\upsilon_k) = (X^*\otimes\id_{\cG_{\upsilon}}) \bU_\upsilon (\id_{\cG_\upsilon}\otimes X)(e^\upsilon_k\otimes u^{\pi}_{i,j})$, which implies\footnote{The operator $(\cdot)_{231}$ takes as input an elementary tensor and uses its first entry as the second entry, its second entry as the third entry, and its third entry as the first entry.}
    \begin{align}\label{eq: exmp: FibreFunctorQAP}
        &
        (\id_{\cG_\upsilon}\otimes X) u^{\upsilon} (\id_{\cG_\upsilon}\otimes X^*) = (\cdot)_{231} \circ \bU_\upsilon.
    \end{align}
    Using Lemma \ref{lemma: JhatJUnitary} in the first equality, we obtain that
    \begin{align*}
    &(\id_{L^2(\bG)}\otimes X)
      W^{\bG}_{21}
      (\id_{L^2(\bG)}\otimes X^*)\\
    &= (U^{\bG *}\otimes X)
       V^{\bG}
       (U^{\bG}\otimes X^*)\\
    &\overset{\mathclap{\eqref{eq: left}}}{=}
       (U^{\bG *}X^*\otimes X)
       (u^{\upsilon}_{13})_{\upsilon\in\Irr(\bG)}
       (XU^{\bG}\otimes X^*)\\
    &\overset{\mathclap{\eqref{eq: exmp: FibreFunctorQAP}}}{=}
       (U^{\bG *}X^*\otimes \id_{\ell^2_\cG(\Irr(\bG))})
       \Big(\big((\cdot)_{231}\circ\bU_\upsilon\big)_{134}\Big)_{\upsilon\in\Irr(\bG)}
       (XU^{\bG}\otimes \id_{\ell^2_\cG(\Irr(\bG))}).
\end{align*}

    Let $(\zeta_i)_i$ be a net consisting of unit vectors that witnesses the QAP of $(\cG,\id)$ (this can be ensured by rescaling). 
    Letting $X\xi_i=\zeta_i$, we see that the QAP of $(\cG,\id)$ is equivalent to the existence of a net $(\xi_i)_i$ of unit vectors in $L^2(\bG)$ such that $\lim_i \| W^{\bG}_{21} (\eta\otimes\xi_i) - \eta\otimes\xi_i \| = 0$ for all $\eta\in L^2(\bG)$. 
    The latter condition is called the strong Voiculescu amenability in \cite{TO06}, and this is equivalent to the coamenability of $\bG$; see e.g.\ \cite[Corollary 3.7 (1), (2)]{TO06} (note that $(H,W,\widehat{A})$ in that paper equals our $(L^2(\bG),W^{\bG*}_{21}, C(\bG))$). 
\end{example}

\subsection{QAP for actions of discrete quantum groups}

Let $\bG$ be a compact quantum group. We can define the Pontryagin dual $\widehat{\bG}=(c_0(\widehat{\bG}),\Delta_{\widehat{\bG}})$ of $\bG$ realised as a discrete quantum group \cite[Definition~8.1]{KusVae00}. 
For our purpose, it is more convenient to treat the discrete quantum group equipped with the opposite comultiplication $(\cdot)_{21}\circ\Delta_{\widehat{\bG}}$. 
Note that, depending on the source, this opposite quantum group is often also denoted by $\widehat{\bG}$. 
To avoid confusion we shall denote this opposite quantum group by $\widecheck{\bG}$, following the convention of \cite{VO17}. 
More explicitly, we can define $\widecheck{\bG}$ as the pair $\widecheck{\bG} \coloneqq (c_0(\widecheck{\bG}),\Delta_{\widecheck{\bG}})$ consisting of the closed subspace 
\[c_0(\widecheck{\bG})\coloneqq \cspan\{ (\id_{\cK(L^2(\bG))}\otimes\omega)(V^\bG) \mid \omega\in \cB(L^2(\bG))_* \}
\]
and the map 
\[\Delta_{\widecheck{\bG}}\colon c_0(\widecheck{\bG})\ni x\mapsto V^{\bG*} (1\otimes x) V^\bG \in \cM(\cK(L^2(\bG))\otimes \cK(L^2(\bG))) . 
\]
Then, $c_0(\widecheck{\bG}) \subset \cB(L^2(\bG))$ is a nondegenerate C$^*$-subalgebra, $\Delta_{\widecheck{\bG}}$ is an injective nondegenerate $*$-homomorphism into $\cM(c_0(\widecheck{\bG})^{\otimes 2})$, and moreover, $\widecheck{\bG}$ is a discrete quantum group (see \cite[Theorem 8.2]{KusVae00} and \cite[pp. 137--139]{VaesThesis}).\footnote{Note that $(M,\Delta)\widehat{\ }'$ in \cite{VaesThesis} coincides with our $\widecheck{\bG}$.} 
We now record a lemma that gives us another useful picture for $c_0(\widecheck{\bG})$.
Recall that, $X$ stands for the unitary in Theorem~\ref{thm: PeterWeyl}.

\begin{lemma}\label{lemma: DiscreteQGrp}
Let $\bG$ be a compact quantum group.
Then consider the $*$-homomorphism \[\varrho\colon \bigoplus_{\pi\in\Irr(\bG)}\cB(\cG_{\pi}) 
	\to 
	c_0(\widecheck{\bG})\]given by $x \mapsto 
	X^* (x\otimes \id_{\cG_{\overline{\pi}}}) X$, where $x\in \cB(\cG_{\pi})$, $\pi\in\Irr(\bG)$. Then $\varrho$ is an isomorphism.
    Moreover, let \[\delta\colon \prod_{\tau\in\Irr(\bG)}\cB(\cG_{\tau}) \to \prod_{\upsilon,\pi\in\Irr(\bG)}\cB(\cG_{\upsilon})\otimes\cB(\cG_{\pi})\] be the unital, normal, injective $*$-homomorphism defined by 
\begin{align*}
	&
	\delta(x) \coloneqq \Big( \sum_{s\in\ONB(\tau,\upsilon\otimes\pi)} s x s^* \Big)_{\pi, \upsilon \in \Irr(\bG)}
\end{align*}for $\tau\in\Irr(\bG)$ and $x\in\cB(\cG_{\tau})$.
Then we have 
\begin{equation}\label{eq_hatDelta}
(\varrho\otimes\id_{C(\bG)})(u^\tau)_{\tau\in\Irr(\bG)} = V^\bG
\end{equation} and
\begin{equation}\label{eq_hatDelta1}
(\varrho\otimes\varrho)\delta = \Delta_{\widecheck{\bG}}\varrho.
\end{equation}
\end{lemma}

\begin{proof}
First note that \eqref{eq_hatDelta} follows from Theorem~\ref{thm: PeterWeyl}.
We will now show that $\varrho$ is an isomorphism.
Note first that $\varrho$ is a nondegenerate and injective $*$-homomorphism as it coincides with the composition described below
\begin{align*}
    &
    \bigoplus_{\pi\in\Irr(\bG)}\cB(\cG_{\pi}) \xto{(\cdot)\otimes\id_{\cG_{\overline{\pi}}}} \cK\Big( \bigoplus_{\pi\in\Irr(\bG)} \cG_{\pi} \otimes \cG_{\overline{\pi}} \Big) \xto{\Ad(X^*)} \cK(L^2(\bG)) . 
\end{align*}Moreover, note that
\begin{align}\label{eq_lemma_DiscreteQGrp}
\bigoplus_{\pi\in\Irr(\bG)}\cB(\cG_{\pi}) 
&=
\cspan\Bigl\{
\Big((\id_{\cB(\cG_{\pi})}\otimes\omega)
(u^\pi)\Big)_{\pi\in\Irr(\bG)}\;\Big|\;
\omega\in \cB(L^2(\bG))_*
\Bigr\}.
\end{align}
Indeed, the right hand side contains the left hand side because for all $\tau\in\Irr(\bG)$ and $k,l\in\{ 1,\ldots, \dim_\bC\cG_\tau \}$, we have $\omega\coloneqq d_\tau (F_l^\tau)^{-1} h_\bG((\cdot)u^{\tau *}_{k,l})\in \cB(L^2(\bG))_*$ and $(\id_{\cB(\cG_\pi)}\otimes\omega)(u^\pi) = \delta_{\pi,\tau} ( \delta_{i,k}\delta_{j,l})_{i,j}$ by the Schur orthogonality for all $\pi\in\Irr(\bG)$ and $i,j\in\{ 1,\ldots, \dim_\bC\cG_\pi \}$. 
The converse inclusion holds because 
\begin{align*}
\cB(L^2(\bG))_*|_{C(\bG)} 
&= \cspan\left\{\langle \xi,(\cdot)\eta\rangle  \ |\ \xi,\eta\in L^2(\bG)
\right\}
\\
&=\cspan\Bigg\{ h_{\bG}(u^{\pi*}_{i,j}(\cdot)u^{\tau}_{k,l}) \ \Bigg|\ 
\begin{array}{l}
     \pi,\tau\in\Irr(\bG), 
     \\
     i,j\in \{ 1 , \ldots , \dim_\bC\cG_\pi \}, 
     \\
     k,l\in \{ 1 , \ldots , \dim_\bC\cG_\tau \} 
\end{array}
\Bigg\}
\end{align*}
and the Schur orthogonality shows
\begin{align*}
    &
    h_\bG(u^{\pi*}_{i,j}(\cdot)u^{\tau}_{k,l}) = (F^\pi_i F^\pi_j)^{-1} h_\bG((\cdot)u^{\tau}_{k,l}u^{\pi*}_{i,j}) 
    \\\in{}& 
    \cspan\{ h_\bG((\cdot)u^{\upsilon}_{m,n}) \mid \upsilon\in\Irr(\bG), m,n\in\{1,\ldots,\dim_\bC\cG_\upsilon \} \} . 
\end{align*}
So using \eqref{eq_hatDelta}, we see that 
\begin{align*}
    &
    \varrho\Big( \bigoplus_{\pi\in\Irr(\bG)}\cB(\cG_{\pi}) \Big) = \cspan\{ (\varrho\otimes\omega) (u^\pi)_{\pi\in\Irr(\bG)} \mid \omega\in \cB(L^2(\bG))_* \} 
    \\={}&
    \cspan\{ (\id_{\cK(L^2(\bG))}\otimes\omega) V^{\bG} \mid \omega\in \cB(L^2(\bG))_* \} 
    = c_0(\widecheck{\bG}), 
\end{align*}
where the first equality is a consequence of \eqref{eq_lemma_DiscreteQGrp}. 
Therefore $\varrho$ is surjective and hence an isomorphism. 

We will now show that \eqref{eq_hatDelta1} holds.
Letting $\tilde{X}=X\otimes X\otimes\id_{C(\bG)}$ and $\tilde{X}^*=X^*\otimes X^*\otimes\id_{C(\bG)}$, note first that 
\begin{align*}
	&
	(\varrho \otimes \varrho \otimes \id_{C(\bG)}) (\delta \otimes \id_{C(\bG)}) ( ( u^{\tau} )_{\tau\in\Irr(\bG)} ) 
	\\={}&
	\tilde{X}^* \Big( \Big( \sum_{\substack{\tau \in \Irr(\bG) \\ s\in\ONB(\tau,\upsilon\otimes\pi) }} (s\otimes \id_{C(\bG)}) u^{\tau} (s^*\otimes \id_{C(\bG)}) \Big)_{\upsilon,\pi\in\Irr(\bG)} \Big)_{135}  \tilde{X} 
	\\={}&
    \tilde{X}^* \Big( \Big( \sum_{\substack{\tau \in \Irr(\bG) \\ s\in\ONB(\tau,\upsilon\otimes\pi) }} (ss^*\otimes \id_{C(\bG)}) u^{\upsilon}_{13} u^{\pi}_{23} \Big)_{\upsilon,\pi\in\Irr(\bG)} \Big)_{135}\tilde{X} 
	\\\stackrel{\eqref{eq: left}}{=}&
	\tilde{X}^* \Big( \Big( \sum_{\substack{\tau \in \Irr(\bG) \\ s\in\ONB(\tau,\upsilon\otimes\pi) }} (ss^*\otimes \id_{C(\bG)}) \Big)_{\upsilon,\pi\in\Irr(\bG)} \Big)_{135}\tilde{X}
	V^\bG_{13} V^\bG_{23}
	\\={}&
	V^\bG_{13} V^\bG_{23}
	\stackrel{\eqref{eq: VGeq}}{=} 
	V^{\bG*}_{12} V^\bG_{23} V^{\bG}_{12} 
	= 
	( \Delta_{\widecheck{\bG}} \varrho \otimes\id_{C(\bG)} ) ( ( u^{\tau} )_{\tau\in\Irr(\bG)} ),
\end{align*}where the last equality follows from definition of $\Delta_{\widecheck{\bG}}$ and \eqref{eq_hatDelta}.
Applying $(\id_{c_0(\widecheck{\bG})}^{\otimes 2}\otimes\omega)$ on both sides for each $\omega\in \cB(L^2(\bG))_*$ and using \eqref{eq_lemma_DiscreteQGrp}, 
we obtain \eqref{eq_hatDelta1}.
\end{proof}

\begin{defn}\label{def: LeftDiscreteAction}
For a C$^*$-algebra $A$ and a compact quantum group $\bG$, a $*$-homomorphism 
$\gamma\colon A\to \cM( c_0(\widecheck{\bG}) \otimes A )$ 
is called a \emph{left $\widecheck{\bG}$-action} on $A$ if 
\begin{enumerate}[leftmargin=*,label=(\roman*)]
	\item\label{item: def: action of discrete quantum group comodume}
	$\cspan \gamma(A)( c_0(\widecheck{\bG}) \otimes 1_{\cM(A)} ) = c_0(\widecheck{\bG}) \otimes A$ and
	\item
	$(\id_{c_0(\widecheck{\bG})} \otimes \gamma) \gamma = (\Delta_{\widecheck{\bG}} \otimes \id_A) \gamma$.\footnote{In particular, $\gamma$ is nondegenerate as a consequence of \ref{item: def: action of discrete quantum group comodume}.}
\end{enumerate}
\end{defn}

We set $\alpha^\gamma\coloneqq (\varrho^{-1}\otimes\id_A)\gamma \colon A\to \cM\big( \bigoplus_{\pi\in\Irr(\bG)} \cB(\cG_{\pi}) \otimes A \big)$, and see that $\alpha^\gamma(A) \subset \prod_{\pi\in\Irr(\bG)} \cB(\cG_{\pi}) \otimes A$ by the first condition on $\gamma$. 
For each $\pi\in\Irr(\bG)$, we write $\alpha^\gamma_{\pi}\colon A\to \cB(\cG_{\pi}) \otimes A \cong \cK(\cG_{\pi} \boxtimes A)$ for the $\pi$-th component of $\alpha^\gamma$ so that $\alpha^\gamma = \prod_{\pi\in\Irr(\bG)} \alpha^\gamma_{\pi}$. Note that applying $\varrho^{-1}\otimes \varrho^{-1}\otimes\id_A$ to the second condition for $\gamma$ and using \eqref{eq_hatDelta1}, we have that
\begin{equation*}
    (\id_{\bigoplus_{\pi\in \Irr(\bG)}\cB(\cG_\pi)}\otimes \alpha^\gamma)\alpha^\gamma=(\delta\otimes \id_A)\alpha^\gamma
\end{equation*}
or equivalently by projecting to the direct summand components 
\begin{equation}\label{eqn:coproduct}    (\id_{\cB(\cG_\upsilon)}\otimes\alpha_\pi^\gamma)\alpha_\upsilon^\gamma(\cdot)=\sum_{\substack{s\in\ONB(\tau,\upsilon\otimes\pi)\\ \tau\in\Irr(\bG)}}(s\otimes\id_A)\alpha_\tau^\gamma(\cdot)(s^*\otimes\id_A)
\end{equation}
for all $\pi,\upsilon\in \Irr(\bG)$. 
In particular, $\alpha^\gamma_{1}\alpha^\gamma_{1}=\alpha^\gamma_{1}$ by identifying $\cB(\cG_1)\cong \bC$. Moreover $\alpha_1^{\gamma}$ is surjective by 
\begin{align*}
    &
    \alpha^\gamma_1(A) = \cspan \alpha^\gamma_1(A) (\cB(\cG_1)\otimes 1_{\cM(A)}) \stackrel{\ref{item: def: action of discrete quantum group comodume}}{=} \cB(\cG_1)\otimes A =A. 
\end{align*}
So it follows that $\alpha_1^\gamma=\id_A$ by cancellation.
Now, we have a C$^*$-functor as follows\footnote{The functor $\alpha^\gamma$ is defined by sending $(\pi,\cG_\pi)$ to $(\cG_\pi\boxtimes A,\alpha^\gamma_\pi)$ for any $\pi \in \Irr(\bG)$ and extended by semisimplicity elsewhere. By Schur's Lemma, it is straightforward that it sends intertwiners of representations to morphisms of $(A,A)$-correspondences.}
\[
\alpha^\gamma\colon\Rep(\bG)\longrightarrow\Cor(A)
\]
\[
\begin{tikzcd}[column sep=large, row sep=large]
(\pi,\cG_\pi)
    \arrow[r, maps to]
    \arrow[d, "f"']
&
\displaystyle
(\cG_\pi\boxtimes A,\sum_{\substack{s\in\ONB(\tau,\pi)\\ \tau\in\Irr(\bG)}}
(s\otimes\id_A)\alpha_\tau(\cdot)(s^*\otimes\id_A))
    \arrow[d, "f\otimes\id_A"]
\\
(\upsilon,\cG_\upsilon)
    \arrow[r, maps to]
&
\displaystyle
(\cG_\upsilon\boxtimes A,\sum_{\substack{s\in\ONB(\tau,\upsilon)\\ \tau\in\Irr(\cC)}}(s\otimes\id_A)\alpha_\tau(\cdot)(s^*\otimes\id_A))
\end{tikzcd}
\]
This $\alpha^\gamma$ can be equipped with the structure of a unitary tensor functor $(\alpha^\gamma,\fu^\gamma)\colon \Rep(\bG)\to \Cor(A)$, where the tensorator maps are defined for $\upsilon,\pi\in \Irr(\bG)$ by
\begin{align*}
	\fu^\gamma_{\upsilon,\pi} \colon{} &\alpha^\gamma(\upsilon)\otimes_A\alpha^\gamma(\pi) 
	= 
	\big( \cG_{\upsilon} \boxtimes \cG_{\pi} \boxtimes A , ( \id_{\cB(\cG_{\upsilon})} \otimes \alpha^\gamma_\pi )\alpha^\gamma_{\upsilon} \big) 
	\\
	\overset{\eqref{eqn:coproduct}}{=}{}& 
	\Big( \cG_{\upsilon\otimes\pi} \boxtimes A , \bigoplus_{\substack{\tau\in\Irr(\bG) \\ s\in \ONB(\tau,\upsilon\otimes\pi)}} (s\otimes \id_A) \alpha^\gamma_{\tau}(\cdot) (s^*\otimes \id_A) \Big) 
	= 
	\alpha^\gamma(\upsilon\otimes\pi). 
\end{align*}
and extended to all $\upsilon,\pi\in \Rep(\bG)$ by linearity. It is clear that the family $(\fu^\gamma_{\upsilon,\pi})_{\upsilon,\pi\in\Rep(\bG)}$ satisfies the pentagon identity and is natural. 
Moreover, $\alpha^\gamma$ is of finite rank by definition and the trivial action of $\widecheck{\bG}$ (i.e.\ $a\mapsto 1_{\cM(c_0(\widecheck{\bG}))}\otimes a$) gives the trivial $\Rep(\bG)$-action.

With this set-up, we can rewrite the (amplified) QAP in a similar spirit to the amenability of an action of a discrete quantum group considered in \cite[Definition~4.1]{VV07}.
Note that in the proposition below, $X$ stands for the unitary in Theorem~\ref{thm: PeterWeyl}.
\begin{prop}\label{prop: VaesVergComparison}
	Let $\bG$ be a compact quantum group, $A$ be a C$^*$-algebra, and $\gamma\colon A\to \cM( c_0(\widecheck{\bG}) \otimes A )$ be a left $\widecheck{\bG}$-action. We write $(\alpha^\gamma,\fu^\gamma)\colon \Rep(\bG)\to \Cor(A)$ for the $\Rep(\bG)$-action on $A$ canonically associated to $\gamma$. 
	Then, $(\alpha^\gamma,\fu^\gamma)$ has the QAP if and only if there is a contractive net $(\xi_i)_{i\in I}$ in $L^2(\bG) \boxtimes A$ such that for any $a\in A$, $\upsilon\in\Irr(\bG)$, and $\eta\in\cG_{\upsilon}$, 
	\begin{enumerate}[leftmargin=*,label=(\roman*)]
		\item
		$\bra \xi_i, \xi_i\ket \xto{i\in I} 1_{\cM(A)}$ in the strict topology of $A$, \label{item: VV1}
		\item
		$\big\| \big( (u^{\upsilon}\otimes\id_A) (\eta\otimes \xi_i) \big)_{213} a - \xi_i \otimes (\eta \otimes a) \big\| 
		\xto{i\in I} 0$, and \footnote{Note that here $\cG_\upsilon\boxtimes A$ is viewed as an $(A,A)$-correspondence with its left $A$-action given by $\alpha^\gamma_\upsilon$.}\label{item: VV2}
        \item $\Big\| (X^*\otimes\id_A) \Big( ( \id_{\cK(\cG_\pi)} \otimes \alpha^\gamma_{\overline{\pi}} ) \alpha^\gamma_\pi(a) \Big)_{\pi\in\Irr(\bG)} (X\otimes \id_A) \xi_i - \xi_i a \Big\|$ converges to $0$ as $i\in I$.\label{item: VV3}
	\end{enumerate}
\end{prop}

\begin{proof}
	 Recall that the $\Rep(\bG)$-action $(\alpha^\gamma,\fu^\gamma)$ on $A$ has the QAP if and only if there is a contractive net $(\zeta_i)_{i\in I}$ in \begin{align*}
     \bigoplus_{\pi\in\Irr(\bG)} \alpha^\gamma(\pi) \otimes_A \alpha^\gamma(\overline{\pi}) &= \left(\bigoplus_{\pi\in\Irr(\bG)} \cG_\pi \boxtimes \cG_{\overline{\pi}} \boxtimes A,\bigoplus_{\pi\in \Irr(\bG)}(\id_{\cB(\cG_\pi)}\otimes \alpha_{\lpi}^\gamma)\alpha_{\pi}^\gamma\right)
     \end{align*}
     such that, for all $a\in A$, $\upsilon\in\Irr(\bG)$, and $\eta\in \cG_\upsilon$, 
    \begin{equation*}
    \bra \zeta_i, \zeta_i\ket \xto{i\in I} 1_{\cM(A)} \ \text{in the strict topology of}\ A,
    \end{equation*}
\begin{equation*}
\| a\rhd \zeta_i - \zeta_i \lhd a \| \xto{i\in I} 0, \ \text{and}
\end{equation*} 
\begin{equation*}
\big\| \bU^{\alpha^\gamma}_{\upsilon} \big((\eta \otimes 1_{\cM(A)}) \otimes \zeta_i\big) a - \big(\zeta_i \otimes (\eta \otimes 1_{\cM(A)})\big)a \big\| \xto{i\in I} 0.
\end{equation*}
	
	By taking $\xi_i\coloneqq (X^*\otimes \id_A)\zeta_i$, the conditions on $(\zeta_i)_i$ above translate to $(\xi_i)_i$ satisfying the conditions in the statement of the proposition. Indeed, condition \ref{item: VV1} follows immediately from the first condition. Condition \ref{item: VV3} follows immediately from the second condition as for all $a\in A$, 
    \[a\rhd \zeta_i=((\id_{\cB(\cG_\pi)}\otimes \alpha_{\lpi}^\gamma)\alpha_{\pi}^\gamma)_{\pi\in \Irr(\bG)}(a)\zeta_i.\]
    Finally, \ref{item: VV2} follows from the third condition above by combining the computation of $\bU^\cG$ in Example~\ref{exmp: FibreFunctorQAP} and that 
    \begin{equation}\label{eq: VaesVergIdentif}
    \bU^{\alpha^\gamma}_{\upsilon}(x\otimes a) = \bU^{\cG}_{\upsilon}(x)\otimes a
    \end{equation} for all $x\in\cG_\upsilon\boxtimes\ell^2_\cG(\Irr(\bG))$ and $a\in A$. Indeed these two formulae give that 
	\begin{align*}
		&
		\big\| \big( (u^{\upsilon}\otimes \id_A) (\eta \otimes \xi_i) \big)_{312}a - \xi_i \otimes (\eta \otimes a) \big\| 
		\\={}& 
		\big\| \bU^{\alpha^\gamma}_{\upsilon} ((\eta\otimes 1_{\cM(A)}) \otimes \zeta_i) a - (\zeta_i \otimes (\eta \otimes 1_{\cM(A)}))a \big\| .
		\qedhere
	\end{align*}
\end{proof}
\begin{defn}
    Let $(A,\gamma)$ be a left $\widecheck{\bG}$-action. We say that $(A,\gamma)$ has the \emph{(amplified) QAP} if the associated $\Rep(\bG)$-action $(\alpha^\gamma,\fu^\gamma)$ has the (amplified) QAP.
\end{defn}

\begin{rmk}
    Note that as the mapping $\gamma\mapsto \alpha^\gamma$ is functorial from (left) $\widecheck{\bG}$-actions to actions of $\Rep(\bG)$, various permanence properties in Section~\ref{sect: Amenable} may be translated into permanence properties for the (amplified) QAP of actions of discrete quantum groups.
\end{rmk}

\begin{rmk}\label{rmk: VVComp}
Note that, as a consequence of Proposition \ref{prop: VaesVergComparison}, the QAP for a left $\widecheck{\bG}$-action is a weaker condition than the notion of amenability defined in \cite[Definition 4.1]{VV07}.
This is the case since we only impose approximate centrality on the net $\xi_i$ rather than genuine centrality.
To see this, we need to translate some of the notation in \cite{VV07} into our language.
Let us fix a compact quantum group $\bG$ and note the following notation dictionary.
\begin{enumerate}[leftmargin=*]
    \item $\widehat{\bG}$ in \cite{VV07} corresponds to our $\widecheck{\bG}$.
    \item 
    In \cite{VV07}, $L^2(\bG)$ is identified with $\bigoplus_{\pi\in\Irr(\bG)} \cG_\pi\boxtimes\cG_{\overline{\pi}}$. 
    Our identification $C(\bG)\subset\cB(L^2(\bG))$ composed with $\Ad(X)$ is denoted by $\rho\colon C(\bG)\to \cB(\bigoplus_{\pi\in\Irr(\bG)} \cG_\pi\boxtimes\cG_{\overline{\pi}})$ in \cite{VV07}. 
    \item By \cite[Notation 1.16, Proposition 1.17]{VV07}, $H_\pi$, $\bV$, $\mathscr{V}$, and $\mathscr{W}$ therein correspond to our $\cG_\pi$, $\bigoplus_{\pi\in\Irr(\bG)}u^{\pi}$, $\Ad(X\otimes 1)V^\bG$, and $\Ad(X\otimes 1)W^{\bG}$ respectively.
    \item 
    In \cite[Notation 1.16]{VV07} the unitary $u\in\cU(\cB(\bigoplus_{\pi\in\Irr(\bG)} \cG_\pi\boxtimes\cG_{\overline{\pi}}))$ is defined by 
    $u(v\otimes w) = f^* w\otimes \widehat{f}\mu_\pi v$, for all $\pi,\pi'\in \Irr(\bG)$ with a unitary $f\colon \pi'\cong \overline{\pi}$, $v\in\cG_\pi$, and $w\in\cG_{\overline{\pi}}$. 
    Note that $u$ does not depend on the choice of $f$. 
    Then, noting that $u^2=1$, the $*$-representation $\Ad(u) \rho = \Ad (uX) \colon C(\bG)\to \cB(\bigoplus_{\pi\in\Irr(\bG)} \cG_\pi\boxtimes\cG_{\overline{\pi}})$ is denoted by $\lambda$ in \cite{VV07} (see \cite[Proposition 1.20]{VV07}). 
    \item By \cite[Definition 1.9]{VV07}, $c_0(\widehat{\bG})$ and $\widehat{\Delta}$ in \cite{VV07} correspond to \[ \bigoplus_{\pi\in\Irr(\bG)}\cB(\cG_\pi) = \varrho^{-1}(c_0(\widecheck{\bG})) \] and $\delta$ respectively.
    \item $\widehat{\rho}\widehat{\lambda}\colon \prod_{\pi,\tau\in\Irr(\bG)}\cB(\cG_\pi)\otimes\cB(\cG_\tau) \to \cB(\bigoplus_{\pi\in\Irr(\bG)}\cG_\pi\boxtimes\cG_{\overline{\pi}})$ before \cite[Definition 4.1]{VV07} can be described as 
\begin{equation}\label{eq: VVFormula}
(\widehat{\rho}\widehat{\lambda})(x\otimes y) = \delta_{\pi,\tau'} y\otimes gxg^* = \delta_{\pi',\tau} \Ad u (x\otimes fyf^*)
\end{equation} for all $\pi,\tau,\pi',\tau'\in\Irr(\bG)$ with unitaries $f\colon \pi'\cong \overline{\pi}$ and $g\colon \tau'\cong\overline{\tau}$, $x\in\cB(\cG_{\pi})$, and $y\in\cB(\cG_{\tau})$. Note that the expressions do not depend on the choices of $f$ and $g$. 
\item $p_\pi \in \bigoplus_{\tau\in\Irr(\bG)}\cB(\cG_\tau)$ in \cite{VV07} is the projection $\id_{\cG_\pi}\in\cB(\cG_\pi)$. 
\end{enumerate}

Then, consider a left $\widecheck{\bG}$-action $\gamma$ on a unital C$^*$-algebra $A$, with the associated $\Rep(\bG)$-action $(\alpha^\gamma,\fu^\gamma)$. 
Note that $(\alpha^\gamma_\upsilon)_{\upsilon\in\Irr(\bG)}\colon A\to \cM(\bigoplus_{\upsilon\in\Irr(\bG)}\cB(\cG_\upsilon)\otimes A)$ is a $\widehat{\bG}$-action on $A$ in the convention of \cite{VV07}. 
This $\widehat{\bG}$-action is amenable in the sense of \cite[Definition 4.1]{VV07} if and only if there is a sequence $(\zeta_n)_{n\in\bN}$ in $L^2(\bG)\boxtimes A$ such that
\begin{itemize}[leftmargin=*]
    \item
    $\bra \zeta_n, \zeta_n\ket \xto{n\to\infty} 1_A$ in norm, 
    \item 
    $\big\| (X \otimes \alpha^\gamma_\upsilon)(\zeta_n) - \big( (\id_{\cB(\cG_\upsilon)}\otimes\Ad (uX))(u^{\upsilon}) \big)_{21} \big( (X\otimes \id_A)\zeta_n \big)_{13} \big\| \xto{n\to\infty} 0$ for all $\upsilon\in \Irr(\bG)$,
    \item 
    $\Big( \Ad(u\otimes 1_A) \big( ( \id_{\cB(\cG_\pi)} \otimes \alpha^\gamma_{\overline{\pi}} ) \alpha^\gamma_\pi(a) \big)_{\pi\in\Irr(\bG)} \Big) (X\otimes \id_A) \zeta_n = (X\otimes \id_A) \zeta_n a$ for all $a\in A$ and $n\in\bN$.
\end{itemize}
Indeed, these three conditions on $(\zeta_n)_{n\in\bN}$ are equivalent to the three conditions on the sequence $(\xi_n)_{n\in\bN} \coloneqq ((X\otimes \id_A)\zeta_n)_{n\in\bN}$ in \cite[Definition 4.1]{VV07}. 
It is easy to see that the first bullet point above is equivalent to the first bullet point in \cite[Definition 4.1]{VV07}. 
Using the identification between $\bV$ in \cite{VV07} and $\bigoplus_{\pi\in\Irr(\bG)}u^\pi$ and the description of $\lambda$ above, we see that the second bullet point above is equivalent to the second bullet point in \cite[Definition 4.1]{VV07} since $\widehat{\mathscr{V}} = (\lambda\otimes\id)(\bV_{21})$ by \cite[Proposition~1.20]{VV07}. 
Moreover, using \eqref{eq: VVFormula} and that $(\widehat{\Delta}\otimes\id) (\alpha^\gamma_\pi)_\pi = (\id\otimes(\alpha^\gamma_\tau)_\tau) (\alpha^\gamma_\pi)_\pi$, the third bullet point above is seen to be equivalent to the third bullet point in \cite[Definition 4.1]{VV07}.

Note also that the first bullet point above holds in the norm topology, so we may further impose $\|\zeta_n\|\leq 1$ by replacing $\zeta_n$ with $(\max\{\|\zeta_n\|,1 \})^{-1}\zeta_n$ if necessary. 
We can now compare the bullet points above for the contractive sequence $(\zeta_n)_{n\in\bN}$ with the conditions in Proposition \ref{prop: VaesVergComparison} for the contractive sequence $(\xi_n)_{n\in \bN}\coloneqq ((X^*u^*X\otimes\id_A) \zeta_n)_{n\in\bN}$. 
It is immediate to see that the first bullet point above is exactly \ref{item: VV1} in Proposition \ref{prop: VaesVergComparison}, while the third bullet point above is a stronger condition than \ref{item: VV3}.
The second bullet point above implies \ref{item: VV2} since 
\begin{align*}
    &
    \xi_n\otimes \eta\otimes a 
    = 
    \big( (X^*u^*X\otimes \alpha^\gamma_\upsilon) (\zeta_n) \big) (\eta\otimes a)
\end{align*}
and 
\begin{align*}
    &
    \big( (u^\upsilon\otimes \id_{A})(\eta\otimes \xi_n) \big)_{213} a 
    = 
    (u^{\upsilon})_{21} ( \xi_n )_{13} (\eta\otimes a) 
    \\&\ = 
    ( X^*u^* \otimes \id_{\cB(\cG_\upsilon) \otimes A} )
    \big( (\id_{\cB(\cG_\upsilon)}\otimes\Ad (uX))(u^{\upsilon}) \big)_{21} \big( (X\otimes \id_A)\zeta_n \big)_{13} (\eta\otimes a) 
\end{align*}
Thus, by Proposition \ref{prop: VaesVergComparison}, amenability in the sense of \cite{VV07} implies that $(A,\gamma)$ has the QAP. 
\end{rmk}

\begin{rmk}
Following the argument in Proposition~\ref{prop: VaesVergComparison}, one can obtain a similar characterisation for the amplified QAP.
Indeed, this simply amounts to taking a contractive net $(\xi_i)_{i\in I}$ in $L^2(\bG)^{\oplus\infty}\boxtimes A$ instead which satisfies the same conditions as the ones in Proposition~\ref{prop: VaesVergComparison}, but with respect to the unitaries $X^{\oplus\infty}$ and $(u^\upsilon)_{\upsilon\in\Irr(\bG)}^{\oplus\infty}$.
\end{rmk}

Using Theorem~\ref{thm_balanced_rep}, we can show that the reduced and full crossed products of actions of discrete quantum groups with the amplified QAP are isomorphic. We recall the constructions of full and reduced crossed products and compare them to our constructions in Appendix \ref{sect: Completions} (see \cite[Proposition 1.26]{VV07}).

\begin{defn}\label{defn: CovarRep}
    Let $\bG$ be a compact quantum group, $A$ be a C$^*$-algebra, $\gamma\colon A\to \cM( c_0(\widecheck{\bG}) \otimes A)$ be a left $\widecheck{\bG}$-action. A nondegenerate \emph{(left) $\widecheck{\bG}$-$*$-representation} of $(A,\gamma)$ on a Hilbert space $\cH$ is a pair $(\Phi,Y)$ of a nondegenerate $*$-representation $\Phi\colon A\to \cB(\cH)$ and a unitary $Y \in \cU(\cM( c_0(\widecheck{\bG}) \otimes \cK(\cH) ))$ such that 
\begin{equation}\label{eq_def_checkG_rep}
	(\Delta_{\widecheck{\bG}}\otimes\id_{\cK(\cH)})(Y) = Y_{13}Y_{23}
\end{equation} and  
\begin{equation}\label{eq_def_checkG_rep1}
	Y^* (\id_{c_0(\widecheck{\bG})} \otimes \Phi(a)) Y = (\id_{c_0(\widecheck{\bG})} \otimes \Phi) \gamma(a). 
\end{equation}
for all $a\in A$.
\end{defn}
Note that the above definition coincides with the notion of covariant representation of $(A,\gamma)$ into $\cK(\cH)$ in the sense of \cite{VV07}.
Moreover, we can relate a (left) $\widecheck{\bG}$-$*$-representation with a certain balanced representation in the sense of Definition~\ref{def_balanced_rep}.

\begin{lemma}\label{lemma: CovarRep}
  Let $\bG$ be a compact quantum group, $A$ be a C$^*$-algebra, $\gamma\colon A\to \cM( c_0(\widecheck{\bG}) \otimes A)$ be a left $\widecheck{\bG}$-action.
  Then there is a one-to-one correspondence between nondegenerate (left) $\widecheck{\bG}$-$*$-representations of $(A,\gamma)$ and $(\alpha^\gamma\boxtimes\cG,\fu^\gamma\otimes(\cdot)_{21})$-balanced $*$-representations of $A\otimes\bC$.
\end{lemma}

\begin{proof}
Let $(\Phi,Y)$ be a nondegenerate $\widecheck{\bG}$-representation of $(A,\gamma)$.
For $\pi\in\Irr(\bG)$, we take $Y^{\pi}\in\cU(\cG_\pi\otimes \cH)$ so that 
\begin{align}\label{eq_prf_lemma: CovarRep_1}
    &(\varrho\otimes\id_{\cK(\cH)})(Y^{\pi})_{\pi\in\Irr(\bG)} = Y
\end{align}
which we can extend by linearity to a family of unitaries $(Y^\pi)_{\pi\in\Rep(\bG)}$ satisfying naturality. 
Moreover, for $\pi\in\Rep(\bG)$, we define \[U^{\pi}\in \cU((\alpha^\gamma(\pi)\boxtimes\bC)\otimes_\Phi\cH,(A\boxtimes\cG_\pi)\otimes_\Phi\cH)\] so that it is sent to $Y^\pi$ by the isomorphism 
\begin{align}\label{eq_prf_lemma: CovarRep_2}
    \cB( (\alpha^\gamma(\pi)\boxtimes\bC)\otimes_\Phi\cH,(A\boxtimes\cG_\pi)\otimes_\Phi\cH ) 
    \cong 
    \cB(\cG_\pi\otimes \cH) 
\end{align}
induced by the unitaries 
\begin{align*}
    (\alpha^\gamma(\pi)\boxtimes\bC)\otimes_\Phi\cH 
    \ni ((v\otimes a)\boxtimes 1_{\bC})\otimes\xi \mapsto{}& v\otimes \Phi(a)\xi \in \cG_\pi\otimes \cH
\end{align*}
and 
\begin{align*}
    (A\boxtimes\cG_\pi)\otimes_\Phi\cH \ni (a\otimes v)\otimes\xi \mapsto{}& v\otimes \Phi(a)\xi \in \cG_\pi\otimes \cH , 
\end{align*}
where $v\in\cG_\pi$, $a\in A$, and $\xi\in\cH$. 
Then the family $(U^\pi)_{\pi\in\Rep(\bG)}$ of unitaries satisfies naturality. 
We see that \eqref{eq_def_checkG_rep1} holds if and only if \[ Y^\pi \in \Hom \big( (\cG_\pi\boxtimes \cH, (\id_{\cB(\cG_\pi)} \otimes \Phi)\alpha^\gamma_\pi), (\cG_\pi\boxtimes \cH, \id_{\cG_\pi}\otimes \Phi) \big) \] for all $\pi\in\Irr(\bG)$, which holds if and only if \[ U^\pi \in \Hom \big( (\alpha^\gamma(\pi)\boxtimes\bC)\otimes_\Phi\cH,(A\boxtimes\cG_\pi)\otimes_\Phi\cH \big) \] for all $\pi\in\Irr(\bG)$ via \eqref{eq_prf_lemma: CovarRep_2}.
Also, \eqref{eq_def_checkG_rep} holds if and only if 
$Y^{\pi\otimes\upsilon} = Y^\pi_{13} Y^\upsilon_{23}$ for all $\pi,\upsilon\in\Irr(\bG)$. 
Indeed, recalling the notation in Lemma~\ref{lemma: DiscreteQGrp}, we get that 
\begin{align*}
	&
	( Y^{\pi\otimes\upsilon} )_{\pi,\upsilon} 
	= 
	\Big( \sum_{\substack{\tau\in\Irr(\bG) \\ s\in\ONB(\tau,\pi\otimes\upsilon)}} 
	(s \otimes \id_{\cK(\cH)}) Y^{\tau} (s^* \otimes \id_{\cK(\cH)}) 
	\Big)_{\pi,\upsilon} 
	\\&=
	(\delta\varrho^{-1} \otimes \id_{\cK(\cH)}) (Y) 
	\stackrel{\eqref{eq_hatDelta1}}{=} 
	(\varrho^{-1} \otimes \varrho^{-1} \otimes \id_{\cK(\cH)}) (\Delta_{\widecheck{\bG}} \otimes \id_{\cK(\cH)}) (Y).
\end{align*}
When \eqref{eq_def_checkG_rep1} holds, the operators $\id_{A\boxtimes\cG_\upsilon} \otimes U^\pi$ and $\id_{\alpha^\gamma(\pi)} \otimes U^\upsilon$ are well-defined by the left $A$-linearity of $U^\upsilon$ and $U^\pi$.
Under this assumption, the equality $Y^{\pi\otimes\upsilon} = Y^\pi_{13} Y^\upsilon_{23}$ corresponds to 
\begin{align*}
    &
    U^{\pi\otimes\upsilon} = ( (\id_A\otimes (\cdot)_{21})\otimes\id_\cH) ( \id_{A\boxtimes\cG_\upsilon} \otimes U^\pi ) ( \id_{\alpha^\gamma(\pi)}\otimes U^\upsilon ) (\fu^{\gamma *}_{\pi,\upsilon}\otimes\id_\cH).  
\end{align*}
for each $\pi,\upsilon\in\Irr(\cC)$ via the isomorphism in \eqref{eq_prf_lemma: CovarRep_2}. 
Thus, given a nondegenerate $*$-representation $(\cH,\Phi)$ of $A$, we see that a unitary $Y$ such that $(\Phi,Y)$ is a nondegenerate $\widecheck{\bG}$-$*$-representation of $(A,\gamma)$ bijectively corresponds to a $(\alpha^\gamma\boxtimes\cG,\fu^\gamma\otimes(\cdot)_{21})$-balanced unitary $U$ on $(\cH,\Phi)$. Moreover, notice that as $\rho$ is invertible, one can reconstruct $Y$ from $U$, in particular the mapping from nondegenerate $\widecheck{\bG}$-representations to $(\alpha^\gamma\boxtimes\cG,\fu^\gamma\otimes(\cdot)_{21})$-balanced $*$-representations is bijective.
\end{proof}

\begin{rmk}\label{rmk: CovarRep}
Under the set-up of Lemma~\ref{lemma: CovarRep}, let $(\Phi,Y)$ be a nondegenerate $\widecheck{\bG}$-representation with associated $(\alpha^\gamma\boxtimes\cG,\fu^\gamma\otimes(\cdot)_{21})$-balanced $*$-representation $(\Phi,U)$.
As a consequence of the correspondence established in the proof of Lemma~\ref{lemma: CovarRep}, we can now describe $\Rep(\bG)\ltimes_U A\subset\cB(\cH)$ as 
\begin{align}
    \overset{\mathclap{\eqref{eqn:representationcreation}}}{={}}&\cspan\left\{
    T_\xi^* U^\pi T_\eta 
    \ \middle|\
    \pi\in\Irr(\bG),\ \xi\in A\boxtimes \cG_\pi,\ \eta\in \alpha^\gamma(\pi)\boxtimes\bC
    \right\} \notag
    \\
    \overset{\mathclap{\eqref{eq_prf_lemma: CovarRep_2}}}{={}}&\cspan\left\{
    \Phi(a) T_v^* Y^\pi T_w \Phi(b)
    \ \middle|\
    a,b\in A,\ \pi\in\Irr(\bG),\ v,w\in \cG_\pi
    \right\}
    \notag\\
    \overset{\mathclap{\eqref{eq_prf_lemma: CovarRep_1}}}{={}}&\cspan\left\{
    \Phi(a)(\omega\otimes\id_{\cK(\cH)})(Y)\Phi(b)
    \ \middle|\
    \begin{aligned}
        &a,b\in A,\ \pi\in\Irr(\bG),\\
        &\omega\in\cB(\cG_\pi)_*\circ\varrho^{-1}
        \subset\ell^\infty(\widecheck{\bG})_*
    \end{aligned}
    \right\}
    \notag\\
    ={}&\cspan\left\{
    (\omega\otimes\id_{\cK(\cH)})
    \big((\id_{c_0(\widecheck{\bG})}\otimes\Phi)(a)Y\big)\Phi(b)
    \ \middle|\
    \begin{aligned}
        &a,b\in A,\\
        &\pi\in\Irr(\bG),\\
        &\omega\in\cB(\cG_\pi)_*\circ\varrho^{-1}
    \end{aligned}
    \right\}
    \notag\\
    \overset{\mathclap{\eqref{eq_def_checkG_rep1}}}{={}}&
    \cspan\left\{
    (\omega\otimes\id_{\cK(\cH)})
    \big(Y(\id_{c_0(\widehat{\bG})}\otimes\Phi)\gamma(a)\big)\Phi(b)
    \ \middle|\
    \begin{aligned}
        &a,b\in A,\ \pi\in\Irr(\bG),\\
        &\omega\in\cB(\cG_\pi)_*\circ\varrho^{-1}
    \end{aligned}
    \right\}
    \notag\\
    ={}&\cspan\left\{
    (\omega\otimes\id_{\cK(\cH)})
    \big(Y(\id_{c_0(\widehat{\bG})}\otimes\Phi)\gamma(a)(x\otimes \id_{\cB(\cH)})\big)\Phi(b)
    \ \middle|\
    \begin{aligned}
        &a,b\in A,\\
        &\pi\in\Irr(\bG),\\
        &\omega\in\cB(\cG_\pi)_*\circ\varrho^{-1},\\
        &x\in c_0(\bG)
    \end{aligned}
    \right\}
    \notag\\
    ={}&\cspan\left\{
    (\omega\otimes\id_{\cK(\cH)})(Y)\Phi(cb)
    \ \middle|\
    \begin{aligned}
        &c,b\in A,\ \pi\in\Irr(\bG),\\
        &\omega\in\cB(\cG_\pi)_*\circ\varrho^{-1}
    \end{aligned}
    \right\}
    \notag\\
    ={}&\cspan\bigl\{
    (\omega\otimes\id_{\cK(\cH)})(Y)\Phi(a)
    \ \big|\
    a\in A,\ 
    \omega\in\ell^\infty(\widecheck{\bG})_*
    \bigr\}\notag,
\end{align}
where we used \ref{item: def: action of discrete quantum group comodume} of Definition~\ref{def: LeftDiscreteAction} in the second to last equality.
\end{rmk}

We will use Lemma~\ref{lemma: CovarRep} to define the reduced and full crossed products for actions of discrete quantum groups.

\begin{example}\label{eg: CovarRep_red}
Let $\bG$ be a compact quantum group, $A$ be a C$^*$-algebra, $\gamma\colon A\to \cM( c_0(\widecheck{\bG}) \otimes A)$ be a left $\widecheck{\bG}$-action.
Let $(\cH,\Phi)$ be a faithful nondegenerate $*$-representation of $A$. Then, we have the well-defined $\widecheck{\bG}$-$*$-representation 
    \[( L^2(\bG)\boxtimes \cH, (\id_{\cK(L^2(\bG))}\otimes\Phi)\gamma, V^\bG\otimes\id_{\cH} ),\] 
    which we call the regular $\widecheck{\bG}$-$*$-representation.
    By Lemma~\ref{lemma: CovarRep}, this $\widecheck{\bG}$-$*$-representation is nothing but 
	the $(\alpha^\gamma\boxtimes\cG,\fu^\gamma\otimes(\cdot)_{21})$-balanced $*$-representation $(\widetilde{\cH},\widetilde{\Phi},V\otimes\id_{\cH})$ in Example~\ref{eg_balanced_rep_red} via 
	\begin{align*}
		L^2(\bG)\otimes \cH \ni \xi \mapsto (X\otimes\id_\cH)(\xi) \in \bigoplus_{\pi\in\Irr(\bG)}( \alpha^\gamma(\pi) \boxtimes \cG_{\overline{\pi}} )\otimes_\Phi \cH. 
	\end{align*}
	Indeed, 
	\begin{align*}
		&
		(\varrho^{-1}\otimes \Ad(X)\otimes\id_{\cK(\cH)})( V^\bG \otimes\id_{\cH} ) 
		\\& \quad \ \stackrel{\eqref{eq_hatDelta}}{=} 
		\big( 
		(\varrho^{-1}\otimes \Ad(X)\otimes\id_{\cK(\cH)}) (\varrho\otimes\id_{C(\bG)\otimes\cK(\cH)}) (u^\upsilon\otimes\id_{\cH})_{\upsilon\in\Irr(\bG)} 
		\big)
		\\& \ \stackrel{\eqref{eq: exmp: FibreFunctorQAP},\eqref{eq: VaesVergIdentif}}{=}
		\big( 
		\big( (\bU^{\cG}_\upsilon(\cdot))_{231} \otimes \id_{\cH} \big)_{\upsilon\in\Irr(\bG)} 
		\big)
		\\& \quad \ \; \: = 
		\sum_{ \substack{\pi,\tau\in\Irr(\bG) \\ s\in\ONB(\tau,\upsilon\otimes\pi)} } 
		\big( \big( (s^*\otimes \overline{s} \otimes \id_\cH) (\cdot) \big)_{2314} \big)_{\upsilon\in\Irr(\bG)} 
        \\& \quad \ \; \: = 
        \sum_{ \substack{\pi,\tau\in\Irr(\bG) \\ s\in\ONB(\tau,\upsilon\otimes\pi)} } 
		\big( ( ( \fu^\gamma\otimes(\cdot)_{21} )_{1\boxtimes\upsilon, \tau\boxtimes\overline{\tau}}^* \otimes \id_\cH ) (s^*\otimes \overline{s} \otimes \id_\cH) \big)_{\upsilon\in\Irr(\bG)} 
        , 
	\end{align*}
	where in the last equality we have used the identifications \[(\alpha^\gamma(\upsilon)\boxtimes\bC)\otimes_{A\otimes\bC}(\alpha^\gamma(\pi)\boxtimes\cG_{\overline{\pi}}) = (\alpha^\gamma(\upsilon)\otimes_A\alpha^\gamma(\pi)) \boxtimes \cG_{\overline{\pi}}\] 
	and 
    \begin{align*}
        &
        (\cG_\tau \otimes \cG_{\overline{\tau}} \otimes \cG_\upsilon \otimes \cH )_{2314}
        = 
        (A\boxtimes\cG_\upsilon) \otimes_{A\otimes\bC} (\alpha^\gamma(\tau) \boxtimes \cG_{\overline{\tau}}) \otimes_{A\otimes\bC} \cH . 
    \end{align*}
    
    We define $\widecheck{\bG}\ltimes_r A \coloneqq \Rep(\bG)\ltimes_r (A\otimes\bC) \subset \cB(L^2(\bG)\otimes\cH)$, which satisfies 
    \[
    \widecheck{\bG}\ltimes_r A = 
    \cspan\{ (\id_{\cK(L^2(\bG))}\otimes\Phi)\gamma(a) (\omega\otimes\id)(V^{\bG}\otimes\id_{\cH}) \mid a\in A, \omega\in\cB(L^2(\bG))_* \} 
    \]
    by Remark~\ref{rmk: CovarRep}.
    Performing similar identifications to the ones in Remark~\ref{rmk: VVComp}, we note that $\widecheck{\bG}\ltimes_r A$ is canonically isomorphic to $\widehat{\bG} \mathbin{{}_{r}{\ltimes}} A$ defined in \cite[D{\'e}finition 7.1]{BS93}(see also \cite[D{\'e}finition 1.3]{BS93}).
\end{example}

\begin{example}\label{eg: CovarRep_full}
    Let $\bG$ be a compact quantum group, $A$ be a C$^*$-algebra, $\gamma\colon A\to \cM( c_0(\widecheck{\bG}) \otimes A)$ be a left $\widecheck{\bG}$-action. 
    We define $\widecheck{\bG}\ltimes_f A \coloneqq \Rep(\bG)\ltimes_f A$, where we recall that $\Rep(\bG)\ltimes_f A$ is the C$^*$-completion of $\Rep(\bG)\ltimes_{\alg}A$ using the $(\alpha^\gamma\boxtimes\cG,\fu^\gamma\otimes(\cdot)_{21})$-balanced $*$-representation $(\widehat{\cH},\widehat{\Phi},\widehat{U})$ as in Example~\ref{eg_balanced_rep_full}. 
    Then, by the universality of $\Rep(\bG)\ltimes_f A$, for any $(\alpha^\gamma\boxtimes\cG,\fu^\gamma\otimes(\cdot)_{21})$-balanced $*$-representation $(\cH,\Phi,U)$ of $A\otimes\bC$, there is a unique surjective $*$-homomorphism $\Rep(\bG)\ltimes_f A\to \Rep(\bG)\ltimes_U A$ extending $\id_{\Rep(\bG)\ltimes_{\alg}A}$. 
    By Lemma~\ref{lemma: CovarRep}, we have the $\widecheck{\bG}$-$*$-representation $(\widehat{\cH},\widehat{Y})$ corresponding to $(\widehat{\cH},\widehat{\Phi},\widehat{U})$ and by Remark~\ref{rmk: CovarRep}, we see that for any $\widecheck{\bG}$-$*$-representation $(\cH,Y)$ of $(A,\gamma)$, there is a unique surjective $*$-homomorphism 
    \begin{align*}
        &
        \Psi_U\colon 
        \widecheck{\bG}\ltimes_f A \to 
        \cspan\{ (\omega\otimes\id)(Y) \Phi(a) \in \cB(\cH) \mid a\in A, \omega\in\cB(L^2(\bG))_* \}
    \end{align*}
    that sends $\widehat{\Phi}(a)(\omega\otimes\id)(\widehat{Y})\widehat{\Phi}(b)$ to $\Phi(a) (\omega\otimes\id)(Y)\Phi(b)$ for all $a,b\in A$ and $\omega \in \bigoplus^{\alg}_{\pi\in\Irr(\bG)} \cB(\cG_\pi)_* \circ \varrho^{-1}\subset \ell^\infty(\widecheck{\bG})_*$. 
    This $*$-homomorphism is equivalently determined by the condition that its extension to the multiplier algebras that is continuous on the unit ball sends $\widehat{\Phi}(a)$ to $\Phi(a)$ and $(\omega\otimes\id)(\widehat{Y})$ to $(\omega\otimes\id)(Y)$ for all $\omega\in \ell^\infty(\widecheck{\bG})_*$. 
    Then, \[(\id_{c_0(\widecheck{\bG})}\otimes\Psi_U)(\widehat{Y}) - Y \in \cM(c_0(\widecheck{\bG}))\otimes1_{\cM(\Rep(\bG)\ltimes_{U}A)}\] by the Lemma \ref{lem_sliceargument} applied to \[(A,B,D) = (c_0(\widecheck{\bG}),\Rep(\bG)\ltimes_{U}A,\bC1_{\cM(\Rep(\bG)\ltimes_{U}A)}).\] Since it vanishes after applying any $\omega\in c_0(\widecheck{\bG})^*$, we see that \[(\id_{c_0(\widecheck{\bG})}\otimes\Psi_U)(\widehat{Y}) = Y.\] 
    Hence, $\widecheck{\bG}\ltimes_f A$ is canonically isomorphic to $\widehat{\bG} \mathbin{{}_{\mathrm{f}}{\ltimes}} A$ defined in \cite[Proposition 1.26]{VV07}.
\end{example}

As a consequence of Theorem~\ref{thm_balanced_rep}, we obtain an analogue of \cite[Proposition 4.4]{VV07} under the weaker assumption of the amplified QAP (see Proposition~\ref{prop: VaesVergComparison} and Remark~\ref{rmk: VVComp}).

\begin{theorem}\label{thm_aQAP_crossprod_nuclear}
	Let $\bG$ be a compact quantum group, $A$ be a C$^*$-algebra, and $\gamma\colon A\to \prod_{\pi\in\Irr(\bG)}\cB(\cG_\pi)\otimes A$ be a left $\widecheck{\bG}$-action on $A$ such that the canonically associated $\Rep(\bG)$-action $(\alpha^\gamma,\fu^\gamma)$ on $A$ has the amplified QAP.
    Then, the canonical quotient map $\widecheck{\bG}\ltimes_f A \to \widecheck{\bG}\ltimes_r A$ is a $*$-isomorphism. 
	If moreover $A$ is nuclear, then so is $\widecheck{\bG}\ltimes_r A$. 
\end{theorem}

\begin{proof}
    Since $\alpha^\gamma$ and $\cG$ are of finite rank, the conclusion follows by combining Example~\ref{eg: CovarRep_red}, Example~\ref{eg: CovarRep_full}, and Theorem~\ref{thm_balanced_rep}.
\end{proof}

\begin{cor}\label{cor_aQAP_crossprod_nuclear}
	Let $\cC$ be a unitary tensor category and $(\alpha,\fu)$ be a $\cC$-action on $\bC$. 
	Then, $(\alpha,\fu)$ has the amplified QAP if and only if it has the QAP. 
\end{cor}

\begin{proof}
	The if part is clear. Suppose that $(\alpha,\fu)$ has the amplified QAP.
    By Tannaka--Krein duality \cite{WO88}, there is a compact quantum group $\bG$ and a unitary monoidal equivalence $(\beta,\fv)\colon\Rep(\bG)\rightarrow \cC$ such that $(\alpha,\fu)\circ (\beta,\fv)$ is unitarily monoidally isomorphic to the fibre functor $(\cG,\id)\colon\Rep(\bG)\rightarrow \Cor(\bC)$ associated with $\bG$. In particular, by Proposition \ref{prop: StrictCategEquiv} and Lemma \ref{lem_QAP_permanence_surj}, $(\cG,\id)$ has the amplified QAP.
	Then, it follows from Theorem~\ref{thm_aQAP_crossprod_nuclear} that $\widecheck{\bG}\ltimes_f\bC \cong \widecheck{\bG}\ltimes_r\bC$, which means that $\bG$ is coamenable (see e.g.\ \cite[Definition~2.7.11]{NETU13}). 
	Thus, by Example~\ref{exmp: FibreFunctorQAP}, $(\alpha,\fu)$ has the QAP. 
\end{proof}

We end this section by showing that, if the given compact quantum group is of Kac type (i.e.\ its Haar state is a trace), then the amplified QAP implies that the induced discrete quantum group action on the double dual (see Section \ref{sect: vNa}) is amenable in the sense of \cite{Moakhar25}.
Note that this notion of amenability has been further extended to the setting of locally compact quantum groups in \cite{DeCommerDeRo24, DeCommerDeRo25, DeRo26}.

\begin{prop}\label{prop: DeSqComparison}
Let $\bG$ be a compact quantum group of Kac type, $A$ be a nuclear C$^*$-algebra, and $\gamma\colon A\to \prod_{\pi\in\Irr(\bG)}\cB(\cG_\pi)\otimes A$ be a left $\widecheck{\bG}$-action on $A$ such that the canonically associated $\Rep(\bG)$-action $(\alpha^\gamma,\fu^\gamma)$ on $A$ has the amplified QAP.
Then the induced $\widecheck{\bG}$-action $\gamma^{**}$ on $A^{**}$ is amenable.
\end{prop}

\begin{proof}
By Theorem~\ref{thm_aQAP_crossprod_nuclear}, the canonical quotient map $\widecheck{\bG}\ltimes_f A \to \widecheck{\bG}\ltimes_r A$ is a $*$-isomorphism, so there is a unique crossed product completion between the full and reduced ones which we denote by $\widecheck{\bG}\ltimes_\gamma A$.
Moreover, Theorem~\ref{thm_aQAP_crossprod_nuclear} also shows that as $A$ is nuclear, so is $\widecheck{\bG}\ltimes_\gamma A$.
Then, \cite[Theorem~3]{ChoiEffros77} yields that $(\widecheck{\bG}\ltimes_\gamma A)^{**}$ is injective.
Since we have a canonical surjection \[(\widecheck{\bG}\ltimes_\gamma A)^{**}\twoheadrightarrow \widecheck{\bG}\bar{\ltimes}_{\gamma^{**}}A^{**}\]and injectivity passes to quotients, we also get that $\widecheck{\bG}\bar{\ltimes}_{\gamma^{**}}A^{**}$ is injective.
Note that $\bG$ is of Kac type if and only if $\widecheck{\bG}$ is a Kac algebra in the sense of \cite{Moakhar25} (see e.g.\ \cite[Section~3.9, Theorem~3.3]{FSS17}).
Hence $\gamma^{**}$ is amenable by \cite[Corollary~6.4]{Moakhar25}.
\end{proof}

\section{Toeplitz--Pimsner \texorpdfstring{$\cC$-C$^*$}{C-C*}-algebras}\label{subsect: ToeplitzPimsner}

\subsection{The crossed product functor}\label{subsect: CrossProdFunctor}
We recall some important properties of the crossed product functor on Hilbert modules following \cite[Section 1, Chapter 3]{ECHKAQURA06}.

Let $G$ be a locally compact group, $A$ and $B$ be C$^*$-algebras, and $\gamma^A\colon G\curvearrowright \Aut(A)$ and $\gamma^B\colon G\curvearrowright \Aut(B)$ be continuous $G$-actions, i.e.\ group homomorphisms from $G$ to $\Aut(A)$ and $\Aut(B)$ that are continuous in the point-norm topology.
For a Banach space $E$, we denote by $\cB(E)^{\times}$ the group of invertible bounded operators on $E$.
We first recall the notion of a $G$-equivariant correspondence.

\begin{defn}\label{defn: EquivCorr}
     A $G$-$(\gamma^A,\gamma^B)$-correspondence consists of an $(A,B)$-correspon-~dence $E$ equipped with a (strongly continuous) $G$-action $\gamma^E\colon G\rightarrow \cB(E)^{\times}$, i.e.\ a group homomorphism that is continuous in the point-norm topology of $\cB(E)^{\times}$, such that
     \begin{enumerate}[leftmargin=*,label=(\roman*)]
         \item $\gamma_g^E(\xi b)=\gamma_g^E(\xi)\gamma_g^B(b)$, 
         \item $\gamma_g^A(a)\gamma_g^E(\xi)=\gamma_g^E(a\xi)$,
         \item $\bra \gamma_g^E(\xi), \gamma_g^E(\eta) \ket = \gamma_g^B(\bra \xi,\eta\ket)$,
     \end{enumerate}
     for all $g\in G$, $\xi,\eta\in E$, $a\in A$, and $b\in B$. A morphism of $G$-$(\gamma^A,\gamma^B)$-correspondences is an adjointable map that intertwines the two actions. We denote by $\Cor^{G}(\gamma^A,\gamma^B)$ the C$^*$-category of nondegenerate $G$-$(\gamma^A,\gamma^B)$-correspondences and denote $ \Cor^{G}(\gamma^A,\gamma^A)$ by $\Cor^{G}(\gamma^A)$, which is a C$^*$-tensor category. 
     When we want to make specific emphasis on the underlying C$^*$-algebra, we may also write $\Cor^{G}(A,\gamma^A)$ for $\Cor^{G}(\gamma^A)$. 
\end{defn}
Any $G$-$(\gamma^A,\gamma^B)$-correspondence $(E,\gamma^E)$ induces a continuous action of $G$ on $\cK(E\oplus B)$ by considering the automorphisms given by the mapping
\begin{align*}
\tilde{\gamma}_g\colon\cK(E\oplus B)&\rightarrow \cK(E\oplus B)\\
T&\mapsto (\gamma_g^E\oplus \gamma_g^B)\circ T\circ ((\gamma_g^E)^{-1}\oplus (\gamma_g^B)^{-1}).
\end{align*}
Using the notation of Section~\ref{sect: notation}, this action satisfies
\[\tilde{\gamma}_g(p_B b p_B) = p_B \gamma_g^B(b) p_B \ \text{and} \ \tilde{\gamma}_g(p_E \varphi(a) p_E) = p_E \varphi(\gamma_g^A(a)) p_E,\]
for all $g\in G$, $a\in A$, and $b\in B$.
Here note that $\varphi\colon A\rightarrow \cL(E)$ denotes the left $A$-action on $E$.
    
We assume that the reader is familiar with the construction of the reduced crossed product of an action $\gamma^A\colon G\curvearrowright A$ of a locally compact group (see e.g.\ \cite{WI07} or \cite{ECHKAQURA06}). Recall that if we denote by $\gamma^A(a)\in C_b(G,A)$ the function $\gamma^A(a)(g)=(\gamma_g^A)^{-1}(a)$ for $a\in A$, then   
\begin{align}
A\rtimes_r G &\coloneqq\overline{\mathrm{span}}\{(\gamma^A(a)\cdot (\id_A\otimes x)\mid a\in A, x\in C_r^*(G)\}\label{eqn:crossedproduct}\\ \notag 
&\subset \cM(A\otimes \cK(L^2(G))).\footnotemark
\end{align}\footnotetext{This is well-known (see e.g.\ \cite[Corollary~2.36 and Lemma~1.87]{WI07}).}
One can also form the crossed product of a $G$-$(\gamma^A,\gamma^B)$-correspondence $(E,\gamma^E)$. This can be done in various equivalent ways, either by completing $C_c(G,E)$ as a right pre-$(C_c(G,A),C_c(G,B))$-Hilbert module, or one may let
\begin{align}\label{eqn:crossedcorr}
		&
		E\rtimes_r G \coloneqq (p_{E}\otimes\id_{L^2(G)}) ( \cK(E\oplus B)\rtimes_r G ) (p_{B}\otimes\id_{L^2(G)}).
	\end{align}
We view the latter as a subset of $\cM(\cK(E\oplus B)\otimes \cK(L^2(G)))$ and thus it inherits left and right actions of $A\rtimes_{r}G$ and $B\rtimes_r G$ respectively and a right $B\rtimes_r G$-valued inner product. Note in particular that identifying $\cK(B,E)$ with $E$ we have that combining \eqref{eqn:crossedcorr} with \eqref{eqn:crossedproduct}
\begin{align}
E\rtimes_{r} G&=\overline{\mathrm{span}}\{(\tilde{\gamma} (T)\cdot (\id_B\otimes x)\mid T\in \cK(B,E), x\in C_r^*(G)\}\notag\\
&=\overline{\mathrm{span}}\{(\gamma^E (\xi)\cdot (\id_B\otimes x)\mid \xi\in E, x\in C_r^*(G)\}\label{eqn:bettercrossproductE}\\
&\subset \cL(B\boxtimes L^2(G),E\boxtimes L^2(G))\notag
\end{align}
where $\gamma^E(\xi)\in C_b(G,E)$ is such that $\gamma^E(\xi)(g)=(\gamma^E_g)^{-1}(\xi)$ and we view a function $C_b(G,E)$ as an adjointable operator from $B\boxtimes L^2(G)=L^2(G,B)$ to $E\boxtimes L^2(G)\cong L^2(G,E)$ by left multiplication, with the left multiplication of an element $\xi\in E$ with $b\in B$ defined by $\xi b$.
\begin{rmk}\label{rmk:discretecrossed}
    Let $(\cH,\Phi)$ be a faithful, nondegenerate $*$-representation of $A$, $\Gamma$ be a discrete group, and $\delta_g\in \ell^2(\Gamma)$ be the point mass at $g\in \Gamma$. The reduced crossed product of an action $\gamma\colon \Gamma\curvearrowright A$ coincides with the closure of the $*$-algebra $A\rtimes_{\alg}\Gamma$ generated by finite sums
    \[
    \sum_{g\in \Gamma}a_gu_g
    \]
    for $a_g\in A$ with the product
    \[
    au_gbu_h=a\gamma_g(b)u_{gh}
    \]
    for $a,b\in A$ and $g,h\in \Gamma$ under the representation on $\cH\boxtimes \ell^2(\Gamma)$ defined by
    \[
    au_g(v\otimes \delta_h)=\Phi(\gamma_{gh}^{-1}(a))v\otimes \delta_{gh}
    \]
    for $a\in A$, $g,h\in \Gamma$ and $v\in \cH$.
    Then for any $\Gamma$-$(\gamma,\gamma)$-correspondence $(E,\gamma^E)$, the C$^*$-algebra $\cK(E\oplus A)$ admits a canonical faithful $*$-representation $\Psi\colon\cK(E\oplus A)\rightarrow \cB((E\otimes_A\cH)\oplus \cH)\cong\cB((E\oplus A)\otimes_A\cH)$ with $\Psi(T)=T\otimes \id_{\cH}$. It is straightforward to check that
    $E\rtimes_r \Gamma$ coincides with the closure of the pre-$(A\rtimes_{\alg} \Gamma,A\rtimes_{\alg} \Gamma)$-correspondence generated by the span of elements of the form $\xi u_g$ for $\xi\in E$, $g\in \Gamma$.
    Here, the left and right $A\rtimes_{\alg}\Gamma$-actions are given by
    \[
    au_h\xi u_g=a\gamma_h^E(\xi)u_{hg},\ \xi u_gau_k=\xi\gamma_g(a)u_{gk}
    \]
    and the right inner product is given by
    \[
    \langle \xi u_g,\eta u_h\rangle=\gamma_{g^{-1}}(\langle \xi,\eta\rangle)u_{g^{-1}h}
    \]
    for $\xi,\eta\in E$, $g,h,k\in \Gamma$ and $a\in A$.
\end{rmk}

    Let $\gamma\colon G\curvearrowright A$ be an action of a locally compact abelian group and denote by $\widehat{G}$ its dual group. Denote by $\widehat{\gamma}\colon \widehat{G}\curvearrowright A\rtimes G$ the dual action given by $\widehat{\gamma}_l(f)(g)=l(g)f(g)$ for $l\in \widehat{G}$, $g\in G$ and $f\in C_c(G,A)$. Then we have a C$^*$-functor 
    \begin{align*}
    \Cor^G(\gamma)&\rightarrow \Cor^{\widehat{G}}(\widehat{\gamma})\\
    (E,\gamma^E)&\mapsto (\widehat{\gamma}^E,E\rtimes_r G) 
    \end{align*}
    with $\widehat{\gamma}_l^E(f)(g)=l(g)f(g)$ for any function $f\in C_c(G,E)$ (see e.g.\ \cite[Section 2.6.2]{ECHTOWF}). Moreover, it admits the structure of a unitary tensor functor by \cite{KA88}.

\begin{lemma}[cf.\ {\cite[Lemma 3.10]{KA88}}]\label{lem:crossprodfunctor}
Let $G$ be a locally compact group and $\gamma\colon G\curvearrowright A$ be an action. Then the functor  
\[
(\cdot)\rtimes_rG\colon \Cor^G(A,\gamma)\rightarrow \Cor(A\rtimes_{r} G)
\]
is a unitary tensor functor. Moreover, if $G$ is abelian, this functor canonically factors through the forgetful functor $\Cor^{\widehat{G}}(A\rtimes_rG,\widehat{\gamma})\to \Cor(A\rtimes_rG)$.
\end{lemma}

Suppose we have two $G$-C$^*$-algebras $(A,\gamma^A)$ and $(B,\gamma^B)$ and a nondegenerate $G$-$(\gamma^A,\gamma^B)$-correspondence $E$ that is a Morita equivalence. In this case, the Morita inverse of $E$ is known to be the contragredient correspondence \cite[Lemma 2.4]{ECHKAQURA06}, which is canonically a $G$-$(\gamma^B,\gamma^A)$-correspondence. Thus $E$ is also invertible in the category $\Cor^G$ whose objects are $G$-C$^*$-algebras and morphisms are isomorphism classes of nondegenerate $G$-correspondences. Note the following consequence of Takesaki--Takai duality \cite{Takesaki73,Takai75} (this is well known, see e.g.\ the discussion following Example 4.4 in \cite{BUME17}). 

\begin{theorem}[cf.\ {\cite{Takesaki73,Takai75}}]\label{thm: TakTakDual}
Let $\gamma\colon G\curvearrowright A$ be an action of a locally compact abelian group $G$. Then there is a $G$-$(A,\gamma)$-$(A\rtimes_r G\rtimes_r \widehat{G},\widehat{\widehat{\gamma}})$ Morita equivalence $E$ such that the functor $(\cdot)\rtimes G$ is an equivalence of C$^*$-tensor categories with quasi-inverse
\[
\Ad(E)\circ ((\cdot)\rtimes \widehat{G})\colon \Cor^{\widehat{G}}(A\rtimes_r G,\widehat{\gamma})\rightarrow \Cor^G(A,\gamma).\footnote{We denote by $\Ad(E)$ the conjugation by the Morita equivalence $E$ i.e.\ $\Ad(E)(X)=E\otimes X\otimes \overline{E}$. Where $\overline{E}$ is the inverse correspondence under the internal tensor product.}
\]
\end{theorem}

\begin{proof}
    That there exists an $E$ such that $\Ad(E)\circ ((\cdot)\rtimes \widehat{G})$ is the inverse functor to $(\cdot) \rtimes G$ has already been observed as a consequence of Takesaki--Takai duality in \cite[Section 2.6.2]{ECHTOWF}. As $\Ad(E)\circ ((\cdot)\rtimes \widehat{G})$ is a composition of unitary tensor functors by Lemma~\ref{lem:crossprodfunctor}, it is itself a unitary tensor functor. Thus the result follows.
\end{proof}

We now discuss the case of circle crossed products which are particularly well-behaved due to the existence of the Fourier transform. The following discussion will be relevant for the results in Sections \ref{subsect: ToeplitzPimsner} and \ref{sect: outerQAP}. Suppose $\gamma\colon\bT\curvearrowright A$ and $(E,\gamma^E)$ is a $\bT$-$(\gamma,\gamma)$-correspondence. We denote by $\widehat{\gamma}\colon \bZ\curvearrowright A$ and $\widehat{\gamma}^E\colon \bZ\curvearrowright E$ the dual action.
As $\gamma^E$ is strongly continuous, we have that
\[
E=\overline{\bigoplus_{n\in \bZ}E_n}
\]
with 
\[
E_n=\{\xi\in E\mid \gamma_z^E(\xi)=z^n\xi,\ \text{for}\ z\in \bT\}.
\]
When $n\in \bZ$, $\xi\in E_n$, and $z\in \bT$ we have that $\gamma^E(\xi)(z)=z^{-n}\xi$.
In particular, $\gamma^E(\xi)$ coincides with $\xi\otimes z^{-n}$ as a subset of $\cL(A\boxtimes L^2(\bT),E\boxtimes L^2(\bT))$. Then by \eqref{eqn:bettercrossproductE} we have that 
\begin{align}
E\rtimes_r \bT &=\cspan\{\gamma^E(\xi)\cdot (1_{\cM(A)}\otimes x)\mid\xi\in E,x\in C_r^*(\bT)\}\notag\\
&=\cspan\{(\xi\otimes z^{-n})x\mid\xi\in E_n,n\in \bZ,x\in C_r^*(\bT)\}\label{eqn:crossedcircle1} \\
&\subset \cL(A\boxtimes L^2(\bT),E\boxtimes L^2(\bT)).\notag
\end{align}
Moreover, the dual action $\widehat{\gamma}^E$ is uniquely defined by
\[
\widehat{\gamma}_l^E((\xi\otimes z^{-n})x)=(\xi\otimes z^{-n})\widehat{\gamma}_l(x).
\]
Denote the Fourier transform by 
\begin{align*}
\cF\colon L^2(\bT)&\rightarrow \ell^2(\bZ)\\
f&\mapsto\Bigl(\int f(z)z^nd\lambda(z)\Bigr)_{n}.
\end{align*}
We also denote by $e_{k,l}\in\cK(\ell^2(\bZ))$ the partial isometry of rank $1$ from the $l$-th basis vector $\delta_l\in\ell^2(\bZ)$ to the $k$-th basis vector $\delta_k\in\ell^2(\bZ)$.
For any $k\in\bZ$, we will simply let $e_k\coloneqq e_{k,k}$.
Then $\cF z^{-n}\cF^{-1}$ coincides with $n$-times the right shift, i.e.\ \[\cF z^{-n}\cF^{-1}=\sum_{k\in \bZ}e_{n+k,k}.\] In particular, conjugating \eqref{eqn:crossedcircle1} by $\cF$ and noting that
\begin{align*}
\cF(\cdot)\cF^{-1}\colon (C_r^*(\bT),\widehat{\gamma})& \rightarrow (c_0(\bZ),\sigma)
\end{align*}
is a $\bZ$-equivariant $*$-isomorphism, where $\sigma$ is the shift given by $\sigma_1(e_{l,l})=e_{l+1,l+1}$, then we have that
\begin{align}
E\rtimes_r \bT &=\cspan\{(\sum_{k\in \bZ}\xi\otimes e_{n+k,k})(1\otimes e_{l,l})\mid l,k,n \in \bZ,\ \xi\in E_n\}\notag \\
&=\cspan\{\xi\otimes e_{n+l,l}\mid l,n \in \bZ,\ \xi\in E_n\}\label{eqn:circlecrossedmain}\\
&\subset \cL(A\boxtimes \ell^2(\bZ),E\boxtimes \ell^2(\bZ))\notag
\end{align}
and 
\begin{equation}\label{eq: DualActionFormula}
\widehat{\gamma}_k(\xi\otimes e_{n+l,l})=\xi\otimes e_{n+l+k,l+k}
\end{equation}for $l,k,n\in \bZ$ and $\xi\in E_n$.

\subsection{The Toeplitz--Pimsner construction}
In this subsection, we recall the construction of $\cC$-actions on Toeplitz--Pimsner C$^*$-algebras from \cite{KI26}. Moreover, we will study the structural properties of the induced $\cC$-action on the crossed product of the Toeplitz--Pimsner algebra with its canonical gauge action.

Fix a nonzero $\cC$-C$^*$-algebra $(A,\alpha,\fu)$ and let $(E,\varphi,\bv)$ be a nondegenerate faithful $\cC$-$(A,A)$-correspondence.\footnote{In particular, $\bv_\pi$ is a unitary for each $\pi\in\cC$.}\ We define the Toeplitz--Pimsner algebra $\cT_E$ by
\[\cT_E\coloneqq\mathrm{C}^*(a, S_\xi \mid a\in A, \xi\in E)\subset \cL(\cF_E)\]
where $\cF_E \coloneqq \bigoplus_{n=0}^{\infty}E^{\otimes_An}$ with $E^{\otimes_A0}=A$ and $S_\xi(\eta)=\xi\otimes \eta$ for $\eta\in \cF_E$ (see also \cite{Pimsner97,Kumjian04}). For $n\in \bZ_{\geq 0}$ and $\xi\in E^{\otimes n}$, we also denote by $S_\xi\in \cL(\cF_E)$ the operator given by $S_\xi(\eta)=\xi\otimes \eta$ (when $n=0$, then $\xi\in A$ and $S_\xi$ is given by  $S_\xi(\eta)=\xi\eta$ by convention). We let $(E^{\otimes n}, \phi^{(n)}, \bv^{(n)}) \coloneqq (E,\phi,\bv)^{\otimes n}$ for $n\in\bZ_{\geq 0}$. The $(A,A)$-correspondence $\cF_E$ inherits the structure of a $\cC$-$(A,A)$-correspondence from $E$ with $\bv^{(\infty)}\coloneqq\bigoplus_{n=0}^{\infty} \bv^{(n)}$.
The Toeplitz--Pimsner algebra $\cT_E$ has a canonical $\cC$-action $(\alpha^\cT,\fu^\cT)$ given by
\begin{align*}
	&
	\alpha^\cT(\pi) \coloneqq \cspan \{ \bv^{(\infty)}_\pi T_\eta x \mid \eta\in\alpha(\pi), x\in\cT_E \} \subset \cL( \cF_E, \cF_E\otimes_A\alpha(\pi) ) 
\end{align*}
for $\pi\in\cC$, where the structure of a $(\cT_E,\cT_E)$-correspondence on $\alpha^{\cT}(\pi)$ and the family of bilinear unitaries $(\fu^\cT_{\pi,\tau})_{\pi,\tau\in\cC}$ are uniquely determined by the condition that the family of the inclusions $\alpha^\cT(\pi)\subset \cL(\cF_E,\cF_E\otimes_A\alpha(\pi))$ induces a $\cC$-cocycle representation $(\cT_E,\alpha^\cT,\fu^\cT)\to (\cK(\cF_E),\alpha^{\cF_E},\fu^{\cF_E})$.\footnote{See Remark~\ref{rmk:adjointabletocompacts}.}
Note that the $\cC$-action on $\cK(\cF_E)$ is induced by $(\alpha,\fu)$ via the $(\cK(\cF_E),A)$-Morita equivalence $\cF_E$  and can be explicitly written down as 
\begin{align}\label{eqn:actioncompacts}
    \alpha^{\cF_E}\colon\cC&\rightarrow \Cor(\cK(\cF_E))\\
    \pi&\mapsto \cK(\cF_E,\cF_E\otimes_A\alpha(\pi))\notag\\
    \Hom(\pi,\eta)\ni f&\mapsto \id_{\cF_E}\otimes\alpha(f)\notag
\end{align}
where the inner product for $T,S\in \alpha^{\cF_E}(\pi)$ is given by $\langle T,S\rangle = T^*S$.\footnote{By construction, $\cF_E$ is full as a right $A$-module, so it is a $(\cK(\cF_E),A)$-Morita equivalence.} Furthermore, for any  $\pi,\tau\in \cC$ and $T\in\cK(\cF_E,\cF_E\otimes_A\alpha(\pi))$ and $S\in\cK(\cF_E,\cF_E\otimes_A\alpha(\tau))$, we have the tensorator
\begin{equation}\label{eq: TensoratorCompacts}
\fu_{\pi,\tau}^{\cF_E}(T\otimes S)= (\id_{\cF_E}\otimes\fu_{\pi,\tau})\circ (T\otimes\id_\tau^\alpha)\circ S.
\end{equation}

\par We now give a more explicit expression of the tensorator maps of $\alpha^\mathcal{T}$. For $\pi,\tau\in\cC$, $\eta\in\alpha(\pi)$, $\zeta\in\alpha(\tau)$, and $x,y\in\cT_E$, we have
\begin{equation}\label{eq: TensoratorToeplitz}
    \fu^\cT_{\pi,\tau}\big( (\bv^{(\infty)}_\pi T_\eta x)\otimes (\bv^{(\infty)}_\tau T_\zeta y) \big) 
     = 
    (\id_{\cF_E}\otimes\fu_{\pi,\tau}) \big( (\bv^{(\infty)}_\pi T_\eta x) \otimes \id_\tau^\alpha \big) \bv^{(\infty)}_\tau T_\zeta y 
\end{equation}
in $\cL(\cF_E, \cF_E \otimes_A \alpha(\pi\otimes\tau) )$. 
Also, $\alpha^\cT(f)$ for $\pi,\tau\in\cC$, and $f\in\Hom(\pi,\tau)$ is given by the composition with $\id_{\cF_E}\otimes\alpha(f)\in\cL(\cF_E\otimes_A\alpha(\pi),\cF_E\otimes_A\alpha(\tau))$. 
By \cite[Theorem~3.3]{KI26}, $(\alpha^\cT,\fu^\cT)$ is a well-defined $\cC$-action on $\cT_E$ such that the canonical inclusion $A\subset \cT_E$ is a $\cC$-cocycle morphism.

\begin{rmk}\label{rmk_CuntzPimsner}
    Let $(A,\alpha,\fu)$ be a nonzero $\cC$-C$^*$-algebra and $(E,\varphi,\bv)$ be a nondegenerate faithful $\cC$-$(A,A)$-correspondence. 
    Then, $\cK(\cF_E I_E) \subset \cT_E$ is an ideal, where $I_E\coloneqq \varphi^{-1}(\cK(\cF_E))\subset A$, and the quotient $\cO_E\coloneqq \cT_E/\cK(\cF_E I_E)$ is called the \emph{Cuntz--Pimsner algebra}.  
    Note that the ideal $I_E\subset A$ is $\cC$-invariant because for all $\pi\in\cC$, $\xi,\zeta\in\alpha(\pi)$, and $a\in I_E$, we have 
    \begin{align*}
        &
        \varphi(\bra \xi, a\zeta\ket) = T_\xi^* T_{a\zeta}=T_{\xi}^*\bv_\pi^*\bv_{\pi}T_{a\zeta} = T_\xi^* \bv_\pi^* (\varphi(a)\otimes \id_{\alpha(\pi)}) \bv_\pi T_\zeta 
    \end{align*}
    as elements in $\cL(E)$.
    The right hand side is contained in $\cK(E)$ as $\varphi(a)\otimes \id_{\alpha(\pi)}\in \cK(E\otimes_A \alpha(\pi))$ by the properness of $\alpha(\pi)$. 
    Then, the ideal $\cK(\cF_E I_E) \subset \cT_E$ is also $\cC$-invariant because for any $\xi,\zeta\in \cF_E$, $a\in I_E$, $\pi\in\cC$, $X,Y\in \cL(\cF_E,\cF_E\otimes_A\alpha(\pi))\supset \alpha^\cT(\pi)$, we have 
    \begin{align*}
        &
        X^* T_\xi a T_\zeta^* Y \in \{ xby^* \mid b\in I_E, x,y\in\cK(\alpha(\pi),\cF_E) \} 
        \\&\ \subset \cspan\{ \xi'\bra \eta', b\eta\ket T_{\zeta'}^* \mid \xi',\zeta'\in\cF_E, \eta,\eta'\in\alpha(\pi), b\in I_E \} 
        \subset \cK(\cF_E I_E), 
    \end{align*}
    where the first containment follows from $T_\xi\in\cK(\alpha(\pi),\cF_E\otimes_A\alpha(\pi))$ by the properness of $\alpha(\pi)$. 
    Thus, we have a canonically induced $\cC$-action on $\cO_E = \cT_E/\cK(\cF_E I_E)$ by Lemma~\ref{lem_CC*alg_ideal_quot}~\ref{item: Quotient} so that the arrows of the short exact sequence $0\to \cK(\cF_E I_E)\to \cT_E\to \cO_E\to 0$ are regarded as $\cC$-cocycle morphisms. 
\end{rmk}

\begin{rmk}\label{rmk_Pimsner_gauge}
    Let $(A,\alpha,\fu)$ be a nonzero $\cC$-C$^*$-algebra, $(E,\phi,\bu)$ be a nondegenerate faithful $\cC$-$(A,A)$-correspondence and denote by $\gamma$ the gauge action on $\cT_E$ defined by 
    \begin{align*}
		&
		\gamma_z(S_\xi S_\zeta^*) \coloneqq z^{k-l} S_\xi S_\zeta^* 
	\end{align*}
    for $k,l\in\bZ_{\geq0}$, $\xi\in E^{\otimes k}$, and $\zeta\in E^{\otimes l}$. We also have a continuous $\bT$-action on $\alpha^{\cT}(\pi)$ for each $\pi\in\cC$ defined by 
	\begin{align*}
		&
		\gamma_z(\bv^{(\infty)}_\pi T_\eta S_\xi S_\zeta^*) \coloneqq z^{k-l} \bv^{(\infty)}_\pi T_\eta S_\xi S_\zeta^* 
	\end{align*}
	for $k,l\in\bZ_{\geq0}$, $\xi\in E^{\otimes k}$, $\zeta\in E^{\otimes l}$, $\eta\in\alpha(\pi)$.\footnote{Note that instead of the notation suggested by Definition~\ref{defn: EquivCorr}, we abuse notation and write $\gamma$ for the induced action on $\alpha^\cT(\pi)$ for any $\pi\in\cC$.}
    Equipped with this $\bT$-action, $\alpha^\cT(\pi)$ has the structure of a $\bT$-$(\cT_E,\cT_E)$-correspondence, and $\fu^\cT_{\pi,\tau}$ is $\bT$-equivariant for all $\pi,\tau\in\cC$. Thus, we have the unitary tensor functor $(\alpha^\cT,\fu^\cT)\colon \cC\to \Cor^{\bT}(\cT_E, \gamma)$.
    Moreover, for each $\pi\in\cC$ and $j\in\bZ$, we define the $j$th spectral subspace of $\alpha^\cT(\pi)$ as 
    \begin{align*}
        &
        \alpha^\cT_j(\pi) \coloneqq 
        \{x\in\alpha^\cT(\pi) \mid \gamma_z(x)=z^jx, \forall \ z\in \bT\}.
    \end{align*}
\end{rmk}

Let us set up some further notation.
For $k\in\bZ_{\geq0}$ we let $p_k\in\cL(\cF_E)$ denote the projection onto the component $E^{\otimes k} \subset \cF_E$ and define $p_{\geq k} \coloneqq \bigoplus_{j=k}^{\infty}p_j \in \cL(\cF_E)$, which is the projection onto $\cF_E\otimes_A E^{\otimes k} = E^{\otimes k}\otimes_A\cF_E$.
In the following proof, we will denote the inclusion $E^{\otimes k}\otimes_{A}\cF_E\subset \cF_E$ by $\iota_k$.
For $x\in \cK(\cF_E,\cF_E)$, we denote by $x\otimes \id_{E^{\otimes k}}\in \cL(\cF_E,\cF_E)$ the composition $\iota_k(x\otimes \id_{E^{\otimes k}})p_{\geq k}$.

Since we will only consider the canonical gauge action on $\cT_E$, we will always denote the crossed product $\cT_E\rtimes_\gamma\bT$ simply by $\cT_E\rtimes\bT$.
Recall from \eqref{eqn:circlecrossedmain} that we can express the crossed product $\cT_E\rtimes\bT$ by
\begin{align}
    \cT_E\rtimes\bT &= \cspan\left\{ S_\xi S_\zeta^* \otimes e_{h+k,h+l} \ \middle|\ \begin{array}{l}
         k,l\in\bZ_{\geq 0}, h\in\bZ, \\ \xi\in E^{\otimes k}, \zeta\in E^{\otimes l}
    \end{array} \right\}\label{eq: CrossedProductToeplitz}
    \\&\quad \subset 
    \cL(\cT_E\boxtimes \ell^2(\bZ)).\notag
\end{align}
Similarly, also by \eqref{eqn:circlecrossedmain}, for each $\pi\in\cC$ we can describe $\alpha^\cT(\pi)\rtimes\bT$ as
\begin{align*}
    &
    \cspan\left\{ (\bv^{(\infty)}_{\pi} T_\eta S_\xi S_\zeta^*) \otimes e_{h+k,h+l} \ \middle|\ \begin{array}{l}
         k,l\in\bZ_{\geq 0}, h\in\bZ , \\ \xi\in E^{\otimes k}, \zeta\in E^{\otimes l}, \eta\in\alpha(\pi)
    \end{array} \right\} 
    \\& \subset 
    \cL(\cT_E\boxtimes \ell^2(\bZ), \alpha^\cT(\pi)\boxtimes \ell^2(\bZ)),
\end{align*}
where the right and left actions of $\cT_E\rtimes\bT$ are induced by the inclusion $\cT_E\rtimes\bT\subset \cL(\cF_E\boxtimes\ell^2(\bZ))$ and the inner product $\bra\xi,\zeta\ket$ is identified with $\xi^*\zeta$. Note that in the proof below, we will often identify an element $\xi\in E^{\otimes k}$ as an element in $\cF_E$ under its canonical inclusion as a direct summand. 

\begin{lemma}\label{lemma: CircleCrossedProd}
Let $\cC$ be a unitary tensor category, $(A,\alpha,\fu)$ be a $\sigma$-unital $\cC$-C$^*$-algebra, and $(E,\phi,\bv)$ be a nondegenerate faithful $\cC$-$(A,A)$-correspondence that is countably generated as a Hilbert $A$-module.
Then the following statements hold.
\begin{enumerate}[leftmargin=*,label=(\roman*)]
    \item For each $h\in\bZ$, we have a $\cC$-cocycle embedding \[\theta_h\colon (\cK(\cF_E),\alpha^{\cF_E},\fu^{\cF_E}) \to (\cT_E\rtimes\bT,\alpha^\cT\rtimes\bT,\fu^\cT\rtimes\bT)\] given by 
	\begin{align*}
		&
		\theta_{h,\pi}(\bv_\pi^{(\infty)}T_\eta T_\xi T_\zeta^*) = (\bv^{(\infty)}_{\pi} T_\eta S_\xi S_\zeta^*) \otimes e_{k+h,l+h}, 
	\end{align*}where $k,l\in\bZ_{\geq0}$, $\xi \in E^{\otimes k}$, $\zeta\in E^{\otimes l}$, $\pi\in\cC$, $\eta\in\alpha(\pi)$.
    Moreover, for all $h\in\bZ$, $j\in\bZ_{\geq 0}$, $\pi,\tau\in\cC$, $x,z\in\cK(\cF_E,\alpha(\pi)\otimes_A\cF_E)$, and $y\in\cK(\cF_E,\alpha(\tau)\otimes_A\cF_E)$, we have 
    \begin{equation}\label{eq: AppB3}
    \bra \theta_{h,\pi}(\bv^{(\infty)}_{\pi}z), \theta_{h+j,\pi}(\bv^{(\infty)}_{\pi}x)\ket = \theta_{h,1}((\bv^{(\infty)}_{\pi}z)^*\bv^{(\infty)}_{\pi}(x\otimes\id_{E^{\otimes j}}) ),
    \end{equation}
    \begin{equation}\label{eq: AppB4}
    \bra \theta_{h+j,\pi}(\bv^{(\infty)}_{\pi}z), \theta_{h,\pi}(\bv^{(\infty)}_{\pi}x)\ket = \theta_{h,1}((\bv_\pi^{(\infty)}(z\otimes\id_{E^{\otimes j}}))^*\bv^{(\infty)}_{\pi}x ),
    \end{equation}
    and
     \begin{align}
    &(\fu^{\cT}\rtimes\bT)_{\pi,\tau}\big( \theta_{h+j,\pi}(\bv^{(\infty)}_{\pi}x)\otimes \theta_{h,\tau}(\bv^{(\infty)}_{\tau}y) \big) \label{eq: AppB1}\\
    &= \theta_{h,\pi\otimes\tau}\big((\id_{\cF_E}\otimes \fu_{\pi,\tau}) (\bv^{(\infty)}_{\pi}(x\otimes\id_{E^{\otimes j}})\otimes \id_\tau^\alpha)\bv^{(\infty)}_{\tau}y  \big),\notag
    \end{align}
    \begin{align}
    &(\fu^{\cT}\rtimes\bT)_{\pi,\tau}\big( \theta_{h,\pi}(\bv^{(\infty)}_{\pi}x)\otimes \theta_{h+j,\tau}(\bv^{(\infty)}_{\tau}y) \big) \label{eq: AppB2}\\
    &= \theta_{h,\pi\otimes\tau}\big((\id_{\cF_E}\otimes \fu_{\pi,\tau}) (\bv^{(\infty)}_{\pi}x\otimes \id_\tau^\alpha) \bv^{(\infty)}_{\tau}(y\otimes\id_{E^{\otimes j}})  \big),\notag
    \end{align}
    \label{item: CircleCrossedProdSubalgebras}
    \item For each $h\in\bZ$ let \begin{equation}\label{eq: zproj}
    z_h \coloneqq \sum_{k=0}^{\infty}p_{k}\otimes e_{k+h,k+h} \in \cL(\cF_E \boxtimes \ell^2(\bZ)) 
    \end{equation}
    in the strict topology.
    Then  $[ z_h, \alpha^\cT(\pi)\rtimes\bT ]=0$ for all $\pi\in\cC$.\label{item: CircleCrossedProdCommutation}
    \item For each $h\in\mathbb{Z}$, we let \[V_h\colon \bigoplus_{k=0}^\infty E^{\otimes k}\boxtimes \mathbb{C}\delta_{k+h}\to\cF_E\] be the unitary isomorphism sending $ \xi\otimes\delta_{k+h}$ to $\xi$ for each $k\geq 0$ and $\xi \in E^{\otimes k}$.
    Then, for each $h\in\bZ_{\geq 0}$, there is a split short exact sequence of $\cC$-cocycle morphisms
    \[
    \begin{tikzcd}
         \sum_{j=0}^{h-1} \theta_{j}(\cK(\cF_E)) 
		\arrow[hookrightarrow,"\subset"]{r} &
		\sum_{j=0}^{h} \theta_{j}(\cK(\cF_E)) \arrow[two heads]{rr}{V_hz_{h}(\cdot)z_{h}V_h^*} &&
		\cK(\cF_E) \arrow[bend left=25]{ll}{\theta_h}.
    \end{tikzcd}
    \]
    \label{item: CircleCrossedProdExactSeq}
    \item The crossed product of $\cT_E$ by the canonical gauge action can be written as an inductive limit\[\cT_E\rtimes\bT = \lim_{h\to\infty} \sum_{j=-h}^{h} \theta_{j}(\cK(\cF_E)).\]\label{item: CircleCrossedProdIndLimit}
    \item By writing $\wh{\gamma}\colon \bZ\to \cB((\alpha^\cT\rtimes\bT)(\pi))^\times$ for the dual $\bZ$-action on $\cT_E\rtimes\bT$, it holds that $\wh{\gamma}_j\theta_{h,\pi}=\theta_{h+j,\pi}$ for all $h,j\in\bZ$ and $\pi\in\cC$. \label{item: CircleCrossedProdDualAction}
\end{enumerate}
\end{lemma}

\begin{proof}
We will first show that $\theta_{h,1_{\cC}}$ restricted to $\cK(\bigoplus_{l=0}^{k}E^{\otimes l})$ is an injective $*$-homomorphism for each $h\in \bZ$ and $k\in\bZ_{\geq 0}$. For this, we apply \cite[Proposition 4.6.3]{BROZ} with $\pi\colon A\ni a\mapsto a\otimes e_{h,h} \in \cT_E\rtimes\bT$ and the map $\tau\colon \bigoplus_{l=0}^{k} E^{\otimes l} \to \cT_E\rtimes\bT$ sending each $\xi\in E^{\otimes l}$ to $S_\xi\otimes e_{l+h,h}$. We now check the compatibility condition in \cite[Proposition 4.6.3]{BROZ}.
Let $0\leq l,l'\leq k$, $\xi\in E^{\otimes l}$, and $\xi'\in E^{\otimes l'}$.
Then 
\begin{align*}
&\tau(\xi)^*\tau(\xi')= S_\xi^*S_{\xi'}\otimes e_{h, l+h}e_{l'+h,h} = \delta_{l,l'}S_{\bra \xi,\xi'\ket}\otimes e_{h,h}=\pi(\bra\xi,\xi'\ket).
\end{align*}
Therefore, for each $k\geq 0$ and $h\in\bZ$, \cite[Proposition 4.6.3]{BROZ} yields that $\theta_{h,1_{\cC}}$ restricted to $\cK(\bigoplus_{l=0}^{k}E^{\otimes l})$ is a well-defined $*$-homomorphism.
Moreover, since $\theta_{h,1_{\cC}}$ restricted to $A$ is injective, \cite[Proposition 4.6.3]{BROZ} shows that $\theta_{h,1_{\cC}}$ restricted to $\cK(\bigoplus_{l=0}^{k}E^{\otimes l})$ is injective, and hence isometric.
Thus, since $\cK(\cF_E)=\lim_{k\to\infty} \cK(\bigoplus_{l=0}^{k}E^{\otimes l})$, $\theta_{h,1_{\cC}}$
is a well-defined isometric $*$-homomorphism as an inductive limit of isometric $*$-homomorphisms.

We will now prove \ref{item: CircleCrossedProdSubalgebras}.
To do this, it suffices to prove \eqref{eq: AppB4}, \eqref{eq: AppB1} and \eqref{eq: AppB2}.
Indeed, \eqref{eq: AppB3} follows by taking adjoints of \eqref{eq: AppB4}. Taking $j=0$ in \eqref{eq: AppB3} and \eqref{eq: AppB1} yields that for each $h\in\mathbb Z$, the family of linear maps $(\theta_{h,\pi})_{\pi\in\cC}$ satisfies the first two conditions in Definition~\ref{def:phiXmaps}.
Finally, naturality of the maps $(\theta_{h,\pi})_{\pi\in\cC}$ follows from the naturality of the isometries $(\bv_\pi^{(\infty)})_{\pi\in\cC}$.
Thus, the family of linear maps $(\theta_{h,\pi})_{\pi\in\cC}$ induces a $\cC$-cocycle morphism.
Since $\theta_{h,1_{\cC}}$ is injective, $\theta_{h}$ is a $\cC$-cocycle embedding.

Therefore, it remains to prove \eqref{eq: AppB4}, \eqref{eq: AppB1} and \eqref{eq: AppB2}.
We will first prove \eqref{eq: AppB4}.
Let $h\in\bZ$ and $j\in\mathbb Z_{\geq 0}$, $\pi\in\cC$, $\eta,\eta'\in\alpha(\pi)$, $k,l,k',l'\in\bZ_{\geq0}$, $\xi\in E^{\otimes k}$, $\zeta\in E^{\otimes l}$, $\xi'\in E^{\otimes k'}$, $\zeta'\in E^{\otimes l'}$.
Since $\bv_\pi^{(\infty)}$ is a unitary, we get 
\begin{align}\label{eq: CircleCrossedProdSubalgebras1}
&
\begin{aligned}
    &\langle\theta_{h+j,\pi}(\bv_\pi^{(\infty)}T_\eta T_\xi T_\zeta^*),\theta_{h,\pi}(\bv_{\pi}^{(\infty)}T_{\eta'}T_{\xi'}T_{\zeta'}^*)\rangle\\
    &= \bra (\bv^{(\infty)}_{\pi}T_\eta S_\xi S_\zeta^*) \otimes e_{k+h+j,l+h+j}, (\bv^{(\infty)}_{\pi} T_{\eta'} S_{\xi'} S_{\zeta'}^*) \otimes e_{k'+h,l'+h}\ket \\ 
   & = (S_\zeta S_{\xi}^* T_\eta^* T_{\eta'} S_{\xi'} S_{\zeta'}^*)\otimes (e_{k+h+j,l+h+j}^*e_{k'+h,l'+h})\\
   &= \delta_{k+j,k'}(S_\zeta S_{\xi}^* T_\eta^* T_{\eta'} S_{\xi'} S_{\zeta'}^*)\otimes e_{l+h+j,l'+h}\\
   &=\delta_{k+j,k'}S_{\zeta\otimes T_\xi^*(\langle \eta,\eta'\rangle\xi')}S_{\zeta'}^*\otimes e_{l+h+j,l'+h}.
\end{aligned}
\end{align}
On the other hand, we have that as $\bv_\pi^{(k)}$ is a unitary for each $k$ 
\begin{align*}
    &\theta_{h,1_{\cC}}((\bv_\pi^{(k+j)}T_\eta T_\xi T_\zeta^*)^*\bv_\pi^{(k')}T_{\eta'}T_{\xi'}T_{\zeta'}^*)\\
    &=\delta_{k+j,k'}\theta_{h,1_{\cC}}(T_\zeta T_\xi^* T_{\langle \eta,\eta'\rangle\xi'}T_{\zeta'}^*)\\
    &=\delta_{k+j,k'} \theta_{h,1_{\cC}}(T_{\zeta\otimes T_{\xi}^*(\langle \eta,\eta'\rangle \xi)} T_{\zeta'}^*)\\
    &=\delta_{k+j,k'}S_{\zeta\otimes T_\xi^*(\langle \eta,\eta'\rangle\xi')}S_{\zeta'}^*\otimes e_{l+h+j,l'+h}.
\end{align*}
Thus \eqref{eq: AppB4} holds for a subset of $\cK(\cF_E,\alpha(\pi)\otimes_A\cF_E)$ such that the closure of its span  is $\cK(\cF_E,\alpha(\pi)\otimes_A \cF_E)$. It thus follows from a direct computation, similar to that of Remark~\ref{rmk: CocycleConj}~\ref{item:isometric}, that as $\theta_{h,1_\cC}$ is an isometry, so is $\theta_{h,\pi}$. Hence $\theta_{h,\pi}$ is well-defined and contractive. Moreover,
\eqref{eq: AppB4} holds for all $x,y\in \cK(\cF_E,\alpha(\pi)\otimes_A \cF_E)$.

We will now show \eqref{eq: AppB1}.
Recall that we denote the inclusion $E^{\otimes k}\otimes_{A}\cF_E\subset \cF_E$ by $\iota_k$. For the following computation it is useful to view $T_\xi$ for $\xi\in E^{\otimes k}$ as an operator in $\cL(\cF_E,E^{\otimes k}\otimes \cF_E)$. Observe the relations
\begin{enumerate}[leftmargin=*,label=(\arabic*)]
    \item $\iota_k\circ T_\xi=S_\xi$ for $\xi\in E^{\otimes k}$,\label{eqn:iota1}
    \item $\bv_\pi^{(\infty)}(\id_\pi^\alpha\otimes \iota_k)=(\iota_k\otimes \id_{\pi}^\alpha)(\id_{E^{\otimes k}}\otimes \bv_\pi^{(\infty)})(\bv_\pi^{(k)}\otimes \id_{\cF_E})$ for $\pi \in \cC$,\label{eqn:iota2}
    \item $S_\xi^*\iota_l=\iota_{l-k}T_\xi^*$ whenever $k\leq l$ and $\xi\in E^{\otimes k}$.\label{eqn:iota3}
\end{enumerate}
Also note that using \ref{eqn:iota1}, for $\xi\in \alpha(\pi)\otimes_A E^{\otimes k}$ for $k\in \bZ_{\geq 0}$ we may equivalently write $\theta_h$ as 
\begin{equation}\label{eqn:iotaequality}
\theta_{h,\pi}(\bv_\pi^{(k)}T_\xi T_\zeta^*)=\bv_{\pi}^{(\infty)}(\id_{\pi}^\alpha\otimes \iota_k)T_\xi S_{\zeta}^* \otimes e_{k+h,l+h}
\end{equation}
whenever $\pi\in \cC$, $h\in \bZ$, $k,l\in \bZ_{\geq 0}$, $\xi\in \alpha(\pi)\otimes_A E^{\otimes k}$ and $\zeta\in E^{\otimes l}$. Now for $\pi \in \cC$, $h\in \bZ$, $k,k',l,l',j\in \bZ_{\geq 0}$, $\xi \in \alpha(\pi)\otimes_A E^{\otimes k}$, $\zeta\in E^{\otimes l}$, $\xi'\in \alpha(\tau)\otimes_A E^{\otimes k'}$, $\zeta'\in E^{\otimes l'}$ we have that
\begin{align*}
    & (\fu^\cT\rtimes\bT)_{\pi,\tau}(\theta_{h+j,\pi}(\bv_\pi^{(k)}T_\xi T_\zeta^*)\otimes\theta_{h,\tau}(\bv_\tau^{(k')}T_{\xi'}T_{\zeta'}^*))\\
    &\stackrel{\eqref{eqn:iotaequality}}{=}\fu_{\pi,\tau}^\cT \bigl( \bv_{\pi}^{(\infty)}(\id_{\pi}^\alpha\otimes\iota_k)T_\xi S_\zeta ^*\otimes \bv_\tau^{(\infty)}(\id_\tau^\alpha\otimes \iota_{k'})T_{\xi'}S_{\zeta'}^* \bigr) \\
    &\qquad\otimes e_{k+h+j,l+h+j}e_{k'+h,l'+h}\\
    & \  \ =\delta_{k',l+j}\fu_{\pi,\tau}^\cT \bigl( \bv_{\pi}^{(\infty)}(\id_{\pi}^\alpha\otimes\iota_k)T_\xi S_\zeta ^*\otimes \bv_\tau^{(\infty)}(\id_\tau^\alpha\otimes \iota_{k'})T_{\xi'}S_{\zeta'}^* \bigr) \otimes e_{k+h+j,l'+h}\\
    & \ \stackrel{\eqref{eq: TensoratorToeplitz}}{=}\delta_{k',l+j} \bigl( (\id_{\cF_E}\otimes \fu_{\pi,\tau})(\bv_{\pi}^{(\infty)}(\id_{\pi}^\alpha\otimes\iota_k)T_\xi S_\zeta ^* \otimes \id_{\tau}^\alpha) \\
    & \qquad \bv_\tau^{(\infty)}(\id_\tau^\alpha\otimes \iota_{k'})T_{\xi'}S_{\zeta'}^* \bigr) \otimes e_{k+h+j,l'+h}\\
    &\ \ \stackrel{\ref{eqn:iota2}}{=}\delta_{k',l+j} \bigl( (\id_{\cF_E}\otimes \fu_{\pi,\tau})(\bv_{\pi}^{(\infty)}(\id_{\pi}^\alpha\otimes\iota_k)T_\xi S_\zeta ^* \otimes \id_{\tau}^\alpha)\\
    &\qquad
    (\iota_{l+j}\otimes \id_\tau^\alpha)(\id_{E^{\otimes l+j}}\otimes \bv_\tau^{(\infty)})
    T_{\bv_\tau^{(l+j)}(\xi')}S_{\zeta'}^* \bigr) \otimes e_{k+h+j,l'+h}\\
    &\ \ \stackrel{\ref{eqn:iota3}}{=}\delta_{k',l+j} \bigl( (\id_{\cF_E}\otimes \fu_{\pi,\tau})(\bv_{\pi}^{(\infty)}(\id_{\pi}^\alpha\otimes\iota_k)T_\xi \iota_jT_\zeta ^* \otimes \id_{\tau}^\alpha)(\id_{E^{\otimes l+j}}\otimes \bv_\tau^{(\infty)}) \\
    &\qquad T_{\bv_\tau^{(l+j)}(\xi')}S_{\zeta'}^* \bigr) \otimes e_{k+h+j,l'+h}\\
    &\ \ =\delta_{k',l+j} \bigl( (\id_{\cF_E}\otimes \fu_{\pi,\tau})(\bv_{\pi}^{(\infty)}(\id_{\pi}^\alpha\otimes\iota_{k+j})\otimes \id_\tau^\alpha){T_\xi T_\zeta ^*} (\id_{E^{\otimes l+j}}\otimes \bv_\tau^{(\infty)}) \\
    &\qquad T_{\bv_\tau^{(l+j)}(\xi')}S_{\zeta'}^* \bigr) \otimes e_{k+h+j,l'+h}\\
    &\ \ =\delta_{k',l+j} \bigl( (\id_{\cF_E}\otimes \fu_{\pi,\tau})(\bv_{\pi}^{(\infty)}(\id_{\pi}^\alpha\otimes\iota_{k+j})\otimes \id_\tau^\alpha)(\id_{\alpha(\pi)\otimes E^{\otimes k+j}}\otimes \bv_\tau^{(\infty)}) \\
    &\qquad {T_\xi T_\zeta ^*} T_{\bv_\tau^{(l+j)}(\xi')}S_{\zeta'}^* \bigr) \otimes e_{k+h+j,l'+h}\\
    &\ \ =\delta_{k',l+j} \bigl( (\id_{\cF_E}\otimes \fu_{\pi,\tau})(\bv_{\pi}^{(\infty)}(\id_{\pi}^\alpha\otimes\iota_{k+j})\otimes \id_\tau^\alpha)(\id_{\alpha(\pi)\otimes E^{\otimes k+j}}\otimes \bv_\tau^{(\infty)}) \\
    &\qquad T_{\xi\otimes T_\zeta^*\bv_\tau^{(l+j)}(\xi')}S_{\zeta'}^* \bigr) \otimes e_{k+h+j,l'+h}\\
    &\ \ \stackrel{\ref{eqn:iota2}}{=}\delta_{k',l+j} \bigl( (\id_{\cF_E}\otimes \fu_{\pi,\tau})((\iota_{k+j}\otimes \id_{\pi}^\alpha)(\id_{E^{\otimes k+j}}\otimes \bv_\pi^{(\infty)})(\bv_\pi^{(k+j)}\otimes \id_{\cF_E})\otimes \id_{\tau}^\alpha)\\
    &\qquad(\id_{\alpha(\pi)\otimes E^{\otimes k+j}}\otimes \bv_\tau^{(\infty)}) T_{\xi\otimes T_{\zeta}^* (\bv_\tau^{(l+j)}(\xi'))}S_{\zeta'}^* \bigr) 
    \otimes e_{k+h+j,l'+h}\\
    &\ \ =\delta_{k',l+j}\bigl((\iota_{k+j}\otimes \id_{\pi\otimes \tau}^\alpha)(\id_{E^{\otimes k+j}}\otimes \bv_{\pi\otimes \tau}^{(\infty)})\\
    &\qquad T_{(\id_{E^{\otimes k+j}}\otimes \fu_{\pi,\tau})(\bv_\pi^{(k+j)}\otimes \id_{\tau}^\alpha)(\xi\otimes T_{\zeta}^*(\bv_\tau^{(l+j)}(\xi')))}S_{\zeta'}^* \bigr) \otimes e_{k+h+j,l'+h}\\
    &\ \ \stackrel{\ref{eqn:iota2}}{=}\delta_{k',l+j} \bigl( \bv_{\pi\otimes \tau}^{(\infty)}(\id_{\pi\otimes \tau}^\alpha\otimes \iota_{k+j})\\
    &\qquad T_{\bv_{\pi\otimes \tau}^{(k+j)*}(\id_{E^{\otimes k+j}}\otimes \fu_{\pi,\tau})(\bv_{\pi}^{(k+j)}\otimes \id_{\tau}^\alpha)(\xi\otimes T_{\zeta}^*(\bv_{\tau}^{(l+j)}(\xi')))}S_{\zeta'}^* \bigr) \otimes e_{k+h+j,l'+h},
\end{align*}
where we used the coherence of $(\bv_\pi^{(\infty)})_{\pi\in\cC}$ in the second to last equality.
On the other hand we have
\begin{align*}
    &\theta_{h,\pi\otimes \tau}\bigl( (\id_{\cF_E}\otimes \fu_{\pi,\tau})(\bv_\pi^{(k)}(T_\xi T_\zeta^*\otimes \id_{E^{\otimes j}})\otimes \id_{\tau}^\alpha)\bv_\tau^{(k')}T_{\xi'}T_{\zeta'}^* \bigr)\\
    & \ \ =\delta_{k',l+j}\theta_{h,\pi\otimes\tau}\bigl( (\id_{E^{\otimes k+j}}\otimes \fu_{\pi,\tau})(\bv_\pi^{(k+j)}\otimes \id_{\tau}^\alpha) T_\xi T_\zeta^* \bv_\tau^{(l+j)}T_{\xi'}T_{\zeta'}^* \bigr)\\
& \ \ =\delta_{k',l+j}\theta_{h,\pi\otimes\tau}\bigl(T_{(\id_{E^{\otimes k+j}}\otimes \fu_{\pi,\tau})(\bv_\pi^{(k+j)}\otimes \id_{\tau}^\alpha) ( \xi \otimes T_\zeta^* (\bv_\tau^{(l+j)}(\xi')) ) }T_{\zeta'}^*\bigr)\\
    &\stackrel{\eqref{eqn:iotaequality}}{=}\delta_{k',l+j}\bv_{\pi\otimes \tau}^{(\infty)}(\id_{\pi\otimes \tau}^\alpha\otimes \iota_{k+j})\\
    &\qquad T_{\bv_{\pi\otimes \tau}^{(k+j)*}(\id_{E^{\otimes k+j}}\otimes \fu_{\pi,\tau})(\bv_{\pi}^{(k+j)}\otimes \id_{\tau}^\alpha)(\xi\otimes T_{\zeta}^*(\bv_{\tau}^{(l+j)}(\xi')))}S_{\zeta'}^* \otimes e_{k+h+j,l'+h}.
\end{align*}
By linearity and continuity of each $\theta_{h,\pi}$ map, this shows \eqref{eq: AppB1}.

Before proceeding, note that \eqref{eq: AppB1} is equivalent to saying that for all $\pi,\tau\in \cC$, $h\in \bZ$, $j\in \bZ_{\geq 0}, x\in \cK(\cF_E,\cF_E\otimes_A\alpha(\pi))$ and $y\in \cK(\cF_E,\cF_E\otimes \alpha(\tau))$ one has that
\begin{align}
    &(\fu^\cT\rtimes \bT)_{\pi,\tau}(\theta_{h+j,\pi}(x)\otimes \theta_{h,\tau}(y))\label{eq:Lemmatech1}\\ &=\theta_{h,\pi\otimes \tau}((\id_{\cF_E}\otimes \fu_{\pi,\tau})(((\id_{\cF_E}\otimes\bv_\pi^{(j)})(x\otimes \id_{E^{\otimes j}}))\otimes \id_{\tau}^\alpha)y).\notag
\end{align}
We now turn to \eqref{eq: AppB2} for which we will use the bar-notation of Lemma \ref{lem:barnotation}. For $\pi,\tau\in \cC$, $h\in \bZ$, $j\in \bZ_{\geq 0}$, $x\in \cK(\cF_E,\cF_E\otimes_A\alpha(\pi))$ and $y\in \cK(\cF_E,\cF_E\otimes \alpha(\tau))$ we note first that using naturality, we get that
\begin{align*}
&\overline{(\id_{\cF_E}\otimes \bv_{\tau}^{(j)})(y\otimes \id_{E^{\otimes j}})}\\
&=(\iota_j\otimes \id_{\ltau}^\alpha)(y^*\otimes \id_{E^{\otimes j}}\otimes \id_\ltau^\alpha)(\id_{\cF_E}\otimes\bv_\tau^{(j)*}\otimes \id_{\ltau}^\alpha)(\iota_j^*\otimes \id_{\tau}^\alpha\otimes \id_{\ltau}^\alpha)(\id_{\cF_E} \otimes \overline{R}_\tau^\alpha)\\
&=(\iota_j\otimes\id_\ltau^\alpha)(y^*\otimes \bv_{\ltau}^{(j)})(\id_{\cF_E}\otimes \overline{R}_{\tau}^\alpha\otimes \id_{E^{\otimes j}})\iota_j^*\\
&=(\id_{\cF_E}\otimes \bv_{\ltau}^{(j)})(\overline{y}\otimes \id_{E^{\otimes j}}).
\end{align*}
Therefore, it follows that
\begin{align*}
&\overline{(\fu^\cT\rtimes\bT)_{\pi,\tau}(\theta_{h,\pi}(x)\otimes \theta_{h+j,\tau}(y))}\\
&=(\alpha^\cT\rtimes \bT)(\nu_{\pi,\tau})(\fu^\cT\rtimes \bT)_{\ltau,\lpi}(\overline{\theta_{h+j,\tau}(y)}\otimes \overline{\theta_{h,\pi}(x)})\\
&=(\alpha^\cT\rtimes \bT)(\nu_{\pi,\tau})(\fu^\cT\rtimes \bT)_{\ltau,\lpi}(\theta_{h+j,\ltau}(\overline{y})\otimes \theta_{h,\lpi}(\overline{x}))\\
&=(\alpha^\cT\rtimes \bT)(\nu_{\pi,\tau})\theta_{h,\ltau\otimes\lpi}((\id_{\cF_E}\otimes \fu_{\ltau,\lpi})(((\id_{\cF_E}\otimes \bv_{\ltau}^{(j)})(\overline{y}\otimes \id_{E^{\otimes j}}))\otimes \id_{\lpi}^\alpha)\overline{x})\\
&=(\alpha^\cT\rtimes \bT)(\nu_{\pi,\tau})\theta_{h,\ltau\otimes\lpi}((\id_{\cF_E}\otimes \fu_{\ltau,\lpi})(\overline{((\id_{\cF_E}\otimes \bv_{\tau}^{(j)})(y\otimes \id_{E^{\otimes j}}))}\otimes \id_{\lpi}^\alpha)\overline{x})\\
&=\theta_{h,\overline{\pi\otimes \tau}}((\id_{\cF_E}\otimes \alpha(\nu_{\pi,\tau})\fu_{\ltau,\lpi})(\overline{((\id_{\cF_E}\otimes \bv_{\tau}^{(j)})(y\otimes \id_{E^{\otimes j}}))}\otimes \id_{\lpi}^\alpha)\overline{x})\\
&=\theta_{h,\overline{\pi\otimes \tau}}(\overline{(\id_{\cF_E}\otimes \fu_{\pi,\tau})(x\otimes \id_\tau^\alpha)((\id_{\cF_E}\otimes \bv_{\tau}^{(j)})(y\otimes \id_{E^{\otimes j}}))})\\
&=\overline{\theta_{h,\pi\otimes \tau}((\id_{\cF_E}\otimes \fu_{\pi,\tau})(x\otimes \id_\tau^\alpha)((\id_{\cF_E}\otimes \bv_{\tau}^{(j)})(y\otimes \id_{E^{\otimes j}})))}
\end{align*}
where the first and sixth equalities follow from Lemma \ref{lem:barnotation}, the second and last equalities are by \cite[Proposition 1.16]{StableUniqUTC}, the third equality is by \eqref{eq:Lemmatech1}, and the fourth equality is by the previous computation. As $\overline{\cdot}$ is an isomorphism, the identity \eqref{eq: AppB2} follows.

We now prove \ref{item: CircleCrossedProdCommutation}.
Indeed, for all $j\in\bZ$, $k,l\in\bZ_{\geq0}$, $\xi \in E^{\otimes k}$, $\zeta\in E^{\otimes l}$, $\eta\in\alpha(\pi)$, we have
	\begin{align*}
		&
		( \bv^{(\infty)}_{\pi} T_{\eta} S_\xi S_\zeta^* \otimes e_{k+j,l+j} ) z_h
		= 
		\sum_{i=0}^{\infty} \delta_{l+j,i+h} \bv^{(\infty)}_{\pi} T_{\eta} S_\xi S_\zeta^* p_{i} \otimes e_{k+j,l+j} 
		\\={}& 
        \delta_{l+j\geq h}
		\bv^{(\infty)}_{\pi} T_{\eta} S_\xi S_\zeta^* p_{l+j-h} \otimes e_{k+j,l+j} 
		= 
		\delta_{j\geq h} \bv^{(\infty)}_{\pi} T_{\eta} S_\xi S_\zeta^* p_{l+j-h} \otimes e_{k+j,l+j} 
		\\={}& 
		\delta_{j\geq h} \bv^{(\infty)}_{\pi} T_{\eta} p_{k+j-h} S_\xi S_\zeta^* \otimes e_{k+j,l+j} 
		= 
		\sum_{i=0}^{\infty} \delta_{k+j,i+h} \bv^{(\infty)}_{\pi} T_{\eta} p_{i} S_\xi S_\zeta^* \otimes e_{k+j,l+j} 
		\\={}&
		\sum_{i=0}^{\infty} \delta_{k+j,i+h} (p_{i}\otimes\id^\alpha_{\pi}) \bv^{(\infty)}_{\pi} T_{\eta} S_\xi S_\zeta^* \otimes e_{k+j,l+j} 
		\\={}& 
		(z_h\otimes\id_\pi^\alpha)_{132} ( \bv^{(\infty)}_{\pi} T_{\eta} S_\xi S_\zeta^* \otimes e_{k+j,l+j} ) , 
	\end{align*}
    where, for $a,b\in\bR$, we set $\delta_{a\geq b}\coloneqq 1$ if $a\geq b$ and $\delta_{a\geq b}=0$ if $a<b$.

We will now prove \ref{item: CircleCrossedProdExactSeq}.
Note that for any $j,h\in\bZ$ with $j\leq h$, we have $\theta_{j}(\cK(\cF_E))\theta_{h}(\cK(\cF_E)) \subset \theta_{j}(\cK(\cF_E))$. Indeed,
	for $k,l,k',l'\in\bZ_{\geq0}$, $\xi \in E^{\otimes k}$, $\zeta\in E^{\otimes l}$, $\xi' \in E^{\otimes k'}$, $\zeta'\in E^{\otimes l'}$ we have that
    	\begin{align*}
		\theta_{j,1_\cC}(T_{\xi'}T_{\zeta'}^*)\theta_{h,1_\cC}(T_{\xi}T_{\zeta}^*) 
		&= 
		(S_{\xi'}S_{\zeta'}^* \otimes e_{k'+j,l'+j}) 
        (S_{\xi}S_{\zeta}^*\otimes e_{k+h,l+h} )\\
        &=
        \delta_{l'+j, k+h} S_{\xi'} (S_{\xi}^*S_{\zeta'})^*S_{\zeta}^* \otimes e_{k'+j,l+h}.
        \end{align*}
    Now when $l'+j=k+h$ and $j\leq h$ we have that $k\leq l'$ and thus setting $\zeta''\coloneqq S_\xi^* \zeta' \in E^{\otimes l'-k}$ we have that
    \[
    \theta_{j,1_\cC}(T_{\xi'}T_{\zeta'}^*)\theta_{h,1_\cC}(T_{\xi}T_{\zeta}^*) = \delta_{l'+j, k+h} S_{\xi'} S_{\zeta\otimes\zeta''}^* \otimes e_{k'+j,(l+l'-k)+j} .
    \]
	Thus, for any $j\in\bZ$, inductively on $h\geq 1$, we see that $\sum_{i=j}^{j+h}\theta_{i,1_{\cC}}(\cK(\cF_E))$ is a well-defined C$^*$-subalgebra of $\cT_E\rtimes\bT$ and contains $\sum_{i=j}^{j+h-1} \theta_{i,1_{\cC}}(\cK(\cF_E))$ as a closed ideal.
    Moreover, using the induced action on the image of a $\cC$-cocycle morphism as described in Remark~\ref{rmk: ActionImageCocMor}, we can also see that $\sum_{i=j}^{j+h} \theta_{i,1_{\cC}}(\cK(\cF_E))$ has a well-defined $\cC$-action that sends each $\pi\in\cC$ to $\sum_{i=j}^{j+h} \theta_{i,\pi}(\cK(\cF_E,\cF_E\otimes_A\alpha(\pi)))$ such that the inclusions $\sum_{i=j}^{j+h} \theta_{i,\pi}(\cK(\cF_E,\cF_E\otimes_A\alpha(\pi))) \subset \alpha^\cT(\pi)\rtimes\bT$ form a $\cC$-cocycle embedding $\sum_{i=j}^{j+h} \theta_i(\cK(\cF_E)) \to \cT_E\rtimes\bT$.

    For each $h\in\bZ_{\geq0}$, 
	we have the $\cC$-cocycle morphism
    \begin{equation}\label{eq: QuotientCircleCocMorp}
    V_hz_{h}(\cdot)z_{h}V_h^* \colon \sum_{j=0}^{h}\theta_{j}(\cK(\cF_E)) \to \cK(\cF_E),
    \end{equation}defined via the family of linear maps
    \[V_{h,\pi}z_{h,\pi}(\cdot)z_{h}V_{h}^*\colon\sum_{j=0}^{h}\theta_{j}(\cK(\cF_E,\cF_E\otimes_A\alpha(\pi))) \to \cK(\cF_E,\cF_E\otimes_A\alpha(\pi)),
    \]where $V_{h,\pi}=(V_h\otimes\id_\pi^\alpha)(\cdot)_{132}$ (i.e., $V_{h,\pi}(\xi\otimes e_{k+h}) = \xi$ for $k\geq 0$ and $\xi\in E^{\otimes k}\otimes_A\alpha(\pi)$) and $z_{h,\pi}=(z_h\otimes\id_\pi^\alpha)_{132}$ for each $\pi\in\cC$.\footnote{Recall the leg notation from Section~\ref{sect: QuantumGroups}.}

    Since $V_h$ is a unitary isomorphism and $z_h$ is a projection, the map in \eqref{eq: QuotientCircleCocMorp} immediately satisfies the conditions in Definition~\ref{def:phiXmaps} by \ref{item: CircleCrossedProdCommutation}.
    Thus, \eqref{eq: QuotientCircleCocMorp} defines a $\cC$-cocycle morphism.
    Moreover, for $0\leq j\leq h$, $k,l\in\bZ_{\geq0}$, $\xi\in E^{\otimes k}$, $\zeta\in E^{\otimes l}$, $\pi\in\Irr(\cC)$, $\eta\in\alpha(\pi)$, we have
	\begin{align*}
		&
		V_{h,\pi}z_{h,\pi} ( (\bv^{(\infty)}_\pi T_\eta S_{\xi}S_{\zeta}^*)\otimes e_{k+j,l+j} ) z_{h}V_{h}^* \\
		={}&
		V_{h,\pi}\Bigl(\sum_{k',l'=0}^{\infty} (\bv_\pi^{(\infty)} T_\eta p_{k'}S_{\xi}S_{\zeta}^* p_{l'})\otimes e_{k'+h,k'+h}e_{k+j,l+j}e_{l'+h,l'+h}\Bigr)V_{h}^*\\
        ={}& \delta_{k+j\geq h}\delta_{l+j\geq h} V_{h,\pi}\Bigl((\bv_\pi^{(\infty)} T_\eta p_{k+j-h}S_{\xi}S_{\zeta}^* p_{l+j-h})\otimes e_{k+j,l+j}\Bigr)V_{h}^*
        \\={}& \delta_{j,h}V_{h,\pi}\Bigl((\bv_\pi^{(\infty)} T_\eta p_k S_{\xi}S_{\zeta}^*p_l)\otimes e_{k+j,l+j}\Bigr)V_{h}^*
		\\={}&
        \delta_{j,h}\bv_\pi^{(\infty)} T_\eta T_{\xi}T_{\zeta}^*.
	\end{align*}This shows that \eqref{eq: QuotientCircleCocMorp} is surjective and its kernel can be identified with $\sum_{j=0}^{h-1}\theta_{j}(\cK(\cF_E))$. Also, the composition \[V_hz_h\theta_h(\cdot)z_hV_h^*\colon \cK(\cF_E)\to \sum_{j=0}^{h}\theta_{j}(\cK(\cF_E))\to \cK(\cF_E)\] equals $\id_{\cK(\cF_E)}$.
    Indeed, for any $\pi\in\cC$, $\eta\in\alpha(\pi)$, $k,l\in\mathbb{Z}_{\geq0}$, $\xi\in E^{\otimes k}$, and $\zeta\in E^{\otimes l}$, we have
    \begin{align*}
    &V_{h,\pi}z_{h,\pi}\theta_{h,\pi}(\bv_\pi^{(\infty)}T_\eta T_\xi T_\zeta^*)z_{h}V_{h}^* \\&= V_{h,\pi}z_{h,\pi}\Bigl( (\bv_\pi^{(\infty)}T_\eta S_\xi S_\zeta^*)\otimes e_{k+h,l+h}\Bigr) z_{h}V_{h}^*\\
    &= V_{h,\pi}\Bigl(\sum_{k',l'=0}^\infty \bv_\pi^{(\infty)}T_\eta p_{k'}S_\xi S_\zeta^*p_{l'}\otimes e_{k'+h,k'+h}e_{k+h,l+h}e_{l'+h,l'+h}\Bigr) V_{h}^*\\
    &= V_{h,\pi} \Bigl(\bv_\pi^{(\infty)}T_\eta p_{k}S_\xi S_\zeta^*p_{l}\otimes e_{k+h,l+h} \Bigr)V_{h}^*\\
    &= \bv_\pi^{(\infty)}T_\eta T_\xi T_\zeta^*.
    \end{align*}
    This finishes the proof of \ref{item: CircleCrossedProdExactSeq}.
    
    The statement in \ref{item: CircleCrossedProdIndLimit} follows since \eqref{eq: CrossedProductToeplitz} gives that the $\cC$-cocycle embeddings \[\sum_{j=-h}^{h} \theta_{j}(\cK(\cF_E)) \subset \sum_{j=-h-1}^{h+1} \theta_{j}(\cK(\cF_E)) \subset \cT_E\rtimes\bT\] induce $\cT_E\rtimes\bT = \lim_{h\to\infty} \sum_{j=-h}^{h} \theta_{j}(\cK(\cF_E))$.
    It remains to show \ref{item: CircleCrossedProdDualAction}.
    Let $h,j\in\mathbb{Z}$, $\pi\in\Irr(\cC)$, $k,l\in\mathbb Z_{\geq 0}$, $\xi\in E^{\otimes k}$, $\zeta\in E^{\otimes l}$, and $\eta\in\alpha(\pi)$.
    We then have 
    \begin{align*}
        & \wh{\gamma}_j\theta_{h,\pi}(\bv_\pi^{(\infty)}T_\eta T_\xi T_\eta^*)=\wh{\gamma}_j(\bv_\pi^{(\infty)}T_\eta S_\xi S_\zeta^*\otimes e_{k+h,l+h})\\
        &\stackrel{\eqref{eq: DualActionFormula}}{=} \bv_\pi^{(\infty)}T_\eta S_\xi S_\zeta^*\otimes e_{k+h+j,l+h+j}=\theta_{h+j,\pi}(\bv_\pi^{(\infty)}T_\eta T_\xi T_\eta^*).
    \end{align*}By continuity, we then get $\wh\gamma_j\theta_{h,\pi}=\theta_{h+j,\pi}$.
\end{proof}

\section{Outer actions with the QAP}\label{sect: outerQAP}

\begin{defn}\label{defn: CGConj}
Let $G$ be a locally compact group and $\gamma\colon G\curvearrowright A$ and $\delta\colon G\curvearrowright B$ be $G$-C$^*$-algebras. Let $\cC$ be a unitary tensor category and $(\alpha,\fu)\colon \cC\rightarrow \Cor^G(A,\gamma)$ and $(\beta,\fv)\colon \cC\rightarrow \Cor^G(B,\delta)$ be $\cC$-actions. Then a \emph{$(\cC,G)$-cocycle morphism} is a $\cC$-cocycle morphism $\phi\colon (A,\alpha,\fu)\rightarrow (B,\beta,\fv)$ such that 
\[
\phi_\pi\gamma_g=\delta_g\phi_\pi
\]
for all $g\in G$ and $\pi\in\cC$.
If $\phi$ is in fact a $\cC$-cocycle conjugacy, we will write $(A,\alpha,\fu,\gamma)\cong (B,\beta,\fv,\delta)$.
\end{defn}
Recall that for a $\cC$-C$^*$-algebra $(A,\alpha,\fu)$ and a nondegenerate, faithful $\cC$-$(A,A)$-correspondence $(E,\varphi,\bv)$, we have a unitary tensor functor $(\alpha^\cT,\fu^\cT)\colon \cC\rightarrow \Cor^\bT(\cT_E)$. In particular, by Lemma \ref{lem:crossprodfunctor}, we have an induced action \[(\alpha^\cT\rtimes \bT,\fu^\cT\rtimes \bT)\colon \cC\rightarrow \Cor^\bZ(\cT_E\rtimes \bT)\] after applying the crossed product functor.
\begin{lemma}\label{lem:crossproductAQAP}
Let $\cC$ be a unitary tensor category, $(A,\alpha,\fu)$ be a $\sigma$-unital $\cC$-C$^*$-algebra, and $(E,\varphi,\bv)$ be a nondegenerate, faithful $\cC$-$(A,A)$-correspondence that is countably generated as a Hilbert $A$-module. If $(\alpha,\fu)$ has the amplified QAP then so does $(\alpha^\cT\rtimes\bT,\fu^\cT\rtimes \bT)$.
\end{lemma}

\begin{proof}
To show that the $\cC$-action $(\alpha^\cT\rtimes\bT,\fu^\cT\rtimes\bT)$ has the amplified QAP, we will use Lemma~\ref{lemma: CircleCrossedProd}, together with the permanence properties of the amplified QAP.
Recall from Lemma~\ref{lemma: CircleCrossedProd} \ref{item: CircleCrossedProdSubalgebras} that for each $h\in\bZ$, we have a $\cC$-cocycle embedding \[\theta_h\colon (\cK(\cF_E),\alpha^{\cF_E},\fu^{\cF_E}) \to (\cT_E\rtimes\bT,\alpha^\cT\rtimes \bT, \fu^\cT\rtimes\bT).\]
Moreover, by recalling $z_h \coloneqq \sum_{k=0}^{\infty}p_{k}\otimes e_{k+h,k+h} \in \cL(\cF_E \boxtimes \ell^2(\bZ))$ from \eqref{eq: zproj} for each $h\in\bZ$ and the unitary isomorphism $V_h$ from Lemma~\ref{lemma: CircleCrossedProd} \ref{item: CircleCrossedProdExactSeq}, we have split short-exact sequences
    \[
    \begin{tikzcd}
         \sum_{j=0}^{h-1} \theta_{j}(\cK(\cF_E)) 
		\arrow[hookrightarrow]{r} &
		\sum_{j=0}^{h} \theta_{j}(\cK(\cF_E)) \arrow[two heads]{rr}{V_hz_{h}(\cdot)z_{h}V_h^*} &&
		\cK(\cF_E) \arrow[bend left=25]{ll}{\theta_h}.
    \end{tikzcd}
    \]
    Since $\cF_E$ is full, it is a $\cC$-$(\cK(\cF_E),A)$-Morita equivalence.\footnote{That it is $\cC$-equivariant is just by the definition of the $\cC$-action on $\cK(\cF_E)$.}
    Then, it follows from the $\sigma$-unitality of $A$, and $\sigma$-unitality of $\cK(\cF_E)$ (which is a consequence of the countable generation of $\cF_E$), and Proposition~\ref{prop_QAP_Morita} that the amplified QAP of $(\alpha,\fu)$ implies the amplified QAP of the $\cC$-action on $\cK(\cF_E)$. 
	Applying Proposition~\ref{prop_QAP_permanence_exact} to the split exact sequence above, we see the amplified QAP of the $\cC$-action on $\sum_{j=0}^{h} \theta_{j}(\cK(\cF_E))$ inductively on $h\in\bZ_{\geq0}$. 
	Then, for any $h\in\bZ_{\geq0}$, we see the amplified QAP of the $\cC$-action on $\sum_{j=-h}^{h} \theta_{j}(\cK(\cF_E))$ because this is $\cC$-cocycle conjugate to $\sum_{j=0}^{2h} \theta_{j}(\cK(\cF_E))$ via $\widehat{\gamma}_h$.
    Furthermore, combining Lemma~\ref{lemma: CircleCrossedProd} \ref{item: CircleCrossedProdIndLimit} and Lemma~\ref{lem_QAP_permanence} \ref{item_lem_QAP_permanence_ind} yields that the $\cC$-action $(\alpha^\cT\rtimes\bT,\fu^\cT\rtimes\bT)$ has the amplified QAP.
\end{proof}

\begin{lemma}\label{lem_aQAP_permanence_cross_ISA}
	Let $A$ be a $\sigma$-unital C$^*$-algebra, $\Gamma$ be a countable discrete amenable group, $\gamma\colon\Gamma\to\Aut(A)$ be a $\Gamma$-action, and $(\alpha,\fu)\colon\cC\to\Cor^{\Gamma}(A, \gamma)$ be a unitary tensor functor. 
	Suppose that there is a $\Gamma$-equivariant, $\bC$-linear map 
	\begin{align}\label{eq_lem_aQAP_permanence_cross_ISA}
		&
		\fs\colon \ell^2(\Gamma)\to \frac{\bigcap_{\pi\in\cC} A_\infty\cap\alpha(\pi)'}{A_\infty\cap A^\bot}
	\end{align}
	such that $\fs_{v}^*\fs_w = \bra v, w\ket$ for all $v,w\in\ell^2(\Gamma)$. 
	Then, \[(\alpha\rtimes\Gamma,\fu\rtimes\Gamma)\colon \cC\to \Cor(A\rtimes \Gamma)\] has the amplified QAP if $(\alpha,\fu)$ has the amplified QAP.\footnote{Here we view $\alpha$ as a functor into $\Cor(A)$.}
\end{lemma}

\begin{proof}
Let $0<\varepsilon<1$, $m\in\bN$, $g_1,\ldots,g_m\in\Gamma$, $\upsilon_1,\ldots,\upsilon_m\in\Irr(\cC)$, and $\eta_k\in\alpha(\upsilon_k)$ with $\|\eta_k\|\leq 1$ for $k=1,\ldots,m$.
By the amenability of $\Gamma$, let $F\subset\Gamma$ be a finite set such that
\begin{equation}\label{item_lem_aQAP_permanence_cross_ISA_1}
1-\frac{|F\cap g_k F|}{|F|}\leq \varepsilon, \ \text{for} \ 1\leq k\leq m.    
\end{equation}

Let $(\xi_i)_{i\in I}$ be a contractive net witnessing the amplified QAP of $(\alpha,\fu)$.
We then let $i\in I$ such that
\begin{equation}\label{item_lem_aQAP_permanence_cross_ISA_2}
\| T^*_{\xi_i} \bU^{\alpha,\infty}_{\upsilon_k} (\gamma_{f^{-1}}(\eta_k) \otimes \xi_i ) - \gamma_{f^{-1}}(\eta_k) \| \leq \varepsilon, \ \text{for} \ 1\leq k\leq m, \ f\in F.\footnote{ Note that instead of the notation suggested by Definition~\ref{defn: EquivCorr}, we abuse notation and write $\gamma$ for the action on $\alpha(\pi)$ for each $\pi\in\cC$.}
\end{equation}

We write $(e_g)_{g\in \Gamma}$ for the standard orthonormal basis of $\ell^2(\Gamma)$. 
For each $g\in\Gamma$, we lift $\fs_{e_g}$ to a bounded sequence $(s_{g,n})_{n\in\bN}$.
Then, using the inner product condition of the map in \eqref{eq_lem_aQAP_permanence_cross_ISA}, we take $n\in\mathbb N$ such that for any $1\leq k\leq m$ and any $f,f'\in F$ we have
\begin{equation}\label{item_lem_aQAP_permanence_cross_ISA_3}
\| s_{f,n}^* s_{g_kf',n} \eta_k - \delta_{f,g_kf'} \eta_k \| |F| \leq \varepsilon\geq \| s_{f,n}^* s_{f',n} \gamma_{f'}(\xi_i) - \delta_{f,f'} \gamma_{f'}(\xi_i) \| |F|.
\end{equation}
Moreover, since $\fs$ is a $\Gamma$-equivariant map into $\frac{\bigcap_{\pi\in\cC} A_\infty\cap\alpha(\pi)'}{A_\infty\cap A^\bot}$, letting $n$ larger if necessary we can also ensure that
\begin{equation}\label{item_lem_aQAP_permanence_cross_ISA_4}
\| \eta_k\gamma_{g_k}(s_{f,n}) - \eta_k s_{g_k f,n} \| |F| \leq \varepsilon    
\end{equation} and
\begin{equation}\label{item_lem_aQAP_permanence_cross_ISA_5}
\| \eta_k s_{g_kf,n} - s_{g_kf,n} \eta_k \| |F| \leq \varepsilon, 
\end{equation}for any $1\leq k\leq m$ and $f\in F$.

We set $\xi_{i,F,n} \coloneqq  |F|^{-1/2}\sum_{f\in F} s_{f,n}\gamma_f(\xi_i)$ and note that
	\begin{align*}
		&
		\| \bra \xi_{i,F,n}, \xi_{i,F,n}\ket \|
		\leq 
		\sum_{f,f'\in F} |F|^{-1} \| \bra s_{f,n} \gamma_f(\xi_i) , s_{f',n} \gamma_{f'}(\xi_i) \ket \|\\
        & = \sum_{f,f'\in F} |F|^{-1} \| \bra \gamma_f(\xi_i) , s_{f,n}^*s_{f',n} \gamma_{f'}(\xi_i) \ket \|\\
        &\stackrel{\eqref{item_lem_aQAP_permanence_cross_ISA_3}}{\leq} \sum_{f\in F} |F|^{-1} \| \bra \gamma_f(\xi_i) , \gamma_{f}(\xi_i) \ket \| + \varepsilon\\
        &\leq 1+\varepsilon, 
	\end{align*}
	which implies that $\| \xi_{i,F,n} \|\leq \sqrt{1+\varepsilon}< 2$.
    
    Then, note that $A\rtimes\Gamma$ acts on $\ell^2_{\alpha\rtimes \Gamma}(\cC)\boxtimes\ell^2(\Gamma)$ by $(\cdot)\otimes \id_{\ell^2(\Gamma)}$ 
	and that $\bU^{\alpha\rtimes\Gamma,\infty}_{\pi}(\eta\otimes\xi)=\bU^{\alpha,\infty}_{\pi}(\eta\otimes\xi)$ for $\eta\in\alpha(\pi)\subset (\alpha\rtimes\Gamma)(\pi)$ and $\xi\in\ell^2_\alpha(\cC) \subset \ell^2_{\alpha\rtimes\Gamma}(\cC)$.
    For each $1\leq k\leq m$ and $g_k\in\Gamma$, we let $u_{g_k}$ be the canonical unitary in $\cM(A\rtimes\Gamma)$ as in Remark \ref{rmk:discretecrossed} such that $\gamma_{g_k}=\Ad(u_{g_k})$.
    We then compute
	\begin{align*}
		&
		T^*_{ \xi_{i,F,n} } \bU^{\alpha\rtimes\Gamma,\infty}_{\upsilon_k}(\eta_k u_{g_k}\otimes \xi_{i,F,n})\\
		& \ =
		\sum_{f,f'\in F} |F|^{-1} 
		T^*_{s_{f,n}\gamma_{f}(\xi_i)} \bU^{\alpha\rtimes\Gamma,\infty}_{\upsilon_k} (\eta_k u_{g_k}\otimes s_{f',n}\gamma_{f'}(\xi_i))\\
        & \ = \sum_{f,f'\in F} |F|^{-1} 
		T^*_{\gamma_{f}(\xi_i)} \bU^{\alpha\rtimes\Gamma,\infty}_{\upsilon_k} (s_{f,n}^*\eta_k u_{g_k}s_{f',n}\otimes \gamma_{f'}(\xi_i))\\
&\stackrel{\eqref{item_lem_aQAP_permanence_cross_ISA_4}}{=_\varepsilon} 
		\sum_{f,f'\in F} |F|^{-1} 
		T^*_{\gamma_{f}(\xi_i)} \bU^{\alpha\rtimes\Gamma,\infty}_{\upsilon_k} (s_{f,n}^*\eta_k s_{g_kf',n}u_{g_k} \otimes \gamma_{f'}(\xi_i))\\
		& \ = 
		\sum_{f,f'\in F} |F|^{-1} 
		T^*_{\gamma_{f}(\xi_i)} \bU^{\alpha\rtimes \Gamma,\infty}_{\upsilon_k} (s_{f,n}^*\eta_k s_{g_kf',n} \otimes \gamma_{g_kf'}(\xi_i)) u_{g_k}\\
        & \ = 
		\sum_{f,f'\in F} |F|^{-1} 
		T^*_{\gamma_{f}(\xi_i)} \bU^{\alpha,\infty}_{\upsilon_k} (s_{f,n}^*\eta_k s_{g_kf',n} \otimes \gamma_{g_kf'}(\xi_i)) u_{g_k}\\ 
&\stackrel{\eqref{item_lem_aQAP_permanence_cross_ISA_5}}{=_\varepsilon} 
		\sum_{f,f'\in F} |F|^{-1} 
		T^*_{\gamma_{f}(\xi_i)} \bU^{\alpha,\infty}_{\upsilon_k} (s_{f,n}^*s_{g_kf',n} \eta_k \otimes \gamma_{g_kf'}(\xi_i)) u_{g_k}\\
&\stackrel{\eqref{item_lem_aQAP_permanence_cross_ISA_3}}{=_\varepsilon}
		\sum_{f\in F\cap g_k F} |F|^{-1} 
		T^*_{\gamma_{f}(\xi_i)} \bU^{\alpha,\infty}_{\upsilon_k} (\eta_k \otimes \gamma_f(\xi_i)) u_{g_k}\\
		& \ = 
		\sum_{f\in F\cap g_k F} |F|^{-1} \gamma_f\big(
		T^*_{\xi_i} \bU^{\alpha,\infty}_{\upsilon_k} (\gamma_{f^{-1}}(\eta_k) \otimes \xi_i ) \big) u_{g_k}\\
&\stackrel{\eqref{item_lem_aQAP_permanence_cross_ISA_2}}{=_\varepsilon} 
		\sum_{f\in F\cap g_k F} |F|^{-1} \gamma_f\big( \gamma_{f^{-1}}(\eta_k) \big) u_{g_k}
		= \sum_{f\in F\cap g_k F} |F|^{-1} \eta_k u_{g_k}\\ 
        & \ = \frac{|F\cap g_k F|}{|F|}\eta_k u_{g_k}\stackrel{\eqref{item_lem_aQAP_permanence_cross_ISA_1}}{=_\varepsilon} \eta_k u_{g_k}. 
	\end{align*}Since the linear span of elements of the form $\eta_k u_{g_k}$ is norm-dense in $(\alpha\rtimes\Gamma)(\upsilon_k)$, Lemma~\ref{def_ExelNg_AmplQAP} yields that $(\alpha\rtimes\Gamma, \fu\rtimes\Gamma)$ has the amplified QAP.
\end{proof}

\begin{rmk}\label{rmk_aQAP_permanence_cross_ISA}
	We will apply Lemma \ref{lem_aQAP_permanence_cross_ISA} to the following case.
    Let $\Gamma$ be a countable discrete amenable group (in particular $\Gamma=\mathbb Z$), $A$ be a $\sigma$-unital C$^*$-algebra with a $\Gamma$-action $\gamma\colon \Gamma\to\Aut(A)$, $D$ be a unital Kirchberg algebra with a pointwise outer $\Gamma$-action $\delta\colon \Gamma\to \Aut(D)$, and $(\alpha,\fu)\colon \cC\to \Cor^\Gamma(A,\gamma)$, the unitary tensor functor. By \cite[Proposition~3.15]{DynamicalKP}, the unitary tensor functor $(\alpha\boxtimes D,\fu\boxtimes1)\colon \cC\to \Cor^\Gamma(A\boxtimes D, \gamma\boxtimes\delta)$ admits a $\Gamma$-equivariant, $\bC$-linear map 
	\begin{align*}
		&
		\fs\colon \ell^2(\Gamma) \to D_\infty\cap D' \subset \frac{\bigcap_{\pi\in\cC} (A\otimes D)_\infty\cap(\alpha(\pi)\boxtimes D)'}{(A\otimes D)_\infty\cap (A\otimes D)^\bot}
	\end{align*}
	such that $\fs_{v}^*\fs_w = \bra v, w\ket$ for all $v,w\in\ell^2(\Gamma)$.
\end{rmk}

\begin{rmk}\label{rmk:aQAPcrossequivalence}
    Note that the assumption in Lemma~\ref{lem_aQAP_permanence_cross_ISA} is invariant under $(\cC,\Gamma)$-cocycle conjugacy.
    Indeed, let $A,B$ be $\sigma$-unital C$^*$-algebras, $\Gamma$ be a countable discrete group, $\gamma\colon\Gamma\to\Aut(A)$ and $\delta\colon\Gamma\to \Aut(B)$ be $\Gamma$-actions, and $(\alpha,\fu)\colon\cC\to \Cor^\Gamma(A,\gamma)$ and $(\beta,\fv)\colon\cC\to\Cor^\Gamma(B,\delta)$ be unitary tensor functors.
    Let $\phi\colon (A,\alpha,\fu)\to (B,\beta,\fv)$ be a surjective $(\cC,\Gamma)$-cocycle morphism and suppose that there is a $\Gamma$-equivariant, $\bC$-linear map 
	\begin{align*}
		&
		\fs\colon \ell^2(\Gamma)\to \frac{\bigcap_{\pi\in\cC} A_\infty\cap\alpha(\pi)'}{A_\infty\cap A^\bot}
	\end{align*}
	such that $\fs_{v}^*\fs_w = \bra v, w\ket$ for all $v,w\in\ell^2(\Gamma)$.
    Let $\phi_\infty\colon A_\infty\to B_\infty$ be the $*$-homomorphism induced by $\phi_{1}$.
    Then, since $\phi$ is a surjective $\cC$-cocycle morphism, each linear map $\phi_\pi\colon \alpha(\pi)\to\beta(\pi)$ is surjective for $\pi\in\cC$ by Corollary~\ref{cor_CC*alg_exact}.
    In particular, given $x=(x_n)_{n\in\bN}\in A_\infty\cap \alpha(\pi)'$ and $\zeta\in\beta(\pi)$, let $\xi\in\alpha(\pi)$ such that $\phi_\pi(\xi)=\zeta$.
    Then, using that $\phi$ is a $\cC$-cocycle morphism, we get that 
\begin{align*}
&\|\phi_\infty(x)\zeta-\zeta\phi_\infty(x)\|=\|\phi_\infty(x)\phi_\pi(\xi)-\phi_\pi(\xi)\phi_\infty(x)\|\\
&\leq \limsup_{n\to\infty}\|\phi_1(x_n)\phi_\pi(\xi)-\phi_\pi(\xi)\phi_1(x_n)\|\\
&=\lim_{n\to\infty}\|\phi_\pi(x_n\xi-\xi x_n)\|=0.
\end{align*}Moreover, $\phi_\infty(A_\infty\cap A^\bot)\subset B_\infty\cap B^\bot$, so $\phi_\infty$ induces a unital $*$-homomorphism \[\tilde{\phi}\colon \frac{\bigcap_{\pi\in\cC} A_\infty\cap\alpha(\pi)'}{A_\infty\cap A^\bot}\to \frac{\bigcap_{\pi\in\cC} B_\infty\cap\beta(\pi)'}{B_\infty\cap B^\bot}.\]
Since $\phi$ is a $(\cC,\Gamma)$-cocycle morphism, Definition~\ref{defn: CGConj} gives that the $*$-homomorphism $\phi_1$ is $\Gamma$-equivariant, and hence $\tilde\phi$ is $\Gamma$-equivariant.
Thus, \[\tilde\phi\circ\fs\colon\ell^2(\Gamma)\to \frac{\bigcap_{\pi\in\cC} B_\infty\cap\beta(\pi)'}{B_\infty\cap B^\bot}\] is a $\Gamma$-equivariant, $\mathbb C$-linear map.
Since $\tilde\phi$ is a unital $*$-homomorphism, we also have that \[\tilde\phi(\fs_v^*)\tilde\phi(\fs_w)=\tilde\phi(\fs_v^*\fs_w)=\tilde\phi(\bra v,w \ket)=\bra v,w\ket.\]
\end{rmk}

For a C$^*$-algebra $A$, a nondegenerate $(A,A)$-correspondence $E$, and a $\bZ$-C$^*$-algebra $(D,\delta)$, we write $E\boxtimes \delta$ for the external tensor product of $E$ and $(D,\delta_1)$, which is a nondegenerate $(A\otimes D, A\otimes D)$-correspondence.

\begin{lemma}\label{lemma: CircleCrossedProdQAP}
    Let $\cC$ be a unitary tensor category, $(A,\alpha,\fu)$ be a $\sigma$-unital $\cC$-C$^*$-algebra, and $(E,\varphi,\bv)$ be a nondegenerate, faithful $\cC$-$(A,A)$-correspondence that is countably generated as a Hilbert $A$-module. Let $(D,\delta)$ be a $\bZ$-C$^*$-algebra. 
	Then, denoting by $\wh{\gamma}$ and $\wh{\gamma^D}$ the dual $\mathbb Z$-actions on $\cT_E\rtimes \bT$ and $\cT_{E\boxtimes \delta}\rtimes\bT$, respectively, there is a $(\cC,\bZ)$-cocycle conjugacy 
	\begin{align*}
		&
		((\cT_{E}\rtimes\bT) \otimes D, (\alpha^\cT\rtimes\bT)\boxtimes D, (\fu^\cT\rtimes\bT)\boxtimes 1, \wh{\gamma}\boxtimes\delta) \\
        &\cong (\cT_{E\boxtimes \delta}\rtimes\bT, (\alpha\boxtimes D)^\cT\rtimes\bT, (\fu\boxtimes 1)^\cT\rtimes \bT,\wh{\gamma^D}).
	\end{align*}
    Moreover, if $D$ is a unital Kirchberg algebra, $\delta$ is pointwise outer, and $(\alpha,\fu)$ has the amplified QAP, then $((\alpha\boxtimes D)^\cT,(\fu\boxtimes 1)^\cT)$ has the amplified QAP.  
\end{lemma}

\begin{proof}
    First, note that $\cF_{E\boxtimes\delta} \cong \bigoplus_{k=0}^{\infty} E^{\otimes k}\boxtimes (D,\delta_k)$ canonically, and the right hand side equals $\cF_E\boxtimes D$ as a (right) Hilbert $A\otimes D$-module.
    Then, we have a $\cC$-cocycle conjugacy $\phi\colon \cK(\cF_E)\otimes D\to \cK(\cF_{E\boxtimes\delta})$ determined by
    \begin{align*}
        \phi_\pi \colon{}& \cK(\cF_E , \cF_E \otimes_A \alpha(\pi)) \otimes D \ni T_\xi T_\eta^* \otimes a 
        \\\mapsto{}& 
        T_{\xi\otimes a} (T^*_{\eta}\otimes\id_D) \in \cK(\cF_E \boxtimes D , (\cF_E \otimes_A \alpha(\pi)) \boxtimes D ) , 
    \end{align*}
    where $\pi\in\cC$, $\xi\in\cF_E$, $\eta\in\cF_E\otimes_A\alpha(\pi)$, and $a\in D$.
    Furthermore, applying Lemma~\ref{lemma: CircleCrossedProd}~\ref{item: CircleCrossedProdSubalgebras} to $E\boxtimes\delta$ in place of $E$ with the corresponding family of $\cC$-cocycle embeddings denoted by $(\theta^D_h)_{h\in\mathbb Z}$, we get that
    \begin{align*}
        &\bra \theta^D_{h,\pi}\phi_{\pi}(\bv^{(\infty)}_{\pi}z\otimes b), \theta^D_{h+k,\pi}\phi_{\pi}(\bv^{(\infty)}_{\pi}x\otimes a)\ket \\
        &= \theta^D_{h,1}\phi_{1}((\bv^{(\infty)}_{\pi}z)^*\bv^{(\infty)}_{\pi}(x\otimes\id_{E^{\otimes k}}) \otimes b^* \delta_k(a)), 
        \end{align*}
        \begin{align*}
        &\bra \theta^D_{h+k,\pi}\phi_{\pi}(\bv^{(\infty)}_{\pi}z\otimes b), \theta^D_{h,\pi}\phi_{\pi}(\bv^{(\infty)}_{\pi}x\otimes a)\ket \\
        & = \theta^D_{h,1}\phi_{1}((\bv^{(\infty)}_{\pi}(z\otimes\id_{E^{\otimes k}}))^* \bv^{(\infty)}_{\pi} x \otimes \delta_k(b)^* a),
        \end{align*}
        and that
        \begin{align*}
        &((\fu\boxtimes1)^{\cT}\rtimes\bT)_{\pi,\tau}\big( \theta^D_{h+k,\pi}\phi_{\pi}(\bv^{(\infty)}_{\pi}x\otimes a)\otimes \theta^D_{h,\tau}\phi_{\tau}(\bv^{(\infty)}_{\tau}y\otimes b) \big) \\
        &= \theta^D_{h,\pi\otimes\tau}\phi_{\pi\otimes\tau}\big( \big(  (\id_{\cF_E}\otimes\fu_{\pi,\tau})( \bv_{\pi}^{(\infty)}(x\otimes\id_{E^{\otimes k}})\otimes \id_{\tau}^\alpha)\bv_{\tau}^{(\infty)}y \big) \otimes \delta_k(a)b \big),
        \end{align*}
        \begin{align*}&((\fu\boxtimes1)^{\cT}\rtimes\bT)_{\pi,\tau}\big( \theta^D_{h,\pi}\phi_{\pi}(\bv^{(\infty)}_{\pi}x\otimes a)\otimes \theta^D_{h+k,\tau}\phi_{\tau}(\bv^{(\infty)}_{\tau}y\otimes b) \big) \\
        &= \theta^D_{h,\pi\otimes\tau}\phi_{\pi\otimes\tau}\big( \big( (\id_{\cF_E}\otimes \fu_{\pi,\tau})(\bv^{(\infty)}_{\pi}x\otimes \id_{\tau}^\alpha) \bv^{(\infty)}_{\tau}(y\otimes\id_{E^{\otimes k}} ) \big) \otimes a\delta_k(b) \big),
        \end{align*}
    for all $h\in\bZ$, $k\in\bZ_{\geq 0}$, $\pi,\tau\in\cC$, $x,z\in \cK(\cF_E,\alpha(\pi)\otimes_A\cF_E)$, $y\in \cK(\cF_E,\alpha(\tau)\otimes_A\cF_E)$, and $a,b\in D$. 

    For each $\pi\in\cC$, we will define a linear map \[\psi_\pi\colon (\alpha^\cT\rtimes\bT)(\pi)\boxtimes D\to ((\alpha\boxtimes D)^\cT\rtimes\bT)(\pi)\] by $\psi_\pi\circ(\theta_{j,\pi}\otimes\delta_{j})=\theta^D_{j,\pi}\circ \phi_\pi$ for any $j\in\mathbb Z$.
    This will induce a $(\cC,\mathbb Z)$-cocycle conjugacy \[\psi\colon (\cT_E\rtimes \bT)\otimes D \to \cT_{E\boxtimes\delta}\rtimes\bT.\]
    
    For each $j\in\bZ$, since $\theta_{j,\pi}\otimes\delta_{j}$ is injective and $\phi$ is a $\cC$-cocycle conjugacy, we have a $\bC$-linear map $\psi_{0,j,\pi}\colon \theta_{j,\pi}(\alpha^\cT(\pi))\boxtimes D\to \theta^D_{j,\pi}((\alpha\boxtimes D)^\cT(\pi))$ such that $\psi_{0,j,\pi}\circ (\theta_{j,\pi}\otimes\delta_{j}) = \theta^D_{j,\pi}\circ\phi_\pi$. 
    We get an induced $\bC$-linear map \[\psi_{h,\pi} \coloneqq \bigoplus_{j=-h}^{h} \psi_{0,j,\pi} \colon \sum_{j=-h}^{h} \theta_{j,\pi}(\alpha^\cT(\pi))\boxtimes D\to \sum_{j=-h}^{h} \theta^D_{j,\pi}((\alpha\boxtimes D)^\cT(\pi)),\] 
    where note that the domain and codomain are direct sums as vector spaces by Lemma \ref{lemma: CircleCrossedProd} \ref{item: CircleCrossedProdExactSeq}. 
    By the four equalities above and the similar equalites for $\theta_h\otimes\delta_h$ coming from Lemma \ref{lemma: CircleCrossedProd} \ref{item: CircleCrossedProdSubalgebras}, we see that $\psi_{h}$ is a $\cC$-cocycle morphism. From this, the contractivity of every $\psi_{h,\pi}$ follows (a $\cC$-cocycle morphism is contractive by Remark \ref{rmk: ExtraConditions}). Now by Lemma~\ref{lemma: CircleCrossedProd}~\ref{item: CircleCrossedProdIndLimit}, we have a well-defined $\cC$-cocycle morphism $\psi\coloneqq\lim_{h\to\infty}\psi_h$.
    Note that each $\psi_{\pi}$ is surjective as $\phi_{\pi}$ is surjective. Moreover, since for each $h\in\mathbb N$ and any $-h\leq j\leq h$, the $*$-homomorphisms $ \theta_{j,1}^D$ and $\phi_1$ are injective, $\psi_{h,1}$ is injective and hence isometric.
    Furthermore, the connecting maps in the inductive limits provided by Lemma~\ref{lemma: CircleCrossedProd}~\ref{item: CircleCrossedProdIndLimit} are injective, so $\psi_1=\lim_{h\to\infty}\psi_{h,1}$ is an injective $*$-homomorphism.
    Hence $\psi$ is a $\cC$-cocycle conjugacy.
    Finally, for each $\pi\in\cC$, $j,k\in\mathbb Z$, Lemma~\ref{lemma: CircleCrossedProd}~\ref{item: CircleCrossedProdDualAction} shows that 
    \begin{align*}
    & \wh{\gamma^D}_k\circ\psi_{\pi}\circ(\theta_{j,\pi}\otimes\delta_j)=\wh{\gamma^D}_k\circ \theta^D_{j,\pi}\circ\phi_\pi=\theta^D_{k+j,\pi}\circ\phi_\pi \\
    &\ =\psi_\pi\circ(\theta_{k+j,\pi}\otimes\delta_{k+j})
    = \psi_\pi\circ (\wh{\gamma}_k\otimes \delta_k)\circ (\theta_{j,\pi}\otimes \delta_j).
    \end{align*}By continuity, we then get \[\wh{\gamma^D}_k\circ\psi_{\pi}= \psi_\pi\circ (\wh{\gamma}_k\otimes \delta_k),\]which shows that $\psi$ is a $(\cC,\mathbb Z)$-cocycle conjugacy.

    Let us now assume that $D$ is a unital Kirchberg algebra, $\delta$ is pointwise outer, and $(\alpha,\fu)$ has the amplified QAP.
    Then, Lemma~\ref{lem_QAP_permanence}~\ref{item_lem_QAP_permanence_tensor} gives that $(\alpha\boxtimes D, \fu\boxtimes 1)$ has the amplified QAP and hence the $\cC$-action $((\alpha\boxtimes D)^\cT\rtimes\bT, (\fu\boxtimes 1)^\cT\rtimes\bT)$ has the amplified QAP by Lemma~\ref{lem:crossproductAQAP}.
    Using the $(\cC,\bZ)$-cocycle conjugacy $\psi$ defined above and combining Remark \ref{rmk_aQAP_permanence_cross_ISA}, Remark \ref{rmk:aQAPcrossequivalence}, and Lemma~\ref{lem_aQAP_permanence_cross_ISA}, we get that the $\cC$-action $((\alpha\boxtimes D)^\cT\rtimes\bT\rtimes \bZ,(\fu\boxtimes 1)^\cT\rtimes \bT\rtimes \bZ)$ on $\cT_{E\boxtimes \delta}\rtimes \bT\rtimes \bZ$ has the amplified QAP.
    We then get that $((\alpha\boxtimes D)^\cT,(\fu\boxtimes 1)^\cT)$ has the amplified QAP by applying Theorem~\ref{thm: TakTakDual} and Proposition~\ref{prop_QAP_Morita}.
\end{proof}

\begin{lemma}\label{lem:outernesstoeplitz}
	Let $(A,\alpha,\fu)$ be a unital $\cC$-C$^*$-algebra, $(E,\varphi,\bv)$ be a full, faithful, unital $\cC$-$(A,A)$-correspondence, and $(D,\delta)$ be a unital, simple C$^*$-algebra with a pointwise outer $\bZ$-action.
    Then, for $\pi,\tau\in\cC$, we have an isometric $\bC$-linear map $\Hom((\alpha\boxtimes D)^{\cT}(\pi),(\alpha\boxtimes D)^{\cT}(\tau)) \to \Hom(\alpha^\cT(\pi),\alpha^\cT(\tau))$. 
\end{lemma}

\begin{proof}
Let $u_k=u_1^k \in C^*(\bZ)\subset D\rtimes_\delta \bZ$ be the unitary corresponding to each $k\in\bZ$ as in Remark \ref{rmk:discretecrossed} satisfying $u_k au_k^* = \delta_k(a)$ for all $a\in D$.
Recall that $\cF_{E\boxtimes\delta} \cong \bigoplus_{k=0}^{\infty} \left(E^{\otimes k}\boxtimes (D,\delta_k)\right)$ canonically, and the right hand side equals $\cF_E\boxtimes D$ as a (right) Hilbert $A\otimes D$-module.

We first claim that we have a $\cC$-cocycle embedding \[\iota\colon ( \cT_{E\boxtimes\delta}, (\alpha\boxtimes D)^\cT, (\fu\boxtimes1)^\cT ) \to ( \cT_E \otimes (D\rtimes\bZ), \alpha^\cT \boxtimes (D\rtimes\bZ), \fu^\cT\boxtimes1)\] defined by 
\begin{align}\label{eq:lem:outernesstoeplitz_iota1}
    \iota_\pi( (\bv\otimes\id_D)^{(\infty)}_\pi T_{\eta\otimes1_D} S_{\xi\otimes a} S^*_{\zeta\otimes b})
    \coloneqq{}& 
    \bv^{(\infty)}_\pi T_\eta S_\xi S_\zeta^* \otimes u_k^* ab^* u_l
\end{align}
for $\pi\in\cC$, $k,l\in\bZ_{\geq0}$, $\xi\in E^{\otimes k}$, $\zeta\in E^{\otimes l}$, $a\in (D,\delta_k)$, $b\in (D,\delta_l)$, and $\eta\in\alpha(\pi)$.
We will first show that $\iota_1$ is an injective $*$-homomorphism.

To show that $\iota_1$ is a $*$-homomorphism, we will use the universality of the Toeplitz--Pimsner algebra.
We thus need to check the conditions in \cite[Definition 4.6.14]{BROZ}.
Let $\xi,\xi'\in E$, $d,d'\in (D,\delta_1)$, $b\in D$, and $a\in A$.
We first note that $\iota_1$ is the identity $*$-homomorphism on $A\otimes D$.
Moreover, 
\begin{align*}
    &
    \iota_1(S_{\xi\otimes d})^*\iota_1(S_{\xi'\otimes d'})= (S_\xi^*\otimes d^*u_1)(S_{\xi'}\otimes u_1^*d') \\
    & =S_{\bra\xi,\xi'\ket}\otimes d^*d'=\iota_1(\bra \xi\otimes d,\xi'\otimes d'\ket).
\end{align*}
We also have that
\begin{align*}
&\iota_1((a\otimes b)S_{\xi\otimes d})=\iota_1(S_{a\xi\otimes \delta_1(b)d})=S_{a\xi}\otimes u_1^*\delta_1(b)d 
\\&\ 
= (a\otimes b)(S_\xi\otimes u_1^*d)
= (a\otimes b)\iota_1(S_{\xi\otimes d})
\end{align*} and 
\[\iota_1(S_{\xi\otimes d}(a\otimes b))=S_{\xi a}\otimes u_1^*db = (S_\xi\otimes u_1^*d)(a\otimes b)=\iota_1(S_{\xi\otimes d})(a\otimes b).\]
Thus, $\iota_1$ satisfies the conditions in \cite[Definition 4.6.14]{BROZ} and hence it is a well-defined $*$-homomorphism on $\cT_{E\otimes\delta}$ by \cite[Theorem 4.6.18]{BROZ}.

We now show that $\iota_1$ is injective.
Let $(e_k)_{k\in\mathbb Z}$ be the canonical orthonormal basis vectors of $\ell^2(\bZ)$ and consider $p\in\cL(\cF_{E\otimes\delta},\cF_E\boxtimes D\boxtimes \ell^2(\bZ))$ given by $p(\xi\otimes d)=\xi\otimes d\otimes e_{-k}$, for any $k\in\mathbb{Z}_{\geq 0}$, $\xi\in E^{\otimes k}$, and $d\in (D,\delta_k)$.
Then for $k,l\in\bZ_{\geq 0}$, $n\in\bZ$, $\xi\in E^{\otimes k}$, $\zeta\in E^{\otimes l}$, $d\in (D,\delta_k)$, and $c\in (D,\delta_l)$, we have
\begin{align*}
&\bra p(\zeta\otimes c),\xi\otimes d\otimes e_n\ket = \bra \zeta\otimes c\otimes e_{-l},\xi\otimes d\otimes e_n\ket\\
&= \delta_{l,k}\delta_{-l,n}\bra \zeta\otimes c, \xi\otimes d\ket.
\end{align*}
Thus, $p^*(\xi\otimes d\otimes e_{n})=\delta_{k,-n}(\xi\otimes d)$.
Hence for any $k,l,n\in\bZ_{\geq0}$, $\xi\in E^{\otimes k}$, $\zeta\in E^{\otimes l}$, $\eta\in E^{\otimes n}$, $a\in (D,\delta_k)$, $b\in (D,\delta_l)$, and $c\in (D,\delta_n)$ we have
\begin{align*}
&p^*\iota_1(S_{\xi\otimes a}S_{\zeta\otimes b}^*)p (\eta\otimes c)= p^*(S_\xi S_\zeta^*\otimes u_k^*ab^*u_l)(\eta\otimes c\otimes e_{-n})\\
&= p^*(S_\xi S_\zeta^*\otimes \delta_{-k}(ab^*)u_{l-k})(\eta\otimes c\otimes e_{-n})\\
& = p^*(S_\xi S_\zeta^*\eta \otimes \delta_{n+k-l}(\delta_{-k}(ab^*))c\otimes e_{l-k-n})\\
&= p^*(S_\xi S_\zeta^*\eta \otimes \delta_{n-l}(ab^*)c\otimes e_{l-k-n})\\
&= \delta_{n+k-l,-(l-k-n)}S_{\xi}S_{\zeta}^*\eta\otimes \delta_{n-l}(ab^*)c\\
&= S_{\xi}S_{\zeta}^*\eta\otimes \delta_{n-l}(ab^*)c
= S_{\xi\otimes a}S_{\zeta\otimes b}^*(\eta\otimes c).
\end{align*}Therefore $\Ad(p^*)\circ\iota_1$ coincides with the canonical inclusion of $\cT_{E\boxtimes\delta}$ into $\cL(\cF_{E\boxtimes\delta})$, and hence $\iota_1$ is injective.

We will now check that the conditions in Definition~\ref{def:phiXmaps} hold.
Let $\pi\in\cC$, $k,l,k',l'\in\bZ_{\geq0}$, $\xi\in E^{\otimes k}$, $\zeta\in E^{\otimes l}$, $\xi'\in E^{\otimes k'}$, $\zeta'\in E^{\otimes l'}$, $a\in (D,\delta_k)$, $b\in (D,\delta_l)$, $a'\in (D,\delta_{k'})$, $b'\in (D,\delta_{l'})$, $\eta,\eta'\in\alpha(\pi)$.
Then, since $(\bv\otimes\id_D)^{(\infty)}_\pi$ is an isometry, we get that
\begin{align*}
& \iota_1\left(\bra (\bv\otimes\id_D)^{(\infty)}_\pi T_{\eta\otimes1_D} S_{\xi\otimes a} S^*_{\zeta\otimes b}, (\bv\otimes\id_D)^{(\infty)}_\pi T_{\eta'\otimes1_D} S_{\xi'\otimes a'} S^*_{\zeta'\otimes b'}\ket \right)\\
& = \iota_1\left(S_{\zeta\otimes b}S_{\xi\otimes a}^* T_{\eta\otimes 1_D}^*T_{\eta'\otimes1_D} S_{\xi'\otimes a'} S^*_{\zeta'\otimes b'}\right)\\
&= \iota_1\left(S_{\zeta\otimes b}S_{\xi\otimes a}^* T_{\bra\eta,\eta'\ket\otimes 1_D}S_{\xi'\otimes a'} S^*_{\zeta'\otimes b'}\right)\\
& = (S_\zeta S_\xi^* \otimes u_l^* ba^*u_k)(T_{\bra\eta,\eta'\ket}S_{\xi'}S_{\zeta'}^*\otimes u_{k'}^*a' (b')^*u_{l'})\\
&= S_\zeta S_\xi^* T_{\eta}^* T_{\eta'}S_{\xi'}S_{\zeta'}^*\otimes u_l^*ba^* u_{k}u_{k'}^* a' (b')^* u_{l'}\\
& = \bra \bv^{(\infty)}_\pi T_{\eta} S_\xi S_\zeta^* \otimes u_k^* ab^* u_l, \bv^{(\infty)}_\pi T_{\eta'} S_{\xi'} S_{\zeta'}^* \otimes u_{k'}^* a'(b')^* u_{l'}\ket,
\end{align*}where we have used that $\iota_1$ is a $*$-homomorphism in the second equality.
By continuity of $\iota_1$, this shows that the first condition in Definition~\ref{def:phiXmaps} is satisfied.
In particular, since $\iota_1$ is a $*$-homomorphism, we also get that $\iota_\pi$ is well-defined and contractive for each $\pi\in\cC$. For each $\pi\in\cC$ denote the spectral decomposition of $\alpha^{\cT}(\pi)$ with respect to its gauge action by \[\alpha^\cT(\pi)=\overline{\mathrm{span}}\bigoplus_{k\in\bZ}\alpha^\cT_k(\pi).\] 
Extending \eqref{eq:lem:outernesstoeplitz_iota1} by continuity, we get that for each $k\in\bZ$, $x\in \alpha^\cT_k(\pi)$, and $d\in D$ we have 
\begin{equation}\label{eq: SpectralSubsIota}
\iota_\pi(x\cdot d)=x\otimes u_k^*d,
\end{equation}where $x\cdot d$ is determined by 
\[(\bv_\pi^{(\infty)}T_\eta S_\xi S_\zeta^*)\cdot d\coloneqq ((\bv\otimes \id_D)_\pi^{(\infty)}T_{\eta\otimes 1_D}S_{\xi\otimes 1_D}S_{\zeta\otimes 1_D}^*)\lhd (1_A\otimes d).\]

Let us now verify the second condition in Definition~\ref{def:phiXmaps}.
Let $\pi,\tau\in\cC$, $k,l\in\bZ$, $x\in\alpha^\cT_k(\pi)$, $y\in\alpha^\cT_l(\tau)$, and $c,d\in D$.
Then
\begin{align*}
&\iota_{\pi\otimes\tau}\left((\fu\boxtimes 1)_{\pi,\tau}^\cT(x\cdot c\otimes y\cdot d)\right) = \iota_{\pi\otimes\tau}(\fu_{\pi,\tau}^\cT(x\otimes y)\cdot \delta_l(c)d)\\
&\stackrel{\eqref{eq: SpectralSubsIota}}{=} \fu_{\pi,\tau}^\cT(x\otimes y)\otimes u_{k+l}^*\delta_l(c)d\\
&\  =\fu_{\pi,\tau}^\cT(x\otimes y)\otimes u_k^*cu_l^*d\\
& \ =(\fu^\cT\boxtimes 1)_{\pi,\tau}((x\otimes y)\otimes u_k^*cu_l^*d)\\
& \ =(\fu^\cT\boxtimes 1)_{\pi,\tau} ((x\otimes u_k^*c)\otimes (y\otimes u_l^*d))\\
&\stackrel{\eqref{eq: SpectralSubsIota}}{=}
(\fu^\cT\boxtimes 1)_{\pi,\tau} (\iota_\pi(x\cdot c)\otimes \iota_\tau(y\cdot d)).
\end{align*}
Since for each $\pi\in\cC$, we also have a spectral decomposition $(\alpha\boxtimes D)^\cT(\pi)=\overline{\mathrm{span}}\bigoplus_{k\in\bZ}(\alpha\boxtimes D)_k^\cT(\pi)$, continuity ensures that the second condition of Definition~\ref{def:phiXmaps} is satisfied.
Finally, naturality follows from the naturality of the family of unitaries $(\bv_\pi^{(\infty)})_{\pi\in\cC}$, so $\iota$ is a $\cC$-cocycle embedding.

We now return to the proof of the lemma.
We assume that $\pi\neq0\neq\tau$; otherwise the statement in the lemma follows trivially. Note that by assumption both $\cT_E,\cT_{E\boxtimes \delta}$ and $D\rtimes \bZ$ are unital, so by Remark \ref{rmk: FiniteRank} we may identify
 \[\cK((\alpha\boxtimes D)^{\cT}(\pi),(\alpha\boxtimes D)^{\cT}(\tau)) = \cL((\alpha\boxtimes D)^{\cT}(\pi),(\alpha\boxtimes D)^{\cT}(\tau))\] and 
 \[\cK(\alpha^\cT(\pi)\boxtimes (D\rtimes\bZ),\alpha^\cT(\tau)\boxtimes (D\rtimes\bZ)) = \cL(\alpha^\cT(\pi)\boxtimes (D\rtimes\bZ),\alpha^\cT(\tau)\boxtimes (D\rtimes\bZ)).\] Performing the construction in Remark~\ref{rmk:cocyclemorphismcompacts} for the $\cC$-cocycle morphism $\iota$ constructed above, we obtain an isometric map
	\begin{align*}
		&
		\iota_{\pi,\tau}\colon 
		\cL((\alpha\boxtimes D)^{\cT}(\pi),(\alpha\boxtimes D)^{\cT}(\tau)) \\&\qquad\to \cL(\alpha^\cT(\pi)\boxtimes (D\rtimes\bZ),\alpha^\cT(\tau)\boxtimes (D\rtimes\bZ))
	\end{align*} given by $T_\xi T^*_\zeta \mapsto T_{\iota_\tau(\xi)} T^*_{\iota_{\pi}(\zeta)}$.
    When $\pi=\tau$, it is easy to see that $\iota_{\pi,\pi}$ is a $*$-homomorphism, which is injective by the injectivity of $\iota_{\pi}\otimes \iota_{\lpi}$.
    It thus follows from a direct computation that $\iota_{\pi,\tau}$ is isometric.
    We proceed to show that $\iota_{\pi,\tau}( \Hom((\alpha\boxtimes D)^{\cT}(\pi),(\alpha\boxtimes D)^{\cT}(\tau)) )$ is contained in $\Hom(\alpha^\cT(\pi),\alpha^\cT(\tau))\otimes 1_{D\rtimes\bZ}$, which is isometrically isomorphic to $\Hom(\alpha^\cT(\pi),\alpha^\cT(\tau))$.
	By considering $\iota_{\pi\oplus\tau,\pi\oplus\tau}$ and passing to the corner, it suffices to show the case when $\pi=\tau\neq 0$. 
	
	Let $x\in\Hom((\alpha\boxtimes D)^{\cT}(\pi),(\alpha\boxtimes D)^{\cT}(\pi))$.
    Then, \[\iota_{\pi,\pi}(x) \in \cK(\alpha^\cT(\pi)) \otimes (D\rtimes\bZ) = \cL(\alpha^\cT(\pi) \boxtimes (D\rtimes\bZ))\] satisfies that for $d\in D$ 
    \begin{align}
        \iota_{\pi,\pi}(x) (1_{\cK(\alpha^\cT(\pi))}\otimes d)&=\iota_{\pi,\pi}(x)\lhd\iota_1(S_{1_A\otimes d})=\iota_{\pi,\pi}(x\lhd S_{1_A\otimes d})\label{eqn:lemmaoutercomm1}\\
        &=\iota_{\pi,\pi}(S_{1_A\otimes d}\rhd x)=(1_{\cK(\alpha^\cT(\pi))}\otimes d)\iota_{\pi,\pi}(x).\notag
    \end{align}
    Similarly for all $k\in \bZ_{\geq 0}$ and $\xi\in E^{\otimes k}$ we have that
    \begin{align}
        \iota_{\pi,\pi}(x)(\alpha_\pi^\cT(S_\xi)\otimes u_k^*)&=\iota_{\pi,\pi}(x)\lhd\iota_1(S_{\xi\otimes 1_{D}})=\iota_{\pi,\pi}(x\lhd S_{\xi\otimes 1_{D}})\label{eqn:lemmaoutercomm2}\\
        &=\iota_{\pi,\pi}(S_{\xi\otimes 1_{D}}\rhd x)= (\alpha_\pi^\cT(S_\xi)\otimes u_k^*)\iota_{\pi,\pi}(x)\notag
    \end{align}
    and also \begin{equation}\label{eqn:lemmaoutercomm3}
    [\iota_{\pi,\pi}(x),(\alpha_\pi^\cT(S_\xi^*)\otimes u_k)]=0.
    \end{equation}
	Since $D$ is simple, unital and $\delta$ is pointwise outer, \cite[Theorem~5.8]{Rordam23} yields that $D'\cap (D\rtimes \bZ)=\bC1_D$.
    Therefore, it follows from \eqref{eqn:lemmaoutercomm1} that
    \[(f\otimes\id_{D\rtimes \bZ})\iota_{\pi,\pi}(x) \in D'\cap (D\rtimes \bZ) = \bC1_{D\rtimes\bZ}\] for any $f\in \cK(\alpha^\cT(\pi))^*$. Thus, $\iota_{\pi,\pi}(x) \in \cK(\alpha^\cT(\pi))\otimes 1_{D\rtimes\bZ}$ by Lemma~\ref{lem_sliceargument}. 
	
	Take $y\in \cK(\alpha^\cT(\pi))$ such that $\iota_{\pi,\pi}(x)=y\otimes 1_{D\rtimes\bZ}$. Then, by \eqref{eqn:lemmaoutercomm2} and \eqref{eqn:lemmaoutercomm3} we have that
    \[[y, \alpha^\cT_\pi(S_\xi)]=0=[y, \alpha^\cT_\pi(S^*_\xi)]\] for all $k\in\bZ_{\geq 0}$ and $\xi\in E^{\otimes k}$. Therefore, $y\in \alpha^\cT_\pi(\cT_E)' \cap \cK(\alpha^\cT(\pi)) = \Hom(\alpha^\cT(\pi),\alpha^\cT(\pi))$. 
	Hence,
    \[\iota_{\pi,\pi}(x) = y\otimes 1_{D\rtimes\bZ} \in \Hom(\alpha^\cT(\pi),\alpha^\cT(\pi)) \otimes 1_{D\rtimes\bZ}\] as desired. 
\end{proof}

Before we prove the main result of this section we recall some constructions from \cite{KI26}. Let $E$ be a nondegenerate $(A,A)$-correspondence. Then the $(A,A)$-correspondence
\[
\ell^2(\cC;E)=\bigoplus_{\pi\in\Irr(\cC)}\alpha(\pi)\otimes_A E\otimes_A \alpha(\lpi) 
\]
has a canonical $\cC$-equivariant structure \cite[Proposition 3.5]{KI26}. If $E$ is faithful, it is easy to see that so is $\ell^2(\cC;E)$. 
Note that, unlike what our $\ell^2_\alpha(\cC)$ might suggest, the definition of $\ell^2(\cC;E)$ in \cite{KI26} does not involve infinite copies. 

We also briefly recall that given $\sigma$-unital $\cC$-C$^*$-algebras $(A,\alpha,\fu)$ and $(B,\beta,\fv)$, $\KK^\cC((\alpha,\fu),(\beta,\fv))$ is an abelian group as constructed in \cite{ARKIKU23}.
Moreover, we say that $(A,\alpha,\fu)$ and $(B,\beta,\fv)$ are \emph{$\KK^\cC$-equivalent} if there exist $x\in \KK^\cC((\alpha,\fu),(\beta,\fv))$ and $y\in \KK^\cC((\beta,\fv),(\alpha,\fu))$ such that $x\hat\otimes y$ is the identity element in $\KK^\cC((\alpha,\fu),(\alpha,\fu))$ and $y\hat\otimes x$ is the identity element in $\KK^\cC((\beta,\fv),(\beta,\fv))$.

\begin{theorem}\label{thm:mainv2}
Let $\cC$ be a countable unitary tensor category, $A$ be a nonzero, separable, nuclear C$^*$-algebra and $(\alpha,\fu)$ be a $\cC$-action on $A$ with the amplified QAP. Then there is a $\cC$-C$^*$-algebra $(B,\beta,\fv)$ such that $B$ is a unital Kirchberg algebra, $(\beta,\fv)$ is outer, $\cO_\infty$-stable and has the QAP and $(B,\beta,\fv)$ is $\mathrm{KK}^\cC$-equivalent to $(A,\alpha,\fu)$.
\end{theorem}

\begin{proof}
Let $\delta\colon \bZ\curvearrowright \cO_\infty$ be a pointwise outer action.
Moreover, let $\Phi\colon A\rightarrow \cB(\cH)$ be a faithful, nondegenerate $*$-representation on a separable Hilbert space $\cH$ and $E_0=\ell^2(\cC;\cH^{\oplus\infty}\otimes_{\bC} A)$ which is a nondegenerate, faithful,  $\cC$-equivariant $(A,A)$-correspondence that is countably generated as a right $A$-module by \cite[Proposition 3.5]{KI26}. Now consider the action $(\alpha\boxtimes \cO_\infty,\fu\boxtimes 1)\colon \cC\curvearrowright A\otimes \cO_\infty$, and the $\cC$-equivariant $(A\otimes \cO_\infty,A\otimes \cO_\infty)$-correspondence $E=E_0\boxtimes \delta$. By Lemma \ref{lemma: CircleCrossedProdQAP}, we have that $(\cT_{E},(\alpha\boxtimes \cO_\infty)^\cT,(\fu\otimes 1)^\cT)$ has the amplified QAP. Note that by construction $\cT_E$ is separable and nuclear. Moreover we check that $E$ satisfies the conditions of \cite[Corollary 2.14]{KI26} so that $\cT_E$ is also simple. Indeed, (i) of \cite[Corollary 2.14]{KI26} holds as $\cK(E_0\boxtimes \cO_\infty)=\cK(E_0)\otimes \cO_\infty$ and since the image of the left action of $A$ in $\cL(E_0)$ does not intersect $\cK(E_0)$ due to the infinite repeat, the image of the left action of $A\otimes \cO_\infty$ does not intersect $\cK(E\boxtimes \cO_\infty)$ either.
For condition (ii) of \cite[Corollary 2.14]{KI26}, let $J\subset A\otimes \cO_\infty$ be a nonzero ideal. Then as a consequence of Kirchberg's Slice Lemma (see \cite[Lemma 4.1.9]{RO02}), there are nonzero elements $a\in A$ and $x\in \cO_\infty$ such that $a\otimes x\in J$. Then we have that for any $b,c\in A$ and $d,d'\in \cO_\infty$ 
\begin{align}\label{eqn:thmkirchberg1}
&b^*c\otimes d^*\delta_1(x)d'\\
&\in \left\{\langle \xi,a^*a\zeta\rangle \otimes \langle d',xd\rangle \ \middle|\ \begin{array}{l}
     \xi,\zeta\in \alpha(1_{\cC})\otimes_A\cH^{\oplus\infty}\otimes_{\bC}\alpha(1_{\cC}), \\
     d,d'\in (\cO_\infty,\delta_1)
\end{array} \right\}\notag \\
&\subset\langle E\boxtimes \delta, J(E\boxtimes \delta)\rangle\subset A\otimes \cO_\infty\notag,
\end{align}
where the first containment holds by choosing $\xi=v\otimes b$ and $\zeta=v\otimes c$ for some vector $v\in \cH^{\oplus\infty}$ such that $\lVert av\rVert=1$. As elements of the form the left hand side of \eqref{eqn:thmkirchberg1} span a dense subspace of $A\otimes \cO_\infty$, we have that the closed linear span of $\langle E\boxtimes \delta, J(E\boxtimes \delta)\rangle$ equals $A\otimes \cO_\infty$ as required.

Thus by \cite[Theorem 7.2.6]{RO02} $\cT_E\otimes \cO_\infty$ is a Kirchberg algebra. Let $p$ be a projection in $\cT_E\otimes \cO_\infty$.
Then $B_0=p(\cT_E\otimes \cO_\infty)p$ is a unital Kirchberg algebra and $M=p(\cT_E\otimes \cO_\infty)$ is a $(B_0,\cT_E\otimes \cO_\infty)$-Morita equivalence. Then we have that $B_0$ is a $\cC$-C$^*$-algebra with the $\cC$-action \[(\gamma,\fw)\coloneqq\Ad(M)\circ((\alpha\boxtimes\cO_\infty)^\cT\boxtimes \cO_\infty,(\fu\boxtimes 1)^\cT\boxtimes 1)\] that has the amplified QAP by Lemma \ref{lem_QAP_permanence}~\ref{item_lem_QAP_permanence_Deligne} and Proposition \ref{prop_QAP_Morita}. Moreover, we have a chain of KK$^\cC$-equivalences
\begin{align*}
    (A,\alpha,\fu)&\sim_{\KK^{\cC}}(A\otimes \cO_\infty,\alpha\boxtimes \cO_\infty,\fu\boxtimes 1)\\
 &\sim_{\KK^\cC}(\cT_E,(\alpha\boxtimes \cO_\infty)^\cT,(\fu\boxtimes 1)^\cT)\\
 &\sim_{\KK^\cC}(\cT_E\boxtimes \cO_\infty,(\alpha\boxtimes \cO_\infty)^\cT\boxtimes \cO_\infty,(\fu\boxtimes 1)^\cT\boxtimes 1)\\
 &\sim_{\KK^\cC} (B_0,\gamma,\fw)
\end{align*}
where the first and third $\KK^\cC$-equivalences hold as $\id\otimes \iota$ is always a $\KK^\cC$-equivalence for the unital inclusion $\iota\colon\bC\rightarrow \cO_\infty$ by \cite[Theorem 3.19]{ARKIKU23}, the second equivalence is by \cite[Proposition 3.4]{KI26} and the fourth equivalence is induced by the $\cC$-equivariant Morita equivalence $M$.

Now repeat the process with $(B_0,\gamma,\fw)$ in place of $(A,\alpha,\fu)$.
Indeed, let $\Psi\colon B_0\rightarrow \cB(\cK)$ be a faithful, nondegenerate $*$-representation on a separable Hilbert space $\cK$, $E_0'=\ell^2(\cC;\cK^{\oplus\infty}\otimes_{\bC}B_0)$ and $E'=E_0'\boxtimes \delta$ (note also that in this case $E_0'$ is full as $B_0$ is simple). Then by the proof of \cite[Theorem 4.9]{KI26}, we have that the $\cC$-C$^*$-algebra $(\cT_{E_0'},\gamma^\cT,\fw^\cT)$ satisfies 
\[
\Hom(\gamma^\cT(\pi),\gamma^\cT(\tau))\cong \bC\delta_{\pi,\tau}
\]
for any $\pi,\tau\in \Irr(\cC)$. In particular, by Lemma~\ref{lem:outernesstoeplitz} we also have that 
\[
\Hom((\gamma\boxtimes \cO_\infty)^\cT(\pi),(\gamma\boxtimes \cO_\infty)^\cT(\tau))\cong \bC\delta_{\pi,\tau}
\]
for all $\pi,\tau\in \Irr(\cC)$, i.e., $(\cT_{E'},(\gamma\boxtimes\cO_\infty)^\cT,(\fw\boxtimes 1)^\cT)$ is outer. Thus by Proposition~\ref{prop_outerness_external}, the $\cC$-action on $B=\cT_{E'}\otimes \cO_\infty$ given by $(\beta,\fv)=((\gamma\boxtimes \cO_\infty)^\cT\boxtimes \cO_\infty,(\fw\boxtimes 1)^\cT\boxtimes 1)$ is also outer.
As before, $\cT_{E'}\otimes\cO_\infty$ is a Kirchberg algebra, which is also unital as $B_0$ is unital and $E'$ is nondegenerate, and $(\beta,\fv)$ has the amplified QAP. 
By construction, $(B,\beta,\fv)$ is $\cO_\infty$-stable and thus has the QAP by Remark \ref{rmk_QAP_vs_aQAP}.
Finally the result follows as we have a chain of KK$^\cC$-equivalences
\[
(A,\alpha,\fu)\sim_{\KK^\cC}(B_0,\gamma,\fw)\sim_{\KK^\cC}(B,\gamma,\fv).\qedhere
\]
\end{proof}

\begin{cor}\label{cor_O2Actions}
\begin{enumerate}[leftmargin=*,label=(\roman*)]
\item Any unitary tensor category $\cC$ with $\Irr(\cC)$ countable admits an outer, $\cO_2$-stable action on $\cO_2$ which has the QAP.\label{item: O2ActionsQAP}
\item Let $\bG$ be a coamenable compact quantum group with $\Irr(\bG)$ countable.
For any unital Kirchberg algebra $A$, there is an outer, $\cO_\infty$-stable $\Rep(\bG)$-action on $A$ which has the QAP.\footnote{For example, let $\bG$ be the $q$-deformation of some connected, simply connected, compact Lie group with $0<q\leq 1$.}\label{item: OInftyActionsQAP}
\end{enumerate}
\end{cor}

\begin{proof}
\ref{item: O2ActionsQAP}:
Applying Theorem~\ref{thm:mainv2} to $c_0(\Irr(\cC))$ equipped with the $\cC$-action $(\rho,\fr)$ from Proposition~\ref{prop: RegularActionSubCateg}, we obtain an outer $\cC$-action on some unital Kirchberg algebra $B$ that is $\KK^\cC$-equivalent to the $\cC$-action on $c_0(\Irr(\cC))$ with the QAP.
By taking the external tensor product with $\cO_2$, the statement follows since $B\otimes\cO_2\cong \cO_2$ \cite[Theorem~3.8]{KIPH00}.

\ref{item: OInftyActionsQAP}:
Applying Theorem~\ref{thm:mainv2} to the $\Rep(\bG)$-action on $\bC$ given by the fibre functor $\Rep(\bG)\to\Hilb$, which has the QAP by Example~\ref{exmp: FibreFunctorQAP}, we obtain an outer $\cC$-action with the QAP on a Kirchberg algebra $B$ that is $\KK^\cC$-equivalent to $\bC$.
Since $B$ is Morita equivalent to $\cO_\infty$ by the Kirchberg--Phillips classification theorem, we may assume $B=\cO_\infty$ by Proposition~\ref{prop_QAP_Morita}.
By taking the external tensor product with $A$ and using \cite[Theorem~3.15]{KIPH00} and Lemma \ref{lem_QAP_permanence}~\ref{item_lem_QAP_permanence_tensor}, we obtain a $\cC$-action on $A$ with the desired properties. 
\end{proof}

\begin{rmk}\label{rmk_nonexact_group}
    Let $\Gamma$ be a countable discrete group and $\gamma\colon\Gamma^{\op}\to \Aut(A)$ be a right $\Gamma$-action on a unital C$^*$-algebra $A$. 
    Then, combining Remark~\ref{rmk:QAPgroup} and \cite[Corollary 3.6]{OZSU21}, $\gamma$ can satisfy the QAP only if $\Gamma^{\op}$ is exact, or equivalently, $\Gamma$ is exact. 
    In view of this result, Corollary~\ref{cor_O2Actions} might appear paradoxical at first sight because there is no assumption related to the exactness on $\cC$.
    However, it does not imply a contradiction since a $\Hilb_\Gamma$-action may involve unitary cocycles, so by the Packer--Raeburn stabilisation trick \cite{PackerRaeburn}, it corresponds to a right $\Gamma$-action on $A\otimes\bK$.
    Indeed, nonexact groups can act amenably on stable C$^*$-algebras (see e.g.\ \cite{Suzuki26}).

    Precisely, let $(\alpha,\fu)$ be a $\Hilb_\Gamma$-action with the QAP on $\cO_2$ given by Corollary~\ref{cor_O2Actions} \ref{item: O2ActionsQAP}. 
    Then, there is a $\Hilb_\Gamma$-action $(\gamma,\fw)$ on $\cO_2$ such that $\gamma(g)=(\cO_2,\gamma_g)$ with some $\gamma_g\in\Aut(\cO_2)$ for each $g\in\Gamma$ and a $\Hilb_{\Gamma}$-cocycle conjuguacy $\phi\colon (\cO_2,\alpha,\fu)\to (\cO_2,\gamma,\fw)$ with $\phi_1=\id_{\cO_2}$ (see e.g.\ \cite[Lemma 7.2]{KI26}). 
    Then, when $\Gamma$ is nonexact (such $\Gamma$ exists by \cite{Gromov03}, \cite{Osajda20}), \cite[Corollary 3.6]{OZSU21} implies that the family of $(\gamma,\fw)$ is not cocycle conjugate to a group action, because any group action that is cocycle conjugate to $(\gamma,\fw)$ and thus to $(\alpha,\fu)$ has the QAP by Lemma~\ref{lem_QAP_permanence_surj}. 
\end{rmk}

\appendix
\section{\texorpdfstring{C$^*$}{C*}-completions of symmetric enveloping algebras}\label{sect: Completions}
Throughout this section, we will restrict ourselves to strict unitary tensor categories $\cC$. However, as a consequence of Maclane's coherence theorem, all arguments follow in the same manner for nonstrict $\cC$ by including associators in the corresponding places. Consider the category $\cC\boxtimes \cC^{\rev}$. In this unitary tensor category, the conjugate equations are given by $R_{\pi\boxtimes\tau}= R_{\pi}\boxtimes\overline{R}_{\tau}$ and $\overline{R}_{\pi\boxtimes\tau}= \overline{R}_{\pi}\boxtimes R_{\tau}$ for all $\pi,\tau\in\cC$. Note that for a morphism $f$ in $\cC$ and $g$ in $\cC^\rev$ we denote their tensor product by $f\boxtimes g$. 
\par In this section, we construct the realisation of the canonical algebra object $\bigoplus_{\pi\in \Irr(\cC)} \pi\boxtimes \overline{\pi}$ in the ind completion of $\cC\boxtimes\cC^{\rev}$ under an action of $\cC\boxtimes \cC^{\rev}$ on a C$^*$-algebra $D$. This construction can be deduced from \cite{JOPE19} in the case where $D$ is unital. We direct the reader to Section \ref{subsect: UTCs} for the notation used in this section.
\begin{defn}\label{def:algebraicrealisation}
	For a $\cC\boxtimes\cC^{\rev}$-C$^*$-algebra $(D,\gamma,\fw)$ there is a  $*$-algebra $\cC\ltimes_{\alg}D$ defined as follows: 
	\begin{enumerate}[leftmargin=*,label=(\roman*)]
		\item
		$\cC\ltimes_{\alg}D \coloneqq \bigoplus_{\pi \in \Irr(\cC)}^{\alg} \gamma(\pi\boxtimes\overline{\pi})$ as a $\bC$-vector space, 
		\item for all $\pi,\tau\in\Irr(\cC)$, $x\in \gamma(\pi\boxtimes\overline{\pi})$ and $y\in\gamma(\tau\boxtimes\overline{\tau})$ we let 
		\[
        x\cdot y \coloneqq \sum_{\substack{\upsilon\in\Irr(\cC) \\ s\in\ONB(\upsilon,\pi\otimes\tau)}} \sqrt{\frac{d_\pi d_\tau}{d_\upsilon}} \gamma(s^* \boxtimes \widehat{s}\nu_{\pi,\tau}) \fw_{\pi\boxtimes\overline{\pi},\tau\boxtimes\overline{\tau}} (x\otimes y),
        \]
        which does not depend on the choice of basis $s$,
		\item
		$x^\dagger \coloneqq \gamma(f^* \boxtimes \widehat{f} \mu_{\pi}) T_x^* \fw^*_{\pi\boxtimes\overline{\pi}, \overline{\pi}\boxtimes\pi} \gamma(\overline{R}_{\pi} \boxtimes \overline{R}_\pi)$, 
		where $\mu_{\pi}\colon\pi\to\overline{\overline{\pi}}$ is the unitary defined in \eqref{eqn:muX}, and $\pi'\in\Irr(\cC)$ is a unique object such that there is a unitary $f\colon \pi'\to \overline{\pi}$.\footnote{Note that the formula of $x^\dagger$ does not depend on the choice of $f$ because $f$ is unique up to multiplication by an element in the circle.} \label{item:algreal3}
	\end{enumerate}
    \end{defn}
    We note for upcoming calculations that $\{\nu_{\pi,\tau}^*\widehat{s}^*\colon s\in \ONB(\upsilon,\pi\otimes\tau)\}$ is an orthonormal basis of $\Hom(\overline{\upsilon},\overline{\tau}\otimes \overline{\pi})$.

    \begin{notation}\label{notation:tripleassoc}
    For an action $(\alpha,\fu)\colon \cC\curvearrowright A$ of a strict category $\cC$ and $\pi,\tau,\upsilon\in \cC$, we denote the triple associator by 
    \begin{align*}
    \fu_{\pi,\tau,\upsilon}&=\fu_{\pi\otimes\tau,\upsilon}(\fu_{\pi,\tau}\otimes \id_\upsilon^\alpha)=\fu_{\pi,\tau\otimes\upsilon}(\id_\pi^\alpha\otimes\fu_{\tau,\upsilon})
    \\&\in\Hom(\alpha(\pi)\otimes_A\alpha(\tau)\otimes_A\alpha(\upsilon),\alpha(\pi\otimes\tau\otimes\upsilon))
    \end{align*}
    where the equality follows by the pentagon diagram.
    \end{notation}

    \begin{lemma}\label{lemma: StarAlgebra}
    Let $\cC$ be a unitary tensor category and $(D,\gamma,\fw)$ be a $\cC\boxtimes\cC^{\rev}$-C$^*$-algebra.
    Then $\cC\ltimes_{\alg}D$ is a $*$-algebra containing $D$ as a nondegenerate $*$-subalgebra.
    \end{lemma}

    \begin{proof}
	As discussed at the beginning of this section, we will assume strictness of $\cC$ to simplify the algebraic computations.
    It is not hard to see
    that $(x,y)\mapsto x\cdot y$ is a well-defined $\bC$-bilinear form and $x\mapsto x^\dagger$ is a well-defined anti-linear map. For the remaining computations we recommend the reader to follow the proof below using graphical calculus (see e.g.\ \cite[Section 3.2]{HPNE25}). We first check that multiplicativity is associative.
    Note first that for $\pi,\tau,\upsilon\in\Irr(\cC)$ and $x\in\gamma(\pi\boxtimes\overline{\pi})$, $y\in\gamma(\tau\boxtimes\overline{\tau})$, $z\in\gamma(\upsilon\boxtimes\overline{\upsilon})$ using the notation in \ref{notation:tripleassoc}, one has that
	\begin{align*}
		&(x\cdot y)\cdot z =
		\Big( \sum_{\substack{\sigma\in\Irr(\cC) \\ s\in\ONB(\sigma,\pi\otimes\tau)}} 
		\sqrt{\frac{d_\pi d_\tau}{d_\sigma}} \gamma(s^* \boxtimes \widehat{s}\nu_{\pi,\tau}) 
		\fw_{\pi\boxtimes\overline{\pi},\tau\boxtimes\overline{\tau}} (x\otimes y) \Big) \cdot z 
		\\={}& 
		\sum_{\substack{\sigma,\varsigma\in\Irr(\cC) \\ s\in\ONB(\sigma,\pi\otimes\tau) \\ r\in\ONB(\varsigma,\sigma\otimes\upsilon)}}
        \begin{aligned}[t]
        &
		\sqrt{\frac{d_\pi d_\tau d_\upsilon}{d_\varsigma}}
		\gamma(r^* \boxtimes \widehat{r}\nu_{\sigma,\upsilon})
        \\&
\fw_{\sigma\boxtimes\overline{\sigma},\upsilon\boxtimes\overline{\upsilon}} 
		\Big( \big( \gamma(s^* \boxtimes \widehat{s}\nu_{\pi,\tau}) \fw_{\pi\boxtimes\overline{\pi},\tau\boxtimes\overline{\tau}} (x\otimes y) \big) \otimes z \Big)
        \end{aligned}
		\\={}& 
		\sum_{\substack{\sigma,\varsigma\in\Irr(\cC)\\ s\in \ONB(\sigma,\pi\otimes\tau)\\
        r\in\ONB(\varsigma,\sigma\otimes\upsilon)}} 
        \begin{aligned}[t]
        &
		\sqrt{\frac{d_\pi d_\tau d_\upsilon}{d_\varsigma}} 
		\gamma\big( (r^* \boxtimes \widehat{r}\nu_{\sigma,\upsilon}) (s^*\otimes\id_{\upsilon} \boxtimes \widehat{s}\nu_{\pi,\tau}\otimes\id_{\overline{\upsilon}}) \big) 
		\\&
\fw_{\pi\boxtimes\overline{\pi},\tau\boxtimes\overline{\tau},\upsilon\boxtimes\overline{\upsilon}} (x\otimes y\otimes z)
\end{aligned}
		\\={}& 
		\sum_{\substack{\sigma,\varsigma\in\Irr(\cC) \\ t\in\ONB(\varsigma,\pi\otimes\tau\otimes\upsilon)}} 
        \begin{aligned}[t]
        &
		\sqrt{\frac{d_\pi d_\tau d_\upsilon}{d_\varsigma}} 
		\gamma( t^* \boxtimes (\widehat{t}\nu_{\pi\otimes \tau,\upsilon}(\id_\lnu\otimes \nu_{\pi,\tau}))) 
		\\&
\fw_{\pi\boxtimes\overline{\pi},\tau\boxtimes\overline{\tau},\upsilon\boxtimes\overline{\upsilon}} (x\otimes y\otimes z).
\end{aligned}
	\end{align*}
    Reversing the computation above by writing $x\otimes y\otimes z$ as $x\otimes (y\otimes z)$ and expanding first with respect to a basis of irreducibles in $\tau\otimes \nu$, we obtain that $(x\cdot y)\cdot z=x\cdot (y\cdot z)$.

    We will now check the compatibility of multiplication with the adjoint operation. For $\sigma\in \Irr(\cC)$ let $h_\sigma\colon \sigma'\to \overline{\sigma}$ be as in Definition \ref{def:algebraicrealisation}\ref{item:algreal3}.
    Then, for each $\pi,\tau\in\Irr(\cC)$, $x\in\gamma(\pi\boxtimes\overline{\pi})$ and $y\in\gamma(\tau\boxtimes\overline{\tau})$ we have
	\begin{align*}
		&(x \cdot y)^\dagger\\ 
		={}&
		\sum_{\substack{\sigma\in\Irr(\cC) \\ s\in\ONB(\sigma,\pi\otimes\tau)}}
        \begin{aligned}[t]
        &
		\gamma(h_\sigma^* \boxtimes \widehat{h}_\sigma \mu_\sigma) 
		T^*_{ \sqrt{\frac{d_\pi d_\tau}{d_\sigma}} \gamma(s^* \boxtimes \widehat{s}\nu_{\pi,\tau}) 
			\fw_{\pi\boxtimes\overline{\pi},\tau\boxtimes\overline{\tau}} (x\otimes y) } 
            \\&
		\fw^*_{\sigma\boxtimes\overline{\sigma}, \overline{\sigma}\boxtimes\sigma} \gamma(\overline{R}_\sigma \boxtimes \overline{R}_\sigma)
        \end{aligned}
		\\={}& 
		\sum_{\substack{\sigma\in\Irr(\cC) \\ s\in\ONB(\sigma,\pi\otimes\tau)}} 
		\begin{aligned}[t]
			&
			\gamma(h_\sigma^* \boxtimes \widehat{h}_\sigma \mu_\sigma) 
			T^*_{ \sqrt{\frac{d_\pi d_\tau}{d_\sigma}} \fw_{\pi\boxtimes\overline{\pi},\tau\boxtimes\overline{\tau}} (x\otimes y) } 
			\fw^*_{(\pi\otimes\tau)\boxtimes(\overline{\pi}\rotimes\overline{\tau}), \overline{\sigma}\boxtimes\sigma} 
			\\&
			\gamma\big( ((s\otimes\id_{\overline{\sigma}})\overline{R}_\sigma) \boxtimes (\nu_{\pi,\tau}^*\widehat{s}^*\rotimes\id_{\sigma})\overline{R}_\sigma) \big) 
		\end{aligned}
		\\={}& 
		\sum_{\substack{\sigma\in\Irr(\cC) \\ s\in\ONB(\sigma,\pi\otimes\tau)}} 
		\begin{aligned}[t]
			&
			\gamma(h_\sigma^* \boxtimes \widehat{h}_\sigma \mu_\sigma) 
			\sqrt{\frac{d_\pi d_\tau}{d_\sigma}} 
			T^*_{\fw_{\pi\boxtimes\overline{\pi},\tau\boxtimes\overline{\tau}} (x\otimes y)} 
			\fw^*_{ (\pi\otimes\tau)\boxtimes(\overline{\pi}\rotimes\overline{\tau}) , \overline{\sigma}\boxtimes \sigma } 
			\\&
			\gamma\big( ( (\id_{\pi\otimes\tau} \otimes \widehat{s}) \overline{R}_{\pi\otimes\tau} ) \boxtimes ( (\nu_{\pi,\tau}^* \rotimes s^*) \overline{R}_{\pi\otimes\tau} ) \big) 
		\end{aligned}
		\\={}& 
		\sum_{\substack{\sigma\in\Irr(\cC) \\ s\in\ONB(\sigma,\pi\otimes\tau)}} 
		\begin{aligned}[t]
			&
			\gamma(h_\sigma^* \boxtimes \widehat{h}_\sigma \mu_\sigma) 
			\sqrt{\frac{d_\pi d_\tau}{d_\sigma}} \gamma(\widehat{s}\nu_{\pi,\tau} \boxtimes s^*) 
			T^*_{\fw_{\pi\boxtimes\overline{\pi},\tau\boxtimes\overline{\tau}} (x\otimes y)} 
			\\&
			\fw^*_{ (\pi\otimes\tau)\boxtimes(\overline{\pi}\rotimes\overline{\tau}) , (\overline{\tau}\otimes\overline{\pi}) \boxtimes (\tau\rotimes\pi) } 
            \\&
			\gamma((\id_{\pi\otimes \tau}\otimes \nu_{\pi,\tau}^*)\overline{R}_{\pi\otimes\tau} \boxtimes (\nu_{\pi,\tau}^*\rotimes\id_{\pi\otimes\tau})\overline{R}_{\pi\otimes\tau}) 
		\end{aligned}
		\\={}& 
		\sum_{\substack{\sigma\in\Irr(\cC) \\ s\in\ONB(\sigma,\pi\otimes\tau)}} 
		\begin{aligned}[t]
			&
			\gamma(h_\sigma^* \boxtimes \widehat{h}_\sigma \mu_\sigma) 
			\sqrt{\frac{d_\pi d_\tau}{d_\sigma}} \gamma(\widehat{s}\nu_{\pi,\tau} \boxtimes s^*) 
			\\&
T^*_{\fw_{\pi\boxtimes\overline{\pi},\tau\boxtimes\overline{\tau}} (x\otimes y)} 
			( \fw_{\pi\boxtimes\overline{\pi},\tau\boxtimes\overline{\tau}} \otimes \fw_{\overline{\tau}\boxtimes\tau,\overline{\pi}\boxtimes\pi} ) 
			\\& 
			\big( \id_{\gamma(\pi\boxtimes\overline{\pi})} \otimes \fw^*_{\tau\boxtimes\overline{\tau}, \overline{\tau}\boxtimes\tau} \gamma(\overline{R}_{\tau} \boxtimes \overline{R}_\tau) \otimes \id_{\gamma(\overline{\pi}\boxtimes\pi)} \big) 
            \\&
			\big( \fw^*_{\pi\boxtimes\overline{\pi}, \overline{\pi}\boxtimes\pi} \gamma(\overline{R}_{\pi} \boxtimes \overline{R}_\pi) \big) 
		\end{aligned}
		\\={}& 
		\sum_{\substack{\sigma\in\Irr(\cC) \\ s\in\ONB(\sigma,\pi\otimes\tau)}} 
		\begin{aligned}[t]
			&
			\gamma(h_\sigma^* \boxtimes \widehat{h}_\sigma \mu_\sigma) 
			\sqrt{\frac{d_\pi d_\tau}{d_\sigma}} \gamma(\widehat{s}\nu_{\pi,\tau} \boxtimes s^*) 
			\fw_{\overline{\tau}\boxtimes\tau,\overline{\pi}\boxtimes\pi} 
			\\&
			\Big( \big( T_y^* \fw^*_{\tau\boxtimes\overline{\tau}, \overline{\tau}\boxtimes\tau} \gamma(\overline{R}_{\tau} \boxtimes \overline{R}_\tau) \big) 
			\otimes 
			\big( T_x^* \fw^*_{\pi\boxtimes\overline{\pi}, \overline{\pi}\boxtimes\pi} \gamma(\overline{R}_{\pi} \boxtimes \overline{R}_\pi) \big) \Big) 
		\end{aligned}
		\\={}&
        \begin{aligned}[t]
        &
		\big( \gamma(h_\tau^* \boxtimes \widehat{h_\tau} \mu_\tau) T_y^* \fw^*_{\tau\boxtimes\overline{\tau}, \overline{\tau}\boxtimes\tau} \gamma(\overline{R}_{\tau} \boxtimes \overline{R}_\tau) \big) 
        \\&
        \cdot 
		\big( \gamma(h_\pi^* \boxtimes \widehat{h_\pi} \mu_\pi) T_x^* \fw^*_{\pi\boxtimes\overline{\pi}, \overline{\pi}\boxtimes\pi} \gamma(\overline{R}_{\pi} \boxtimes \overline{R}_\pi) \big)
        \end{aligned}
		\\={}&
		y^\dagger x^\dagger,
	\end{align*} where we have used the conjugate equations in the third equality, that the the solutions to the conjugate equations are standard in the fourth equality (see \cite[Definition 2.2.14]{NETU13}) and the independence on the basis in the seventh equality. Using the notation of Definition \ref{def:algebraicrealisation}, for a unitary $f\colon \pi'\rightarrow \overline{\pi}$ we let $f'=\widehat{f}\mu_\pi$ which is a unitary in $\Hom(\pi,\overline{\pi'})$. We have that
	\begin{align*}
		(x^\dagger)^\dagger 
		={}& 
		\big( \gamma(f^* \boxtimes \widehat{f} \mu_\pi) T_x^* \fw^*_{\pi\boxtimes\overline{\pi}, \overline{\pi}\boxtimes\pi} \gamma(\overline{R}_{\pi} \boxtimes \overline{R}_\pi) \big)^\dagger 
		\\={}& 
		\gamma({f'}^* \boxtimes \widehat{f'} \mu_{\pi'}) T^*_{ \gamma(f^* \boxtimes \widehat{f} \mu_\pi) T_x^* \fw^*_{\pi\boxtimes\overline{\pi}, \overline{\pi}\boxtimes\pi} \gamma(\overline{R}_{\pi} \boxtimes \overline{R}_\pi) } 
		\fw^*_{\pi'\boxtimes\overline{\pi'}, \overline{\pi'}\boxtimes\pi'} \gamma(\overline{R}_{\pi'} \boxtimes \overline{R}_{\pi'}) 
		\\={}& 
		\begin{aligned}[t]
			\gamma\Big({}& 
			\big( (\overline{R}_\pi^* \otimes \id_{\pi} ) (\id_{\pi} \otimes f \otimes {f'}^*) ( \id_{\pi} \otimes \overline{R}_{\pi'} ) \big) 
			\\&\boxtimes 
			\big( (\overline{R}_\pi^* \rotimes \id_{\overline{\pi}} ) (\id_{\overline{\pi}} \rotimes \mu_\pi^* \widehat{f}^* \rotimes \widehat{f'}\mu_{\pi'}) ( \id_{\overline{\pi}} \rotimes \overline{R}_{\pi'} ) \big) 
			\Big) 
			( x ) 
		\end{aligned}
		\\={}& 
		\begin{aligned}[t]
			\gamma\Big({}& 
			\big( (\overline{R}_\pi^* \otimes \id_{\pi} ) (\id_{\pi} \otimes f \otimes {f'}^*) ( \id_{\pi} \otimes \overline{R}_{\pi'} ) \big) 
			\\&\boxtimes 
			\big( (\overline{R}_\pi^* \rotimes \id_{\overline{\pi}} ) (\id_{\overline{\pi}} \rotimes {f'}^* \rotimes \widehat{f'}) ( \id_{\overline{\pi}} \rotimes R_{\overline{\pi'}} ) \big) 
			\Big) 
			( x ) 
		\end{aligned}
		\\={}&
		\begin{aligned}[t]
			\gamma\Big({}& 
			\big( (\overline{R}_\pi^* \otimes \id_{\pi} ) (\id_{\pi} \otimes ff^*\otimes \mu_\pi^*) ( \id_{\pi} \otimes \overline{R}_{\overline{\pi}} ) \big) 
			\\&\boxtimes 
			\big( (\overline{R}_\pi^* \rotimes \id_{\overline{\pi}} ) (\id_{\overline{\pi}} \rotimes f'^*f'\rotimes\id_{\lpi}) ( \id_{\overline{\pi}} \rotimes R_{\pi} ) \big) 
			\Big) 
			( x ) 
		\end{aligned}
		\\={}&
		\gamma\Big( 
		\big( (\overline{R}_\pi^* \otimes \id_{\pi} ) ( \id_{\pi} \otimes R_{\pi} ) \big) 
		\boxtimes 
		\big( (\overline{R}_\pi^* \rotimes \id_{\overline{\pi}} ) ( \id_{\overline{\pi}} \rotimes R_{\pi} ) \big) 
		\Big) 
		( x ) 
		\\={}& x,
	\end{align*}
    where in the third equality we have used naturality, in the fourth equality we have used the definition of $f'$ and in the fifth equality both the conjugate equations and the definition of $f'$.
    
	Note that there is a canonical map $D\rightarrow \cC\ltimes_{\alg} D$ by sending $D$ isomorphically onto $\gamma(1_\cC\boxtimes1_\cC)$. Under this identification, the left and right multiplication of elements in $D$ with arbitrary elements in $\cC\ltimes_{\alg}D$ coincides with the left and right actions of $D$ on the correspondences $\gamma(\pi\boxtimes \lpi)$. 
	In particular, by the nondegeneracy of $\gamma(\pi\boxtimes \overline{\pi})$ for all $\pi \in \Irr(\cC)$, for any $x\in\cC\ltimes_{\alg}D$, there are $a,b\in D$ and $y\in\cC\ltimes_{\alg}D$ such that $x=ayb$. In particular, $D\subset \cC\ltimes_\alg D$ is nondegenerate.
    \end{proof}
	
	This construction is called the symmetric enveloping algebra.
    In the case when $\cC$ is a unitary fusion category, this coincides with the Longo--Rehren inclusion (see \cite[Section 3.3]{BIKALORE15}). When $D=c_0(\Irr(\cC))$ with its canonical $\cC\boxtimes\cC^{\rev}$-action (see the discussion preceeding Proposition \ref{prop: RegularActionSubCateg}), the resulting algebra is related to the tube algebra as follows.
    We have the $*$-subalgebra 
    \begin{align*}
        &
        \bigoplus_{\sigma,\pi,\tau\in \Irr(\cC)}^{\alg}  \Hom(\tau,\overline{\sigma}\otimes\pi\otimes\sigma)\boxtimes e_{\pi,\tau} 
        \subset \bigoplus_{\sigma\in\Irr(\cC)}^{\alg} \gamma(\sigma\boxtimes\overline{\sigma}) = \cC\ltimes_{\alg}c_0(\Irr(\cC)), 
    \end{align*}
    which is $*$-isomorphic to the tube algebra of $\cC$ by 
    \begin{align*}
        &
        \bigoplus_{\sigma,\pi,\tau\in \Irr(\cC)}^{\alg} \Hom(\tau,\overline{\sigma}\otimes\pi\otimes\sigma)\boxtimes e_{\pi,\tau} 
        \ni a\otimes e_{\pi,\tau} 
        \\&\ \mapsto 
        \sqrt{d_\sigma}
        (\overline{R}_{\sigma}^*\otimes \id_{\pi\otimes\sigma}) (\id_{\sigma}\otimes a) 
        \in \bigoplus_{\pi,\tau,\sigma\in\Irr(\cC)} \Hom(\sigma\otimes\tau,\pi\otimes\sigma) 
    \end{align*}
    by a direct comparison with the formulae in e.g., \cite[Section 3]{GJ16}. In particular, when $\Irr(\cC)$ is finite, $\cC\ltimes_{\alg}c_0(\Irr(\cC))$ is $*$-isomorphic to the tube algebra of $\cC$. 
    
    \begin{rmk}
        For a group action $\alpha\colon \Gamma\curvearrowright A$, one can induce a $\Hilb_\Gamma$-action on $A$ as in \cite[Section 3.1]{AFclass} which we also denote by $\alpha$. The computation therein shows that if one takes $\gamma=\alpha\boxtimes \triv$ with $\triv\colon \Gamma^{\op}\curvearrowright\bC$ the trivial action, then $\Hilb_\Gamma\ltimes_{\alg}A\cong A\rtimes_\alg\Gamma$.
    \end{rmk}
    
    We now discuss how to complete the symmetric enveloping algebra into a C$^*$-algebra with particular emphasis on the reduced and universal completions. Recall that a C$^*$-completion $\iota\colon A\rightarrow B$ of a $*$-algebra $A$ is called \emph{universal} if for any other C$^*$-algebra $C$ and $*$-homomorphism $\phi\colon A\rightarrow C$ there exists a unique $*$-homomorphism $\psi\colon B\rightarrow C$ such that $\psi\circ \iota=\phi$. In the case of actions of $\cC\boxtimes \cC^{\op}$ on unital C$^*$-algebras, the completions of the symmetric enveloping algebra can be deduced from the work in \cite{JOPE19} and \cite[Section 2.3]{HPNE25}.

\begin{defn}\label{def_balanced_rep}
	Let $\cC$ be a strict unitary tensor category and $(D,\gamma,\fw)$ be a $\cC\boxtimes\cC^{\rev}$-C$^*$-algebra.\ A \emph{$(\gamma,\fw)$-balanced $*$-representation} of $D$ is a triple $(\cH,\Phi,U)$, where $(\cH,\Phi)$ is a nondegenerate $*$-representation of $D$ and $U=(U^\pi)_{\pi\in\cC}$ is a family of unitaries $U^\pi\in \Hom( \gamma(\pi\boxtimes1_\cC) \otimes_D\cH , \gamma(1_\cC\boxtimes\pi) \otimes_D\cH )$ such that for all $\pi,\tau\in\cC$ and $f\in\Hom(\pi,\tau)$ we have that
    \begin{enumerate}[leftmargin=*,label=(\roman*)]
        \item\label{item:naturalbalanced} $(\gamma(\id_1\boxtimes f) \otimes\id_\cH) U^\pi 
			= 
			U^\tau (\gamma(f\boxtimes \id_1) \otimes\id_\cH),$
        \item\label{item:coherentbalanced} $\begin{aligned}[t]
        U^{\pi\otimes\tau}=&(\fw_{1\boxtimes\tau,1\boxtimes\pi}\otimes\id_\cH) 
			( \id_{\gamma(1\boxtimes\tau)} \otimes U^\pi ) (\fw^*_{1\boxtimes\tau,\pi\boxtimes1}\fw_{\pi\boxtimes1,1\boxtimes\tau}\otimes\id_\cH)\\
            &( \id_{\gamma(\pi\boxtimes1)}\otimes U^\tau ) (\fw^*_{\pi\boxtimes1,\tau\boxtimes1}\otimes\id_\cH).
            \end{aligned}$
    \end{enumerate}
    We call $U$ a \emph{$(\gamma,\fw)$-balanced unitary} on $(\cH,\Phi)$.\footnote{Recall that from our convention in Section~\ref{sect: notation}, the unitaries $U^\pi$ are left $D$-linear.}
\end{defn}

\begin{notation}\label{notation:balanced}
For a $(\gamma,\fw)$-balanced $*$-representation $(\cH,\Phi,U)$ of $D$, we set the following notation
		\begin{align*}
			U^{\upsilon}_{\pi\boxtimes\tau}
			\coloneqq {}& 
			( \fw_{\pi\boxtimes\tau, 1\boxtimes\upsilon}\otimes\id_{\cH} ) ( \id_{\pi\boxtimes\tau}\otimes U^\upsilon ) ( \fw^*_{\pi\boxtimes\tau, \upsilon\boxtimes 1}\otimes\id_{\cH} ) 
			\\ \in{}& 
			\cU\big( \gamma((\pi\otimes\upsilon)\boxtimes\tau)\otimes_\Phi\cH , \gamma(\pi\boxtimes(\tau\rotimes\upsilon))\otimes_\Phi\cH \big). 
		\end{align*}
Under this notation, we have that $U^\pi_{1\boxtimes 1}=U^\pi$.
Moreover, the second condition \ref{item:coherentbalanced} in Definition \ref{def_balanced_rep} is rewritten as 
$U^\pi_{1\boxtimes\tau} U^\tau_{\pi\boxtimes 1} = U^{\pi\otimes\tau}$.
By letting $\pi=\tau=1_\cC$, we obtain $U^1U^1=U^1$ and thus $U^1=\id_\cH$. Note that \ref{item:coherentbalanced} along with the coherence of $\fw$ implies that for $f\in \Hom(\pi',\pi)$, $g\in \Hom(\tau',\tau)$ and $h\in \Hom(\upsilon',\upsilon)$ we have that
\[
U_{\pi\boxtimes \tau}^\upsilon(((f\otimes h)\boxtimes g)\otimes\id_{\cH})=((f\boxtimes (g\rotimes h))\otimes\id_{\cH})U_{\pi'\boxtimes \tau'}^{\upsilon'}.
\]
\end{notation}

\begin{lemma}\label{lem_balanced_rep}
	Let $\cC$ be a strict unitary tensor category, $(D,\gamma,\fw)$ be a $\cC\boxtimes\cC^{\rev}$-C$^*$-algebra, and $(\cH,\Phi)$ be a nondegenerate $*$-representation of $D$. 
	Then, associated to any $(\gamma,\fw)$-balanced unitary $U=(U^\pi)_{\pi\in\cC}$ on $(\cH,\Phi)$, there is a nondegenerate $*$-representation $\cC\ltimes_U\Phi\colon \cC\ltimes_{\alg}D \to \cB(\cH)$ defined by 
	\begin{align*}
		(\cC\ltimes_U\Phi)(x) 
		\coloneqq{}& 
		\sqrt{d_\pi} \big( \gamma(\id_1\boxtimes\overline{R}^*_{\pi})\fw_{1\boxtimes\overline{\pi},1\boxtimes\pi}\otimes\id_{\cH} \big) (\id_{\gamma(1\boxtimes\overline{\pi})}\otimes U^\pi)\\
        &(\fw_{1\boxtimes\overline{\pi},\pi\boxtimes1}^*(x)\otimes\id_{\cH}) 
		\\={}& 
		\sqrt{d_\pi} \big( \gamma(\id_1\boxtimes\overline{R}^*_{\pi}) \otimes\id_{\cH} \big) U^\pi_{1\boxtimes\overline{\pi}} T_x 
	\end{align*}
	for all $\pi\in\Irr(\cC)$ and $x\in \gamma(\pi\boxtimes\overline{\pi})$, which extends $\Phi$. 
	If moreover $\gamma$ is of finite rank, then any $*$-representation of $\cC\ltimes_{\alg}D$ on $\cH$ that extends $\Phi$ is of this form for some $(\gamma,\fw)$-balanced unitary $U$ on $(\cH,\Phi)$. 
\end{lemma}

\begin{proof}
	First, let $U=(U_\pi)_{\pi\in\cC}$ of $U^\pi\in\cB(\gamma(\pi\boxtimes1_\cC)\otimes_D\cH,\gamma(1_\cC\boxtimes\pi)\otimes_D\cH)$ be an arbitrary natural family with $U^1=\id_\cH$ (i.e.\ satisfying Definition \ref{def_balanced_rep}~\ref{item:naturalbalanced}). We consider a linear map $\Psi\colon \cC\ltimes_{\alg}D \to \cB(\cH)$ defined by 
	\begin{align}\label{eq_lem_balanced_rep_1}
		\Psi(x) 
		={}&  
		\sqrt{d_\pi} \big( \gamma(\id_1\boxtimes\overline{R}^*_{\pi}) \big) U^\pi_{1\boxtimes\overline{\pi}} T_x 
	\end{align}
	for all $\pi\in\Irr(\cC)$ and $x\in \gamma(\pi\boxtimes\overline{\pi})$, which extends $\Phi$. 
	Here, we have employed the same notation as introduced for balanced unitaries in Notation \ref{notation:balanced}. 
	
	Fix $\pi,\tau\in\Irr(\cC)$, $x\in \gamma(\pi\boxtimes\overline{\pi})$, and $y\in\gamma(\tau\boxtimes\overline{\tau})$ arbitrarily. 
	Note that 
	$\Psi(x \cdot y) = \Psi(x)\Psi(y)$ holds if and only if 
	\begin{align}\label{eq_lem_balanced_rep_2}
		&
		\begin{aligned}
			&
			\big( \gamma(\id_1 \boxtimes (\overline{R}_\pi^*(\id_{\lpi}\rotimes\overline{R}_\tau^*\rotimes\id_\pi))) \otimes\id_\cH \big) 
			U^{\pi\otimes\tau}_{1\boxtimes(\overline{\pi}\rotimes\overline{\tau})} 
			T_{ \fw_{\pi\boxtimes\overline{\pi} , \tau\boxtimes\overline{\tau}} (x\otimes y) } 
			\\&\ = 
			\big( \gamma(\id_1 \boxtimes (\overline{R}_\pi^*(\id_{\lpi}\rotimes\overline{R}_\tau^*\rotimes\id_\pi)) 
			\otimes\id_\cH \big) 
			U^{\pi}_{1\boxtimes(\overline{\pi} \rotimes \overline{\tau}\rotimes\tau)} 
			\\&\hphantom{\ {}={}} U^{\tau}_{\pi\boxtimes(\overline{\pi}\rotimes\overline{\tau})} 
			T_{ \fw_{\pi\boxtimes\overline{\pi}, \tau\boxtimes\overline{\tau}} (x\otimes y) }.
		\end{aligned}
	\end{align}
	Indeed
	\begin{align*}
		&
		\Psi(x \cdot y)= 
		\Psi \Big( \sum_{\substack{\upsilon\in\Irr(\cC) \\ s\in\ONB(\upsilon,\pi\otimes\tau)}} \sqrt{\frac{d_\pi d_\tau}{d_\upsilon}} \gamma(s^* \boxtimes \widehat{s}\nu_{\pi,\tau}) \fw_{\pi\boxtimes\overline{\pi},\tau\boxtimes\overline{\tau}} (x\otimes y) \Big) 
		\\={}& 
		\sum_{\substack{\upsilon\in\Irr(\cC) \\ s\in\ONB(\upsilon,\pi\otimes\tau)}}
        \begin{aligned}[t]
		&\sqrt{d_\pi d_\tau} 
		( \gamma(\id_1\boxtimes\overline{R}^*_{\upsilon})\otimes\id_{\cH} )
        U^\upsilon_{1\boxtimes\overline{\upsilon}} 
		T_{ \gamma(s^* \boxtimes \widehat{s}\nu_{\pi,\tau}) \fw_{\pi\boxtimes\overline{\pi},\tau\boxtimes\overline{\tau}} (x\otimes y) }
        \end{aligned}
		\\={}& 
		\sum_{\substack{\upsilon\in\Irr(\cC) \\ s\in\ONB(\upsilon,\pi\otimes\tau)}}
        \begin{aligned}[t]
		&\sqrt{d_\pi d_\tau} 
		\big( \gamma\big( \id_1 \boxtimes (\overline{R}^{*}_{\upsilon} (\widehat{s}\nu_{\pi,\tau} \rotimes s^*) ) \big) \otimes\id_\cH \big) \\& 
        U^{\pi\otimes\tau}_{1\boxtimes(\overline{\pi} \rotimes \overline{\tau})} 
		T_{ \fw_{\pi\boxtimes\overline{\pi} , \tau\boxtimes\overline{\tau}} (x\otimes y) }
        \end{aligned}
		\\={}& 
		\sqrt{d_\pi d_\tau} 
		\big( \gamma( \id_1 \boxtimes (\overline{R}_\pi^*(\id_{\lpi}\rotimes\overline{R}_\tau^*\rotimes\id_\pi))) ) \otimes\id_\cH \big) 
        U^{\pi\otimes\tau}_{1\boxtimes(\overline{\pi} \rotimes \overline{\tau})} 
		T_{ \fw_{\pi\boxtimes\overline{\pi} , \tau\boxtimes\overline{\tau}} (x\otimes y) },
	\end{align*}
	where we have used the naturality of $U$ in the third equality (see Notation \ref{notation:balanced}) and that the solutions to the conjugate equations are standard in the last equality. On the other hand 
	\begin{align*}
    &\Psi(x)\Psi(y)\\
    & =
		\sqrt{d_\pi d_\tau} 
		( \gamma(\id_1\boxtimes\overline{R}^*_{\pi})\otimes\id_{\cH} ) U^\pi_{1\boxtimes\overline{\pi}} T_{x} 
		( \gamma(\id_1\boxtimes\overline{R}^*_{\tau})\otimes\id_{\cH} ) 
        U^\tau_{1\boxtimes\overline{\tau}} T_{y} \\
		& =
		\sqrt{d_\pi d_\tau} 
		\big( \gamma(\id_1 \boxtimes (\overline{R}_\pi^*(\id_{\lpi}\rotimes\overline{R}_\tau^*\rotimes\id_\pi))) \otimes\id_\cH \big) 
		U^{\pi}_{1\boxtimes(\overline{\pi}\rotimes\overline{\tau}\rotimes\tau)} 
		\\&\quad\quad U^{\tau}_{\pi\boxtimes(\overline{\pi}\rotimes\overline{\tau})} 
		T_{ \fw_{\pi\boxtimes\overline{\pi},\tau\boxtimes\overline{\tau}} (x\otimes y) }. 
	\end{align*}
	Also, under the assumption that $U^{\pi}_{1\boxtimes\overline{\pi}} U^{\overline{\pi}}_{\pi\boxtimes1} = U^{\pi\otimes\overline{\pi}}$, note that $\Psi(x^\dagger) = \Psi(x)^*$ if and only if 
	\begin{align}\label{eq_lem_balanced_rep_3}
		&
		\begin{aligned}
			&
			T_x^* U^{\overline{\pi}}_{\pi\boxtimes1} 
			( \gamma(\overline{R}_\pi \boxtimes \id_1) \otimes\id_{\cH} ) 
			\\={}& 
			T_x^* 
			U^{\pi*}_{1\boxtimes\overline{\pi}} U^{\pi}_{1\boxtimes\overline{\pi}} U^{\overline{\pi}}_{\pi\boxtimes1} 
			( \gamma(\overline{R}_\pi \boxtimes \id_1) \otimes\id_{\cH} ) 
		\end{aligned}
	\end{align}
	Indeed, letting $\pi'\in\Irr(\cC)$ and $f\colon \pi'\to \overline{\pi}$ be a unitary, we check that using the naturality and coherence of $U$ and $\fw$
	\begin{align*}
		\Psi(x^\dagger)={}&
		\Psi \big( \gamma(f^* \boxtimes \widehat{f} \mu_{\pi}) T_x^* \fw^*_{\pi\boxtimes\overline{\pi}, \overline{\pi}\boxtimes\pi} \gamma(\overline{R}_{\pi} \boxtimes \overline{R}_\pi) \big) 
		\\={}& 
		\sqrt{d_\pi} ( \gamma(\id_1\boxtimes\overline{R}^*_{\pi'})\otimes\id_{\cH} ) 
        \\&U^{\pi'}_{1\boxtimes\overline{\pi'}} 
		\big( \big( \gamma(f^* \boxtimes \widehat{f} \mu_{\pi}) T_x^* \fw^*_{\pi\boxtimes\overline{\pi}, \overline{\pi}\boxtimes\pi} \gamma(\overline{R}_{\pi} \boxtimes \overline{R}_\pi) \big)\otimes\id_{\cH} \big) 
		\\={}& 
		\sqrt{d_\pi} \big( \gamma(\id_1\boxtimes R^*_{\pi})\otimes\id_{\cH} \big) 
		U^{\overline{\pi}}_{1\boxtimes\pi} 
		\big( \big( T_x^* \fw^*_{\pi\boxtimes\overline{\pi}, \overline{\pi}\boxtimes\pi} \gamma(\overline{R}_{\pi} \boxtimes \overline{R}_\pi) \big)\otimes\id_{\cH} \big)
        \\={}& \sqrt{d_\pi}T_x^*(\gamma(\id_\pi\boxtimes(\id_\lpi \rotimes R_\pi^*))\otimes \id_\cH)U_{\pi\boxtimes(\lpi\rotimes \pi)}^\lpi\big(\gamma(\overline{R}_{\pi} \boxtimes \overline{R}_\pi)\otimes\id_{\cH}\big)
		\\={}& 
		\sqrt{d_\pi} T_x^* \big( \gamma\big( \id_{\pi} \boxtimes (\id_{\overline{\pi}}\rotimes R^*_{\pi}) \big)\otimes\id_{\cH} \big) 
		\big( \gamma\big( \id_{\pi} \boxtimes (\overline{R}_{\pi}\rotimes\id_{\overline{\pi}}) \big) \otimes\id_{\cH} \big) 
		\\&U^{\overline{\pi}}_{\pi\boxtimes 1} 
		\big( \gamma( \overline{R}_\pi \boxtimes \id_1 ) \otimes\id_{\cH} \big) 
		\\={}& 
		\sqrt{d_\pi} T_x^* U^{\overline{\pi}}_{\pi\boxtimes 1} 
		( \gamma( \overline{R}_\pi \boxtimes \id_1 ) \otimes\id_{\cH} ).
	\end{align*}
	On the other hand
	\begin{align*}
		& 
		\sqrt{d_\pi} T_x^* 
		U^{\pi *}_{1\boxtimes\overline{\pi}} U^{\pi}_{1\boxtimes\overline{\pi}} U^{\overline{\pi}}_{\pi\boxtimes 1} 
		( \gamma( \overline{R}_\pi \boxtimes \id_1 ) \otimes\id_{\cH} ) 
        \\={}& \sqrt{d_\pi} T_x^* 
		U^{\pi *}_{1\boxtimes\overline{\pi}} U^{\pi\otimes \overline{\pi}} 
		( \gamma( \overline{R}_\pi \boxtimes \id_1 ) \otimes\id_{\cH} ) 
		\\={}& 
		\sqrt{d_\pi} T_x^* U^{\pi *}_{1\boxtimes\overline{\pi}} 
		( \gamma( \id_1 \boxtimes \overline{R}_\pi ) \otimes\id_{\cH} ) U^1 
		\\={}& 
		\big( \sqrt{d_\pi} ( \gamma( \id_1 \boxtimes \overline{R}^*_{\pi} )\otimes\id_{\cH} ) U^\pi_{1\boxtimes\overline{\pi}} T_{x} \big)^* 
		\\={}& 
		\Psi(x)^*, 
	\end{align*}
	where we use that $U^1=1$ in the fourth equality. Therefore, if $U$ is a $(\gamma,\fw)$-balanced unitary on $(\cH,\Phi)$, then $\cC\ltimes_U\Phi$ is a well-defined $*$-homomorphism. Its restriction to $D$ coincides with $\Phi$ by definition. 
	Since $\Phi$ is nondegenerate, so is $\cC\ltimes_{\alg}\Phi$. 
	
	Next, suppose $\gamma$ is of finite rank and take any $*$-representation $\Psi\colon \cC\ltimes_{\alg}D \to \cB(\cH)$ that extends $\Phi$. 
	For each $\pi\in\Irr(\cC)$, we define \[U_\pi\colon \gamma(\pi\boxtimes 1_\cC)\otimes_D\cH \to \gamma(1_\cC\boxtimes\pi)\otimes_D\cH\] by 
	\begin{align*}
		&
		U^{\pi}( \eta \otimes v ) 
		\coloneqq 
		\frac{1}{\sqrt{d_\pi}}
		\big( (\id_{\gamma(1\boxtimes\pi)}\otimes\Psi) \big( (\fw^*_{1\boxtimes\pi,\pi\boxtimes\overline{\pi}})\gamma(\id_\pi\boxtimes R_\pi)(\eta) \big) \big) \otimes v , 
	\end{align*}
	for $\eta\in\gamma(\pi\boxtimes 1_{\cC})$ and $v\in\cH$. 
	Here we let \[\id_{\gamma(1\boxtimes\pi)}\otimes\Psi\colon \gamma(1_{\cC}\boxtimes\pi)\odot_{D+\bC1_{\cM(D)}} \gamma(\pi\boxtimes\overline{\pi}) \to \gamma(1_{\cC}\boxtimes\pi)\odot_{D+\bC1_{\cM(D)}} \cB(\cH).\] Note that $U^\pi$ is a well-defined linear mapping of $(D,\bC)$-correspondences using the identification \[\gamma(\pi\boxtimes1_{\cC})\odot_{D+\bC1_{\cM(D)}}\cH=\gamma(\pi\boxtimes1_{\cC})\otimes_{D}\cH\] given by the assumption that $\gamma$ is of finite rank. 
	We start by checking that $U^\pi$ is bounded for all $\pi \in \Irr(\cC)$. Taking contractive elements $r_1,\ldots,r_n\in \cL(D, \gamma(\pi\boxtimes1_{\cC}))$ with $n\in\bN$ such that $\sum_{k=1}^{n} r_k r_k^* =\id_{\gamma(\pi\boxtimes1_{\cC})}$, we see that 
	\begin{align}\label{eq_lem_balanced_rep_0}
		&
		U^\pi 
		= 
        \frac{1}{\sqrt{d_\pi}} \sum_{k=1}^{n}
		\big( (\id_{\gamma(1\boxtimes\pi)}\otimes\Psi) \big( (\fw^*_{1\boxtimes\pi,\pi\boxtimes\overline{\pi}})\gamma(\id_{\pi}\boxtimes R_\pi)(r_k) \big) \big)(r_k^*\otimes \id_\cH) 
	\end{align}
    which is bounded as a finite sum of bounded operators. It follows from $\Psi|_D=\Phi$ that $U^1=\id_\cH$. We extend $U^\pi$ to be defined for all $\pi \in \cC$ by the linearity of $\cC$, this ensures that the family $(U^\pi)_{\pi\in\cC}$ satisfies naturality. 
	Moreover, we can check that $\Psi$ and $U$ satisfy \eqref{eq_lem_balanced_rep_1} as a consequence of the conjugate equations. Thus we know by the proof of the foreward direction that since $\Psi$ is a homomorphism and $U$ is natural, \eqref{eq_lem_balanced_rep_2} holds i.e.\ for all $x\in \gamma(\pi\boxtimes\overline{\pi})$ and $y\in\gamma(\tau\boxtimes\overline{\tau})$ we have that 
	\begin{align*}
		&
		\big( \gamma(\id_1 \boxtimes (\overline{R}_\pi^*(\id_{\lpi}\rotimes\overline{R}_\tau^*\rotimes\id_\pi))) \fw_{1\boxtimes(\overline{\pi}\rotimes\overline{\tau}) , 1\boxtimes\tau , 1\boxtimes\pi} ) \otimes\id_\cH \big) 
		\\&( \id_{\gamma(1\boxtimes(\overline{\pi}\rotimes\overline{\tau}))} \otimes U^{\pi\otimes\tau} ) 
		\\={}& 
		\big(\gamma(\id_1 \boxtimes (\overline{R}_\pi^*(\id_{\lpi}\rotimes\overline{R}_\tau^*\rotimes\id_\pi)))\fw_{1\boxtimes(\overline{\pi}\rotimes\overline{\tau}) , 1\boxtimes\tau , 1\boxtimes\pi} ) 
		\otimes\id_\cH \big) 
		\\&\big( \id_{\gamma(1\boxtimes(\overline{\pi}\rotimes\overline{\tau}))} \otimes 
		( U^{\pi}_{1\boxtimes\tau} U^{\tau}_{\pi\boxtimes 1} ) \big) , 
	\end{align*}
	which by the conjugate equations is the case if and only if 
	\begin{align*}
		&
		U^{\pi\otimes\tau} 
		= 
		U^{\pi}_{1\boxtimes\tau} 
		U^{\tau}_{\pi\boxtimes 1} . 
	\end{align*}
	for all $\pi,\tau\in\Irr(\cC)$. We now check surjectivity of $U^\pi$. Indeed, for all $\eta\in\gamma(1_{\cC}\boxtimes\lpi)$ we have that
	\begin{align*}
		&
		U^{\pi} T_\eta^* ( \fw^*_{1\boxtimes \lpi,\pi\boxtimes 1} \otimes \id_{\cH} ) U^{\overline{\pi}}_{\pi\boxtimes 1} ( \gamma(\overline{R}_{\pi}\boxtimes\id_1) \otimes \id_{\cH} ) 
		\\={}& 
		T_\eta^* ( \fw^*_{1\boxtimes\lpi,1\boxtimes\pi} \otimes \id_{\cH} ) 
		U^{\pi}_{1\boxtimes\overline{\pi}} U^{\overline{\pi}}_{\pi\boxtimes1} ( \gamma(\overline{R}_{\pi}\boxtimes\id_1) \otimes \id_{\cH} ) 
		\\={}& 
		T_\eta^* (  \fw^*_{1\boxtimes\lpi,1\boxtimes\pi} \otimes \id_{\cH} ) 
		U^{\pi\otimes\overline{\pi}} ( \gamma(\overline{R}_{\pi}\boxtimes\id_1) \otimes \id_{\cH} ) 
		\\={}& 
		T_\eta^* 
		(  \fw^*_{1\boxtimes\lpi,1\boxtimes\pi} \gamma(\id_1\boxtimes\overline{R}_{\pi}) \otimes \id_{\cH} ) U^1 
        \\={}&
        T_\eta^*R_{1\boxtimes \pi}^\gamma\otimes \id_{\cH}
	\end{align*}
	using that $U^1 =\id_\cH$ in the last equality. Observe that by \cite[Lemma 1.7]{StableUniqUTC} expressions of the form $T_\eta^*R_{1\boxtimes \pi}^\gamma$ saturate $\cK(D,\gamma(1\boxtimes \pi))$ and so we get the surjectivity of $U^\pi$ for $\pi \in \Irr(\cC)$.
    
    As $\Psi$ is a $*$-homomorphism, it follows from the proof of the forward direction of the lemma that \eqref{eq_lem_balanced_rep_3} holds. Equivalently, as \[\gamma(\pi\boxtimes\overline{\pi})=\fw_{\pi\boxtimes 1,1\boxtimes \lpi}(\gamma(\pi\boxtimes 1_{\cC})\otimes_D\gamma(1_{\cC}\boxtimes \lpi)),\] we have that for any $\xi\in \gamma(\pi\boxtimes 1_{\cC})$ and $\zeta\in\gamma(1_{\cC}\boxtimes\overline{\pi})$ 
	\begin{align*}
		&
		T^*_{\zeta\otimes\xi} 
		\fw_{\pi\boxtimes 1,1\boxtimes \lpi}^*U_{\pi\boxtimes 1}^\lpi \gamma((\overline{R}_\pi \boxtimes \id_1) \otimes\id_{\cH} ) 
		\\={}& 
		T^*_{\zeta\otimes\xi} 
		\fw_{\pi\boxtimes 1,1\boxtimes \lpi}^*U^{\pi *}_{1\boxtimes\overline{\pi}} U^{\pi}_{1\boxtimes\overline{\pi}} U^{\overline{\pi}}_{\pi\boxtimes1} 
		(\gamma(\overline{R}_\pi \boxtimes \id_1) \otimes\id_{\cH} ). 
	\end{align*}
	This holds if and only if
    \begin{align*}
        &\fw_{\pi\boxtimes 1,1\boxtimes \lpi}^*U_{\pi\boxtimes 1}^\lpi \gamma((\overline{R}_\pi \boxtimes \id_1) \otimes\id_{\cH} ) 
		\\={}&\fw_{\pi\boxtimes 1,1\boxtimes \lpi}^*U^{\pi *}_{1\boxtimes\overline{\pi}} U^{\pi}_{1\boxtimes\overline{\pi}} U^{\overline{\pi}}_{\pi\boxtimes1} 
		(\gamma(\overline{R}_\pi \boxtimes \id_1) \otimes\id_{\cH} ) 
    \end{align*}
    for all $\pi \in \Irr(\cC)$.
    By the conjugate equations, this is further equivalent to
	\begin{align*}
		&
		U^{\overline{\pi}}_{\pi\boxtimes 1} 
		= 
		U^{\pi *}_{1\boxtimes\overline{\pi}} U^{\pi}_{1\boxtimes\overline{\pi}} U^{\overline{\pi}}_{\pi\boxtimes 1}. 
	\end{align*}
    Note that as $U^\pi$ is surjective, so is $U^{\overline{\pi}}_{\pi\boxtimes 1}$.
    Thus, as a consequence of the previous equality, $ U^{\pi}_{1\boxtimes\overline{\pi}}$ is a surjective isometry and hence a unitary. By definition, this also implies that $U^{\pi}$ is a unitary for all $\pi \in \cC$. 
	Thus, $U$ is a $(\gamma,\fw)$-balanced unitary on $(\cH,\Phi)$ and $\Psi=\cC\ltimes_{U}\Phi$. 
\end{proof}
As a consequence of Lemma \ref{lem_balanced_rep}, we have that for any $(\gamma,\fw)$-balanced $*$-representation $(\cH,\Phi,U)$ of $D$, 
\begin{align}\label{eqn:representationcreation}
	\notag&\cC\ltimes_{U} D \\
    \notag&\coloneqq{} \cspan(\cC\ltimes_U\Phi)(\cC\ltimes_{\alg}D)\\ 
	\notag &\,={}
	\cspan\{ (\gamma(\id_1\boxtimes\overline{R}_{\pi}^*) \otimes\id_\cH) U^\pi_{1\boxtimes\overline{\pi}} T_x 
	\mid \pi\in\Irr(\cC), x\in\gamma(\pi\boxtimes\overline{\pi}) \}
	\\&\,={}
	\cspan\{  (\gamma(\id_1\boxtimes\overline{R}_{\pi}^*) \otimes\id_\cH) U^\pi_{1\boxtimes\overline{\pi}}(\fw_{1\boxtimes \lpi,\lpi\boxtimes 1}\otimes \id_{\cH})T_\eta T_\zeta \mid \pi\in\Irr(\cC),\notag
    \\&\quad \quad \eta\in\gamma(1_{\cC}\boxtimes\lpi), \zeta\in\gamma(\pi\boxtimes1_{\cC}) \}\notag
    \\&\,=\cspan\{ (\gamma(\id_1\boxtimes\overline{R}_{\pi}^*)\fw_{\lpi\boxtimes 1,1\boxtimes \pi}^*\otimes \id_{\cH}) T_\eta U^\pi T_\zeta\mid \pi\in\Irr(\cC),\notag
    \\&\quad \quad \eta\in\gamma(1_{\cC}\boxtimes\lpi), \zeta\in\gamma(\pi\boxtimes1_{\cC}) \}\notag
     \\&=\cspan\{ T_\xi^* U^\pi T_\zeta \mid \pi \in \Irr(\cC),\xi\in \gamma(1_{\cC}\boxtimes \pi),\zeta\in \gamma(\pi\boxtimes 1_{\cC})\}
\end{align}
is a nondegenerate C$^*$-subalgebra of $\cB(\cH)$.
Note that in the last equality we have used \cite[Lemma 1.7]{StableUniqUTC}. 

\begin{example}\label{eg_balanced_rep_red}
	Assume we are in the setting of Lemma~\ref{lem_balanced_rep} and let $(\cH,\Phi)$ be a faithful nondegenerate $*$-representation of $D$. 
	Then, \[\widetilde{\cH}\coloneqq \bigoplus_{\pi \in \Irr(\cC)}\gamma(\pi\boxtimes\overline{\pi})\otimes_D \cH\] has a canonical $(\gamma,\fw)$-balanced unitary $(V^\upsilon\otimes\id_\cH)_{\upsilon\in\cC}$, where 
	\begin{align*}
		V^\upsilon\coloneqq {}&
		\sum_{ \substack{\tau\in\Irr(\cC) \\ s\in\ONB(\tau,\upsilon\otimes\pi)} } 
		\fw^*_{1\boxtimes \upsilon, \tau\boxtimes\overline{\tau}} \gamma(s^*\boxtimes\overline{s}) \fw_{\upsilon\boxtimes 1,\pi\boxtimes\overline{\pi}} 
		\\\in {}& 
		\Hom\Big( \bigoplus_{\pi \in \Irr(\cC)} \gamma(\upsilon\boxtimes 1_{\cC}) \otimes_D \gamma(\pi\boxtimes\overline{\pi}) , \bigoplus_{\pi \in \Irr(\cC)} \gamma(1_{\cC}\boxtimes\upsilon) \otimes_D \gamma(\tau\boxtimes\overline{\tau}) \Big)
	\end{align*} is independent of the choice of basis. Indeed, performing similar computations to the fact that $\bU_\upsilon$ is a well-defined $\cC$-equivariant structure of $\ell^2_\alpha(\Irr(\cC))$, shows that for all $\sigma,\varsigma\in\cC$ and $f\in\Hom(\sigma,\varsigma)$,
    \begin{equation}\label{eq: reduced1}
		\gamma(\id_1\boxtimes f) V^\sigma 
		= 
		V^\varsigma \gamma(f\boxtimes \id_1)
    \end{equation} and 

\begin{align}\label{eq: reduced2} 
V^{\sigma\otimes\varsigma}=&\fw_{1\boxtimes\varsigma,1\boxtimes\sigma} 
		( \id_{\gamma(1\boxtimes\varsigma)} \otimes V^\sigma ) \fw^*_{1\boxtimes\varsigma,\sigma\boxtimes 1} \fw_{\sigma\boxtimes1,1\boxtimes\varsigma}\\
        &( \id_{\gamma(\sigma\boxtimes 1)} \otimes V^\varsigma ) \fw^*_{\sigma\boxtimes1,\varsigma\boxtimes1}.\notag
\end{align}
	
	Let
	\begin{align}
		\cC\ltimes_r D \coloneqq {}&
		\cspan\{ T^*_{\xi} V^\upsilon T_\zeta \mid \pi\in\Irr(\cC), \xi\in\gamma(1_{\cC}\boxtimes\upsilon), \zeta\in\gamma(\upsilon\boxtimes 1_{\cC}) \} \label{eq: RedGener}
		\\\notag \subset {}&
		\cL\Big( \bigoplus_{\pi \in \Irr(\cC)}\gamma(\pi\boxtimes\overline{\pi}) \Big), 
	\end{align}
    which is a closed $*$-subalgebra of $\cL\Big( \bigoplus_{\pi \in \Irr(\cC)}\gamma(\pi\boxtimes\overline{\pi}) \Big)$. Indeed, it follows from \eqref{eqn:representationcreation} that
    \[\cC\ltimes_{V\otimes\id_\cH} D = (\cC\ltimes_rD) \otimes \id_\cH \subset \cL\Big( \bigoplus_{\pi \in \Irr(\cC)}\gamma(\pi\boxtimes\overline{\pi})\otimes_D\cH \Big). \]
    Moreover, since $(\cdot)\otimes_D\id_\cH\colon \cL\Big( \bigoplus_{\pi \in \Irr(\cC)}\gamma(\pi\boxtimes\overline{\pi}) \Big) \to \cB(\widetilde{\cH})$ is an injective $*$-homomorphism, $\cC\ltimes_rD=((\cdot)\otimes_D\id_\cH)^{-1}(\cC\ltimes_{V\otimes\id_\cH} D)$ is a C$^*$-subalgebra of $\cL\Big( \bigoplus_{\pi \in \Irr(\cC)}\gamma(\pi\boxtimes\overline{\pi}) \Big)$ (as the former is a C$^*$-algebra by Lemma \ref{lem_balanced_rep}). 
	Note also that, as $\cC\ltimes_r D$ does not depend on the faithful nondegenerate $*$-representation $(\cH,\Phi)$, neither does $\cC\ltimes_{V\otimes\id_\cH} D$.
    
    Note also that $\cC\ltimes_{\alg} D$ is a $*$-subalgebra of $\cC\ltimes_r D$. Indeed, as in Lemma \ref{lem_balanced_rep} we have a $*$-homomorphism $\Lambda\colon \cC\ltimes_{\alg}D \to \cC\ltimes_r D$ defined by 
	\begin{equation}\label{eq: InjCrossProd}
		\Lambda(x)\coloneqq 
		\sqrt{d_\upsilon} \gamma(\id_1\boxtimes\overline{R}^*_{\upsilon}) \fw_{1_\cC\boxtimes\overline{\upsilon},1_\cC\boxtimes\upsilon} (\id_{\gamma(1_\cC\boxtimes\overline{\upsilon})}\otimes V^\upsilon) \fw_{1_\cC\boxtimes\overline{\upsilon},\upsilon\boxtimes 1_\cC}^*(x) 
	\end{equation}
	for all $\upsilon\in\Irr(\cC)$ and $x\in\gamma(\upsilon\boxtimes\overline{\upsilon})$. We show also that this $*$-homomorphism is injective. Let $\iota\colon D\rightarrow \bigoplus_{\pi\in \Irr(\cC)}\gamma(\pi\boxtimes\lpi)$ be the canonical inclusion sending $D$ isomorphically to the summand $\gamma(1_{\cC}\boxtimes 1_{\cC})$ and $x\in \gamma(\tau\boxtimes\ltau)$.
    Then, it is a direct computation from the definitions that
    \begin{equation}\label{eqn:injectivityform}
    \Lambda(x)(\iota(a))=\sqrt{d_\tau}xa
    \end{equation}
    for all $a\in D$. In particular, if $y\in\bigoplus_{\pi\in \Irr(\cC)}\gamma(\pi\boxtimes \lpi)$ is such that $\Lambda(y)=0$ then $\Lambda(y)\circ\iota=0$, which implies that $y=0$ as $d_\pi>0$ for all $\pi\in \Irr(\cC)$.
\end{example}

The following lemma is an immediate consequence of Example~\ref{eg_balanced_rep_red}.
\begin{lemma}\label{lemma: ReducedTensor}
Let $\cC$ be a unitary tensor category and $(D,\gamma,\fw)$ be a $\cC\boxtimes\cC^{\rev}$-C$^*$-algebra.
Then for any C$^*$-algebra $A$, we have a canonical isomorphism \[ A\otimes ( \cC\ltimes_{r}D )\to \cC\ltimes_{r}(A\otimes D)\]which extends the map $a\odot (\eta_\pi)_{\pi\in\Irr(\cC)}\mapsto (a\odot \eta_\pi)_{\pi\in\Irr(\cC)}$, for any $a\in A$ and $\eta_\pi\in\gamma(\pi\boxtimes\overline{\pi})$.
\end{lemma}

\begin{example}\label{eg_balanced_rep_full}
    Let $(D,\gamma,\fw)$ be an action of $\cC\boxtimes \cC^{\rev}$ for a unitary tensor category $\cC$. For $x\in \cC\ltimes_{\alg} D$ We define $\lVert x\rVert_f$ as 
    \[
    \sup\{ \|(\cC\ltimes_U\Phi)(x)\| \mid \text{$(\gamma,\fw)$-balanced $*$-representation $(\cH,\Phi,U)$ of $D$} \}.
    \]
    By Lemma~\ref{lem_balanced_rep}, $\|(\cC\ltimes_U\Phi)(x)\| \leq d_\pi \|x\|_{\gamma(\pi\boxtimes\overline{\pi})}$ for all $\pi\in\Irr(\cC)$ and $x\in\gamma(\pi\boxtimes\overline{\pi})$.
    Therefore $\lVert x\rVert_f<\infty$ for all $x\in \cC\ltimes_{\alg} D$. Moreover, by Example~\ref{eg_balanced_rep_red}, the linear map $\Lambda\colon \cC\ltimes_{\alg}D \to \cC\ltimes_r D$ defined in \eqref{eq: InjCrossProd} is injective, so$\lVert x\rVert_f=0$ if and only if $x=0$. In particular, $\lVert\cdot\rVert_f$ defines a C$^*$-norm on $\cC\ltimes_{\alg} D$ and the completion of $\cC\ltimes_{\alg} D$ with respect to this norm is denoted by $\cC\ltimes_f D$.
    
    By taking the direct sum of (possibly uncountably) many $(\gamma,\fw)$-balanced $*$-representations of $D$, there is a $(\gamma,\fw)$-balanced $*$-representation $(\widehat{\cH},\widehat{\Phi},\widehat{U})$ of $D$ such that $\|(\cC\ltimes_{\widehat{U}}\widehat{\Phi})(x)\|$ attains the supremum above for all $x\in\cC\ltimes_{\alg}D$. The resulting C$^*$-completion of $\cC\ltimes_{\alg}D$ with respect to $(\widehat{\cH},\widehat{\Phi},\widehat{U})$ coincides with $\cC\ltimes_{f}D$. 
\end{example}
By construction $\cC\ltimes_f D$ is a universal completion of $\cC\ltimes_{\alg} D$ whenever $(D,\gamma,\fw)$ is of finite rank. Recall that if $D$ is either unital or $\sigma$-unital and stable, any action of a unitary tensor category on $D$ is automatically of finite rank.

\begin{cor}\label{cor_balanced_rep}
    Let $(D,\gamma,\fw)$ be a $\cC\boxtimes\cC^{\rev}$-C$^*$-algebra with $\gamma$ of finite rank. Then $\cC\ltimes_f D$ is the universal C$^*$-completion of $\cC\ltimes_{\alg}D$. 
\end{cor}

\begin{proof}
   This follows from
   Lemma \ref{lem_balanced_rep}.
\end{proof}

Using the corollary above and hence the universal property of the completion from Example~\ref{eg_balanced_rep_full}, we record the following lemma. 

\begin{lemma}\label{lemma: FullTensor}
Let $\cC$ be a unitary tensor category and $(D,\gamma,\fw)$ be a $\cC\boxtimes\cC^{\rev}$-C$^*$-algebra such that $(\gamma,\fw)$ is of finite rank.
Then for any C$^*$-algebra $A$, we have a canonical isomorphism \[ A\motimes ( \cC\ltimes_{f}D )\to \cC\ltimes_{f}(A\motimes D)\]which extends the map $a\odot (\eta_\pi)_{\pi\in\Irr(\cC)}\mapsto (a\odot \eta_\pi)_{\pi\in\Irr(\cC)}$, for any $a\in A$ and $\eta_\pi\in\gamma(\pi\boxtimes\overline{\pi})$.
\end{lemma}

\begin{proof}
Using the universal property of the maximal tensor product, we will first obtain a $*$-homomorphism \[\varphi\colon A\motimes ( \cC\ltimes_{f}D )\to \cC\ltimes_{f}(A\motimes D).\]
Indeed, let $\varphi_1\colon A\to \cM(\cC\ltimes_{f}(A\motimes D))$ be the $*$-homomorphism given by \[\varphi_1(a)= a\otimes 1_{\cM(D)}\in \cM(A\motimes D)\subset \cM(\cC\ltimes_{f}(A\motimes D)).\]
Then, using the universal property of the universal completion, we let \[\varphi_2\colon \cC\ltimes_f D\to \cM(\cC\ltimes_{f}(A\motimes D))\] be the $*$-homomorphism given by \[\varphi_2\left((\eta_\pi)_{\pi\in\Irr(\cC)}\right)=(1_{\cM(A)}\otimes\eta_\pi)_{\pi\in\Irr(\cC)}.\]
Since the images of $\varphi_1$ and $\varphi_2$ commute, the universal property of the maximal tensor product yields a $*$-homomorphism \[\varphi\colon A\motimes ( \cC\ltimes_{f}D )\to \cM(\cC\ltimes_{f}(A\motimes D))\] such that $\varphi(a\otimes x)=\varphi_1(a)\varphi_2(x)$ for any $a\in A$ and $x\in\cC\ltimes_f D$.
Since $\varphi_1(a)\varphi_2(x)\in \cC\ltimes_{\alg}(A\motimes D)$ for any $a\in A$ and $x\in \cC\ltimes_\alg D$, continuity implies that the image of $\varphi$ lands into $\cC\ltimes_{f}(A\motimes D)$.

We will now construct the inverse of $\varphi$. 
Let $(\cH,\Phi)$ be a faithful nondegenerate $*$-representation of $A\motimes (\cC\ltimes_{f} D)$, which restricts to faithful nondegenerate $*$-representations of $A$, $\cC\ltimes_{f} D$, and $D$, denoted by $(\cH,\Phi|_A)$, $(\cH,\Phi|_{\cC\ltimes_{f} D})$, and $(\cH,\Phi|_D)$ respectively. By the universality of the maximal tensor product, $\Phi|_A$ and $\Phi|_D$ induce a nondegenerate $*$-representation of $A\motimes D$ denoted by $(\cH,\Psi)$.
Since $\gamma$ is of finite rank, we have an associated $(\gamma,\fw)$-balanced unitary $U$ on $(\cH,\Phi|_D)$ such that $\cC\ltimes_U \Phi|_D = \Phi|_{\cC\ltimes_f D}$ by Lemma \ref{lem_balanced_rep}; explicitly, $U$ is defined by \eqref{eq_lem_balanced_rep_0} using the representation $\Phi|_{\cC\ltimes_f D}$. 
For $\pi,\tau\in\cC$, we denote by $\Psi_{\pi\boxtimes\tau}$ the nondegenerate $*$-representation of $A\motimes D$ on $(A\mboxtimes\gamma(\pi\boxtimes\tau))\otimes_{\Psi}\cH = \gamma(\pi\boxtimes\tau)\otimes_D \cH$, we have $\Psi_{\pi\boxtimes\tau}(a\otimes d)(\xi\otimes v) = d\xi\otimes av$ for all $a\in A$, $d\in D$, $\xi\in\gamma(\pi\boxtimes\tau)$, and $v\in\cH$. 
By \eqref{eq_lem_balanced_rep_0}, each $U^\pi$ is left $A$-linear and thus left $A\motimes D$-linear as a map $(\gamma(\pi\boxtimes1_{\cC^{\rev}})\otimes_D\cH,\Psi|_{\pi\boxtimes1}) \to (\gamma(1_\cC\boxtimes\pi)\otimes_D\cH,\Psi|_{1\boxtimes\pi})$. 
By using this, and the canonical identification \[(\gamma(\pi\boxtimes\tau)\otimes_{\Phi|_D}\cH,\Psi_{\pi\boxtimes\tau})\cong((A\motimes\gamma(\pi\boxtimes\tau))\otimes_{\Psi}\cH),\] it is routine to check the remaining conditions for $U^\pi$ being a $(A\mboxtimes\gamma,1_A\mboxtimes\fw)$-balanced unitary on $(\cH,\Psi)$. 
Thus, we have an induced nondegenerate $*$-representation $\cC\ltimes_U\Psi$ of $\cC\ltimes_f (A\motimes D)$ on $\cH$ defined by \eqref{eq_lem_balanced_rep_1}, and by this formula we see that $\cC\ltimes_U\Psi$ coincides with $\Phi$ on $A\odot\bigoplus_{\pi\in\Irr(\cC)}^{\alg}\gamma(\pi\boxtimes\overline{\pi}) = A\odot (\cC\ltimes_{\alg} D)$. 
Therefore we obtain a $*$-homomorphism $\psi\colon\cC\ltimes_f(A\motimes D)\to A\motimes(\cC\ltimes_f D)$ by the universality of $\cC\ltimes_f(A\motimes D)$ that extends the identity of $A\odot (\cC\ltimes_{\alg} D)$.

Finally, $\varphi$ and $\psi$ are inverses of each other as they are both the identity on the dense subset $A\odot (\cC\ltimes_{\alg} D)$.
\end{proof}

\begin{example}\label{example:crossedgroupact}
As discussed in Section \ref{sect: Groups}, a group action $\alpha:\Gamma^{\op}\curvearrowright A$ gives rise canonically to a $\Hilb_\Gamma$-action. Denote by $\gamma$ the $\Hilb_\Gamma\boxtimes \Hilb_\Gamma^{\rev}$-action given by tensoring $\alpha$ with the trivial action of $\Hilb_\Gamma^{\rev}$ on $\bC$. It follows as in \cite[Section 3.1]{AFclass} that $\Hilb_{\Gamma}\ltimes_{\alg} A\cong A\rtimes_{\alpha^{\op}}\Gamma$, where $\alpha^{\op}$ is the $\Gamma$-action defined by $\alpha^{\op}_g=\alpha_{g^{-1}}$ for $g\in \Gamma$, while the Longo--Rehren construction on the left hand side is constructed using the action $\gamma$.

In this case, the definition of a $\gamma$-balanced $*$-representation is easily seen to coincide with the notion of a covariant representation of $\alpha^{\op}$. Indeed, for every $g\in \Gamma$, identifying \[\gamma(\bC_g\boxtimes 1)\otimes_A\cH= (A,\alpha_g)\otimes_A \cH\cong \cH \ \text{and} \ \gamma(1\boxtimes\bC_g)\otimes_A \cH=A\otimes_A\cH\cong \cH\] as right $\bC$-modules for a nondegenerate $*$-representation $\Phi:A\rightarrow \cB(\cH)$, identifies a family of unitaries $U^g\in \Hom(\gamma(\bC_g\boxtimes 1)\otimes_A\cH,\gamma(1\boxtimes\bC_g)\otimes_A \cH)$ with a family of unitaries $U_g\in \cB(\cH)$ satisfying $\Phi(\alpha^{\op}_g(a))=U_g\Phi(a)U_g^*$. Under these identifications, Definition \ref{def_balanced_rep}\ref{item:coherentbalanced} is precisely that $U_gU_h=U_{gh}$ and $\Hilb_\Gamma\ltimes_U \Phi$ is the associated $*$-representation of $A\rtimes_\alpha^{\op} \Gamma$ by the covariant representation $U$. This shows that $\Hilb_{\Gamma}\ltimes_{f} A\cong A\rtimes_{\alpha^{\op}}\Gamma$, where the right hand side is the full C$^*$-algebraic crossed product. Similarly, $\Hilb_\Gamma\ltimes_r A\cong A\rtimes_{\alpha^{\op},r} \Gamma$ as a direct consequence of \eqref{eq: RedGener}.
\end{example} 
\begin{rmk}\label{rmk:functoriality}
   In this remark we discuss functoriality properties of the crossed product constructions. Let $(D,\gamma,\fw)$ and $(B,\rho,\fv)$ be actions of $\cC\boxtimes \cC^\rev$.
   Then any $\cC$-cocycle morphism $\phi\colon (D,\gamma,\fw)\rightarrow (B,\rho,\fv)$ induces a $*$-homomorphism
    \[
    \bigoplus_{\pi\in \Irr(\cC)}\phi_{\pi\boxtimes \lpi}\colon \cC\ltimes_{\alg}D\rightarrow \cC\ltimes_{\alg} B.
    \]
    Moreover, if we denote by $V_{\gamma}$ and $V_\rho$ the balanced unitaries of Example \ref{eg_balanced_rep_red}. It is clear that
    \[
    \big(\bigoplus_{\pi\in \Irr(\cC)}\phi_{\upsilon\boxtimes 1_{\cC}}\otimes \phi_{\pi\boxtimes\lpi})V^\upsilon_\gamma=V^\upsilon_\rho \big(\bigoplus_{\pi\in \Irr(\cC)}\phi_{\upsilon\boxtimes 1_{\cC}}\otimes \phi_{\pi\boxtimes\lpi}\big).
    \]
    This equivariance condition for the balanced unitaries ensures that $\phi$ also induces a $*$-homomorphism 
    \begin{align*}
    \cC\ltimes_r \phi\colon\cC\ltimes_rD&\rightarrow \cC\ltimes_r B\\
    T_\xi^*V^\upsilon_\gamma T_\zeta&\mapsto T_{\phi_{1\boxtimes \pi}(\xi)}^*V_\rho^\upsilon T_{\phi_{\upsilon\boxtimes 1}(\zeta)}
    \end{align*}
    such that the diagram
    \[
    \begin{tikzcd}
        \cC\ltimes_{\alg}D \ar[rr,"\Lambda"]  \arrow[d,"\bigoplus_{\pi\in \Irr(\cC)}\phi_{\pi\boxtimes \lpi}"']&& \cC\ltimes_r D\ar[d,"\cC\ltimes_r\phi"]\\
        \cC\ltimes_{\alg} B\ar[rr,"\Lambda"]&&\cC\ltimes_r B
    \end{tikzcd}
    \]commutes.
    
    Moreover, suppose we have that $(D,\gamma,\fw)$ is of finite rank. Then for any nondegenerate $*$-representation $(\cH,\Phi)$ of $D$ and $(\rho,\fv)$-balanced representation $U$ on $(\cH,\Phi)$, we have an induced $*$-representation of $\cC\ltimes_{\alg} D$ on $\cH$ via the composition $(\cC\ltimes_{U}\Phi)\circ(\bigoplus_{\pi\in \Irr(\cC)} \phi_{\pi\boxtimes\lpi})$. As $(D,\gamma,\fw)$ is of finite rank, this representation arises from a $(\gamma,\fw)$-balanced representation by Lemma \ref{lem_balanced_rep}. In particular, for any $x\in \cC\ltimes_{\alg} D$ we have that
    \[
    \lVert\bigoplus_{\pi\in \Irr(\cC)}\phi_{\pi\boxtimes\lpi}(x)\rVert_f\leq \lVert x\rVert_f
    \]
    and thus $\bigoplus_{\pi\in \Irr(\cC)}\phi_{\pi\boxtimes\lpi}$ extends to a $*$-homomorphism from $\cC\ltimes_f D$ to $\cC\ltimes_f B$. 

    Finally, we discuss the functoriality with respect to the unitary tensor category $\cC$. Suppose we have an equivalence of unitary tensor categories $F\colon \cD\rightarrow \cC$ with quasi-inverse $\overline{F}\colon \cC\rightarrow \cD$ and denote by $\lambda\colon F \overline{F}\Rightarrow \id_{\cC}$ the unitary natural monoidal equivalence. Then note that $F$ also induces an equivalence between $\cD^\rev$ and $\cC^\rev$. Moreover, denoting $\alpha=\rho\circ F\boxtimes F$ (omitting the tensorators for convenience), we have that
    \[
    \cD\ltimes_{\alg} B\cong \cC\ltimes_{\alg} B 
    \]
    where the first $*$-algebra is formed by the action $\alpha$ and the second by $\rho$.
    Indeed, it is easy to see that the construction of $\cD\ltimes_{\alg}B$ does not depend on the choice of irreducible objects. Thus letting $\Irr(\cD)$ be $\{\overline{F}(\pi)\colon \pi\in \Irr(\cC)\}$, we have that
    \[
    \cD\ltimes_{\alg}B=\bigoplus_{\tau\in \Irr(\cD)} \alpha(\tau\boxtimes \ltau)=\bigoplus_{\pi\in \Irr(\cC)}\rho(F\overline{F}(\pi)\boxtimes F\overline{F}(\lpi)).
    \]
    It is now straightforward that $\bigoplus_{\pi\in \Irr(\cC)}\gamma(\lambda_\pi\boxtimes \lambda_{\lpi})$ is an isomorphism from $\cD\ltimes_{\alg} B$ to $\cC\ltimes_{\alg} B$ (one way to see this is that $\gamma(\lambda_\pi\boxtimes \lambda_\upsilon)\colon \gamma(F\overline{F}(\pi)\boxtimes F\overline{F}(\upsilon))\rightarrow \gamma(\pi\boxtimes \upsilon)$ is a cocycle conjugacy). We also have that $\bigoplus_{\pi\in \Irr(\cC)}\gamma(\lambda_\pi\boxtimes \lambda_{\lpi})$ extends to isomorphisms $\cD\ltimes_r B\cong \cC\ltimes_r B$ and $\cD\ltimes_f B\cong \cC\ltimes_f B$ by the previous discussion. Note that we do not need $(B,\rho,\fv)$ to be of finite rank for the latter isomorphism as $\gamma(\lambda_\pi\boxtimes \lambda_\upsilon)$ is a cocycle conjugacy rather than simply a cocycle morphism.
\end{rmk}

\bibliographystyle{abbrv}
\bibliography{QAPMemoirs}
\end{document}